\documentclass[11pt, reqno]{amsart}

\usepackage[a4paper,
            top=30mm,bottom=30mm,
            left=30mm,right=30mm]{geometry}

\usepackage{amsmath,
            amsthm,
            amsfonts,
            amssymb,
            amscd,
            mathtools,
            bm}
\usepackage{mathrsfs}
\usepackage{xcolor}
\usepackage[unicode=true,hidelinks,bookmarksdepth=2]{hyperref}
\usepackage[shortlabels]{enumitem}
\usepackage[T1]{fontenc}
\usepackage{lmodern}
\usepackage{empheq}
\usepackage{placeins}
\usepackage{float}

\usepackage{tikz}
\usepackage{graphicx}
\usepackage{subcaption, wrapfig,verbatim}

\theoremstyle{plain}
\newtheorem{theorem}{Theorem}[section]
\newtheorem{lemma}[theorem]{Lemma}
\newtheorem{corollary}[theorem]{Corollary}
\newtheorem{proposition}[theorem]{Proposition}

\theoremstyle{definition}

\theoremstyle{remark}

\numberwithin{equation}{section}
\allowdisplaybreaks

\newcommand{\rd}{\mathrm{d}}
\newcommand{\R}{\mathbb{R}}
\newcommand{\Z}{\mathbb{Z}}
\newcommand{\N}{\mathbb{N}}
\newcommand{\T}{\mathbb{T}}
\newcommand{\eps}{\varepsilon}
\newcommand{\av}[2]{\langle #1\rangle_{#2}}
\DeclareMathOperator{\dist}{dist}
\DeclareMathOperator{\sgn}{sgn}
\DeclareMathOperator{\supp}{supp}

\newcommand{\M}{\mathcal M}
\newcommand{\cB}{\mathcal B}
\newcommand{\cJ}{\mathcal J}
\newcommand{\cU}{\mathcal U}

\newcommand{\cA}{\mathcal A}
\newcommand{\wh}{\widehat}

\newcommand{\D}{\mathcal D}

\begin{document}
\title[]{Uniform quantitative bounds for the\\ bilinear Hilbert transforms}
\author[]{Nuno J. Alves}
\author[]{Loukas Grafakos}

\address[N.~J.~Alves]{
      King Abdullah University of Science and Technology, CEMSE Division, Thuwal, Saudi Arabia, 23955-6900.}
\email{nuno.januarioalves@kaust.edu.sa}

\address[L.~Grafakos]{
      University of Missouri, Department of Mathematics, Columbia MO 65211, USA.}
\email{grafakosl@umsystem.edu}

\begin{abstract}
We fix $\alpha,\beta\in\R$ with $\alpha\beta(\alpha-\beta)\ne0$. We study the directional 
bilinear Hilbert transforms,   defined for Schwartz functions $f,g$ on $\R$ by
\[
 H_{\alpha,\beta}(f,g)(x)
 =\frac{1}{\pi}\,\mathrm{p.v.}
 \int_{\R}f(x-\alpha y)\,g(x-\beta y)\,
 \frac{\rd y}{y} .
\]
We determine, up to multiplicative constants depending  only on $p_1,p_2$, the 
  behavior in $\alpha,\beta$ of the operator norm of $ H_{\alpha,\beta}$  from $L^{p_1}(\R)\times L^{p_2}(\R)$ to $L^p(\R)$ throughout the range $1<p_1,p_2\le\infty$, $1/2<p<\infty$, and $1/p=1/p_1+1/p_2$. For fixed finite $p_1,p_2$, the strong-type bounds are uniform over all nondegenerate pairs of slopes if and only if $p>1$, and the weak-type bounds are uniform if and only if $p\ge1$. For $1/2<p\le1$, the strong-type bounds remain uniform over slopes of opposite signs. At $p=1$, the strong-type norm grows logarithmically as $\beta/\alpha$ approaches one. We also obtain polynomial control in the exponents and logarithmic distributional estimates for input functions dominated by characteristic functions 
  of sets of finite measure.
\end{abstract}
\keywords{bilinear Hilbert transforms, uniform estimates, Fourier coefficients,
autocorrelation, wave packets, distribution functions}
\subjclass[2020]{42B20, 42B25}
\maketitle
\thispagestyle{empty}
%

\section{Introduction}

For Schwartz functions $f,g$ on $\R$ and real numbers
$\alpha,\beta$ with $(\alpha,\beta)\ne(0,0)$, we define
the bilinear Hilbert transform by
\begin{equation}\label{definition}
 H_{\alpha,\beta}(f,g)(x)=\frac{1}{\pi}\,\mathrm{p.v.}
 \int_{\R}f(x-\alpha y) \, g(x-\beta y)\,\frac{\rd y}{y},
 \qquad x\in\R,
\end{equation}
where the principal value is the limit of the integrals over
$|y|>\eps$ as $\eps \to 0^{\scriptscriptstyle +}$. Unless otherwise indicated, we assume throughout that the slopes $\alpha,\beta$ are nondegenerate, that is,
$\alpha\beta(\alpha-\beta)\ne0$.

Our purpose is to establish the estimate
\begin{equation}\label{norm}
 \big\|H_{\alpha,\beta}(f,g)\big\|_p
 \le \bm{C}_{\alpha,\beta}(p_1,p_2)\,
 \|f\|_{p_1}\,\|g\|_{p_2},
\end{equation}
throughout the range
\begin{equation}\label{eq:exponents}
 1<p_1,p_2\le\infty,\qquad
 \frac12<p<\infty,\qquad
 \frac1p=\frac1{p_1}+\frac1{p_2},
\end{equation}
and to determine how the best constant
$\bm{C}_{\alpha,\beta}(p_1,p_2)$ depends on the slopes $\alpha$ and $\beta$. We also keep track of its dependence on the Lebesgue exponents. We write $\|\cdot\|_q$ for the quasi-norm of $L^q=L^q(\R)$, $0<q\le\infty$, and use $1/\infty=0$
and $1/q+1/q'=1$ for $1\le q\le\infty$.

In~\cite{AG} we established~\eqref{norm} throughout the
range~\eqref{eq:exponents} in the symmetric case
$\alpha=1$, $\beta=-1$. In the present paper we address
the two questions raised in~\cite[Section~14]{AG}
concerning arbitrary slopes and logarithmic distributional
estimates.

Our proof builds on several ideas introduced in~\cite{AG}, including the selection by convolution averages, simultaneous estimates for Fourier coefficients and an averaging identity. The treatment of arbitrary slopes requires new Fourier and wave packet estimates on two possibly very different spatial scales. We also obtain a logarithmic improvement of the local estimate in~\cite{AG}, even in the symmetric case. Finally, when the two slopes are nearly equal, a separate argument is needed to establish the uniform weak $L^1$ estimate and the sharp dependence of the strong-type
bounds on the slopes.

\subsection{Main results}

To describe the dependence of the norm on the slopes, we introduce the ratios
\begin{equation}\label{ratios}
 D_1(\alpha, \beta)=\frac{|\alpha|+|\alpha-\beta|}{|\beta|},\qquad
 D_2(\alpha, \beta)=\frac{|\beta|+|\alpha-\beta|}{|\alpha|},\qquad
 D_3(\alpha, \beta)=\frac{|\alpha|+|\beta|}{|\alpha-\beta|}.
\end{equation}
Notice that all these quantities lie in $[1,\infty)$. 
The ratio $D_3(\alpha, \beta)$ is large when $\beta/\alpha$ is close to one.
The corresponding ratios for the two partial adjoints are
$D_1(\alpha, \beta)$ and $D_2(\alpha, \beta)$ (see Section~\ref{sec:adjoints}).
For $D\ge1$ and $0<q<\infty$, let
\begin{equation}\label{Phi}
 \Phi_q(D)=1+\int_1^D t^{-q}\,\rd t
 =\begin{cases}
 1+\dfrac{D^{1-q}-1}{1-q},& \qquad q\ne1,\\[2mm]
 1+\log D,& \qquad q=1 .
 \end{cases}
\end{equation}
The function $\Phi_q$ arises naturally when testing the bilinear
Hilbert transform on characteristic functions of intervals
(see Section~\ref{sec:lower}). Its integral representation is
particularly useful when $q$ is close to one and $D$ is large.

\begin{theorem}\label{main}
Let $p_1,p_2,p$ be as in~\eqref{eq:exponents} and set
\[
S_{p_1,p_2}(\alpha, \beta)=\Phi_{p_1'}(D_1(\alpha, \beta))+\Phi_{p_2'}(D_2(\alpha, \beta))+\Phi_p(D_3(\alpha, \beta)).
\]
For every pair $(\alpha,\beta)$ with $\alpha\beta(\alpha-\beta)\ne0$, the operator
in~\eqref{definition} extends to a bounded bilinear map from
$L^{p_1}(\R)\times L^{p_2}(\R)$ to $L^p(\R)$ satisfying~\eqref{norm}. Moreover, there
are absolute constants $c,C>0$ and an absolute positive integer
$M$ such that, for $1/2<p\le1$,
\begin{equation}\label{mainquasi}
 c\,\Phi_p(D_3(\alpha, \beta))^{\frac 1 p}\le \bm{C}_{\alpha,\beta}(p_1,p_2)
 \le C \,\max\{p_1',p_2'\}^M\Phi_p(D_3(\alpha, \beta))^{\frac 1 p},
\end{equation}
while, for $1\le p<\infty$,
\begin{equation}\label{mainbanach}
 c\,\big(\max\{p_1',p_2',p\}+S_{p_1,p_2}(\alpha, \beta)\big)\le \bm{C}_{\alpha,\beta}(p_1,p_2)\le C \max\{p_1',p_2',p\}^M \, S_{p_1,p_2}(\alpha, \beta).
\end{equation}
When one   of $p_1,p_2$ is infinite, the extension is defined by duality in that variable.
\end{theorem}

For each fixed pair of nondegenerate slopes, the range
\eqref{eq:exponents} is optimal (see
Proposition~\ref{prop:strongboundary}).

For fixed exponents, Theorem~\ref{main} yields the following sharp dependence of the operator norm on the slopes.

\begin{corollary}\label{sharp}
For every triple of exponents $(p_1,p_2,p)$ as in~\eqref{eq:exponents} we have
\[
 c\,\Psi_{p_1,p_2}(\alpha,\beta)\le \bm{C}_{\alpha,\beta}(p_1,p_2)
 \le C\,\Psi_{p_1,p_2}(\alpha,\beta),
\]
where $c,C>0$ depend only on $p_1,p_2$ and
\[
 \Psi_{p_1,p_2}(\alpha,\beta)=
 \begin{cases}
 D_3(\alpha,\beta)^{1/p-1},& \qquad 1/2<p<1,\\
 1+\log D_3(\alpha,\beta),&\qquad p=1,\\
 1,&\qquad p>1,\quad p_1,p_2<\infty,\\
 1+\log D_1(\alpha,\beta),& \qquad p_1=\infty,\\
 1+\log D_2(\alpha,\beta),&\qquad p_2=\infty .
 \end{cases}
\]
\end{corollary}
\begin{proof}
For $0<q<1$, $D^{1-q}\le\Phi_q(D)\le D^{1-q}/(1-q)$.
For $q>1$, $1\le\Phi_q(D)\le q'$. The assertion follows from
Theorem~\ref{main} and $\Phi_1(D)=1+\log D$.
\end{proof}

For fixed $1<p_1,p_2<\infty$, Corollary~\ref{sharp}
gives the following characterization of uniform strong-type
boundedness:
\[
 \sup_{\alpha\beta(\alpha-\beta)\ne0}
 \bm{C}_{\alpha,\beta}(p_1,p_2)<\infty
 \quad\Longleftrightarrow\quad p>1.
\]
For $1/2<p\le1$, uniform bounds still hold over any
family of slopes for which $D_3(\alpha,\beta)$ remains bounded.
In particular, this is always the case for slopes of
opposite signs, since then $D_3(\alpha,\beta)=1$.

The situation is different for weak-type estimates.
For $0<q<\infty$, we write
\[
 \|u\|_{q,\infty}
 :=\sup_{\lambda>0}\lambda|\{|u|>\lambda\}|^{1/q}.
\]
We shall show that, for fixed $1<p_1,p_2<\infty$,
\[
 \sup_{\alpha\beta(\alpha-\beta)\ne0}
 \|H_{\alpha,\beta}\|_{L^{p_1}\times L^{p_2}
 \to L^{p,\infty}}<\infty
 \quad\Longleftrightarrow\quad p\ge1.
\]
Indeed, for $p>1$ this follows from the strong-type
estimate, while for $1/2<p<1$ uniform weak-type
boundedness fails by the example in
Section~\ref{sec:lower}.

The case $p=1$ is of particular interest. Recall that
in the degenerate case $\alpha=\beta=1$ we have
\[
 H_{1,1}(f,g)=\mathcal H(fg),
\]
where $\mathcal H$ denotes the linear Hilbert transform,
which is of weak type $(1,1)$. The following theorem
shows that the logarithmic loss in Corollary~\ref{sharp}
disappears when $L^1$ is replaced by weak $L^1$.

\begin{theorem}\label{endpt:thm}
There exist absolute constants $C>0$ and $M\in\N$ such that, for every $1<r<\infty$,
\begin{equation}\label{weakone}
 \|H_{\alpha,\beta}(f,g)\|_{1,\infty}
 \le C\max\{r,r'\}^M\,\|f\|_r\,\|g\|_{r'}.
\end{equation}
More generally, if $p_1,p_2,p$ satisfy~\eqref{eq:exponents}
with $1/2<p\le1$, then
\begin{equation}\label{weakall}
 \|H_{\alpha,\beta}(f,g)\|_{p,\infty}
 \le C\, \max(p_1',p_2')^M D_3(\alpha,\beta)^{\frac 1 p-1}\,\|f\|_{p_1}\,\|g\|_{p_2}.
\end{equation}
\end{theorem}

The following theorem gives a distributional estimate for
input functions dominated by characteristic functions of sets of finite measure.

\begin{theorem}\label{th:dist}
There exist absolute constants $C>0$ and $M,N\in\N$ with the following properties. If $|f|\le\chi_A$, $|g|\le\chi_B$ for sets of finite measure,
let $D=D_3(\alpha,\beta)\ge 1$ and $E_\lambda=\{|H_{\alpha,\beta}(f,g)|>\lambda\}$.
Then for all $\lambda>0$,
\begin{equation}\label{endpt:endpoint}
 |E_\lambda|\le C\sqrt{|A||B|}
 \min\left\{ \frac{ \sqrt{D} }{ \sqrt{\lambda}}
       \left[\log\left(2+\frac1{D\lambda}\right)\right]^M,
          \frac1\lambda,\frac1{\lambda^{3/2}}\right\}.
\end{equation}
The logarithmic factor in \eqref{endpt:endpoint} can be omitted for $\lambda\ge D^{-3}[\log(2+D)]^N$ and also for $\lambda\ge D^{-2}$ with the same constant $C$.
\end{theorem}

We briefly explain the relation between the preceding theorems. We first establish the uniform weak $L^1$
estimate~\eqref{weakone} of Theorem~\ref{endpt:thm}.
This estimate plays an important role in the proof of
Theorem~\ref{th:dist}. Combining these two results,
we obtain the upper bound in~\eqref{mainquasi}, which
in turn allows us to complete the proof of
Theorem~\ref{endpt:thm}. The Banach range and the
lower bounds in Theorem~\ref{main} are treated separately.

The powers of $D_3(\alpha,\beta)$ in~\eqref{weakall} and \eqref{endpt:endpoint} are sharp, as shown in Section~\ref{sec:lower}. In Sections~\ref{sec:add}--\ref{sec:digit} we study the
dependence of the operator norm on the slopes and the exponents when both vary simultaneously. In particular,
we show that the behavior near $p=1$ differs from that near $p=1/2$. Finally, in Section~\ref{sec:rwboundary} we show that restricted weak type fails whenever one of $p_1,p_2$ is equal to one. In particular, the logarithmic factor in~\eqref{endpt:endpoint} cannot be omitted, even for fixed slopes.

\subsection{Background}

The bilinear Hilbert transforms~\eqref{definition} arise in
Calder\'on's study of commutators of singular integral
operators~\cite{calderon1965commutators}. The Fourier
multiplier of $H_{\alpha,\beta}$ is
$-i\sgn(\alpha\xi_1+\beta\xi_2)$. Its singularity along
an entire line and its invariance under translations
parallel to that line are central to the problem.

Lacey and Thiele~\cite{lacey1997p,LT} established
\eqref{norm} for fixed nondegenerate slopes in the range
$1<p_1,p_2\le\infty$ and $2/3<p<\infty$.
For distributional estimates for characteristic functions,
we refer to Bilyk and Grafakos~\cite{bilykgrafakos2006distributional}.
On the open critical line $1/p_1+1/p_2=3/2$, with
$1<p_1,p_2<2$, Di Plinio~\cite{diplinio2026critical}
obtained weak $L^{2/3}$ estimates for a class of
modulation invariant bilinear multipliers, and
Hu~\cite{hu2026weak} obtained such estimates for the
symmetric bilinear Hilbert transform.

The question of uniformity in the slopes was studied by
Thiele~\cite{thiele2002uniform}, Grafakos and Li~\cite{grafakosli}
and Li~\cite{li}. In particular, the uniform bounds of
Grafakos and Li~\cite{grafakosli} for $2<p_1,p_2<\infty$
and $1<p<2$ include the estimate at $(3,3,3/2)$,
which we shall use in our approximation arguments.
For $1<p_1,p_2<2$ and $p>2/3$, Li~\cite{li} obtained
uniform bounds when $|\alpha/\beta-1|$ is bounded below
by a positive constant. Uraltsev and Warchalski~\cite{UW}
obtained uniform bounds for $H_{1,-\beta}$, $0<\beta\le1$,
whenever $1<p_1,p_2<\infty$ and $p>2/3$.

\subsection{Outline of the proof}

The main ingredient in our proof is a local estimate for
a sum of trilinear forms over a dyadic tree, stated in
Proposition~\ref{prop:local} of Section~\ref{sec:adjoints}.

We distinguish two cases according to the relative positions
of the three points $x$, $x-\alpha y$ and $x-\beta y$.
When $D_3(\alpha,\beta)\le3$, the two input points may lie at very
different distances from $x$. When $D_3(\alpha,\beta)>3$, they are
closer to each other than either is to $x$.

In Section~\ref{endpt:app:ft} we establish simultaneous
estimates for Fourier coefficients on two spatial scales.
In Sections~\ref{endpt:sec:model}--\ref{endpt:sec:col}
we develop the wave packet estimates needed in the two
cases. In Sections~\ref{endpt:sec:variable}--\ref{endpt:sec:rest}
we combine these estimates with a selection procedure
based on convolution averages and an averaging identity
to complete the proof of Proposition~\ref{prop:local}.

In Section~\ref{sec:global} we sum the local estimates
over the trees. When $D_3(\alpha,\beta)\le3$, this yields the desired
bound at conjugate   exponents. When $D_3(\alpha,\beta)>3$, we
use the fact that both partial adjoints fall into the
first case to establish the uniform weak $L^1$ estimate
\eqref{weakone} in
Sections~\ref{endpt:p:sec:model}--\ref{sec:spread}.

In Section~\ref{sec:levels} we prove
Theorem~\ref{th:dist}, establish the upper bound
in~\eqref{mainquasi} and complete the proof of
Theorem~\ref{endpt:thm}. The upper bound in the Banach
range and the lower bounds are proved in
Sections~\ref{sec:ban} and~\ref{sec:lower}, respectively,
completing the proof of Theorem~\ref{main}.

Sections~\ref{sec:add}--\ref{sec:digit} concern the
simultaneous dependence on the slopes and the exponents.
Finally, in Section~\ref{sec:rwboundary} we establish
the failure of restricted weak type when one of the
input exponents is equal to one.

\subsection*{Notation and conventions}

For $u\in L^1(\R)$, we use the conventions
\[
 \widehat u(\xi)=\int_\R u(x)e^{-2\pi i x\xi}\,\rd x,
 \qquad
 \check u(x)=\int_\R u(\xi)e^{2\pi i x\xi}\,\rd\xi
\]
for the Fourier transform and the inverse Fourier
transform, respectively.

We write $\log$ for the natural logarithm and set $\log_+ x=\max\{0,\log x\}$. We denote by $\M$ the uncentered Hardy--Littlewood maximal operator.

Unless otherwise indicated, the constants $c,C>0$ and
the exponents $K\in\N$ are absolute and may change from
one occurrence to the next.

\section{Normalization of the slopes and the local estimate}
\label{sec:adjoints}

The purpose of this section is to state the local estimate
that will be used to prove our main results. We first
record some elementary identities concerning the partial
adjoints of $H_{\alpha,\beta}$ and reduce the analysis
to two cases according to the relative positions of
$\alpha,\beta$ and~$0$.

\subsection{Partial adjoints}

Let $s_1=\alpha$, $s_2=\beta$ and $s_3=0$. For Schwartz
functions $f_1,f_2,f_3$ on $\R$ and any permutation
$(i,j,k)$ of $(1,2,3)$, we have
\begin{equation}\label{adjoint}
 \int_\R H_{\alpha,\beta}(f_1,f_2)(x)\,f_3(x)\,\rd x
 =
 \int_\R H_{s_j-s_i,s_k-s_i}(f_j,f_k)(x)\,f_i(x)\,\rd x.
\end{equation}
Indeed, writing $t$ for the integration variable in
\eqref{definition}, the change of variables $u=x-s_it$
gives
\[
 x-s_jt=u-(s_j-s_i)t,\qquad
 x-s_kt=u-(s_k-s_i)t.
\]
Applying this change of variables to the integrals over
$\eps<|t|<R$ and letting $\eps\to0$ and $R\to\infty$
gives~\eqref{adjoint}. The passage to the limit follows
from the rapid decay of the functions and the cancellation
of the kernel at the origin.

By the $L^3\times L^3\to L^{3/2}$ bound of Grafakos
and Li~\cite{grafakosli}, identity~\eqref{adjoint}
extends by approximation to all $f_1,f_2,f_3\in L^3(\R)$.

Note that the ratio $D_3(s_j-s_i,s_k-s_i)$ associated with the operator
on the right-hand side of~\eqref{adjoint} is
\[
 \frac{|s_j-s_i|+|s_k-s_i|}{|s_j-s_k|}=D_i(\alpha,\beta).
\]
This explains the introduction of the three ratios
in~\eqref{ratios}.

For $p\ge1$, set
\[
 (q_1,q_2,q_3)=(p_1,p_2,p'),\qquad
 \frac1{q_1}+\frac1{q_2}+\frac1{q_3}=1.
\]
By duality, identity~\eqref{adjoint} gives
\[
 \bm{C}_{\alpha,\beta}(p_1,p_2)
 =\bm{C}_{s_j-s_i,s_k-s_i}(q_j,q_k).
\]
This remains valid when one of the exponents $q_i$ is
infinite, since the $L^1$ norm can be computed by testing
against smooth compactly supported functions bounded by one.

For example, if $p_1=\infty$ and $p=p_2$, once the
boundedness of $H_{\beta-\alpha,-\alpha}$ from
$L^p\times L^{p'}$ to $L^1$ has been established,
we define $H_{\alpha,\beta}(f,g)$ by
\[
 \int_\R H_{\alpha,\beta}(f,g)\,h\,\rd x
 =\int_\R f\,H_{\beta-\alpha,-\alpha}(g,h)\,\rd x,
 \qquad h\in L^{p'}.
\]
The right-hand side defines a bounded linear functional
on $L^{p'}$ and hence determines an element of $L^p$.
For fixed $g$, this extension is continuous from
$L^\infty$ with its weak-star topology to $L^p$ with
its weak topology. The case $p_2=\infty$ follows by
interchanging the input functions.

\subsection{Normalization of the slopes}

Suppose that the consecutive distances between the
three points $0,\alpha,\beta$, arranged in increasing
order, are $a,b>0$. The corresponding ratios
in~\eqref{ratios}, in the same order, are
\[
 1+\frac{2a}{b},\qquad 1,\qquad 1+\frac{2b}{a}.
\]
In particular, at most one of $D_1(\alpha,\beta),D_2(\alpha,\beta),D_3(\alpha,\beta)$ can exceed
three. Thus, if $D_3(\alpha,\beta)>3$, both partial adjoints have
their corresponding ratio bounded by three.

Since
\[
 H_{r\alpha,r\beta}
 =\sgn(r)H_{\alpha,\beta},\qquad r\ne0,
\]
we may rescale both slopes by the same nonzero constant.
We may also interchange the two slopes together with
their corresponding inputs.

Writing $D=D_3(\alpha,\beta)$, we distinguish two cases.

\begin{itemize}
\item If $D\le3$, we normalize the slopes to
\[
 1,-\gamma,\qquad
 0<|\gamma|\le1,\qquad 1+\gamma\ge\frac12.
\]
Indeed, we may assume that $|\alpha|\ge|\beta|$ and
take $\gamma=-\beta/\alpha$. The last inequality follows
from
\[
 D=\frac{1+|\gamma|}{1+\gamma}\le3.
\]

\item If $D>3$, the slopes have the same sign and their
absolute values differ by a factor of less than two.
We normalize them to
\[
 1+\delta,1,\qquad 0<\delta<1.
\]
In this case,
\[
 D=1+\frac2\delta.
\]
\end{itemize}

We shall refer to these two cases as \emph{separated
slopes} and \emph{nearly equal slopes}, respectively.

\subsection{The local estimate}

We denote the normalized slopes by $a_1,a_2$ and write
\[
 y=x-a_1t,\qquad z=x-a_2t.
\]
Let $\rho$ and $\psi$ be the Schwartz functions chosen
in Section~\ref{endpt:sec:model}, satisfying
\[
 \sum_{n\in\Z}\rho(x-n)=1,\qquad
 \sum_{j\in\Z}\widehat\psi(2^j\xi)
 =-i\sgn(\xi),\quad \xi\ne0.
\]
The same functions are used in both cases.

For a dyadic interval $J$ with center $o_J$ and length
$s=|J|$, define
\[
 \Lambda_J(f,g,h)
 :=
 \iint_{\R^2}
 \rho\left(\frac{x-o_J}{s}\right)
 f(y)g(z)h(x)
 \psi\left(\frac{t}{s}\right)
 \frac{\rd t}{s}\,\rd x.
\]
For Schwartz functions $f,g,h$, we have
\[
 \int_\R H_{a_1,a_2}(f,g)(x)\,h(x)\,\rd x
 =
 \lim_{N\to\infty}
 \sum_{j=-N}^N\sum_{|J|=2^j}\Lambda_J(f,g,h).
\]
Indeed, at fixed length $s$ the centers are $s(n+1/2)$,
$n\in\Z$. Applying the partition identity at $x/s-1/2$
removes the spatial cutoff and gives the trilinear form
associated with the multiplier
\[
 \widehat\psi\big(s(a_1\xi_1+a_2\xi_2)\big).
\]
The identity follows by Fourier inversion and dominated
convergence, since $\widehat\psi$ is compactly supported away from the origin and its dyadic dilates therefore have
bounded overlap.

The change of variables $(x,t)\mapsto(y,z)$ gives
\[
 x=\frac{a_1z-a_2y}{a_1-a_2},\qquad
 t=\frac{z-y}{a_1-a_2},\qquad
 \rd x\,\rd t=\frac{\rd y\,\rd z}{|a_1-a_2|}.
\]
Since
\[
 \max\{|a_1|,|a_2|\}\le2,\qquad
 \frac1{|a_1-a_2|}\le D,
\]
the rapid decay of $\rho$ and $\psi$ implies that,
for every $m\ge1$, the absolute value of the kernel
in the variables $y,z$ is bounded by
\begin{equation}\label{endpt:dec}
 C_m\frac{D}{s}
 \prod_{u\in\{x,y,z\}}
 \left(1+\frac{\dist(u,J)}{s}\right)^{-m}.
\end{equation}

We take dyadic intervals to be half-open and denote by
$rJ$ the concentric dilate of $J$ by a factor $r>0$.
For a bounded interval $V$ of positive length, we write
\[
 \av{u}{V}:=\frac1{|V|}\int_V u(x)\,\rd x.
\]
A \emph{dyadic tree} with top $I$ is a finite collection
$\cB$ of dyadic subintervals of $I$ containing $I$ and
every dyadic interval between any member of $\cB$ and $I$.

We can now state the main local estimate. Recall that $D=D_3(\alpha,\beta)\ge1$.

\begin{proposition}\label{prop:local}
Let $\cB$ be a dyadic tree with top $I$ and let
$0<a,b\le1$. Suppose that $f,g,h$ are supported on $I$
and satisfy
\[
 |f|\le\chi_F,\qquad |F|\le a|I|,\qquad
 |g|,|h|\le1,
\]
for some measurable set $F\subseteq\R$. Assume also that
\[
 \av{|g|}{V}\le b
\]
for every bounded interval $V$ containing some
$J\in\cB$. Then
\begin{equation}\label{endpt:localboth}
 \sum_{J\in\cB}|\Lambda_J(f,g,h)|
 \le C\,D\,a\,b\, |I|
 \left[\log\left(2+\frac{D}{ab}\right)\right]^K,
\end{equation}
where $C>0$ and $K\in\N$ are absolute constants.
\end{proposition}

For intervals of a fixed length $s$, the estimate
holds without the logarithmic factor. Indeed, summing
over successive dilates of $J$, we obtain
\[
 \int_\R |g(z)|
 \left(1+\frac{\dist(z,J)}s\right)^{-4}\,\rd z
 \le C\, b\, s.
\]
Since
\[
 \sum_{|J|=s}
 \left(1+\frac{\dist(y,J)}s\right)^{-4}\le C,
\]
it follows from~\eqref{endpt:dec} that
\[
 \sum_{\substack{J\in\cB\\|J|=s}}
 |\Lambda_J(f,g,h)|
 \le C\,D\,b\, \|f\|_1
 \le C\, D\, a\, b\, |I|.
\]
The difficulty is to sum over all lengths with a bound
independent of the depth of the tree.

Note also the asymmetry of the hypotheses on $f$
and $g$. For $f$ we only require a bound on the measure
of a set on which it is supported, whereas for $g$ we require bounds on
its averages. This distinction will be important in
the selection procedure of Section~\ref{endpt:sec:variable}.

The proof of Proposition~\ref{prop:local} occupies
Sections~\ref{endpt:app:ft}--\ref{endpt:sec:rest}.
In Section~\ref{sec:global} we show how the local
estimate leads to distributional estimates for
$H_{\alpha,\beta}$.

\section{Simultaneous Fourier estimates on two spatial scales}\label{endpt:app:ft}

We shall choose a Fourier projection of the first input using
information about the second input $g$. A frequency is to be
retained if it passes a test on \emph{some} interval. Thus the
interval may vary with the frequency. Furthermore, the spatial scale
of $g$ can be much smaller than the length of the testing interval.
We first formulate the estimate which allows us to make all these
choices simultaneously.

Let $O$ be a bounded interval and let $\cA$ be a finite tree obtained
by successive bisections, with top $O$ and containing all intermediate
ancestors. All dyadic intervals in this section are relative to $O$.
Given $0<|\gamma|\le1$, let
$\delta$ be the dyadic number satisfying $|\gamma|\le\delta<2|\gamma|$.
Denote by $\D_\delta(V)$ the partition of $V$ into dyadic intervals
of length $\delta|V|$, including the case $\delta=1$.
For $0\le g\le1$ on $O$ set
\[
 m_D=\av gD,\qquad
 Q_V(\xi)=\frac{1}{|V|}\sum_{D\in\D_\delta(V)}
   \frac{|D|}{m_D}\left|\frac1{|D|}\int_D g(x)e^{-2\pi i x\xi}\,\rd x\right|^2.
\]
A summand with $m_D=0$ is zero, since $g=0$ almost everywhere on $D$. Throughout this section we assign the value zero to $0/0$.
For a measurable $F\subseteq O$ suppose that
\begin{equation}\label{endpt:caps}
 \av gV\le c,\qquad \av{\chi_F}V\le d_0
                       \qquad(V\in\cA).
\end{equation}
The normalization by $m_D$ allows the density to vary among
the shorter intervals without restriction, since the term
corresponding to $D$ is at most $|D|m_D/|V|$. In particular
$Q_V(\xi)\le\av gV\le c$.

Let $N$ be sufficiently large, $L=\log(2N)$, $Z=L^4$,
$e^{-Z}\le c\le1$, $0\le d_0\le1$ and $N^{-1}\le v_0\le1$.
We are given finitely many intervals $B_i\subseteq O$, of arbitrary
positive lengths $k_i$, and functions $U_i$ with
\[
 \supp U_i\subseteq B_i,\qquad \sum_i |U_i|\le\chi_F .
\]
We call each pair $(B_i,U_i)$ a copy. The same interval may occur
many times. Transfer $U_i$ to a function $u_i$ on $\T=\R/\Z$
by setting $u_i(x)=U_i(\inf B_i+k_i x)$ for $0\le x<1$. Write
\[
 \mu_i=\int_\T |u_i(x)|\,\rd x,\qquad
 w_{i,n}=|\wh u_i(n)|^2
       =\left|\int_0^1 u_i(x)e^{-2\pi i n x}\,\rd x\right|^2 .
\]
The selection of the first input in Section~\ref{endpt:sec:variable} will supply
the following hypothesis. Assume, for every bounded $P\ge0$ on $\T$, that
\begin{equation}\label{endpt:mix}
 \||u_i|*P\|_2^2\le C_0\mu_i
 (v_0\|P\|_1^2+\eta\|P\|_\infty\|P\|_1),\qquad
 0\le\eta\le c\,e^{-C_f L^2}.
\end{equation}
Here all norms and convolutions are on the circle with normalized Lebesgue
measure.

\begin{theorem}\label{endpt:normalized}
Under the above assumptions, for $C_f$ sufficiently large in terms of $C_0$,
\begin{equation}\label{endpt:normalgoal}
 \sum_i k_i\sum_{n\in\Z} w_{i,n}
 \sup_{\substack{V\in\cA,\ V\supseteq B_i\\|\gamma k_i\xi-n|\le N^{10}}}Q_V(\xi)
 \le C Z^2 L^5\,v_0d_0 c|O| .
\end{equation}
The supremum is over $V$ and $\xi\in\R$ and is zero for an empty
family. The constant $C$ depends only on $C_0$. The bound is independent of the
slope, the depth of the tree,
the number of copies and the lengths of their intervals.
\end{theorem}

Parseval's identity gives $\sum_n w_{i,n}\le\mu_i$, so that
\eqref{endpt:caps} alone yields the bound $d_0 c|O|$. Our purpose
is to gain the factor $v_0$, allowing powers of $L$.

For a fixed $V$ the square in $Q_V$ suggests expanding an
even power and using the convolution hypothesis. The difficulty
with a different $V$ for each $n$ is that the factors in such
an expansion no longer come from the same function on the same
interval. We shall first obtain the gain in an even moment estimate
with a common weight. The rest of
the argument will enable us to use the moment estimate in spite
of the supremum in~\eqref{endpt:normalgoal}.

We begin by recording a sufficient condition for the convolution
estimate on the circle. In particular, the use of Fourier series
will require no periodicity assumption on the original sets.

\begin{lemma}\label{endpt:circlemix}
Suppose $|U_i|\le\chi_{B_i}$ and
\[
 \|\chi_X*\chi_Y\|_2^2\le v_0|X||Y|^2
\]
on $\R$ for all measurable $X\subseteq\{U_i\ne0\}$ and
$Y\subseteq B_i$ with $|Y|\ge\eta k_i$. Then the convolution
inequality of~\eqref{endpt:mix} holds with an absolute constant $C_0$.
\end{lemma}

\begin{proof}
If $|Y|<\eta k_i$, Young's inequality bounds the square of the norm
by $\eta k_i |X||Y|$. The convolution is supported in an interval
of length $2k_i$. Thus in periodizing it with period $k_i$ at
most two terms overlap almost everywhere. Dividing the squared
norm by $k_i^3$ to pass to the circle of measure one, we obtain,
in the new coordinates,
\[
 \|\chi_X*\chi_Y\|_2^2\le 2 |X|(v_0|Y|^2+\eta|Y|)
\]
for arbitrary $Y\subseteq\T$. For $Y_t=\{P>t\}$, write
$P=\int_0^{\|P\|_\infty}\chi_{Y_t}\,\rd t$. By Cauchy--Schwarz,
omitting empty levels,
\[
 \|\chi_X*P\|_2^2
 \le \|P\|_1\int_0^{\|P\|_\infty}
            \frac{\|\chi_X*\chi_{Y_t}\|_2^2}{|Y_t|}\,\rd t
 \le 2|X|(v_0\|P\|_1^2+\eta\|P\|_\infty\|P\|_1).
\]
Set $X_s=\{|u_i|>s\}$. Since $|u_i|\le1$, Cauchy--Schwarz
in $s$ and the preceding estimate give
\[
 \big\||u_i|*P\big\|_2^2
 \le\int_0^1\|\chi_{X_s}*P\|_2^2\,\rd s
 \le 2\mu_i\big(v_0\|P\|_1^2+\eta\|P\|_\infty\|P\|_1\big).
\]
Thus we may take $C_0=2$ in~\eqref{endpt:mix}.
\end{proof}

\subsection{An even moment with an autocorrelation weight}

For a function $a$ on the line set
\[
 A_a(y)=\int_\R a(x+y)\overline{a(x)}\,\rd x
\]
and use the analogous notation on $\T$. The identity
$\wh{A_a}=|\wh a|^2$ explains the use of this weight. When we
expand an even power of the modulus of a sum of exponentials
with nonnegative coefficients and integrate against $A_a$,
each resulting Fourier factor is nonnegative. Moreover, the square in the
definition of $Q_V$ is itself the Fourier transform of an
autocorrelation, after rescaling the interval $D$.

Fix a copy and suppress $i$ in $k_i,u_i,\mu_i,w_{i,n}$.
For finitely many disjoint finite sets of integers $\mathcal N_b$,
a length $\ell\ge|\gamma|k$ and frequencies with
$|\gamma k\xi_n-n|\le 2N^{10}$, set
\[
 W(y)=\left(\sum_b\left|\sum_{n\in\mathcal N_b}w_n
                      e^{-2\pi i\ell\xi_n y}\right|^2\right)^{1/2}.
\]
We claim that if $0\le a\le1$ is supported on $[0,1]$ and $m=\int a\,\rd x$,
then for every even integer $q\ge2$,
\begin{equation}\label{endpt:mom}
 \int_\R A_a(y) W(y)^q\,\rd y\le (C\mu)^q
       \big(v_0^q m^2+(1+2qN^{10})\eta m\big).
\end{equation}

First write $G=|u|$ and, for $P\ge0$ bounded on the circle, set
\[
 I_j(P)=\int_\T A_P(y) A_G(y)^j\,\rd y .
\]
We have $I_0(P)=\|P\|_1^2$ and $I_1(P)=\|G*P\|_2^2$.
To pass from one power to the next, multiply $P$ by a translate
of $G$ and integrate. Indeed, writing $P_t(x)=P(x)G(x+t)$,
we have $\int_\T A_{P_t}(y)\,\rd t=A_P(y)A_G(y)$, whence
\[
 I_{j+1}(P)=\int_\T I_j(P_t)\,\rd t .
\]
Since $\int_\T\|P_t\|_1^2\,\rd t=I_1(P)$,
$\int_\T\|P_t\|_1\,\rd t=\mu\|P\|_1$ and
$\|P_t\|_\infty\le\|P\|_\infty$, induction gives
\[
 I_j(P)\le (C\mu)^j
        (v_0^j\|P\|_1^2+\eta\|P\|_\infty\|P\|_1).
\]
In fact the induction step gives the upper bound
$(C\mu)^j(v_0^j I_1(P)+\eta\mu\|P\|_\infty\|P\|_1)$, so that
\eqref{endpt:mix} applies with $C=C_0+1$ in the induction.

Write $\sigma\bm n=\sum_{s\le q/2}n_s-\sum_{s>q/2}n_s$ for
$\bm n\in\Z^q$. Since $\wh{A_u}(n)=w_n$, $\sum_n w_n\le\mu$
and $|A_u|\le A_G$, expansion of $|A_u|^q$ gives
\begin{equation}\label{ft:tuple}
 \sum_{\bm n\in\Z^q}\Big(\prod_{s=1}^q w_{n_s}\Big)
 |\wh P(\sigma\bm n)|^2=\int_\T A_P |A_u|^q\,\rd y\le I_q(P).
\end{equation}
Here $P$ is nonnegative, as required in~\eqref{endpt:mix}, and $|\wh P|^2$ is even. The Fourier series for $A_u$ converges absolutely since $\sum_n w_n\le\mu$.

We now expand $(W^2)^{q/2}$. The indices $n_s$ and $n_{s+q/2}$
must belong to the same group for $1\le s\le q/2$. By disjointness
of the groups each ordered tuple occurs at most once.
The integral against $A_a$ supplies the factor
\[
 \big|\wh a\big(\lambda(\sigma\bm n+\Delta_{\bm n})\big)\big|^2,
 \qquad \lambda=\frac{\ell}{|\gamma| k}\ge1,\qquad
 |\Delta_{\bm n}|\le2qN^{10},
\]
where $\Delta_{\bm n}$ is the signed sum of the errors
$\gamma k\xi_{n_s}-n_s$. We used evenness to allow either sign
of $\gamma$. All terms are nonnegative, so we may drop the
restriction on the pairs of indices.

To compare these factors with those in~\eqref{ft:tuple}, let
$H_0=1+2qN^{10}$ and split $[0,\lambda]$ into at most
$2\lambda H_0$ intervals $D$ of length at most $1/H_0$.
Set $A(x)=\lambda^{-1}a(x/\lambda)$.
For $D=[d,b)$ and $d\le t\le b$ write
\[
 J_t(l)=\int_d^t A(x)e^{-2\pi i l x}\,\rd x,\qquad
 m'_D=\int_D A(x)\,\rd x .
\]
Translating the interval supporting $A\chi_{[d,t]}$ into $[0,1]$
changes only the phase of its Fourier coefficient. Thus by
\eqref{ft:tuple} the norm of $(J_t(\sigma\bm n))_{\bm n}$ in
$\ell^2$ with weights $\prod_s w_{n_s}$ is bounded by
\[
 (C\mu)^{q/2}
 \left(v_0^{q/2}m'_D+\sqrt{\eta m'_D/\lambda}\right).
\]
Integration by parts gives, for $l=\sigma\bm n$ and
$\Delta=\Delta_{\bm n}$,
\[
 \int_D A(x)e^{-2\pi i (l+\Delta)x}\,\rd x
 =e^{-2\pi i\Delta b}J_b(l)
  +2\pi i\Delta\int_d^b e^{-2\pi i\Delta t}J_t(l)\,\rd t .
\]
Since $|\Delta||D|\le1$, Minkowski's inequality gives the same
bound for the left side in the weighted space, up to a factor
$1+2\pi$. Sum over $D$, using
$\sum_D\sqrt{m'_D}\le (2\lambda H_0m)^{1/2}$, and square the
result to obtain~\eqref{endpt:mom}.

\subsection{Two inequalities for weighted averages}

We shall use the same elementary observation twice. First we shall
refine weights in order to approximate $g$ by trigonometric
polynomials. Later we shall apply the inequalities to ordinary
averages over nested dyadic intervals.

Consider a finite rooted tree. Assign to each vertex $A$ a mass
$\tau_A>0$ and a number $z_A\ge0$. At each nonterminal vertex
assume that
\[
 \sum_B \tau_B=\tau_A,\qquad
 \sum_B \tau_B z_B=\tau_A z_A,
\]
where the sums are over its children. For example, if a weight
$w_A$ is the sum of the weights of its children, we may take
$\tau_A=\int w_A\,\rd x$ and $z_A=\tau_A^{-1}\int g w_A\,\rd x$, omitting weights
of zero integral.

\begin{lemma}\label{ft:averages}
Let $A_0$ be the root, $z_0=z_{A_0}$ and $\mathcal L$ the set of
terminal vertices. Set $\varphi(t)=t\log t$ for $t>0$, $\varphi(0)=0$ and
\[
 \mathcal H=\sum_{B\in\mathcal L}\tau_B\varphi(z_B)
                      -\tau_{A_0}\varphi(z_0).
\]
Denote by $B^-$ the parent of $B$ and by $z_B^*$ the largest
value on the path from $A_0$ to $B$, including both endpoints.
Then
\begin{align}
 \sum_{B\ne A_0}\tau_B
   \frac{(z_B-z_{B^-})^2}{z_B+z_{B^-}}&\le2\mathcal H,
        \label{ft:inc}\\
 \sum_{B\in\mathcal L}\tau_B z_B^*
       &\le2\big(\tau_{A_0}z_0+\mathcal H\big).
       \label{ft:maximal}
\end{align}
\end{lemma}

\begin{proof}
For $s>0$ and $t\ge0$,
\[
 \varphi(t)-\varphi(s)-\varphi'(s)(t-s)\ge\frac{(t-s)^2}{2(t+s)}
\]
by integrating $\varphi''(u)=1/u$ between $s$ and $t$, and by
continuity at zero. Sum over the children of a vertex with
$s=z_A$, using the two identities for the masses. The linear
terms cancel. When $s=0$ the children also have value zero.
Summation over the tree now gives~\eqref{ft:inc} by telescoping.

For~\eqref{ft:maximal} we may assume $z_0>0$. If $\lambda>z_0$,
consider the first vertex where $z_A\ge\lambda$ along each path
on which this occurs. Summing the two identities down to the
terminal descendants of each such vertex gives
\[
 \lambda\sum_{\substack{B\in\mathcal L\\ z_B^*\ge\lambda}}\tau_B
 \le\sum_{\substack{B\in\mathcal L\\ z_B^*\ge\lambda}}\tau_B z_B .
\]
Integrating against $\rd\lambda/\lambda$ from $z_0$ to infinity,
we obtain
\begin{align*}
 \sum_{B\in\mathcal L}\tau_B z_B^*
 &\le\tau_{A_0}z_0+
          \sum_{B\in\mathcal L}\tau_B z_B\log(z_B^*/z_0)\\
 &\le\tau_{A_0}z_0+\mathcal H+
                   \tfrac12\sum_{B\in\mathcal L}\tau_B z_B^* .
\end{align*}
In the last line we used $s\log(t/s)\le t/e$ for $0<s\le t$,
with the summand interpreted as zero at $s=0$.
\end{proof}

We may keep only some vertices, provided we keep the root and all
terminal vertices. Indeed, joining each retained vertex to its
nearest retained ancestor preserves both identities for the
masses. This allows us to estimate differences between averages
at widely separated stages of a refinement.

\subsection{Approximation on the tree}\label{endpt:learn}

The next step replaces $g$ on a testing node by a sum of restrictions
of trigonometric polynomials. Two features of the construction will
be used together. The number of frequencies chosen along a path will
be bounded by a fixed power of $N$, apart from a small exceptional
set. Also, each frequency chosen at a node $V$ will be common to
all $D\in\D_\delta(V)$. The coefficients may depend on $D$.

Each update will produce a convex combination of weighted
averages of $g$. When the Fourier coefficient of the error at
some frequency $\xi$ is too large, we refine each weight by
multiplying it by the three functions
\[
 q_j(x)=\frac{1+\cos(2\pi(\xi x-j/3))}{3},
 \qquad j=0,1,2 .
\]
They are nonnegative, and
\begin{equation}\label{ft:split}
 \sum_{j=0}^2 q_j(x)=1,\qquad
 \sum_{j=0}^2 e^{-2\pi i j/3}q_j(x)=\tfrac12 e^{-2\pi i x\xi}.
\end{equation}
The second identity will show that a large Fourier coefficient
forces a substantial change in the weighted averages. The advantage
of~\eqref{ft:inc} here is that the sum of these changes is
controlled by the local mass times a logarithm, even for very
small densities.

Number the successive updates along each path in $\cA$, beginning at
one. Several updates at the same $V$ are allowed. Each acts on
all the short intervals $D\in\D_\delta(V)$ at once. These short
intervals themselves form a collection of dyadic trees with tops $\D_\delta(O)$, since
$D$ determines $V$ as its ancestor $\log_2(1/\delta)$ levels above it.
On each short interval keep a list of approximations to $g$,
which we call predictions. The list is initially empty.
The current prediction $p$ is the last in the list, or zero when
the list is empty. On entry to a new $D$, restrict the old predictions
to $D$. If any has average greater than $16m_D$, erase the list on
$D$ and start afresh. Call this a reset.

At $V$, if there is a real $\xi$ with
\begin{equation}\label{endpt:trigger}
 \sum_{D\in\D_\delta(V)}
       \left|\int_D(g-p)(x)e^{-2\pi i x\xi}\,\rd x\right|
                 >c N^{-6}|V|,
\end{equation}
choose one such $\xi$. On each short top start with the weight
one. At a spatial subdivision restrict the weights to the new
intervals. At an update, on every $D\in\D_\delta(V)$, replace
each current weight $w_s$ by $w_{sj}=w_s q_j$, $j=0,1,2$, where
$s$ lists the choices of indices in all preceding updates.
Form the new prediction on $D$ by putting
\[
 t_{sj}=\frac{\int_D g\,w_{sj}\,\rd x}{\int_D w_{sj}\,\rd x},
 \qquad p_{\rm new}(x)=\sum_{s,j}w_{sj}(x)t_{sj}.
\]
A coefficient with zero denominator can be set to zero.
Since the weights sum to one, $0\le p_{\rm new}\le1$ and
$\av{p_{\rm new}}D=m_D$. Append $p_{\rm new}$ to the list and
repeat the test. A reset erases only the list of predictions.
The weights are always retained.

Locally in this proof set $M=\lceil N^{60}\rceil$. If the number of updates along
a path reaches $M$, set this long interval and its descendants
aside. Otherwise, when~\eqref{endpt:trigger} fails for every
frequency, call $V$ passed, record its current prediction $p_V$
and proceed to its children. On a passed interval
$\av{p_V}D\le16m_D$. Each absolute integral
in~\eqref{endpt:trigger} is therefore at most $17|D|m_D$.
Consequently, for every $\xi\in\R$,
\begin{equation}\label{endpt:residual}
 \frac1{|V|}\sum_{D\in\D_\delta(V)}
    \frac{|\wh{(g-p_V)\chi_D}(\xi)|^2}{|D|m_D}
 \le 17 c N^{-6}.
\end{equation}

We next estimate the contribution of the resets. The weights on a short
top and its descendants, extended by zero off their intervals,
form a tree as in Lemma~\ref{ft:averages}. In a spatial subdivision
we include both children, terminating one if the corresponding
long interval is absent. The values at the vertices are the
weighted averages of $g$, computed also at spatial subdivisions.
The total of $\mathcal H$ over all the trees is at most
\[
 -\sum_{D\in\D_\delta(O)}|D|\varphi(m_D)
 \le -|O|\varphi(\av gO)\le c\log(e/c)|O|\le C c Z |O|
\]
by convexity and the fact that $\varphi$ is nonpositive on $[0,1]$.

Divide each tree into successive parts, starting at its root
or at a reset and ending at the next reset or termination on
each path. A reset occurs on entry to a short interval, before
any updates there. Include the resetting vertices both as ends
of one part and as roots of the next. The quantities $\mathcal H$
for all these parts add up to the original total. At a reset on
$D$, let $z_s^*$ be the largest weighted average along the
preceding part ending in the weight $w_s\chi_D$. Then
$\sum_s w_s(x)z_s^*$ dominates every prediction on the erased
list, for $x\in D$. Indeed, each earlier weight is the sum on $D$
of its descendants and its coefficient is at most each of their
corresponding maxima. Thus
\[
 \sum_s z_s^*\int_D w_s(x)\,\rd x\ge16\int_D g(x)\,\rd x .
\]
At a start on $D$, the sum of the masses times the starting
averages equals $\int_D g\,\rd x$. Applying~\eqref{ft:maximal} on all
parts and putting $B=\sum_{D\ {\rm reset}}\int_D g\,\rd x$, we obtain
\[
 16B\le 2\left(\int_O g\,\rd x+B+C cZ|O|\right),\qquad
 \sum_{D\ {\rm start}}\int_D g\,\rd x\le C cZ|O|.
\]
In the second sum we include all the short tops.

\subsection{Differences of successive approximations}

We shall need differences over entire blocks of updates, since
a prediction may involve many more than $L$ frequencies. We
shall recover it by a telescoping sum with at most $CL$ terms.

A block $[a,b)$ of indices represents the updates $a+1,\ldots,b$.
On a short interval at update $b$ use the block if there was no
reset between updates $a+1$ and $b$. A reset immediately before
update $a+1$ is allowed. Write $p^+$ for the prediction just after
update $b$, and $p^-$ for the current one just before update $a+1$,
restricted to this short interval. On unused intervals take both
to be zero. Set
\begin{equation}\label{endpt:xr}
 h=p^+-p^-,\qquad r=p^++p^-,\qquad X=|h|^2/r .
\end{equation}

For any disjoint family of index blocks, the sum of the integrals
of $X$ over all their ending intervals is at most $C cZ|O|$. In fact, if
the first update of the block is the first of a part then
$p^-=0$, $X=p^+$. For a given part start, the short ending
intervals of such used blocks are disjoint, since along each path
only one of the disjoint blocks can include that first update.
The mean identity for $p^+$ and the preceding estimate for starts
give the desired bound for these terms.

On the other used intervals $p^-$ was formed at update $a$.
Write $t_s$ for the coefficient at the end of the block and
$t_s^-$ for the coefficient of its ancestor at update $a$.
Since the weights at update $b$ refine the earlier ones,
\[
 X(x)\le \sum_s w_s(x)
             \frac{(t_s-t_s^-)^2}{t_s+t_s^-}
\]
by Cauchy--Schwarz. After integration each weight gives the mass
of its vertex. Retain the vertices immediately after updates
at the ordered block endpoints, together with the roots and
terminal vertices. On the paths under consideration the
endpoints $a,b$ are consecutive among these retained indices.
Thus~\eqref{ft:inc} bounds the sum of the integrals of the right
side by $CcZ|O|$. For blocks starting a new part the same
estimate holds upon setting $t_s^-=0$, since the right side then
equals $p^+$. In particular the bound holds before applying
Cauchy--Schwarz.

Apply this conclusion to blocks of one update each. For an update
on $V$, write $t_s^-$ for the previous coefficient on each $D$,
using zero if its list is empty. Then $p=\sum_s w_s t_s^-$ on $D$.
By the definition of $t_{sj}$ and~\eqref{ft:split},
\[
 \sum_{s,j}e^{-2\pi i j/3}\int_D w_{sj}(x)(t_{sj}-t_s^-)\,\rd x
    =\frac12\int_D(g-p)(x)e^{-2\pi i x\xi}\,\rd x .
\]
Taking absolute values and summing in $D$ gives a lower bound
$c N^{-6}|V|/2$ by~\eqref{endpt:trigger}. On the other hand
$\int_V\sum_{s,j} w_{sj}(t_{sj}+t_s^-)\,\rd x\le17c|V|$, by the bounds
on the means of the predictions. Hence Cauchy--Schwarz gives
\[
 \int_V\sum_{s,j}w_{sj}
          \frac{(t_{sj}-t_s^-)^2}{t_{sj}+t_s^-}\,\rd x
       \ge cN^{-12}|V|/68 .
\]
Here the coefficients are understood separately on the short
intervals. Summing over the updates, we conclude that
\begin{equation}\label{endpt:updatecount}
 \sum_{\rm updates}|V|\le C N^{12} Z |O|\le N^{13}|O| .
\end{equation}
Let $n(x)$ count the updates on intervals containing $x$, counting
each update separately even when several occur on the same interval.
The set put aside is contained in $\{n\ge M\}$. By~\eqref{endpt:updatecount}
and $M=\lceil N^{60}\rceil$ its measure is at most
\[
 M^{-1}\int_O n(x)\,\rd x\le M^{-1}N^{13}|O|\le N^{-47}|O|.
\]

Take the blocks $[a,b)\subset[0,M)$ of length $2^j$ with
$a$ a multiple of $2^j$, $j\ge0$. For each such block and each long
interval $Y$ at which update $b$ occurs use the label
$\lambda=(Y,a,b)$. Denote the functions in \eqref{endpt:xr} on $Y$
by $h_\lambda,r_\lambda,X_\lambda$. At a fixed block length the
blocks are disjoint, so
\begin{equation}\label{endpt:pack}
 \sum_\lambda\int_Y X_\lambda\,\rd x\le C c Z L |O|,
       \qquad \sum_\lambda |Y|\le N^{14}|O|.
\end{equation}
Here $\log(2M)\le C L$ and the second estimate follows from
\eqref{endpt:updatecount}.

On a passed $V$, for each $D\in\D_\delta(V)$ separately, partition
the consecutive update indices since its last reset into maximal
dyadic blocks. At most two occur at each length. Call the resulting
labels active on $D$. The differences $h_\lambda$ telescope to
$p_V$ on $D$, with zero for the empty list. Whenever a label is active,
\begin{equation}\label{endpt:active}
 \av{r_\lambda}D\le32m_D .
\end{equation}
Both nonzero endpoint predictions have been checked on entry to $D$
or formed there. At most $CL$ labels are active on any single $D$.
We do not need a corresponding bound for their union over $D$.

\subsection{A finite list of lengths for each label}\label{endpt:listsec}
Fix $\lambda=(Y,a,b)$ and write $h,r,X$ for its functions.
We shall choose a common auxiliary scale $\ell$ for all frequencies
of a given copy. The number of distinct lengths $k_i$ is arbitrary. Our aim here
is to reduce the choices of $\ell$ to
a list of polynomial size, determined by the label alone.
On every $D_0\in\D_\delta(Y)$ both $h$ and $r$ are restrictions of finite
sums of exponentials on the line with frequencies in the same set
\[
 \Omega=\left\{\sum_{j=1}^b\epsilon_j\xi_j:
                  \epsilon_j\in\{-1,0,1\}\right\}.
\]
Indeed the frequencies $\xi_1,\ldots,\xi_b$ used up to update
$b$ are common to $Y$. On $D_0$ all coefficients and reset
decisions in the construction of $h,r$ are fixed. The products
of the functions $q_j$ used in an approximation are nonnegative
and sum to one on the entire line. Hence each approximation,
continued as a trigonometric polynomial, is between zero and one
on the line. In particular $|h|\le1$, $|h|\le r\le2$ and $X\le1$.
Each individual coefficient of $h,r$ is bounded by two, as is
seen by averaging the demodulated polynomial over intervals of
length tending to infinity.

We retain the lengths at which two frequencies in $\Omega$ can
be distinguished on one scale but might be indistinguishable
on a slightly smaller scale. By a dyadic length here we mean
$2^{-j}|Y|$, $j\ge0$. Set $H=10^4\,3^M N^{40}/c$. List $\delta |Y|$ and every
$u,u/2$ for dyadic $u\le\delta |Y|$ for which
\[
 H^{-1}\le u|\omega-\omega'|\le H
 \quad\text{for distinct }\omega,\omega'\in\Omega .
\]
There are at most $N^{200}$ listed lengths. To see this, group
the nonzero absolute differences in the intervals $[2^j,2^{j+1})$,
$j\in\Z$. Choose one difference from every third occupied interval,
in increasing order. Successive values increase by a factor at
least four, so all their subset sums are distinct. If there are $s$
chosen values, each subset sum is a linear combination of at most
$M$ fixed frequencies with integer coefficients between $-2s$ and
$2s$. Thus $2^s\le(4s+1)^M$. Taking logarithms and using
$\log(4s+1)\le C\sqrt{s}$, we see that at most $C(1+M)^2$ of the
intervals are occupied. For an occupied interval $[2^j,2^{j+1})$, all qualifying lengths
$u$ satisfy
\[
 2^{-j-1}/H<u\le 2^{-j}H.
\]
Thus even after including $u/2$ there are at most $C\log H$
lengths per occupied interval. Since $c\ge e^{-Z}$,
$\log H\le C(M+Z+\log N)$, so the list has at most
$1+C(1+M)^2\log H\le C N^{180}\le N^{200}$ entries
for sufficiently large $N$.

For a copy of length $k\le|Y|$, let $\ell$ be the smallest listed
length at least $\delta k$. In particular $\ell\ge|\gamma| k$,
as required in~\eqref{endpt:mom}. For each dyadic $E\subseteq Y$
of length $\ell$, transfer $h$ to $h_E$ on $[0,1)$ as before
and extend by zero to the line. Set
\[
 P_E=\frac{A_{h_E}}{\av rE},\qquad
 R_E=\frac{A_{|h_E|}}{\av rE}.
\]
We call these functions of the displacement $y$ the profiles
of $E$. Both vanish outside $[-1,1]$. At each $x\in Y$ take
the profiles of the interval $E$ containing $x$. Average these
functions in $x$ over any dyadic $V\subseteq Y$ to form
$P_V^\ell,R_V^\ell$. If $|V|<\ell$ these are just the profiles
of the unique enclosing interval. We have
\begin{equation}\label{endpt:profile}
 |P_E|\le R_E\le1,\quad
 \int R_E\,\rd y=\frac{\av{|h|}E^2}{\av rE}\le\av XE,\quad
 \wh P_E(\ell\xi)=\frac{|\wh{h\chi_E}(\xi)|^2}{|E|^2\av rE}\ge0 .
\end{equation}
The first bound follows from $A_{|h_E|}(y)\le\|h_E\|_2^2\le\av rE$.
The integral inequality follows from Cauchy--Schwarz since
$X=|h|^2/r$, and the Fourier identity follows by rescaling.

Our choice of $\ell$ allows us to use these same profiles even
for a test on a shorter interval. We may have to move the
frequency slightly. It is important that the change be the same
on \emph{all} the short intervals of the test.

\begin{lemma}\label{endpt:transfer}
Suppose $V$ is passed, $B_i\subseteq V\subseteq Y$, $k=k_i$,
and $|\gamma k\xi-n|\le N^{10}$. There is a frequency $\xi'$
with $|\gamma k\xi'-n|\le2N^{10}$ such that
\begin{align}
 \frac{1}{|V|}\sum_{D\ {\rm active}}
       \frac{|\wh{h\chi_D}(\xi)|^2}{|D|m_D}
 &\le C \wh P_V^\ell(\ell\xi') \nonumber\\[-1mm]
 &\quad +\frac{C}{|V|}\sum_{D\ {\rm active}}|D|
          (N^{-12}m_D+cN^{-20}).
 \label{endpt:transferest}
\end{align}
The active intervals are those $D\in\D_\delta(V)$ using $\lambda$.
\end{lemma}

\begin{proof}
If $\delta|V|\ge\ell$, take $\xi'=\xi$. Subdivide $D$ into
intervals $E$ of length $\ell$. By Cauchy--Schwarz and
\eqref{endpt:profile},
\[
 |\wh{h\chi_D}(\xi)|^2\le
 \bigg(\sum_{E\subseteq D}|E|\av rE\bigg)
 \bigg(\sum_{E\subseteq D}|E|\wh P_E(\ell\xi)\bigg).
\]
The first factor is at most $32|D|m_D$ on active intervals
by~\eqref{endpt:active}. Sum and use nonnegativity.

Suppose $\delta|V|<\ell$, and set $s=\delta|V|$. For no dyadic
$u$ with $s\le u\le\ell$ can two frequencies satisfy
$H^{-1}\le u|\omega-\omega'|\le H$. Otherwise $u$ would be
listed, and in the case $u=\ell$ its half would also be listed
and at least $s\ge\delta k$. Since the ranges
$[1/(Hu),H/u]$ overlap for consecutive dyadic $u$, any two
frequencies of $\Omega$ differ by less than $1/(H\ell)$ or
by more than $H/s$. As $2/(H\ell)<H/s$, the first relation is
transitive and defines clusters of diameter less than $1/(H\ell)$.
Choose one representative per cluster, using zero for the cluster
containing zero.

Let $E$ be the interval of length $\ell$ containing $D$. Since
$\ell\le\delta|Y|$, both intervals lie in the same $D_0\in\D_\delta(Y)$
and the polynomial on $D_0$ applies to both. If a representative
$\omega$ lies within $H/(3s)$ of $\xi$, it is unique. On $E$
the part of $h$ from this cluster differs from
$b_E e^{2\pi i x\omega}$ by at most $C3^M/H$. Indeed, after
demodulation each of at most $3^M$ terms has oscillation at
most $C/H$ on $E$, so we may take $b_E$ to be the value of
the demodulated sum at the center. For the other clusters
use
\[
 \left|\int_J e^{2\pi i x t}\,\rd x\right|
 \le\min(|J|,1/|t|)\qquad(t\ne0)
\]
on $D$ at frequency $\xi$ and on $E$ at frequency $\omega$.
All the frequency differences here are at least $H/(2s)$.
For example, on $D$ each omitted exponential contributes at most $2/H$ in normalized modulus, and on $E$ at most $2s/(H\ell)\le2/H$. Including the coefficient bounds, the total error is at most $C3^M/H=CcN^{-40}/10^4$.
Consequently
\begin{equation}\label{endpt:cluster}
 \left|\frac{\wh{h\chi_D}(\xi)}{|D|}
       -\frac{b_E}{|D|}\int_D e^{2\pi i x(\omega-\xi)}\,\rd x\right|
   +\left|\frac{\wh{h\chi_E}(\omega)}{|E|}-b_E\right|\le C cN^{-30}.
\end{equation}
If no representative is that close, all frequencies have distance
at least $H/(4s)$ from $\xi$, giving
$|\wh{h\chi_D}(\xi)|/|D|\le CcN^{-30}$. Applying the calculation
with the zero cluster to $r$ at frequency zero gives in every case
\[
       |\av rE-\av rD|\le C cN^{-30}.
\]

On active intervals with $m_D<cN^{-20}$ we have
$|\wh{h\chi_D}(\xi)|/|D|\le\av rD\le32m_D$, so their contribution
is covered by the error in~\eqref{endpt:transferest}. On the other
active intervals $\av rE\le C m_D$, so $|b_E|\le C m_D$ when
present. If the representative is absent or $s|\xi-\omega|>N^8$,
we take $\xi'=\xi$. In fact, integrating the exponential
in~\eqref{endpt:cluster} in the latter case gives
\[
 \frac{|\wh{h\chi_D}(\xi)|^2}{|D|^2 m_D}
 \le C(N^{-16}m_D+c^2N^{-60}/m_D)
 \le C(N^{-12}m_D+cN^{-20}).
\]
Otherwise set $\xi'=\omega$. By~\eqref{endpt:cluster} and
\eqref{endpt:profile},
\[
 \frac{|\wh{h\chi_D}(\xi)|^2}{|D|^2 m_D}
 \le C\frac{|\wh{h\chi_E}(\omega)|^2}{|E|^2 m_D}
            + C cN^{-20}
 \le C\wh P_E(\ell\xi')+C cN^{-20}.
\]
The choice depends only on $\Omega,s,\xi$, with the representatives
fixed, even when some coefficients vanish. Since $|\gamma|k\le s$,
$|\gamma k\xi'-n|\le N^{10}+N^8$. Averaging over $V$ and using
nonnegativity proves~\eqref{endpt:transferest}, also when $\ell>|V|$.
\end{proof}

\subsection{Sampling the profiles}\label{endpt:paths}

We have reduced the lengths $\ell$ to a short list, but there is
still no bound on the number of long intervals $V$ containing a
given copy. We next show that along almost every path it suffices to
sample the profiles on a controlled number of these intervals.
For the fixed label $\lambda$ set
\[
 t_\lambda(V)=\max\left(cN^{-40},\ \max_{V\subseteq J\subseteq Y}\av XJ\right),
\]
where $J$ is dyadic. For each listed $\ell$, the pair
$P_J^\ell,R_J^\ell$ at a vertex is the average of the two pairs at
its children. The profiles are constant under further subdivision
after the length $\ell$ is reached. In particular
$\int R_J^\ell\,\rd y\le t_\lambda(J)$ by~\eqref{endpt:profile}, also
below that length.

\begin{lemma}\label{endpt:sample}
For each label there are exceptional dyadic intervals in $Y$ of
total length at most $N^{-100}|Y|$ with the following property.
Let $V_*$ have no exceptional ancestor, including itself. For each
listed $\ell$ one can select at most $N^{20}+1$ intervals along
the path from $Y$ to $V_*$, starting with $Y$. Denote their
profiles in this order by $P_0,\ldots,P_m$ and $R_0,\ldots,R_m$.
Writing $t=t_\lambda(V_*)$, we have $\int R_j\,\rd y\le2t$.
For every $V$ on the path, the last selected interval at or
before $V$ satisfies
\[
 \int |P_V^\ell(y)-P_j(y)|\,\rd y\le2N^{-6}t ,
\]
where $j$ is its index. Furthermore, for every dyadic integer $d\ge1$,
\begin{equation}\label{endpt:path}
 \int \left(\sum_{1\le j\le m/d}|P_{jd}(y)-P_{(j-1)d}(y)|^2
       \right)^{1/2}\,\rd y\le C ZL\, t .
\end{equation}
\end{lemma}

\begin{proof}
Fix $\ell$ and a dyadic threshold $\theta$ ranging from the
upward dyadic rounding of $cN^{-40}$ to $1$. There are at most
$CZ$ choices. Keep the path as long as $t_\lambda\le\theta$.
Starting with $Y$, select the first later interval on each
remaining path where the $L^1$ distance of $P^\ell$ from the
last selected profile exceeds $N^{-6}\theta$. Repeat this rule.
There is nothing to select if $t_\lambda(Y)>\theta$, and no
further change is possible after the length $\ell$. Thus all
our arguments can be made on a finite tree.

We record the bound on any subtree beginning at a selected
interval $J$. Average in $x$ over $J$ and denote this operation
by $\av{\cdot}J$. Along the path through $x$ we may keep a
subsequence of the selected intervals by taking every $d$th
one, starting at $J$. For the estimates include also as a last
interval the first one where the threshold is exceeded, or the
final interval if it is never exceeded. Thus the retained
intervals form a tree with the averaging property, since the
immediate descendants of each nonterminal interval partition it.
Write $P_j,R_j$ temporarily for the profiles along this path,
with $j=0$ at $J$. We claim that
\begin{align}
 \av{\int\sum_j
       \frac{|P_{j+1}-P_j|^2}{R_{j+1}+R_j}\,\rd y}J
   &\le C\theta Z,\qquad
 \av{\int\max_j R_j\,\rd y}J\le C\theta Z, \label{ft:incrementprofile}\\
 \av{\int\bigg(\sum_j|P_{j+1}-P_j|^2\bigg)^{1/2}\,\rd y}J
   &\le C\theta Z. \label{endpt:sq2}
\end{align}
For each $y$, apply Lemma~\ref{ft:averages} with masses equal
to the lengths of the intervals and values $R_j+P_j$ and
$R_j-P_j$. These values are real and lie in $[0,2]$, since $h$
is real. For either sign, if the starting value is $z(y)$,
the quantity $\mathcal H/|J|$ is at most $z(y)\log(2/z(y))$
by the upper bound on the terminal values. We have
$\int_{-1}^1 z(y)\,\rd y\le2\theta$, so by concavity
\[
 \int_{-1}^1 z(y)\log(2/z(y))\,\rd y
 \le 2\theta\log(2e/\theta)\le C\theta Z .
\]
This follows also by first replacing $2$ by $2e$ inside the
logarithm to make the integrand increasing for $0\le z\le2$.
Adding the two bounds in~\eqref{ft:inc} and using
Cauchy--Schwarz for the difference of the two increments gives
the first estimate of~\eqref{ft:incrementprofile}. The maximal
estimate follows from~\eqref{ft:maximal}. For~\eqref{endpt:sq2}
bound $R_{j+1}+R_j$ by $2\max_j R_j$ and apply Cauchy--Schwarz
in $x,y$. The last step to an unselected terminal interval
may now be dropped from the square sum.

Return to the indices of all selected intervals starting at
$Y$. Fix a dyadic integer $1\le d\le N^{20}$. Along each path
follow the left side of~\eqref{endpt:path}, adding one term to
the square sum at each completed block of $d$ steps. At any
block endpoint the average of the further increase over the
corresponding interval is at most $C\theta Z$. Indeed the
increase is bounded by the integrated square function of the
remaining blocks by the triangle inequality in $\ell^2$, so
\eqref{endpt:sq2} applies starting at this endpoint.

Mark the first block endpoints where the increase from the start
exceeds $2C\theta Z$. By the preceding average bound, their
intervals have total length at most $|Y|/2$. Start the same
procedure at each marked endpoint, measuring the new increase
from there. At each repetition the total length decreases by at
least a factor of two. A single block increases the integral by
at most $2\theta$, since both endpoint profiles have $L^1$ norm
at most $\theta$. We declare a path exceptional when it reaches
a mark of generation $\lceil 400\log_2 N\rceil$. These intervals
have total length at most $N^{-400}|Y|$. Up to, but excluding,
this mark the integral is at most
$\lceil 400\log_2 N\rceil(2C\theta Z+2\theta)\le C'\theta ZL$,
including on paths which stop before reaching that generation.

The case $d=1$ also bounds the number $m$ of steps. Indeed by
Minkowski's inequality the integral in~\eqref{endpt:path} is
at least
\[
 \left(\sum_{j=1}^m\|P_j-P_{j-1}\|_1^2\right)^{1/2}
 \ge \sqrt m\,N^{-6}\theta .
\]
Choose $\theta$ to be the upward dyadic rounding of $t_\lambda(V_*)$, so that the path to $V_*$ has no threshold exit. On a path avoiding the marks of generation $\lceil400\log_2 N\rceil$ for $d=1$, the upper bound just proved is $C'\theta ZL$. Comparing the two bounds and cancelling $\theta>0$ gives $m\le C N^{12}Z^2L^2\le N^{20}$ for sufficiently large $N$. Larger block lengths need not be considered.

Collect the last marked intervals for all the at most $CL$
block lengths, $CZ$ thresholds and $N^{200}$ listed lengths,
keeping the maximal intervals. Their total length is at most
$N^{-100}|Y|$. For the threshold chosen above,
$t_\lambda(V_*)\le\theta\le2t_\lambda(V_*)$, and no threshold
exit occurs up to $V_*$. The selection rule and the estimates
just proved give the assertion.
\end{proof}

\subsection{Proof of Theorem~\ref{endpt:normalized}}\label{endpt:finish}

First restrict the sum to finitely many indices $n$ for each
copy. For each of these indices choose an admissible pair
$(V_n,\xi_n)$, omitting indices for which no test exists. We
suppress the copy index on the pairs.

Take the intervals set aside at update $M$, together with the
exceptional intervals of Lemma~\ref{endpt:sample} for all labels. More precisely,
include an exceptional interval only if the interval itself belongs to
$\cA$. This suffices since every dyadic interval between a label
interval $Y$ and a test $V_n\subseteq Y$ belongs to $\cA$.
By~\eqref{endpt:updatecount}, \eqref{endpt:pack} and
Lemma~\ref{endpt:sample}, the union $\mathcal B$ of the intervals
so obtained has measure at most
\[
 N^{-47}|O|+N^{-100}\sum_\lambda |Y|\le N^{-40}|O| .
\]
Discard a copy if any $V_n$ for that copy is contained in one
of these intervals. Then $B_i\subseteq\mathcal B$ for every
discarded copy. Taking disjoint maximal intervals in the union
and using~\eqref{endpt:caps}, we obtain
\[
 \sum_{i\ {\rm discarded}} k_i\mu_i
      \le\int_{\mathcal B}\sum_i|U_i|\,\rd x
      \le d_0|\mathcal B| .
\]
It follows from $Q_V\le c$ and $\sum_n w_{i,n}\le\mu_i$ that
the total contribution  of the discarded copies is at most
$N^{-40}c d_0|O|$.

Fix a remaining copy and suppress $i$ in the weights and frequencies.
Write
\[
 B_\lambda(V,\xi)=\frac1{|V|}\sum_{D\ {\rm active}}
      \frac{|\wh{h_\lambda\chi_D}(\xi)|^2}{|D|m_D},
\]
taken to be zero when the label is unused. By telescoping on
each $D$, Cauchy--Schwarz on its at most $CL$ blocks and
\eqref{endpt:residual},
\begin{equation}\label{endpt:decompose}
 Q_V(\xi)\le C cN^{-6}+C L\sum_\lambda B_\lambda(V,\xi).
\end{equation}
Denote the error on the second line of~\eqref{endpt:transferest},
including its constant, by $\mathfrak r_\lambda(V)$. For each $D$ at most $CL$ labels contribute. Summing first
over the labels active on that particular $D$ gives
\[
 \sum_\lambda\mathfrak r_\lambda(V)
 \le \frac{CL}{|V|}\sum_{D\in\D_\delta(V)}
        |D|(N^{-12}m_D+cN^{-20})
 \le CLcN^{-12},
\]
since $\sum_D |D|m_D=\int_V g\,\rd x\le c|V|$.
This uses only the multiplicity on each $D$.

Fix $\lambda$ and consider just the indices $n$ using this label.
If this set is nonempty, the intervals $V_n$ are nested, since
they all contain $B_i$. Let $V_*$ be the smallest of them and
set $t=t_\lambda(V_*)$. The length $\ell$ is common to these
indices by Subsection~\ref{endpt:listsec}. We claim that
\begin{equation}\label{endpt:single}
 \sum_n w_n B_\lambda(V_n,\xi_n)
 \le C v_0\mu\, ZL^2 \min(t,N^2c)
          +\sum_n w_n \mathfrak r_\lambda(V_n).
\end{equation}
If $t>N^2c$, the bound $B_\lambda(V,\xi)\le32^2c$ from
\eqref{endpt:active} suffices since $v_0\ge N^{-1}$.
Otherwise apply Lemma~\ref{endpt:transfer} and then
Lemma~\ref{endpt:sample}. Replacing each profile by its last sample changes its Fourier
transform by at most $C N^{-6}t$ in the supremum norm. Since
$\sum_n w_n\le\mu$, the total error is at most $C N^{-6}t\mu$.
This is absorbed by the first term in~\eqref{endpt:single}
because $t\le N^2c$ and $v_0\ge N^{-1}$. It remains to estimate
\[
                   \sum_n w_n\wh P_{j(n)}(\ell \xi'_n),
\]
where $j(n)$ is the last sample index at $V_n$ and $\xi'_n$ is
the frequency given by Lemma~\ref{endpt:transfer}.

Expand $P_{j(n)}$ into $P_0$ and the increments on maximal
dyadic blocks of $[0,j(n))$. For each fixed block length, the
groups $\mathcal N_b$ of indices $n$ using a block $b$ are
disjoint, since the decomposition of a prefix contains at most
one block of each length. Write $\Delta_b P=P_j-P_i$ if
$b=[i,j)$. The contribution at this length is
\[
 \int_\R\sum_b\Delta_b P(y)
               \sum_{n\in\mathcal N_b}w_n e^{-2\pi i\ell \xi'_n y}\,\rd y .
\]
With $W$ as in~\eqref{endpt:mom} at the modified frequencies
$\xi'_n$, Cauchy--Schwarz bounds the absolute value by
\[
             \int_\R\left(\sum_b |\Delta_b P(y)|^2\right)^{1/2}W(y)\,\rd y.
\]
On $\{W\le C_1v_0\mu\}$, \eqref{endpt:path} gives a bound
$C C_1 v_0\mu\,ZLt$.

To handle the complementary set, we use the autocorrelation
weight in~\eqref{endpt:mom}. Apply that estimate with
$a=|h_E|$ on each rescaled interval of length $\ell$ and
divide by $\av rE$, omitting zero denominators. By
\eqref{endpt:profile} we have $\|h_E\|_1/\av rE\le1$ and
$\|h_E\|_1^2/\av rE=\int R_E\,\rd y$. Averaging over the interval
of any sampled endpoint therefore gives
\begin{equation}\label{endpt:weightedend}
 \int R_j W^q\,\rd y
      \le (C\mu)^q\big(2v_0^q t+(1+2qN^{10})\eta\big).
\end{equation}
Take $q=2\lceil L\rceil$. Since $t\ge cN^{-40}$ and
$v_0\ge N^{-1}$, the hypothesis on $\eta$ for sufficiently
large $C_f$ makes the last term in parentheses at most $v_0^q t$.
Indeed, using $q=2\lceil L\rceil$ and $\eta\le c e^{-C_fL^2}$,
we obtain
\[
 \frac{(1+2qN^{10})\eta}{v_0^q t}
 \le (1+2qN^{10})N^{q+40}e^{-C_fL^2}
 \le \exp\big((2-C_f)L^2+O(L)\big).
\]
Thus the choice of $C_f$ is independent of the lower bound for $c$.
Assume $\mu>0$, as otherwise all terms vanish. On
$\{W>C_1v_0\mu\}$ use $W\le W^q/(C_1v_0\mu)^{q-1}$.
Choose $C_1= e^{32}\max(1,C)$, where $C$ is the constant in
\eqref{endpt:weightedend}. Since $q\ge2\log(2N)$, we have
$(C/C_1)^q\le(2N)^{-64}$. Thus for sufficiently large $N$
\[
 \int R_j W\chi_{\{W>C_1 v_0\mu\}}\,\rd y
 \le 3 C_1(C/C_1)^q v_0\mu t
 \le N^{-60} v_0\mu t .
\]
For a fixed block length, $|\Delta_bP|\le R_i+R_j$ for
$b=[i,j)$. There are at most $N^{20}$ such blocks. Hence the
integral of the square function times $W$ over this exceptional
set is at most $2N^{-40}v_0\mu t$. Together with the estimate
on $\{W\le C_1v_0\mu\}$ this gives $C v_0\mu ZLt$ for one
block length. For the initial term
use a single group with~\eqref{endpt:weightedend} and
$\int R_0\,\rd y\le2t$. Summing over the at most $CL$ block lengths
proves~\eqref{endpt:single}.

It remains to sum over the copies and the labels. For each label set
\[
 T_\lambda(x)=\min\left\{N^2c,\
       \max\left(cN^{-40},\sup_{x\in J\subseteq Y}\av{X_\lambda}J\right)\right\},
\]
using dyadic $J\subseteq Y$ and setting $T_\lambda=0$ outside
$Y$. If the value $\min(t_\lambda(V_*),N^2c)$ assigned to a
copy exceeds $s\ge0$, its tested interval $V_*$ lies in
$\{T_\lambda>s\}$. Take disjoint maximal intervals among these
$V_*$ for fixed $\lambda,s$. Since each contains its corresponding
copy, the sum of the $k_i\mu_i$ in question is bounded by the
integral of $\chi_F$ over their union, hence by
$d_0|\{T_\lambda>s\}|$. Integrating in $s$ gives
\[
   \sum_{i\ {\rm using}\ \lambda}
       k_i\mu_i\min(t_\lambda(V_{*,i}),N^2c)
          \le d_0\int_Y T_\lambda\,\rd x .
\]
The upper bound $N^2c$ in \eqref{endpt:single} is useful here. The dyadic weak
maximal inequality, integrated only from $cN^{-40}$ to $N^2c$, yields
\[
 \sum_\lambda\int_Y T_\lambda\,\rd x
 \le\sum_\lambda\left(cN^{-40}|Y|+42\log N\int_Y X_\lambda\,\rd x\right)
 \le C c Z L^2 |O|
\]
by \eqref{endpt:pack}. Finally \eqref{endpt:decompose} and \eqref{endpt:single}
give a total bounded by
\[
 C L\,v_0 ZL^2\,d_0\,(c ZL^2 |O|)
       +C c (N^{-6}+L^2 N^{-12}+N^{-40}) d_0 |O|.
\]
This is \eqref{endpt:normalgoal} since $v_0\ge N^{-1}$. For each of the finitely many pairs $(i,n)$ take the supremum over all admissible $(V,\xi)$ independently. The frequency need not range over a finite set. Monotone convergence as the finite index sets increase gives the full sum.
This proves Theorem~\ref{endpt:normalized}. \hfill$\square$

\section{Two spatial scales for separated input slopes}\label{endpt:sec:model}

Throughout this section and up to the end of
Section~\ref{endpt:sec:forest} we consider the slopes $1,-\gamma$,
where $0<|\gamma|\le1$ and $1+\gamma\ge1/2$. We use
\[
 y=x-t,\qquad z=x+\gamma t,\qquad (1+\gamma)x=z+\gamma y.
\]
The spatial length in the first entry is $s$, whereas the other two
entries have length $|\gamma|s$. Counting the shorter intervals in
a longer one would introduce an unbounded factor. We shall use
square integrals over whole long intervals instead. When both
short factors have low frequency relative to a tree, we keep their
product inside the integral against the long packet. A variance
estimate will provide the cancellation required for this product.

For a dyadic interval $J$ we set
\[
 D_J(x)=1+\frac{\dist(x,J)}{|J|}.
\]
In the packet estimates we use a large parameter $D$ which specifies
the accuracy of the estimates. It is independent of the slope ratio
$D_3(\alpha,\beta)$. The choice of $D$ will determine the widths of some frequency
windows and the size of the spatial neighborhoods on which we need
to estimate the packets. It is important that the constants coming
from these enlargements grow at most polynomially in $D$. We shall
write $C D^C$ for such bounds, allowing the two absolute constants
to change from line to line. All constants in the decay estimates
for the kernels are independent of the slopes.

\subsection{The localized forms}
For $s=|J|$ and center $o_J$ set
\[
 \Lambda_J(f,g,h)=\iint \rho((x-o_J)/s)\, f(x-t)g(x+\gamma t)h(x)
               \psi(t/s)\,\frac{\rd t}{s}\,\rd x .
\]
The translates of $\rho$ sum to one and $\wh\psi$ telescopes over dyadic dilations
to $- i\sgn$, which is already the multiplier for the normalization $1/\pi$. For
example, with $\chi$ smooth and even, one on $[-1,1]$ and zero off $[-2,2]$, take
$\wh\psi(\xi)=- i\sgn(\xi)(\chi(\xi)-\chi(2\xi))$. Take $\wh\rho(0)=1$ with
$\wh\rho$ supported in
$[-\sigma,\sigma]$, where $\sigma=10^{-8}$. The partition identity
follows by taking Fourier coefficients of the periodization.

We choose the frequency cutoffs of Gevrey order $4/3$. In general,
a compact cutoff of order $b>1$ has derivatives bounded by
$C^{j+1}(j!)^b$ in order $j$. For clarity we describe its construction.
Let $u_n$ be the indicator of the interval of length $c n^{-b}$
centered at zero, divided by its length. In the convolution of the
first $m$ functions $u_n$, $m\ge j+2$, differentiating once on each
of the first $j$ factors contributes $(2/c)^j(j!)^b$ in total variation.
The next factor has supremum norm $(j+1)^b/c$, and all the remaining
factors have integral one and are nonnegative. This proves the
desired bound for the $j$th derivative. For $m\ge j+3$, the bound
for the next derivative shows that convolution with $u_{m+1}$
changes the $j$th derivative in supremum norm by at most
$C_j(m+1)^{-b}$. Thus the convolutions converge with all derivatives
to a smooth nonnegative function of integral one, supported on an
interval of length $c\sum_{n\ge1}n^{-b}$. Convolving with an
interval indicator gives cutoffs equal to one on a prescribed smaller interval.
Products obey the same estimates by Leibniz's rule, and reciprocals
on sets where the denominator is bounded away from zero do so by
induction in the product identity. Integration by parts with $j$ the
integer part of a small multiple of $|u|^{1/b}$ gives Fourier decay
$Ce^{-c|u|^{1/b}}$. We will often weaken order $4/3$ to order
two and use decay $Ce^{-c\sqrt{|u|}}$.
In the variables $y,z$ the absolute kernel is bounded by
\begin{equation}\label{endpt:kernel}
 C s^{-1}D_J(y)^{-10}D_J(z)^{-10}
\end{equation}
and has additional Gevrey decay when any of $x,y,z$ is far from $J$ in units of
$s$. This follows from the Jacobian $1+\gamma$ and the displayed relations between
the variables.

\subsection{The short product remains inside the integral}
There is a summable expansion into model sums of terms
\begin{equation}\label{endpt:model}
 |c_P|\left|\int a_P(x)\,(\Pi_P g)(x)\,(\Pi'_P h)(x)\,\rd x\right|,
 \qquad c_P=\langle F_{u(P)},\phi_P\rangle,\quad P=(J,n).
\end{equation}
They majorize the sum of absolute localized forms with one assigned long input per
$J$. Here $F_{u(P)}$ is the input assigned to $J$ from a finite family
indexed by labels $u$. In the packet estimates we use the inner
product $\langle F,\phi\rangle=\int F\overline\phi\,\rd x$ for coefficients.
The trilinear forms themselves have no conjugations.
For both long packets $b\in\{a_P,\phi_P\}$ we have
\[
 \left|\partial_x^j\left(e^{-2\pi i x\zeta_{P,f}}b(x)\right)\right|
 \le C^{j+1}(j!)^{4/3}s^{-1/2-j} e^{-c(\dist(x,J)/s)^{3/4}}.
\]
The two short symbols at fixed scale and frequency index are independent of $J$
within one model. All three normalized frequencies are expressed in the
coordinates
$\xi_f,\gamma\xi_g,-\gamma\xi_h/(1+\gamma)$. With the mesh $\sigma$ chosen above, the centers in units of $1/s$ are
\begin{equation}\label{endpt:center}
 s(\zeta_{P,f},\zeta_{P,g},\zeta_{P,h})
 =\sigma(n+m,n,n+\gamma m/(1+\gamma)),\quad
             .49\le|\sigma m|\le2.01 .
\end{equation}
The index $m$ is fixed in each model. The normalized support radii of the two long packets and both short
multipliers are at most $10^{-5}/s$. Both short multipliers have uniformly Gevrey
symbols in the translated variables $|\gamma|s(\xi-\xi_i^0)$, where $\xi_i^0$ is
the physical center. Their physical kernels after demodulation have the analogous
bounds at scale $|\gamma|s$, with normalization $(|\gamma|s)^{-1}$. The centers of
$f$ and $h$ are separated by at least $.24/s$ in normalized coordinates.

Here are details of this reduction. Use a nonnegative function $\omega$ supported on
$[-\sigma,\sigma]$ whose translates by $\sigma\Z$ sum to one.
It can be obtained by convolving the indicator of
$[-\sigma/2,\sigma/2]$ with a Gevrey bump of integral one and
support in $[-\sigma/2,\sigma/2]$. Insert these partitions in $s\xi_f,\gamma
s\xi_g$ with step and radius $\sigma$. The symbol $\wh\psi(s\xi_f-\gamma s\xi_g)$
is smooth on the resulting box. The factor $\rho$ permits insertion of a cutoff on
$h$ as in \eqref{endpt:center}, since $|s(\xi_f+\xi_g+\xi_h)|$ is small there.
Indeed
$|s(\xi_f+\xi_g+\xi_h)|\le\sigma$
and the two input supports imply
$|s(\gamma\xi_h+(1+\gamma)\zeta_{P,h})|\le3\sigma$.
In fact, setting $u=s(\xi_f-\zeta_{P,f})$ and
$v=s(\gamma\xi_g-\zeta_{P,g})$, we have
\[
 s(\gamma\xi_h+(1+\gamma)\zeta_{P,h})
 =s\gamma(\xi_f+\xi_g+\xi_h)-\gamma u-v .
\]
Take a Gevrey cutoff in the variable on the left, equal to one
on $[-3\sigma,3\sigma]$ and supported in $[-4\sigma,4\sigma]$.
Its radius in the normalized output coordinate is at most
$4\sigma/((1+\gamma)s)\le8\sigma/s$. Set $X=(x-o_J)/s$ and expand
\[
 M(u,v)=\wh\psi(\sigma m+u-v)\omega(u)\omega(v)
\]
on the square $[-4\sigma,4\sigma]^2$. Write $M_j(u)$ for its Fourier coefficient
of index $j$ in the variable $v$. The coefficient of index $l$ in $u$ of
$e^{2\pi i Xu}M_j(u)$ is
\[
 A_{lj}(X)=\frac1{8\sigma}\int_{-4\sigma}^{4\sigma}
          M_j(u)e^{2\pi i (X-l/(8\sigma))u}\,\rd u.
\]
Reinsert cutoffs $\chi_0(u)\chi_0(v)$ equal to one on the original support and
vanishing outside $[-2\sigma,2\sigma]^2$. Before normalization the two long
factors for index $(l,j)$ are
\begin{align*}
 c_{P,l}&=\sqrt s\int_\R \wh F_{u(P)}(\xi_f)\chi_0(u)
           e^{2\pi i(o_J/s+l/(8\sigma))u}\,\rd \xi_f,\\
 a_{P,lj}(x)&=s^{-1/2}\rho(X)e^{2\pi i x\zeta_{P,f}} A_{lj}(X).
\end{align*}
The short $g$ symbol is $\chi_0(v)e^{2\pi i jv/(8\sigma)}$, and the $h$ symbol is
the cutoff already inserted. Multiplication recovers the integrand by
$x\xi_f=x\zeta_{P,f}+(o_J/s+X)u$. The first factor is the pairing with a
translated packet by Plancherel.
The Fourier transform of $A_{lj}$ in $X$ is supported on
$[-\sigma,\sigma]$, so that multiplication by $\rho$ gives normalized
support radius at most $2\sigma/s$ for $a_{P,lj}$. Derivatives after removal of
the carrier have the displayed bounds by Leibniz and integration by parts. For the
Fourier index $l$ in $u$ the product of the two spatial decays at $X=(x-o_J)/s$
and $X-l/(8\sigma)$ gains $e^{-c|l|^{3/4}}$ after reducing the decay constant. For
the index $j$ the gain $e^{-c|j|^{3/4}}$ comes from
integration by parts in $v$, simultaneously with integration by parts
in $u$. Allocate a small part of each gain to
$\phi_P$ and the short kernel, respectively. This absorbs their
translations by subadditivity of $u^{3/4}$ for $u\ge0$. The short
symbols then also have the stated derivative bounds, using
$\sup_{v\ge0}v^qe^{-c v^{3/4}}\le C^{q+1}(q!)^{4/3}$.
This leaves summable scalar coefficients, uniformly in the slope.

We will use the expansion after localizing the entries of the
original form. The identity first proved for Schwartz functions
extends by approximation to three $L^2$ entries, at fixed $J$.
Indeed, for the spatial formula, Cauchy--Schwarz in $t$ bounds
the integral of the absolute product of the two translated inputs
against $s^{-1}|\psi(t/s)|$ by
$C s^{-1}|\gamma|^{-1/2}\|f\|_2\|g\|_2$. The remaining integral
is bounded by $C\sqrt{s}\|h\|_2$. Only this continuity argument
uses a constant depending on $\gamma$. For the expansion use
$|c_P|\le C\|F_{u(P)}\|_2$, $\|a_P\|_\infty\le C s^{-1/2}$ and
\[
 \sum_n \|\Pi_{(J,n)}g\|_2\|\Pi'_{(J,n)}h\|_2
 \le C\|g\|_2\|h\|_2.
\]
The last assertion follows by Cauchy--Schwarz and Plancherel, since
each family of frequency supports has bounded overlap at a fixed
length. This also justifies the summation of the absolute majorants.

From now on a tile is a pair $P=(J,n)$ in one fixed model.
Estimates for a finite set of tiles suffice by monotone convergence
of the positive majorants. We establish two packing lemmas, one
for frequencies separated from a chosen top frequency, and the
other for frequency windows containing that frequency.

\section{Selection of trees by square sums}\label{endpt:sec:high21}

We group tiles whose spatial intervals are contained in a common
interval and whose frequencies remain near a common frequency
in the normalized coordinates. A sum of squares will measure the
size of the coefficients over those tiles in the group that stay
a prescribed distance away from the common frequency.

We allow two different widths in this definition. The width
$A$ describes the whole tree. The width $w_i$ describes the
frequency resolution of a packet in the position $i$ where we
measure the size. For the models of the previous section $w_i=1$.
Allowing larger values will let us apply the same proof to
the third position when the two input slopes are nearly equal.

Fix a position $i$. To each tile $P$ we associate its dyadic interval
$J_P$ of length $s_P$, a reference frequency $\zeta_P$ defining
the tree and a frequency $\zeta_{P,i}$ in position $i$. Frequencies
in this position are measured in a coordinate which is a fixed
nonzero multiple of physical frequency. Suppose
\[
 A\ge10,\quad 1\le w_i\le A,\qquad
 s_P|\zeta_{P,i}-\zeta_P|\le A/2.
\]
At each fixed $J$ the numbers $s_P\zeta_{P,i}$, $J_P=J$, are to
have bounded multiplicity in intervals of length $w_i$.
The bound is absolute, in particular independent of $A$.
Set $a=1/100$. A tree of top $(T,\beta)$, with $T$ a bounded
interval and $\beta\in\R$, consists of the available tiles satisfying
\[
 J_P\subseteq T,\qquad s_P|\zeta_P-\beta|\le A.
\]
We call it a full tree to distinguish it from its two parts
of sign $\nu=\pm1$ in position $i$, determined by the additional
condition
\[
 \nu s_P(\zeta_{P,i}-\beta)\ge a w_i .
\]
The union of these two parts will be called the lacunary part
in position $i$.

We attach a number $d_{P,i}\ge0$ to each tile, in either of
the following two ways. For a family $(F_u)_u$ of functions in
$L^2(\R)$, set
\[
 d_{P,i}=|c_P|,\qquad c_P=\langle F_{u(P)},\phi_P\rangle,\qquad
 E_i^2=\sum_u\|F_u\|_2^2.
\]
Here $u(P)$ is a label, and
$|\phi_P(x)|\le C s_P^{-1/2}D_{J_P}(x)^{-40}$. Alternatively,
to measure a whole short square in position $i$, set
\[
 d_{P,i}=b_P=\|D_{J_P}^{-20}\Pi_Pg\|_2,\qquad E_i=\|g\|_2.
\]
Here $\Pi_P$ is a multiplier with convolution kernel bounded by
$C t_P^{-1}(1+|x|/t_P)^{-100}$, where $0<t_P\le s_P$.
In both definitions the frequency support of the packet or
multiplier, in the chosen coordinate, lies within
$a w_i/(100s_P)$ of $\zeta_{P,i}$.

For \eqref{endpt:model} take $\zeta_P=\zeta_{P,g}$,
$w_f=w_g=1$, and $t_P=|\gamma|s_P$. The preceding assumptions
hold by \eqref{endpt:center}. In this case we also use the notation
$E_F,E_G$ and $S_F,S_G$ for the energies and sizes in the first
and second positions.

The size $S_i$ is the supremum over full trees of the square root of
$|T|^{-1}\sum_P d_{P,i}^2$ on the union of the two signed parts in that
position. These suprema are unchanged if $T$ is required to be dyadic.
Indeed, for fixed $\beta$, decompose $T$ into maximal dyadic
subintervals and distribute all $J_P$ among them. This also applies
to a single signed part.

\begin{lemma}\label{pk:extraction}
Suppose $S_i\le2\lambda$ on a finite collection, where $\lambda>0$.
We can remove full trees leaving size at most $\lambda$, with
\begin{equation}\label{endpt:eq:high21packing}
 \sum_{\mathcal T}|T_{\mathcal T}|
 \le C(1+\log A)\lambda^{-2} E_i^2 .
\end{equation}
The constant depends only on the multiplicity and packet bounds
above. In particular it is independent of the ratio $t_P/s_P$.
\end{lemma}

\begin{proof}
Process one sign $\nu$ at a time. As long as a signed part has sum of
squares greater than $\lambda^2|T|/2$, choose such a tree with largest
$\nu\beta$ and delete the full available tree. By the preceding observation we can take $T$ dyadic.
One can further shrink the dyadic top to the smallest dyadic interval
containing the qualifying subset. For each of the finitely many possible
qualifying subsets the simultaneous frequency constraints are closed and
bounded. This gives the stated extremal choice.
The other sign is processed on the remainder. Sizes decrease under
deletion, so the required final bound follows.

For the rest of the proof fix one sign and let $\mathcal P$ consist of
the selected signed parts for that sign only. Each $P\in\mathcal P$
has a unique selecting tree $\mathcal T(P)$, of top
$(T(P),\beta(P))$. Write $d_P=d_{P,i}$. Then
\begin{equation}\label{endpt:eq:high21total}
 \tfrac12\lambda^2\sum_{\mathcal T}|T_{\mathcal T}|
 \le B:=\sum_{P\in\mathcal P}d_P^2
 \le 4\lambda^2\sum_{\mathcal T}|T_{\mathcal T}|,\qquad
 d_P\le 2\lambda\sqrt{s_P}.
\end{equation}
Here the sums over trees concern this sign. For the individual bound
use the selecting frequency with spatial top $J_P$.

To estimate $B$ we use one $L^2(\R)$ coordinate per label
in the case of coefficients, letting $\Phi_P$ have just the
coordinate $c_P\phi_P$ at $u(P)$. For short squares we use
scalar $L^2(\R)$ and set
\[
 \Phi_P=\Pi_P^*(D_{J_P}^{-40}\Pi_Pg).
\]
In either case $\Phi_P$ has the required frequency support and
\begin{equation}\label{endpt:eq:high21weighted}
 \|D_{J_P}^{20}\Phi_P\|_2\le C d_P,\qquad
 B\le E_i\left\|\sum_{P\in\mathcal P}\Phi_P\right\|_2 .
\end{equation}
Indeed the second inequality follows by pairing with $(F_u)_u$ or $g$.
In the coefficient case the first estimate follows from the
packet bound. For short squares apply Young's inequality, observing
that $D_{J_P}(x)\le D_{J_P}(y)(1+|x-y|/s_P)$ and that the
kernel of $\Pi_P^*$ multiplied by $(1+|x|/s_P)^{20}$ has bounded
integral in modulus since $t_P\le s_P$.

At any fixed length $s$,
\[
 \left\|\sum_{P:s_P=s}\Phi_P\right\|_2^2
       \le C \sum_{P:s_P=s}d_P^2 .
\]
In fact a pair with disjoint frequency supports has zero inner product.
Otherwise its inner product is bounded in modulus by
$C d_Pd_Q(1+\operatorname{dist}(J_P,J_Q)/s)^{-10}$ by
\eqref{endpt:eq:high21weighted}. For fixed $P$ there are boundedly many
possible $Q$ per spatial interval, by the multiplicity assumption. The row sums of the
decay factors are bounded, proving the assertion.
Let $m\ge1$ be least such that $2^{-m}\cdot 2A\le a/100$.
The contribution to the squared norm from pairs of lengths
with ratio strictly between $2^{-m}$ and $2^m$ is at most
$CmB$ by Cauchy--Schwarz and the preceding estimate.

Here the estimate for comparable lengths is applied to the inner products of the sums at each length, before taking absolute values. For the other pairs of lengths it is important to avoid counting
all the frequencies over a fixed interval. Fix a selecting tree
with top $(T,\beta)$ and an interval $J$ of length $s$ in this
tree. Add the selected packets of the tree over $J$ before
estimating their interactions with the smaller lengths. Write
\[
 \Phi_J=\sum_{P:\,J_P=J}\Phi_P,\qquad
 W_J(x)=\left(1+\frac{(x-o_J)^2}{s^2}\right)^4,
\]
where the sum is restricted to this selected part. Multiplication
by the polynomial $W_J$ preserves frequency support. Using
bounded overlap in frequency and \eqref{endpt:eq:high21weighted}
we obtain
\begin{equation}\label{endpt:groupgram}
 \|W_J\Phi_J\|_2^2\le C\sum_{P:\,J_P=J}d_P^2\le C\lambda^2 s.
\end{equation}
For the last inequality use the top $(J,\beta)$ in the definition
of size on the collection before deletion.

Let $\mathcal N(J)$ consist of all selected $Q$ of this sign
with $t=s_Q\le2^{-m}s$ whose frequency support meets that of
at least one summand in $\Phi_J$. We claim that all $J_Q$,
$Q\in\mathcal N(J)$, are disjoint from $T$, and their multiplicity
is at most $Cm$. Indeed
\[
 t|\beta-\zeta_{Q,i}|\le (t/s)(3A/2+a w_i/100)+a w_i/100
 \le a w_i/10 .
\]
Thus $\nu\beta>\nu\beta(Q)$ by the defining signed inequality.
Our tree was selected before that of $Q$, since a qualifying
subset at any later stage would have qualified before the
intervening deletions. Moreover
$t|\beta-\zeta_Q|\le A/2+a w_i/10<A$. If $J_Q$ met $T$ in
positive measure, dyadic nesting would give $J_Q\subseteq T$,
and the full deletion would have removed $Q$.

Now let $Q,Q'\in\mathcal N(J)$, with $t'=s_{Q'}\le2^{-m}t$.
Although the two tiles may meet different summands, comparison
with the same $\beta$ gives
\[
 t'|\beta(Q)-\zeta_{Q',i}|
 \le (t'/t)(3A/2+a w_i/10)+a w_i/10<a w_i .
\]
The same argument gives disjointness of $J_{Q'}$ from $T(Q)$,
and hence from $J_Q$. At each fixed smaller length the centers
are all within $a w_i/(10t)$ of $\beta$, so there are at most
a bounded number of tiles per interval. As the lengths through
a point occupy at most $m$ consecutive dyadic levels, this
proves the claim.

Set $H_J=W_J|\Phi_J|$, using the Euclidean norm in the case of
several coordinates, and let $\mathcal M_2 H=(\mathcal M(|H|^2))^{1/2}$.
For $Q\in\mathcal N(J)$ we have
\[
 |\langle\Phi_J,\Phi_Q\rangle|
 \le C\lambda t
 \left(1+\frac{\dist(J,J_Q)}s\right)^{-8}
 \inf_{J_Q}\mathcal M_2 H_J .
\]
Indeed $D_J(x)D_{J_Q}(x)\ge 1+\dist(J,J_Q)/s$ and
$D_J^8\le C W_J$. Extract eight powers of decay and use
Cauchy--Schwarz together with
\[
 \|D_{J_Q}^{20}\Phi_Q\|_2\le C\lambda\sqrt t,\qquad
 \|D_{J_Q}^{-12}H_J\|_2\le C\sqrt t\inf_{J_Q}\mathcal M_2H_J .
\]
The second inequality follows by integration on successive
dilates of $J_Q$.

Group these $Q$ by $2^j\le1+\dist(J,J_Q)/s<2^{j+1}$,
$j\ge0$. Their intervals lie in $2^{j+4}J$ with multiplicity
at most $Cm$. Weak type $(2,2)$ of $\mathcal M_2$ gives
\[
 \int_{2^{j+4}J}\mathcal M_2 H_J\,\rd x
 \le C (2^j s)^{1/2}\|H_J\|_2
 \le C 2^{j/2}\lambda s .
\]
Here the first inequality follows by integrating the minimum
of $2^{j+4}s$ and $C\|H_J\|_2^2/\lambda_0^2$ in the level
$\lambda_0>0$. Since $J_Q$ lies outside $T$, only groups with
$2^{j+1}>1+\dist(J,\partial T)/s$ occur. Therefore
\[
 \sum_{Q\in\mathcal N(J)}|\langle\Phi_J,\Phi_Q\rangle|
 \le C m\lambda^2 s
 \left(1+\frac{\dist(J,\partial T)}s\right)^{-6}.
\]
At length $s$, summing from the two ends of $T$ contributes at most
$Cm\lambda^2s$, as there is now only one sum $\Phi_J$ per $J$
in this tree. Sum in $s$, then in the selecting trees, and add
the estimate for comparable lengths. By \eqref{endpt:eq:high21total},
\[
 \left\|\sum_{P\in\mathcal P}\Phi_P\right\|_2^2
 \le C m\lambda^2\sum_{\mathcal T}|T_{\mathcal T}|.
\]
Together with \eqref{endpt:eq:high21weighted} and the lower bound
in \eqref{endpt:eq:high21total}, this gives the conclusion for
one sign, since $m\le C(1+\log A)$. Summing over the two signs
proves the lemma.
\end{proof}

\section{Packing of short low-pass tests on long intervals}\label{endpt:sec:low21}

The low frequencies give a different type of size. We shall
bound a smooth projection on an interval longer than the packet
interval, with an additional weight in one of the positions.
Here the frequency windows may all contain the frequency of
the top. Instead of separating them by their distance from this
frequency, we select disjoint rectangles in space and frequency.

Fix $0<|\gamma|\le1$, $1+\gamma\ge1/2$, $C_0\ge0$, $B\ge1$, and $R\ge10$.
Write $\kappa=-(1+\gamma)$ for the output position and $\kappa=1$ for the short input position.
Let $\phi$ be a fixed Gevrey cutoff of order two, equal to one on $[-1,1]$ and supported on $[-2,2]$.
For $t>0$ define
\[
 \widehat{\Pi_{\xi,t}h}(\nu)
   =\phi\left(\frac{t(\gamma\nu-\kappa\xi)}{B}\right)\widehat h(\nu).
\]
The spatial scale of this multiplier is $|\gamma|t/B\le t$.
For a packet $P$ with spatial interval $J_P$ of length $s_P$ and normalized center $\zeta_{P,g}$ set
\[
 \mathcal H(P)=
 \sup_{\substack{V\supseteq J_P,\ t=|V|\ge s_P,\ t\ \mathrm{dyadic}\\
                  |\xi-\zeta_{P,g}|\le C_0/s_P}}
 \left(\frac1t\int_{RV}w(y)\,|\Pi_{\xi,t}h(y)|^2\,\rd y\right)^{1/2}.
\]
We may allow arbitrary centers for the intervals $V$ or
restrict them to prescribed grids. An empty supremum means zero.
Suppose $|h|\le1$, $0<w\le2$, and $\langle w\rangle_I\le K\operatorname*{ess\,inf}_{I} w$
on every interval $I$, with $K\ge1$.
We write $\|h\|_{L^2(w)}=(\int |h|^2w\,\rd x)^{1/2}$ and assume
that this norm is finite. The same notation applies to the second
position in place of the third using $\kappa=1$.

The weight compensates for possible concentration on a short
interval. The particular weight needed later is a maximal
function plus a small positive constant. For the covering estimate
only the indicated bound for its averages will matter.

\begin{lemma}\label{pk:cover}
For any finite packet family and any $\lambda>0$, all packets with $\mathcal H(P)>\lambda$
can be covered by trees with
\[
 J_P\subseteq T,\qquad |\zeta_{P,g}-\xi_T|\le A/s_P,
 \qquad A=1000(1+C_0+B).
\]
The sum of the lengths of their top intervals satisfies
\begin{equation}\label{endpt:eq:low21packing}
 \sum_T |T|\le C
   R K\,[1+\log(2+R/\lambda)]^2\,\lambda^{-2}
       \int_{\R}w(y)\,|h(y)|^2\,\rd y .
\end{equation}
The constant $C$ depends only on the fixed cutoff.
\end{lemma}

\begin{proof}

Choose one strict witness $(V,\xi)$ per packet and select disjoint rectangles
\[
    10RV\times[\xi-8B/(|\kappa|t),\xi+8B/(|\kappa|t)]
\]
greedily in decreasing $t$. For each selected rectangle use $T=32RV$ with center frequency $\xi_T=\xi$.
If a discarded witness of length $t'$ meets a selected one of length $t\ge t'$,
its spatial interval lies in $32RV$ and its frequency differs from $\xi_T$ by at
most $16B/(|\kappa|t')$.
Since $|\kappa|\ge1/2$ and $s_P\le t'$, the discarded packet satisfies
\[
 s_P|\zeta_{P,g}-\xi_T|
 \le C_0+\frac{16B s_P}{|\kappa|t'}\le C_0+32B<A.
\]
The same bound holds for the selected packets, with the second
term omitted. Thus the aperture is independent of $\gamma$. A further bounded enlargement of the tops is harmless.

Index the selected witnesses by $i$. Use $V_i,t_i,\xi_i$ for their data and $\sigma_i=|\gamma|t_i/B$.
Let $P_{i,b}$, $b=0,1$, have symbol $u^b\phi(u)$ with $u=t_i(\gamma\nu-\kappa\xi_i)/B$.
The second operator gives the scaled derivative of the first after demodulation, up to a constant and a modulation.
We first prove the following dual estimate. Suppose $b_{i,a,j}$ are supported on
$2RV_i$, $j=0,1$, with an auxiliary countable index $a$ and
$\sum_{a,j}\|b_{i,a,j}\|_2^2\le t_i$ for each $i$. Then
\begin{equation}\label{endpt:eq:low21dual}
    \sum_{a,j}\left\|\sum_i P_{i,j}^* b_{i,a,j}\right\|_2^2
    \le C\sum_i t_i .
\end{equation}
Indeed the diagonal terms follow from Plancherel. For the other terms orient a
pair so that $t_{i'}\le t_i$, using any fixed order in a tie. Only overlapping
multiplier supports matter. In this case
\[
 |\xi_i-\xi_{i'}|\le\frac{4B}{|\kappa|t_{i'}}.
\]
For fixed $i$ every such smaller rectangle has frequency interval containing $\xi_i$.
Thus their $10RV_{i'}$ are mutually disjoint and disjoint from $10RV_i$.
Let $d_{ii'}$ be the distance between the centers of $V_i$ and $V_{i'}$.
Then $d_{ii'}\ge5R(t_i+t_{i'})$.
The kernel of $P_{i',j}P_{i,j}^*$ is bounded by
\[
 C\sigma_i^{-1}(1+|x|/\sigma_i)^{-4}.
\]
This follows by removing the larger spatial scale's modulation, rescaling
frequency by $1/\sigma_i$, and integrating by parts four times. Derivatives of the
other factor contribute powers of $\sigma_{i'}/\sigma_i\le1$. Since
$\big(\sum_{a,j}\|b_{i,a,j}\|_1^2\big)^{1/2}\le(2R)^{1/2}t_i$,
Cauchy--Schwarz in $a,j$ bounds the pair by
\[
 C R t_i t_{i'}\sigma_i^{-1}(1+d_{ii'}/\sigma_i)^{-4}.
\]
For $x\in RV_{i'}$ we have
$|x-o_{V_{i'}}|\le Rt_{i'}/2\le d_{ii'}/10$.
Thus $|x-o_{V_i}|$ is comparable to $d_{ii'}$. Since
$|RV_{i'}|=Rt_{i'}$ and these intervals are disjoint for fixed $i$,
the sum of the pair bounds over $i'$ is at most
\[
 C t_i\int_{\R}\sigma_i^{-1}
       (1+|x-o_{V_i}|/\sigma_i)^{-4}\,\rd x\le C t_i .
\]
In particular this summation introduces no further factor of $R$.
This proves \eqref{endpt:eq:low21dual} first with finitely many auxiliary indices and then by passage to the limit.

We next explain how to reduce the weighted integrals to
\eqref{endpt:eq:low21dual}. The reduction is made at the spatial
scale of each multiplier. To treat points where the weight is
small we shall use the exponential decay of its kernel.

Tile the line by intervals $D$ of length $\sigma_i$, keeping those meeting $RV_i$.
Their union is contained in $2RV_i$. Write $a/2<\langle w\rangle_D\le a$ with $a\le2$ dyadic.
Set
\[
 L_*=C_*[1+\log(2+R/\lambda)]^2,\qquad
 h_a=h\,\chi_{\{w\ge a/(2K L_*)\}}.
\]
On $L_*D$ the weight is almost everywhere at least $a/(2K L_*)$, by the hypothesis on interval averages.
The convolution kernel of $P_{i,0}$ is bounded by
\[ C\sigma_i^{-1}e^{-c\sqrt{|x|/\sigma_i}}.\] This follows by integration by
parts with derivative bounds $C^{n+1}(n!)^2$ and $n$ comparable to a
sufficiently small multiple of $\sqrt{|x|/\sigma_i}$ at large distance.
Consequently on $D$,
\[
 |P_{i,0}(h-h_a)|\le Ce^{-c'\sqrt{L_*}}\le\lambda/(10\sqrt R)
\]
for a sufficiently large absolute $C_*$. The squared error integrated over
$RV_i$ against $w$ is then at most $\lambda^2t_i/50$.
The Sobolev inequality on $D$, applied after demodulation by $\kappa\xi_i/\gamma$, gives
\[
 \int_D w\,|P_{i,0}h_a|^2\,\rd y
 \le a\sigma_i\sup_D|P_{i,0}h_a|^2
 \le C a\sum_{j=0}^1\int_D |P_{i,j}h_a|^2\,\rd y .
\]
Write $X_{i,a}$ for the union of the retained $D$ at level $a$. Since each selected witness is strict, we obtain
\[
 \lambda^2 t_i\le C\sum_{a,j} a\,
            \|\chi_{X_{i,a}} P_{i,j} h_a\|_2^2.
\]
Normalize the vector
$(\sqrt a\,\chi_{X_{i,a}}P_{i,j}h_a)_{a,j}$ to have norm
$\sqrt{t_i}$ for each $i$. This gives functions $b_{i,a,j}$ supported on
$X_{i,a}$ with total squared norm $t_i$ for each $i$, such that
\[
 \lambda\sum_i t_i\le C
 \sum_{a,j}\sqrt a\left|\left\langle h_a,\sum_i P_{i,j}^*b_{i,a,j}\right\rangle\right|
 \le C
 \left(\sum_a a\|h_a\|_2^2\right)^{1/2}
 \left(\sum_i t_i\right)^{1/2}
\]
by \eqref{endpt:eq:low21dual}. At each point $\sum_{a\le2K L_*w}a\le4K L_* w$.
Squaring and using $|T_i|=32Rt_i$ gives \eqref{endpt:eq:low21packing}.
\end{proof}

\section{Two low frequencies on the short intervals}\label{endpt:sec:variance}

When one short factor vanishes at the top frequency, its square
function can be summed in scale. When both are low frequency,
the cancellation is in the long atom instead. We transfer that
cancellation to a derivative of a smoothed product. The smoothing
kernels at adjacent lengths will be related by convolution with
a nonnegative function of integral one. Its variance controls
the derivative, and the change in the product at the shorter scale
will be handled by integration by parts.

Later we will also have to localize this product to regions which
depend on the scale. To avoid repeating the argument, we allow
a multiplier $M_s(x)$ on the product. In the first
application one may simply take $M_s=1$ throughout.

Let $T$ be a bounded interval and $\mathcal J$ a finite nonempty collection of
dyadic intervals $J\subseteq T$ in one grid. Let $s_0$ be a dyadic length at least
$\max_{J\in\mathcal J}|J|$ and at most $2|T|$. For dyadic $s$ between
$\min_{J\in\mathcal J}|J|$ and $s_0$, let $A_s$ be the union of all grid intervals
of length $s$ containing some $J\in\mathcal J$. In particular $A_s\subseteq
A_{2s}$ for $s<s_0$. Write $A_s^{(a)}=\{x:\operatorname{dist}(x,A_s)<as\}$ and fix
$R\ge10$.

Let $0<\beta\le1$ denote the ratio of the two lengths, and write
$t_s=\beta s$. The tree frequency has already been removed.
For $|g|,|h|\le1$ and a fixed Gevrey cutoff $\psi_0$ of order two,
compactly supported and equal to one near zero, set
\[
 B_s=\psi_0(t_s D_x)g,\qquad H_s=\psi_0(t_s D_x)h,\qquad
 D_x=\frac1{2\pi i}\partial_x .
\]
Thus $m(t_s D_x)$ acts on the Fourier side by multiplication by
$m(t_s\xi)$. Take measurable sets $\Omega_s\subseteq\Omega_{2s}$
and Lipschitz functions $|M_s|\le\chi_{\Omega_s}$. For a positive
weight $w$, suppose that on each interval $I$ of length $s$
meeting $A_s^{(R)}$ we have
\begin{equation}\label{endpt:var:low}
 \int_{I\cap\Omega_s}|B_s|^2w^{-1}\,\rd x\le S_g^2s,\qquad
 \int_{I\cap\Omega_s}|H_s|^2w\,\rd x\le S_h^2s .
\end{equation}
For the fixed symbols $m$ listed below suppose also that
\begin{equation}\label{endpt:var:high}
 \begin{aligned}
 \sum_s\int_{A_s^{(R)}\cap\Omega_s}|m(t_s D_x)g|^2w^{-1}\,\rd x
 &\le S_g^2 |T|,\\
 \sum_s\int_{A_s^{(R)}\cap\Omega_s}|m(t_s D_x)h|^2w\,\rd x
 &\le S_h^2 |T| .
 \end{aligned}
\end{equation}
We use only the symbols
\[
 \psi_0(2z)-\psi_0(z),\qquad
 \frac{\psi_0(2z)-\psi_0(z)}{2\pi i z},\qquad
 2\pi i z\psi_0(z),\qquad 2\pi i z\psi_0(2z),
\]
all vanishing at zero. The quotient is extended by zero near zero.

The additional condition to handle the cutoff functions is as follows. Suppose
that for $s<s_0$ there are functions $0\le d_s\le C$ such that
almost everywhere
\[
 |M_{2s}-M_s|\le d_s^2,\qquad
 |t_s\partial_x M_s|\le d_s\chi_{\Omega_s},
\]
and
\begin{equation}\label{var:mask}
 \begin{aligned}
 \sum_{s<s_0}\int_{A_s^{(R)}} d_s^2(|B_s|^2+|B_{2s}|^2)w^{-1}\,\rd x
 &\le S_g^2 |T|,\\
 \sum_{s<s_0}\int_{A_s^{(R)}} d_s^2(|H_s|^2+|H_{2s}|^2)w\,\rd x
 &\le S_h^2 |T|.
 \end{aligned}
\end{equation}
For $M_s=1$ take $\Omega_s=\R$ and $d_s=0$.
Set $W_s=M_sB_sH_s$.

\begin{lemma}\label{endpt:lem:variance}
For $J\in\mathcal J$ of length $s$ let $a_J$ satisfy
\[
 |a_J(x)|\le C s^{-1/2}e^{-c\sqrt{\dist(x,J)/s}},
 \qquad
 \operatorname{supp}\widehat a_J\subseteq\{\xi:\kappa\le s|\xi|\le K_0\},
\]
where $0<\kappa<K_0$ are fixed. Then for arbitrary scalars $c_J$,
\begin{equation}\label{endpt:var:goal}
 \sum_{J\in\mathcal J}|c_J|
   \left|\int_{\R} a_J(x) W_{|J|}(x)\,\rd x\right|
 \le C
 \left(\sqrt R\,S_g S_h+e^{-c_1\sqrt R}\right)
 |T|^{1/2}\left(\sum_{J\in\mathcal J}|c_J|^2\right)^{1/2}.
\end{equation}
The constants may depend on the fixed annulus, the atom bounds, $\psi_0$ and the
uniform bound on $d_s$. They are independent of $\beta$, the collection and its
depth.
\end{lemma}

\begin{proof}
Write $S=S_g S_h$. Let $n_s$ be the number of connected components of $A_s$, disregarding endpoints. We have
\begin{equation}\label{endpt:var:edges}
 \sum_s s n_s\le C |T|.
\end{equation}
Indeed $A_{s_0}$ has length at most $|T|+2s_0$. From one length to the next
smaller one, remove the missing children of the intervals in the union. All
removed children $L$ are disjoint over all lengths, and $n_s\le
n_{s_0}+\#\{L:|L|\ge s\}$. Sum the geometric series for each $L$.

Choose a smooth, even, nonnegative function $\phi$ of integral
one supported on $[-r,r]$, with $0<r<1/10$, such that
$\int |\phi'|^2/\phi\,\rd x<\infty$ with $0/0=0$. A normalized square
of a real smooth bump suffices. For $k_s(x)=s^{-1}k(x/s)$ write
$K$ for the convolution of the factors $\phi_{2^{-j}}$, $j\ge1$.
To see that the finite convolutions converge with all derivatives,
keep the first factor and use
\[
 \|\phi_{2^{-j}}*u-u\|_\infty\le r2^{-j}\|u'\|_\infty
\]
on each derivative of the preceding convolution. Its next
derivative has supremum norm bounded by that of the corresponding
derivative of $\phi_{1/2}$. The limit is supported on $[-r,r]$,
is nonnegative of integral one, and satisfies
\[
 K_{2s}=\phi_s*K_s.
\]
Choose $r$ small enough that $\widehat\phi$ and $\widehat K$ are bounded away from
zero on $[-2K_0,2K_0]$. This follows directly from the support and unit integral
of both densities.

Set $U_s=K_s*W_s$, $V_s=\phi_s*U_s=K_{2s}*W_s$. By \eqref{endpt:var:low} and Cauchy--Schwarz,
\begin{equation}\label{endpt:var:sup}
 |U_s|+|V_s|+|s\partial_x V_s|\le C S\quad\text{on }A_s^{(R/2)} .
\end{equation}
All three functions are bounded by a fixed constant everywhere by the unweighted supremum bounds on $g,h$. Set
\[
 D_s(x)=\int_\R \phi_s(x-y)|U_s(y)-V_s(x)|^2\,\rd y
       =(\phi_s*|U_s|^2)(x)-|V_s(x)|^2 .
\]
Subtracting the constant $V_s(x)$ before differentiating the kernel and using Cauchy--Schwarz gives
\begin{equation}\label{endpt:var:der}
 |s\partial_x V_s(x)|^2\le
 \left(\int_\R |\phi'|^2/\phi\,\rd x\right)D_s(x).
\end{equation}

\medskip
For the sum of the variances we claim that $\mathcal E=\sum_{s<s_0}\int_{A_s} D_s\,\rd x\le C S^2 |T|$.
Replacing $\int_{A_s}\phi_s*|U_s|^2\,\rd x$ by $\int_{A_s}|U_s|^2\,\rd x$ contributes at most $C S^2 s
n_s$ by \eqref{endpt:var:sup}, since the difference of the two weights is
supported within $rs$ of the endpoints. The sum of
$\int_{A_s}(|U_s|^2-|U_{2s}|^2)\,\rd x$ is bounded above by $C S^2 |T|$ by telescoping,
using \eqref{endpt:var:sup} on the smallest set and on the disjoint differences
$A_s\setminus A_{s/2}$. Thus, setting $E_s=U_{2s}-V_s=K_{2s}*(W_{2s}-W_s)$, we
have
\begin{equation}\label{endpt:var:tel}
 \mathcal E\le C S^2 |T|+
 \sum_{s<s_0}\int_{A_s}\big(|E_s|^2+2\operatorname{Re}(\overline{V_s}E_s)\big)\,\rd x .
\end{equation}

Here are the two estimates on products that we need. For a symbol
in \eqref{endpt:var:high}, set $P_s=m(t_s D_x)g$, and let $H_s^0$
stand for $H_s$ or $H_{2s}$. Then
\begin{equation}\label{endpt:var:products}
 \sum_{s<s_0}\int_{A_s}|K_{2s}*(M_s P_s H_s^0)|^2\,\rd x
       \le C S^2 |T|.
\end{equation}
Indeed, by Cauchy--Schwarz the integrand is at most
\[
 \frac{C S_h^2}s\int_{[x-s/2,x+s/2]\cap\Omega_s}|P_s|^2w^{-1}\,\rd y .
\]
We used \eqref{endpt:var:low}, enlarging to an interval of
length $2s$ in the second case, and the inclusions
$A_s\subseteq A_{2s}$, $\Omega_s\subseteq\Omega_{2s}$. Integrate
and use \eqref{endpt:var:high}. The same estimate holds for
$K_{2s}*((M_{2s}-M_s)B_{2s}H_{2s})$ by using
$d_s|B_{2s}|$ in place of $|P_s|$ and integrating on
$\Omega_{2s}$, with \eqref{var:mask} in place of
\eqref{endpt:var:high}.

Secondly, if $Q_s=m_1(t_s D_x)h$ is another factor as in
\eqref{endpt:var:high}, then
\begin{equation}\label{endpt:var:products2}
 \sum_{s<s_0}\int_{A_s}|K_{2s}*(M_s P_s Q_s)|\,\rd x
 \le C S |T|.
\end{equation}
This follows by Fubini, the support of $K_{2s}$ and weighted
Cauchy--Schwarz on the enlarged regions. The same proof applies to
\[
 (M_{2s}-M_s)B_{2s}H_{2s},\qquad
 (t_s\partial_xM_s)P_s H_s^0
\]
in place of $M_s P_s Q_s$, by applying \eqref{var:mask} to both
factors in the first case and to the second factor in the second
case. Both product estimates allow interchange of the two functions
and inversion of $w$.

We now expand
\[
 W_{2s}-W_s=(M_{2s}-M_s)B_{2s}H_{2s}
       +M_s\big((B_{2s}-B_s)H_{2s}+B_s(H_{2s}-H_s)\big).
\]
By \eqref{endpt:var:products} and its variants, the sum of the
integrals of $|E_s|^2$ in \eqref{endpt:var:tel} is at most
$CS^2|T|$. In the cross term we use the product rule. Let $B'_s$
and $H'_s$ be the results of applying the quotient multiplier in
our list to $g$ and $h$, so $t_s\partial_xB'_s=B_{2s}-B_s$
and likewise for $H'_s$. Set
\[
 Z_s=K_{2s}*\big(M_s(B'_s H_{2s}+B_s H'_s)\big).
\]
Then $E_s-t_s\partial_x Z_s$ is $K_{2s}$ convolved with
\begin{align*}
 &(M_{2s}-M_s)B_{2s}H_{2s}
   -M_s\big(B'_s\,t_s\partial_x H_{2s}
            +(t_s\partial_x B_s)H'_s\big)\\
 &\hspace{25mm}-(t_s\partial_xM_s)(B'_s H_{2s}+B_s H'_s).
\end{align*}
Every term satisfies the summed integral estimate
\eqref{endpt:var:products2}. After multiplication by $\overline{V_s}$
their total contribution is at most $CS^2|T|$.

We integrate $t_s\partial_x Z_s$ against $\overline{V_s}$ by
parts on each component of $A_s$. At an endpoint $x$ of $A_s$,
the Cauchy--Schwarz inequality as in \eqref{endpt:var:products}
gives
\[
 s|Z_s(x)|^2\le C
 \int_{[x-s/2,x+s/2]\cap\Omega_s}
    \big(S_h^2|B'_s|^2w^{-1}+S_g^2|H'_s|^2 w\big)\,\rd y .
\]
The intervals on the right have bounded overlap at each length since the endpoints
belong to a grid of spacing $s$. Hence $\sum_{s<s_0}\sum_{x\in\partial A_s} s
|Z_s(x)|^2\le C S^2 |T|$. Using \eqref{endpt:var:edges} and \eqref{endpt:var:sup},
all boundary terms together contribute at most $C S^2 |T|$. In the interior,
\eqref{endpt:var:der} and \eqref{endpt:var:products} give a bound $C\mathcal
E^{1/2} S |T|^{1/2}$, since $t_s\le s$. Substitution into \eqref{endpt:var:tel}
and absorption prove the claim.

Together with \eqref{endpt:var:edges}, \eqref{endpt:var:sup} and \eqref{endpt:var:der}, the claim yields
\begin{equation}\label{endpt:var:collar}
 \sum_s\int_{A_s^{(R/2)}} |s\partial_x V_s|^2\,\rd x
       \le C R S^2 |T|.
\end{equation}
At $s=s_0$ there is no variance term in $\mathcal E$.
Instead,~\eqref{endpt:var:sup} bounds the integral on $A_{s_0}$
by $CS^2(|T|+2s_0)\le5CS^2|T|$. At every scale the enlargement
adds at most $Rs$ per component. Hence the sum over all the added
regions is at most $CRS^2\sum_s s n_s\le CRS^2|T|$.

\medskip
We now use the bound for $s\partial_x V_s$ to estimate the pairings of $W_s$ with the long atoms $a_J$.
On $\kappa\le |z|\le K_0$ the function
$M(z)=2\pi i z\,\widehat\phi(z)\widehat K(z)$
is nonzero. Take a Gevrey cutoff of order two supported in $\kappa/2<|z|<2K_0$ and
equal to one on the stated annulus. Let $q(z)$ be this cutoff divided by $M(-z)$
on its support and extended by zero elsewhere. Since the denominator is analytic
and nonvanishing near the support, $q$ has derivative bounds $C^{j+1}(j!)^2$.
Integration by parts $j$ times with $j$ a small constant times $\sqrt{|x|}$,
rounded down, gives $|\check q(x)|\le C e^{-c\sqrt{|x|}}$. Define $\widetilde
a_J=(\check q)_s*a_J$. The same spatial decay as for $a_J$ holds with a possibly
smaller constant in the exponent, by convolution. Since the pairing uses no
conjugation, transposition gives
\[
 \int_\R a_J W_s\,\rd x=\int_\R \widetilde a_J\,s\partial_x V_s\,\rd x .
\]
This identity uses only integrable kernels and bounded $W_s$.

Write $p_s=s\partial_x V_s$. By weighted Cauchy--Schwarz using the spatial decay of $\widetilde a_J$,
\[
 \left|\int_\R \widetilde a_J p_s\,\rd x\right|^2
 \le C \int_\R e^{-c\sqrt{\dist(x,J)/s}}
                     |p_s(x)|^2\,\rd x .
\]
At each $s$ the weights over the $J$ of length $s$ sum to a bounded function by
lattice spacing. On $A_s^{(R/2)}$ use \eqref{endpt:var:collar}. Outside this set
the sum of the weights is bounded by
$Ce^{-c'\sqrt{\dist(x,A_s)/s}}$
by factoring out half the exponential and summing the other half. The integral of
this last bound over the exterior is at most $C s n_s e^{-c''\sqrt R}$ by
integration from the endpoints of the components. Use the global bound for $p_s$
and sum by \eqref{endpt:var:edges}. Taking square roots and applying
Cauchy--Schwarz in $J$ proves \eqref{endpt:var:goal}.
\end{proof}

\section{Short square functions from tests on long intervals}\label{endpt:sec:whit}

We now show that the long interval tests suffice to control the two
short factors in the tree estimate. The main difficulty is that the
frequency window in each test is determined by the length of the
long interval, whereas the two functions are averaged on much shorter
intervals. In the first of the two cases below the test is a smooth
Fourier projection. In the second it is a collection of modulated
averages, with a common frequency on all short intervals. The
normalization by their individual densities will give the reciprocal
weight needed in Lemma~\ref{endpt:lem:variance}.

Take the precision $D$ sufficiently large, independently of the slopes, and set
\[
 r=D^4,\qquad B=D^{50},\qquad C_0=40,\qquad
 A=1000(1+C_0+B).
\]
Thus $\sqrt r$ and $\sqrt{B/r}$ grow faster than $D$, which permits
us to absorb the errors in the iterations below. In the low-pass
test of Section~\ref{endpt:sec:low21} allow arbitrary centers and
take $R=10$ with these $C_0,B$.
The two short factors require different tests. For the third
function we can use an ordinary projection and estimate its contribution
by its weighted $L^2$ norm. For the second function this would
discard the gain from the Fourier coefficients in
Section~\ref{endpt:app:ft}. We therefore work out the implication
of both kinds of tests for the same square function.

Write $H_D$ for the supremum of $\mathcal H(P)$ over the tiles under consideration, using $h$ and $\kappa=-(1+\gamma)$ in Section~\ref{endpt:sec:low21}. For $G_D$ use $g$, $\kappa=1$ and weight one. In the unweighted estimates the weight for $H_D$ is also one. These quantities may be taken on
any subcollection. A tree with frequency $\beta$ will be called near on the tiles
with $s|\zeta_{P,g}-\beta|\le C_0$. For any nonempty part under consideration,
form the sets $A_s$ of Section~\ref{endpt:sec:variance} from just those tiles.
This may include the full aperture in case (ii) below. They are made from dyadic
ancestors of their spatial intervals, regardless of any missing intermediate
tiles. Use $s_0=\max_P s_P$ within the collection in question.

Let $\delta$ be the dyadic number satisfying $|\gamma|\le\delta<2|\gamma|$.
For a short input $u$, $|u|\le1$, we use two types of hypotheses.
In both cases the physical frequency corresponding to $\beta$ is
$\beta_*=\kappa\beta/\gamma$.
The short input after modulation is
$u^0(x)=e^{-2\pi i x\beta_*}u(x)$.
For the low-pass hypothesis we consider only the near part.
All the hypotheses refer to every tile of the part in question.
\begin{enumerate}[leftmargin=*,label=(\roman*)]
\item Use the low-pass quantity of Section~\ref{endpt:sec:low21} with weight $W$,
where $W=1$ or $W=w$, $e^{-D}\le w\le2$, $[w]_{A_1}\le C D$. We use
$[w]_{A_1}=\sup_I\av wI/(\operatorname*{ess\,inf}_I w)$ and $[w]_{A_2}=\sup_I\av
wI\av{w^{-1}}I$. Write $S$ for an upper bound for the quantity.
\item For $u=g\ge0$ and $\kappa=1$, take $N$ sufficiently large and set $L=\log(2N)$, $Z=L^4$ and $D=Z$. Take $W=1/w$ with $w$ as above, and with
\[
 w\ge \M_{\cU}g,\qquad
 \cU=\{U\colon (4/|\gamma|)U\text{ contains some active }J\}.
\]
Here $\M_{\cU}$ denotes the uncentered maximal operator over
intervals in $\cU$. The active intervals include every $J_P$. Suppose each tile
has tests on grid intervals $V$ containing $(10r+10)J_P$,
\begin{equation}\label{endpt:Qscore}
 Q_V(\xi)=\frac1{|V|}\sum_{C\in\D_\delta(V)}
       |C|\frac{\left|\frac1{|C|}\int_C g(x)e^{-2\pi i x\xi}\,\rd x\right|^2}{m_C}
       \le S^2,
 \qquad m_C=\av gC,
\end{equation}
whenever $|\gamma\xi-\zeta_{P,g}|\le N^5/s_P$.
Here $\D_\delta(V)$ is the partition into intervals of length
$\delta|V|$, with $0/0=0$ in the sum. We assume $\av gV\le c$
on these testing intervals and $S\ge N^{-2}\sqrt c$.
The input $g$ is supported on $4rT_0$ for a bounded interval $T_0$ with all
$J_P\subseteq T_0$. We use the two translated grids specified in the proof. In
this case the entire aperture $A$ is allowed.
\end{enumerate}

\begin{lemma}\label{pk:squares}
Under either hypothesis the following estimates hold. Set 
\[
 S_*=C D^C(S+e^{-1000D}).
\]
 If $t_s=|\gamma|s$, then
\begin{align}
 \int_I |m(t_s D_x)u^0|^2 W\,\rd x
       &\le S_*^2 s, \label{endpt:wl}\\
 \sum_s\int_{A_s^{(r)}}|m_s(t_s D_x)u^0|^2 W\,\rd x
       &\le S_*^2 |T|\qquad(m_s(0)=0).\label{endpt:wh}
\end{align}
Here $I$ has length $s$ and meets $A_s^{(r)}$. As before, $m(t_s D_x)$ has symbol
$m(t_s\xi)$. We use the smooth multipliers after demodulation from
\eqref{endpt:model}, the fixed Gevrey multipliers of
Lemma~\ref{endpt:lem:variance}, and their differences after subtracting the value
at zero times a fixed low-pass cutoff of Gevrey order two equal to one near zero. In \eqref{endpt:wh}
a pointwise supremum over such a uniformly bounded family is allowed. In (i) their
supports and Gevrey constants are uniformly bounded. In (ii) translated symbols
can have centers up to $C(1+A)$ in scaled frequency, with the same kernel decay in
modulus. In addition, under (i) the estimate
\begin{equation}\label{mask:localmax}
 \int_{\R}\sup_{s:\,x\in A_s^{(r)}}|m_s(t_s D_x)u^0(x)|^2
 W(x)\,\rd x\le S_*^2 |T|
\end{equation}
holds without the condition $m_s(0)=0$. An empty supremum means zero.
\end{lemma}

\begin{proof}
In these bounds $s$ ranges over the dyadic lengths from the
smallest tile length to $s_0$, including intermediate levels.
All the hypotheses give $[W]_{A_2}\le C D$ and $W\le2e^D$.
The convolutions at scale $t_s$ have kernels bounded by
$C t_s^{-1}e^{-c\sqrt{|x|/t_s}}$. After rescaling, the same decay
with a factor $C^{j+1}(j!)^2$ holds for derivatives of order $j$
in (i). For (ii) we need only $j\le2$ and gain a factor
$C(1+A)^2$ in these derivative bounds. This follows by Leibniz's
rule after removing the frequency translations. For a fixed-width
symbol before translation one can apply integration by parts to the
symbol multiplied by $(2\pi i\xi)^j$, using the derivative bounds
for the polynomial on the fixed support. All frequency suprema
below can be taken over countable dense subfamilies by continuity
of the convolutions in the symbol.

\medskip
For a square sum use
\[
 d(x)=\min_P(s_P+\dist(x,J_P))
\]
and the maximal dyadic intervals $K$ with $1000r k\le\inf_K d$,
$k=|K|$. They partition the line, since $d$ is positive with
a positive minimum and the inequality fails on large ancestors
of any fixed point. The parent test and the Lipschitz bound give
\[
 1000r k\le d(o_K)\le2010r k.
\]
The doubles have bounded overlap by comparability of intersecting
lengths. Take a smooth partition of unity $\vartheta_K$ supported in
$2K$ by dividing nonnegative Gevrey bumps equal to one on $K$
by their sum. Comparability and the reciprocal rule give uniform
bounds of order two at scale $k$.

Retain only $K$ meeting $100r T$. The other supports are at
distance $\ge c  r|T|$ from every $A_s^{(r)}$, since $s\le|T|$
and $1000r k\le d(o_K)\le2|T|+\dist(o_K,T)$.
Their total contribution at each point of this region is thus at most
\[
 C e^{-2000D}(s/|T|)^2
\]
by the kernel decay and $|u|\le1$. Its squares sum acceptably
even with $W\le2e^D$ and $|A_s^{(r)}|\le C r|T|$.
The retained $K$ have total length at most $Cr|T|$.

Partition $2K$ into intervals $H$ of length $l=\delta k$.
Split $\vartheta_K=\sum_H\vartheta_H$ by a second smooth partition.
For instance divide bumps supported inside $3H$ and equal to one
on $H$ by their sum on $2K$, then multiply by $\vartheta_K$ and extend
by zero. This gives
\[
 \supp\vartheta_H\subseteq 3H\cap 2K,\qquad
 |\vartheta_H^{(j)}|\le C^{j+1}(j!)^2l^{-j}.
\]
In particular the intervals $H$ have bounded overlap even across
lengths. Define
\[
 a_H=\sup_b\frac1l\left|\int u^0(y)\vartheta_H(y)b(y)\,\rd y\right|,
 \qquad E_l=\sum_{|H|=l}a_H\chi_H .
\]
Here $b$ ranges over tests on $3H$ satisfying
$|b^{(j)}|\le C_b^{j+1}(j!)^2 l^{-j}$ for a sufficiently large
absolute $C_b$. In (ii) impose this only for $0\le j\le2$.
We claim
\begin{equation}\label{endpt:whitmass}
 \sum_l\|E_l\|_{L^2(W)}^2
       \le C D^C(S+e^{-1500D})^2 |T|.
\end{equation}

Fix $K$ and a tile $P$ attaining $d(o_K)$. In (i) choose a
dyadic length $t$ with 
\[
 10^4rk\le t<2\cdot10^4rk.
\]

Then an interval $V$ of length $t$ can be chosen to contain
both $10K$ and $J_P$. Since the tree is near,
the frequency $\beta$ is allowed in the low-pass quantity at $P$.
After demodulation denote the corresponding projection by $P_t$,
with symbol one up to $B/(|\gamma|t)$ in frequency. We may
replace $u^0$ by $P_t u^0$ in the definition of $a_H$ up to an
error bounded by $Ce^{-3000D}$. Indeed the $L^1$ norm of the transpose
of $1-P_t$ applied to $\vartheta_H b$ is at most
\[
 C\,l\,e^{-c\sqrt{lB/(|\gamma|t)}}.
\]
After centering and rescaling by $l$, the Fourier transform of
the test and its first two derivatives decay like
$Ce^{-c\sqrt{|\xi|}}$. Apply the high-pass multiplier and
integrate by parts twice in the inverse transform outside the unit
spatial interval. The above error follows since
$lB/(|\gamma|t)\ge c  B/r$. Weighted Cauchy--Schwarz gives
\[
 a_H^2 W(H)
 \le C [W]_{A_2}\int_{3H}|P_tu^0|^2 W\,\rd x
          {}+ C e^{-6000D}W(H),\qquad W(H)=\int_H W\,\rd x .
\]
Here $3H\subseteq10K\subseteq V$ and the $3H$ have bounded overlap for fixed $K$. Since $W\le 2e^D$, the sum of the error terms is at most $C e^{-5999D}k$. The low-pass test on $V$ therefore bounds the sum over these $H$ by $C(D S^2 t+e^{-5000D}k)$.

In (ii) we need only $K$ for which $2K$ meets $4rT_0$. Then
$d(o_K)\le(2r+2)|T_0|+k$, hence $k\le|T_0|$. There is an
interval containing $10K$ and $(10r+10)J_P$, of length at most
$C r^2k$, inside $10^5r^2 T_0$. To cover it by a grid interval,
use two tops of common dyadic length
$t_0\in[10^7r^2|T_0|,2\cdot10^7r^2|T_0|)$ with centers
$o_{T_0}\pm t_0/6$, subdivided dyadically. At each length $t$
the two boundary lattices are separated by $t/3$. Taking the first
length larger than three times the length to cover gives a grid
interval $V$ in one of these two grids with $|V|\le C r^2 k$.
Write $l'=\delta |V|$, so $1\le l'/l\le C r^2$.
For any $C\in\D_\delta(V)$ let
\[
 A_C=\int_{\R}(1+|v|)^{-2}
      \left|\frac1{|C|}\int_C g(x)e^{-2\pi i x(\beta_*+v/l)}\,\rd x\right|\,\rd v .
\]
Fourier inversion of $\vartheta_H b$ on the whole line before
restricting the integral to $C$ gives
\begin{equation}\label{endpt:shorttest}
 a_H\le C (l'/l)\sum_{C:\,C\cap 3H\ne\varnothing} A_C ,
\end{equation}
since $|\widehat{\vartheta_H b}(v/l)|\le C l(1+|v|)^{-2}$.
For fixed $K$ the frequency at each $v$ is common to all these
short intervals. Hence Minkowski and \eqref{endpt:Qscore} yield
\begin{equation}\label{endpt:shortenergy}
 \left(\sum_C |C| A_C^2/m_C\right)^{1/2}
 \le C |V|^{1/2}(S+N^{-3}\sqrt c)
 \le C |V|^{1/2}S .
\end{equation}
For $|v|\le N^3$, use $\gamma\beta_*=\beta$, $l=\delta k$
and $s_P\le d(o_K)\le2010rk$ to obtain
\[
 s_P|\gamma(\beta_*+v/l)-\zeta_{P,g}|
 \le A+\frac{s_P|\gamma|}{\delta k}|v|
 \le A+2010rN^3\le N^5 .
\]
Indeed $D=Z=L^4$, so $r=L^{16}$ and $A\le C L^{200}$.
The last inequality therefore holds for all sufficiently large $N$,
uniformly in $\gamma$. On the tail use $Q_V\le\av gV\le c$.

For each such $C$, $(4/|\gamma|)C$ contains $V$, so $C\in\cU$.
The family is closed under enlargement. Thus $w\ge m_C/5$
on every $H$ with $3H\cap C\ne\varnothing$, by testing on $5C$. Those $H$ in
this $K$ have total length at most $Cl'$.
Only boundedly many $C$ meet each $3H$, and terms where $m_C=0$
vanish. Therefore
\[
 \sum_{H\text{ from }K}a_H^2 W(H)
 \le C (l'/l)^2 \sum_C |C| A_C^2/m_C
 \le C r^6 k S^2.
\]
Summing the two respective estimates over $K$ proves
\eqref{endpt:whitmass}.

\medskip
Write $u^0\vartheta_H=b_H\chi_H+q_H$ with
$b_H=l^{-1}\int u^0\vartheta_H\,\rd x$. Then $|b_H|\le a_H$, $\int q_H\,\rd x=0$
and $\supp q_H\subset 3H$. By bounded overlap
$F=\sum_H b_H\chi_H$ has squared $L^2(W)$ norm bounded by
a constant times the right side of \eqref{endpt:whitmass}.

We record the weighted square estimate used on $F$. For symbols
as above with $m(0)=0$ and common support in $[-M,M]$, $M\ge1$,
\begin{equation}\label{endpt:squareM}
 \left\|\left(\sum_{t\in t_0 2^\Z}
        \sup_m|m(t D_x)F|^2\right)^{1/2}\right\|_{L^2(W)}
 \le C [W]_{A_2}^2(1+M)^C\|F\|_{L^2(W)}
\end{equation}
for any $t_0>0$. Here the symbols have uniform bounds up to
order three, since translations preserve derivative bounds.
To keep the supremum inside the square function, take one smooth
function $\chi$ supported in $(-2,2)$ and equal to one on $[-1,1]$.
Factor
\[
 m(z)=b_m(z)\,\varphi(z/M),\quad
 \varphi(z)=z\chi(z),\qquad
 b_m(z)=M\frac{m(z)}z=M\int_0^1 m'(vz)\,\rd v .
\]
Thus $b_m$ is supported on $[-M,M]$ and its first two derivatives
are bounded by $CM$. Two integrations by parts give
$|\check b_m(x)|\le C M^2(1+|x|)^{-2}$. Summing on concentric
annuli therefore gives
\[
 \sup_m|m(t D_x)F|\le C M^2\mathcal M\big(\varphi((t/M)D_x)F\big).
\]
Buckley's inequality~\cite{Buckley} bounds the maximal operator on
$L^2(W)$ by $C[W]_{A_2}$. After applying this separately at every
length and summing the squares, it remains to prove the weighted
square estimate for $\varphi$.

For a finite set $\mathcal I\subset\Z$, set $r_j=2^jt_0/M$ and
consider the multipliers
\[
 \sum_{j\in\mathcal I} e^{2\pi i j\omega}\varphi(r_j\xi),
 \qquad 0\le\omega\le1 .
\]
They are uniformly bounded by geometric summation, since
$|\varphi(z)|\le C|z|$ on its support. The kernels and their
first derivatives are bounded respectively by $C/|x|$ and
$C/|x|^2$ away from the origin. Indeed for $b=0,1$ sum the bounds
$C r_j^{-1-b}(1+|x|/r_j)^{-4}$, splitting at $r_j=|x|$. Thus
the unweighted $L^2$ norms and the Calder\'on--Zygmund kernel
constants are uniformly bounded. By Hyt\"onen's weighted
theorem~\cite{Hyt} the $L^2(W)$ operator norms are at most
$C[W]_{A_2}$. Here $C$ is uniform since the unweighted norm,
the kernel size bound and the two smoothness bounds are uniform. Square the
estimate on $F$ and integrate in $\omega$.
Orthogonality gives
\[
 \sum_{j\in\mathcal I}\|\varphi(r_j D_x)F\|_{L^2(W)}^2
 \le C[W]_{A_2}^2\|F\|_{L^2(W)}^2.
\]
Increasing the finite sets proves \eqref{endpt:squareM}.
We apply it with $M\le C(1+A)$ and $[W]_{A_2}\le CD$.
For \eqref{mask:localmax}, on the means simply use the pointwise
bound $C\M F$ from kernel decay, where $\M$ acts on absolute
values. Buckley's inequality \cite{Buckley} bounds $\M$ on
$L^2(W)$ by $C[W]_{A_2}$.

For $t=t_s$ let $K_t$ denote any of the kernels under consideration.
When $k\le s$ we have $l\le2t$ and
\begin{equation}\label{endpt:qshort}
 |K_t*q_H(x)|\le C D^C(l/t)^2
            (1+\dist(x,H)/t)^{-6}a_H.
\end{equation}
Indeed subtract $K_t(x-o_H)$ inside the pairing. On $3H$ the
difference divided by
$t^{-1}(l/t)(1+\dist(x,H)/t)^{-6}$ is a permitted test up
to a polynomial factor. This follows at order zero by the
mean value theorem and at higher orders by $l/t\le2$ and the
derivative estimates, using only two derivatives in (ii).
The part involving $b_H$ has the same bound. When $k>s$ and
$x\in A_s^{(r)}$, we have $d(x)\le(r+3)s$ and
$d(o_K)\ge1000rk$, so $\dist(x,3H)\ge c  r k$.
Since $|q_H|\le C$, kernel decay gives
\begin{align*}
 |K_t*q_H(x)|
 &\le C(l/t)e^{-c_1\sqrt{rk/t}}(1+\dist(x,H)/t)^{-6}\\
 &\le C e^{-3000D}(1+\dist(x,H)/t)^{-6}.
\end{align*}
Indeed $l\le k$, $k/t>1$ and $\sqrt r=D^2$.
Here $k>s$ implies $l/t>1$. Since $\dist(x,H)\ge c r k$
and $l\le k$, we have
\[
 (1+\dist(x,H)/t)^{-6}
 \le C\frac{t}{l}\int_H t^{-1}(1+|x-y|/t)^{-6}\,\rd y .
\]
For $k\le s$, the corresponding factor from~\eqref{endpt:qshort}
is $l/t$, which is at most $4\min(l/t,t/l)$ since $l/t<2$. In both cases
the quantities $1+|x-y|/t$ and $1+\dist(x,H)/t$ are
within a fixed factor of one another for $y\in H$.
Consequently the sum for fixed $l$ is bounded on $A_s^{(r)}$ by
\[
 C D^C\min(l/t,t/l)\,
 \M\big(E_l+e^{-3000D}F_l\big)(x),
 \qquad F_l=\sum_{|H|=l}\chi_H.
\]
This follows by integrating the decreasing radial kernel
$t^{-1}(1+|x-y|/t)^{-6}$ over $H$ and summing.
The functions $F_l$ have total squared weighted norm
at most $Ce^D r|T|$. For the summation in scale, with $l=\delta k$ and $t=|\gamma|s$,
\[
 \min(l/t,t/l)\le 2\min(k/s,s/k),
\]
since $1\le\delta/|\gamma|<2$. The row and column sums are thus bounded by $2\sum_{j\in\Z}2^{-|j|}=6$, independently of $\gamma$.
Apply the resulting $\ell^2$ operator bound for the matrix $(\min(l/t,t/l))_{t,l}$ pointwise, then Buckley's inequality and
\eqref{endpt:whitmass}. This proves the required square sum for
the remainders without imposing $m(0)=0$, so also their maximal
bound. This finishes \eqref{endpt:wh} and \eqref{mask:localmax}.

\medskip
For \eqref{endpt:wl} take a single smooth cutoff on $2K$ equal
to one on $K$, now with $K$ of length $100r s$ centered at the
midpoint of $I$. Its exterior error on $I$ is bounded by $Ce^{-3000D}$.
A descendant tile $P$ of length $s_P\le s$ is within $(r+2)s$ of
$I$ by construction of $A_s$. Use a test interval of length
at most $Crs$ containing $2K$ and $(10r+10)J_P$, enlarged to a dyadic
length in (i) and to a grid interval in (ii). The latter cover is
available since $s\le |T_0|$ and $J_P\subseteq T_0$.
This time take the short length $l=\delta s$, so
$t_s\le l<2t_s$, using
the same partition on $2K$ after rounding $100r$ upwards to an
integer. The preceding test argument gives
$\|E_l\|_{L^2(W)}^2\le C D^C(S+e^{-1500D})^2s$.
Indeed $lB/(|\gamma|t)\ge c  B/r$ in (i), whereas in (ii)
$l'/l\le C r$ and $s_P|\gamma|/l\le1$ in
\eqref{endpt:shorttest}--\eqref{endpt:shortenergy}.
Test the kernel directly on $3H$, without subtraction. The bound
is $C D^C(l/t_s)(1+\dist(x,H)/t_s)^{-6}a_H$ per interval,
so the sum is controlled by $C D^C\M E_l$.
This proves \eqref{endpt:wl}. For a single tile the argument
also applies with frequency $\zeta_{P,g}$ even if the tile is
far from a given tree frequency.
\end{proof}

\section{Tree and forest estimates}\label{endpt:sec:forest}

We now combine the three estimates. At high frequencies we
shall sum squares of coefficients. When a short factor has low
frequency, the smooth projection tests supply the necessary
control. If both short factors have low frequency,
Lemma~\ref{endpt:lem:variance} allows us to use the cancellation
of the long packet. The two forms of the estimate serve different
purposes. The first takes advantage of small Fourier coefficients
of $g$. The second can be applied to an arbitrary remainder and
will allow us to increase the accuracy of the estimates.

\subsection{The tree estimate}
\begin{lemma}\label{pk:trees}
We have the following two bounds for the sum of \eqref{endpt:model} on any part of
a tree with top $(T,\beta)$ and aperture $A=A(D)$. Write $S_F,S_G$ for the square
sizes of Section~\ref{endpt:sec:high21} at this aperture, and $G_D,H_D$ for the
low-pass quantities of Section~\ref{endpt:sec:whit}. In particular $|c_P|\le
S_F\sqrt{s_P}$ by taking a singleton with frequency offset $1/s_P$ in the first
position.
\begin{enumerate}[leftmargin=*,label=(\roman*)]
\item Under \eqref{endpt:Qscore} with $D=Z$, the bound is
\begin{equation}\label{endpt:wtree}
          C D^C|T|\,S_F(S+e^{-900D})(H_D+e^{-900D}) ,
\end{equation}
where $H_D$ uses $w$.
\item For the unweighted estimates one may choose $D'=D$ or $D/2$. The bound is
\begin{equation}\label{endpt:utree}
 C D^C|T|\, S_F\,(S_G+G_D+e^{-900D})
                       (H_{D'}+e^{-900D'}).
\end{equation}
The second choice uses the previous output quantity only. In particular the aperture
of the full tree can be much larger than the frequency window of this quantity.
\end{enumerate}
We require both short inputs to be bounded by one. In (i) we assume the full hypotheses of
Section~\ref{endpt:sec:whit} for $g$ with $W=w^{-1}$ and $h$
with $W=w$, using the low-pass hypothesis on near tiles and after
recentering on individual far tiles for $h$. In (ii) the size $S_G$ is for the
actual short multiplier $\Pi_P$ from \eqref{endpt:model}.

\end{lemma}

\begin{proof}
Split first into the near part of Section~\ref{endpt:sec:whit} and its complement.
There are at most $C(1+A)$ tiles for each $J$. Whenever necessary split each part
into that many subcollections with at most one tile per $J$. Demodulate the inputs
by removing physical frequencies $\beta,\beta/\gamma,-(1+\gamma)\beta/\gamma$ in
the three positions. In \eqref{endpt:model} this means demodulating $a_P$ by $\beta$
and recentering both short multipliers. The three modulations cancel exactly.
Write
\[
 (B_g,B_h)=
 \begin{cases}
 (S+e^{-900D},H_D+e^{-900D}) &\text{in (i)},\\
 (S_G+G_D+e^{-900D},H_{D'}+e^{-900D'}) &\text{in (ii)} .
 \end{cases}
\]
We seek a bound $C D^C|T|S_F B_g B_h$.

On the near part split a short multiplier symbol $m$ as
$m(0)\psi_0+(m-m(0)\psi_0)$, where $\psi_0$ is a fixed compact Gevrey cutoff equal
to one near zero in the scaled frequency. The second term vanishes at zero. A long
factor with $s|\zeta_{P,f}-\beta|<1/100$ forces both short symbols to vanish at
zero by \eqref{endpt:center}. On those tiles the bound follows from $|c_P|\le
S_F\sqrt s$ and the two short square estimates \eqref{endpt:wh} with reciprocal
weights. Indeed on $A_s^{(r')}$, $r'=(D')^4$ (use $D'=D$ in the weighted case),
the spatial decay factors for $a_P$ have bounded sum at each $x$. Outside this
collar sum the absolute estimates using $|g|,|h|\le1$. The weighted spatial tails
have total integral at most $Ce^{-c\sqrt{r'}}|T|$ by \eqref{endpt:var:edges} as in
the proof of Lemma~\ref{endpt:lem:variance}. Since $r'\ge(D/2)^4$, the coefficient
$Ce^{-c\sqrt{r'}}$
is smaller than the product of $e^{-900D}$ and $e^{-900D'}$ for
all sufficiently large $D$. The same exterior estimate applies to the other near terms below.

On the remaining near tiles the long factors are separated from the top frequency
and $\sum |c_P|^2\le S_F^2 |T|$. For any term with one vanishing short symbol use
\eqref{endpt:wh} for this symbol and \eqref{endpt:wl} for the other. More
explicitly, letting $p_s$ denote the first result and $q_s$ the other, with
weights $W,1/W$ in this order and bounds $B_p,B_q$ denoting $B_g,B_h$ in the
corresponding order, we have
\[
 \left|\int_{A_s^{(r')}} a_P p_s q_s\,\rd x\right|^2
 \le C D^C B_q^2
       \int_{A_s^{(r')}}D_J^{-6}|p_s|^2 W\,\rd x .
\]
Indeed the second factor in the squared Cauchy--Schwarz inequality
is at most
\[
 \int_{A_s^{(r')}} |a_P|^2D_J^6|q_s|^2 W^{-1}\,\rd x
 \le C s^{-1}\int_{A_s^{(r')}}D_J^{-4}|q_s|^2 W^{-1}\,\rd x
 \le C D^C B_q^2,
\]
by summing \eqref{endpt:wl} on intervals of length $s$. In the first
factor use the pointwise supremum in \eqref{endpt:wh} for $p_s$
before summing the weights $D_J^{-6}$ at length $s$. Thus the sum
of the squared integrals is at most $C D^C B_g^2 B_h^2|T|$.
Cauchy--Schwarz with the $c_P$ gives the desired bound. For the term with both $\psi_0$ factors, absorb the bounded
coefficients $m(0)$ into $c_P$. The long atoms, after demodulation,
have frequency support in $.009\le s|\xi|\le C_0+4$. Apply
Lemma~\ref{endpt:lem:variance} with $R=r'$, using \eqref{endpt:wl} and
\eqref{endpt:wh} on all the filled ancestors of this subcollection. This proves
the near estimates. In particular we never replace the integral of the long atom
against the low product by the integral of its modulus.

On the far part both the first and second positions are separated from
the top frequency by at least $(C_0-3)/s$. For \eqref{endpt:wtree} apply
\eqref{endpt:wh} to the actual translated $g$ symbols, which vanish at zero. For
$h$ use \eqref{endpt:wl} at each single $P$ with center $\zeta_{P,g}$. In units
$|\gamma|s$, the physical output center differs from
$-(1+\gamma)\zeta_{P,g}/\gamma$ by at most $3$, by \eqref{endpt:center}. Thus
\[
 \int e^{-c_0\sqrt{\dist(x,J)/s}}|\Pi'_P h|^2 w\,\rd x
       \le C D^C B_h^2 s.
\]
Indeed, choose $c_0>0$ small enough that the exponential in this integral can be extracted from the decay of the long atom. On the individual collar, sum~\eqref{endpt:wl} over intervals of length $s$, using $\sum_{j\ge0}e^{-c_0\sqrt j}<\infty$. Outside the collar, the global supremum bound and $w\le2$ give
$Cs e^{-c\sqrt{r'}}\le Cs e^{-1800D'}\le Cs B_h^2$
for sufficiently large $D'$, since $\sqrt{r'}=(D')^2$. On the union collar the argument with $p_s,q_s$ applies with
this individual exponential weight, and outside the union collar use
\eqref{endpt:var:edges}. For \eqref{endpt:utree}, use the unweighted individual
exponential bound for $h$ at precision $D'$ to obtain directly
\[
 \left|\int a_P(\Pi_P g)(\Pi'_P h)\,\rd x\right|
       \le C D^C B_h b_P
\]
by Cauchy--Schwarz, since the exponential absorbs $D_J^{20}$. The two square sizes
suffice. This proves \eqref{endpt:wtree} and \eqref{endpt:utree}.
\end{proof}

\subsection{A finite range of heights}
A forest consists here of trees removed successively from a
finite collection. The top intervals can overlap. We bound the
sum over the whole collection by decreasing the sizes together.
When a size is reduced to a height $\lambda$ times a normalized
energy, the covering estimates contribute  a factor $\lambda^{-2}$.
Thus we need two factors of $\lambda$ in the tree estimate.
In~\eqref{endpt:wtree} we obtain these from $S_F,H_D$ and keep
the Fourier bound $S$ unchanged. In~\eqref{endpt:utree} we have
three factors to choose from. We shall use this freedom to
estimate the terms left over at the smallest height.

We call the successive reductions through a finite range of
heights at one precision a pass.
Write $U$ for a reference length. For a weighted pass at precision $D=Z$ let
$\mathfrak e_f,\mathfrak e_h$ be upper bounds for $E_F/\sqrt U$ and $\|h\|_{L^2(w)}/\sqrt U$. In an
unweighted pass let $\mathfrak e_f,\mathfrak e_g,\mathfrak e_h$ also bound the corresponding unweighted energies
divided by $\sqrt U$. Take all these upper bounds in $[e^{-100D},e^{100D}]$,
raising them to the lower endpoint if necessary. Assume the initial long size is
$\le e^{200D}$ for all apertures $A(D)$ used in that pass. We verify this
hypothesis in the application. The low-pass quantities of functions bounded by one are
bounded by an absolute constant by the uniform kernel integral, $R=10$ and $w\le2$.
Also $S_G\le C D^C$. Indeed on a lacunary tree the normalized supports, at
distance between $.009/s$ and $(A+4)/s$ from $\beta$, have overlap at most
$C(1+\log A)$ across dyadic scales. For $g\chi_{3T}$, sum the spatial weights at
fixed length and
frequency index before applying Plancherel. The symbols at that length
have bounded overlap. The sum over lengths is thus at most
$C(1+\log A)\|g\chi_{3T}\|_2^2$. For the exterior input, on $1.5T$ use kernel
decay gaining $(s/|T|)^4$, and outside $1.5T$ sum the spatial tails of $D_J^{-40}$
with the global supremum bound. The squared contribution per
tile in this exterior estimate is at most $C s(s/|T|)^4$, summable over
the at most $|T|/s$ spatial intervals per length and all lengths.
In this argument there are at most $C(1+A)$ possible frequency indices per length
for a fixed tree, independent of $J$, by \eqref{endpt:center}.

Process decreasing dyadic heights $\lambda$ from the first above $e^{400D}$
through a last one in $[e^{-400D}/2,e^{-400D}]$. Reduce $S_F$ to $\lambda \mathfrak e_f$ by
Lemma~\ref{pk:extraction}, and $H_D$ to $\lambda \mathfrak e_h$ by
Lemma~\ref{pk:cover}. For the latter step delete full trees covering the
tiles above the threshold, retaining only tiles still present at each step. In an
unweighted pass also reduce $S_G,G_D$ to $\lambda \mathfrak e_g$ by the respective sections.
Before each step these quantities are at most twice the thresholds. All the
deleted trees at height $\lambda$ have total top length at most
\[
                     C D^C\lambda^{-2} U .
\]
This uses \eqref{endpt:eq:high21packing} and \eqref{endpt:eq:low21packing}, since
$|\log(\lambda \mathfrak e_i)|\le CD$ and all apertures, dilation and weight constants have
polynomial bounds. A tested size on a deleted tree is bounded by its value just
before the deletion. The order among the positions is immaterial.

In a weighted pass \eqref{endpt:wtree} therefore provides total contribution
\begin{equation}\label{endpt:wpass}
              C D^C U \mathfrak e_f \mathfrak e_h(S+e^{-900D}).
\end{equation}
There are at most $CD$ heights and $e^{-900D}\le\lambda \mathfrak e_h$. In an unweighted
pass, by \eqref{endpt:utree} with $D'=D$ we get either of the bounds
\begin{equation}\label{endpt:upass}
        C D^C U \mathfrak e_f \mathfrak e_g,\qquad
        C D^C U \mathfrak e_g \mathfrak e_h\, S_F^{\rm initial}.
\end{equation}
For the first use the uniform bound for the low-pass quantity for $h$ and for the second use the
initial long size throughout. In addition, if $H_{D/2}\le b_*$ on this whole
collection, the first bound in \eqref{endpt:upass} gains the factor
$b_*+e^{-450D}$ by taking $D'=D/2$.

\subsection{The part below the last height}
The pass just described can leave tiles. We give the summation because an additive
error per tile at this stage would be insufficient. Let $D_0$ be a sufficiently
large initial precision, equal to $Z$ for a weighted pass. At its end the
unweighted quantity $H_{D_0}$ of the remainder is at most $e^{-299D_0}$, since $w\ge
e^{-D_0}$ if a weight was used.
Indeed the last weighted quantity is at most
$e^{-400D_0}e^{100D_0}$, and removal of the weight contributes at most
$e^{D_0/2}$ in a square root. Now run successive unweighted passes at $D_j=2^jD_0$
on what remains, resetting all apertures and sizes, and using $\mathfrak e_f,\mathfrak e_g,\mathfrak e_h\le
e^{100D_0}$ throughout (take the new floors when needed). Here we assume that the
unweighted energies divided by
$\sqrt U$ are bounded by $e^{100D_0}$, and that the initial
long size on entry to every pass is at most $e^{200D_j}$. For $j\ge1$ the quantity $H_{D_j/2}$ on entry is computed
with weight one and the preceding cutoff $(D_j/2)^{50}$.
For $j=1$ the preceding comparison with the weighted estimate
applies if needed. For $j\ge2$ the last height of the preceding
unweighted pass gives
\[
 H_{D_j/2}\le e^{-400D_{j-1}}\mathfrak e_h
 \le e^{-300D_{j-1}},
\]
where $\mathfrak e_h$ is the upper bound used in that pass.
Thus $H_{D_j/2}\le e^{-299D_j/2}$ in either case.
This bound is used only at the preceding precision. Thus the total contributions of the new passes are at most
\begin{equation}\label{endpt:tailpass}
 \sum_{j\ge1}C D_j^C U e^{200D_0} (e^{-299D_j/2}+e^{-450D_j})
              \le e^{-90D_0} U .
\end{equation}
In fact $D_j\ge2D_0$ for $j\ge1$, so
\[
 200D_0-299D_j/2\le-99D_j/2,\qquad
 200D_0-450D_j\le-350D_j.
\]
For sufficiently large $D_0$ the polynomial factors, including
the constants, are bounded by $e^{D_j}$ uniformly in $j$.
The series is then at most $2U\sum_{j\ge1}e^{-48D_j}$,
which is bounded by $Ue^{-90D_0}$. On any fixed finite
collection, every tile with nonzero long coefficient is eventually removed by the
singleton test. Hence \eqref{endpt:wpass} or \eqref{endpt:upass} with
\eqref{endpt:tailpass} bounds the full sum. The bound is uniform in the
cardinality of the original collection.

\section{Packets for nearly equal input slopes}\label{endpt:sec:col}

Normalize the speeds to $1+\delta,1$, where $0<\delta<1$. Throughout
this section $B=\delta^{-1}$, so $D_3(1+\delta,1)=1+2B$. The point of this choice
of coordinates is that the two inputs can be treated on the same spatial
scale. In the normalized frequency coordinates the test function has
coarser resolution than either input. We have
\[
 y=x-(1+\delta)t,\qquad z=x-t,\qquad y=(1+\delta)z-\delta x .
\]
Take the same annular multiplier $\widehat\psi$ as in
Section~\ref{endpt:sec:model}, now applied to $s((1+\delta)\xi_f+\xi_g)$. Choose
the spatial cutoff there with Fourier radius at most $10^{-8}$. Thus
\[
 \Lambda_J(f,g,h)=\iint f(y)g(z)h(x)\frac B s
 \rho((x-o_J)/s)\psi(B(z-y)/s)\,\rd y\,\rd z .
\]
The sign of the argument follows from $z-y=\delta t$. The absolute Jacobian of
$(x,t)\mapsto(y,z)$ is $\delta$. The kernel satisfies \eqref{endpt:dec}, since
$|x-y|+|x-z|\le3B|z-y|$. In addition one can retain $e^{-c\sqrt R}$ whenever any
of the three variables has distance at least $Rs$ from $J$. All constants below
are independent of $B$.

\begin{proposition}\label{endpt:col}
Under the hypotheses of Proposition~\ref{prop:local}, for an absolute integer $K_0$,
\begin{equation}\label{endpt:colbound}
 \sum_{J\in\cB}|\Lambda_J(f,g,h)|
 \le C B ab |I|\, [\log(2+B/(ab))]^{K_0}.
\end{equation}
\end{proposition}
The proof will be completed in Section~\ref{endpt:sec:rest},
together with that for separated slopes. The factor $B$ arises
as a factor $\sqrt B$ in a square sum and a second factor $\sqrt B$
in the recovery of the removed sets. In the present section we
must therefore derive our packing estimates without losing any
additional power of $B$. The point is that many pairs of input
frequencies now share the same output frequency. In the output
square sums that frequency must be counted only once.

\subsection{Frequency clusters}
Set $\delta_0=10^{-7}$. Partition $s\xi_f$ and $s((1+\delta)\xi_f+\xi_g)$ by
smooth Gevrey cutoffs of mesh and radius $\delta_0$. Let $n,m$ be the respective
indices and $j=\lfloor\delta n\rfloor$. There are only a fixed number of $m$'s and
$0.49\le|\delta_0 m|\le2.01$. Use the physical centers
\[
 s(\xi^0_f,\xi^0_g,\xi^0_h)=\delta_0(n,m-(1+\delta)n,j-m)
\]
and normalized centers $\zeta_i=\xi_i^0/k_i$, where
$(k_f,k_g,k_h)=(1,-(1+\delta),\delta)$. Then
\begin{equation}\label{endpt:colcenters}
 s|\zeta_f-\zeta_g|\ge0.24,\qquad
 0.23B\le s|\zeta_i-\zeta_h|\le2.1B\quad(i=f,g).
\end{equation}
Indeed $s(\zeta_f-\zeta_h)=\delta_0 B(m+\{\delta n\})$ and
$s(\zeta_g-\zeta_h)=\delta_0 B(m/(1+\delta)+\{\delta n\})$.

In frequency variables the integrand, apart from the three transformed
entries and the partition cutoffs, contains
\[
 s e^{2\pi i o_J(\xi_f+\xi_g+\xi_h)}
 \widehat\rho(-s(\xi_f+\xi_g+\xi_h))
 \widehat\psi(s((1+\delta)\xi_f+\xi_g)).
\]
Fourier inversion here follows by approximation for bounded entries of
bounded support. Indeed integration of the $h$ factor against the
absolute scaled $\widehat\rho$ contributes at most $C\|h\|_1$, and for each fixed
$(1+\delta)\xi_f+\xi_g$ the integral of
$|\widehat f(\xi_f)\widehat g(\xi_g)|$ in $\xi_f$ is bounded by
$\|f\|_2\|g\|_2$ by Cauchy--Schwarz. This also justifies insertion of
the partitions.

In the variables $s(\xi_i-\xi_i^0)/\delta_0$ the support radii are
at most $1,3,5$, respectively. Indeed, denote these variables by
$v_f,v_g,v_h$. Then $|v_f|\le1$ and $|(1+\delta)v_f+v_g|\le1$,
so $|v_g|\le3$ and $|v_f+v_g|\le2$. The support of $\widehat\rho$
gives $|v_f+v_g+v_h-\{\delta n\}|\le1/10$, proving the last bound.
After factoring out $s$ and the centering phase, expand in a Fourier
series on $[-10,10]^3$. Insert separate Gevrey cutoffs equal to one
on $[-5,5]$ and supported in $(-8,8)$ after this expansion.
The coefficients are bounded by $Ce^{-c|\ell|^{3/4}}$ for $\ell\in\Z^3$
by the uniform Gevrey bounds of order $4/3$ in these variables.
As in Section~\ref{endpt:sec:model}, the centering phase and the
Fourier series characters are absorbed into the three packets.
In detail, for an index $\ell\in\Z^3$, if $\omega_0$ is the
cutoff just inserted, the corresponding coefficient in position
$i$ is, before multiplication by a scalar,
\[
 \sqrt s\int_{\R}\widehat F_i(\xi)\,
   \omega_0(v)\,e^{2\pi i(o_J\xi+\ell_i v/20)}\,\rd\xi,
 \qquad v=\frac{s(\xi-\xi_i^0)}{\delta_0}.
\]
It is the pairing of $F_i$ with a packet by Plancherel.
The translations in units of $s$ have magnitude at most $C|\ell|$.
Give each packet a factor $e^{-c'|\ell|^{3/4}}$, with $3c'<c$.
After decreasing the spatial decay constant, the translated packets
then satisfy
\[
 \left|\partial_x^r\left(e^{-2\pi i x\xi_i^0}\phi_{P,i}(x)\right)\right|
 \le C^{r+1}(r!)^{4/3}s^{-1/2-r}
              e^{-c_1(\dist(x,J)/s)^{3/4}}
\]
uniformly, with physical frequency supports of radius $8\delta_0/s$.
The remaining coefficients are absolutely summable in $\ell$,
uniformly in $n,m,J$.

Fix $m,\ell$. Up to the preceding summable factors we need to bound
\begin{equation}\label{endpt:cmodel}
 \sum_{P=(J,n)}s^{-1/2}\prod_{i=f,g,h}|\theta_{P,i}|,\qquad
 \theta_{P,i}=\langle F_{i,u(P)},\phi_{P,i}\rangle .
\end{equation}
The normalization is $s(s^{-1/2})^3=s^{-1/2}$. The first entry may
have one assigned label per $J$. The other two entries each have
only one label. For a fixed $(J,j)$ the $h$ packet is identical for
all $n$ in that cluster, since the separate cutoff and character in
that variable depend on $n$ only through $j$.

At fixed $J,m,\ell$, Cauchy--Schwarz in $n$ gives absolute
convergence in \eqref{endpt:cmodel}. Indeed each of the two input
packet families has bounded frequency overlap in $n$ and bounded
$L^2$ norms, and each individual coefficient of $h$ is bounded by
$C\|h\|_2$. We can therefore work with arbitrary finite collections.
The cluster indexed by $(J,j)$ is understood to consist of all
the available indices over $J$ with $\lfloor\delta n\rfloor=j$.

\subsection{The square sums in the three positions}

Write $E_i^2=\sum_u\|F_{i,u}\|_2^2$. We apply the definitions of
Section~\ref{endpt:sec:high21} with reference frequency $\zeta_h$,
aperture $A=10B$ and widths
\[
 w_f=w_g=1,\qquad w_h=B .
\]
Thus a tree of top $(T,\theta)$ consists of all available
clusters satisfying
\[
 J\subseteq T,\qquad |\zeta_h-\theta|\le10B/s.
\]
Use the normalized frequency coordinate $\xi/k_i$ in position $i$.
The support radii are at most $8\delta_0 w_i/s$, and the distance
to the reference frequency is at most $2.1B/s$ by
\eqref{endpt:colcenters}. For fixed $J$, increasing $n$ by one changes each normalized input center by $\delta_0/s$, and increasing $j$ by one changes the cluster center by $\delta_0 B/s$. In a subcollection the input spacing bound applies to distinct
indices $n$, whereas the output spacing bound applies only to
distinct cluster indices $j$. In fact, a single cluster may contain
as many as $\lceil B\rceil$ indices $n$, since
$jB\le n<(j+1)B$. In particular the required
multiplicities are bounded independently of $B$ if in position
$h$ we treat an entire cluster as one tile. This is possible
because all of its output packets agree. We use $d_{P,i}=|\theta_{P,i}|$
in defining the size $S_i$.

The sum on a tree is at most $C |T| S_f S_g S_h$. Indeed,
each coefficient is at most $S_i\sqrt{s}$ by using $T=J$ and
shifting the $i$th center by $w_i/s$ for the top frequency.
This is permitted since $w_i+2.1B<10B$. At least two positions
satisfy $s|\zeta_i-\theta|\ge w_i/100$ at each tile, by
\eqref{endpt:colcenters}. When both inputs do, use their square
sums and the individual bound on the output. When the first
input fails this condition, use its individual bound and sum
the squares in the other two positions. Here each output packet
is used at most $C$ times, since at a given interval $J$ there
are at most $1+2/(100\delta_0)$ such first indices. Likewise
when the second input fails the condition. In each case
Cauchy--Schwarz gives the stated estimate.

Apply Lemma~\ref{pk:extraction} in each position. The deletion
of a full tree always removes entire clusters, so the convention
of counting the cluster once in the last position is preserved.
For positive upper bounds $E_i^*,S_i^*$ for energies and sizes
we obtain, for every permutation $(i,j,l)$, the bound
\begin{equation}\label{endpt:colforest}
 C(1+\log B) E_l^* \min(A_1,A_2)
           \big(1+|\log(A_1/A_2)|\big)
\end{equation}
for the entire sum in \eqref{endpt:cmodel}, where
$A_1=S_i^* E_j^*$ and $A_2=S_j^* E_i^*$. To see this,
at decreasing dyadic heights $u$, starting with sizes at most
$2uE_i^*$, reduce the sizes successively to $uE_i^*$ in all three
positions. The total length of removed tops is at most
$C(1+\log B)u^{-2}$ at height $u$, and all terms with nonzero
product are eventually removed. By the tree estimate the
contribution at this height is bounded by
\[
 C(1+\log B)u^{-2}\prod_i \min(S_i^*,2uE_i^*).
\]
Use $2uE_l^*$ in position $l$ and put
$u_i=S_i^*/(2E_i^*)$, $u_j=S_j^*/(2E_j^*)$. By symmetry suppose
$u_i\le u_j$, so $A_1\le A_2$. The bound at height $u$ becomes
\[
 C(1+\log B)E_l^* A_1
 \begin{cases}
 u/u_i,&u<u_i,\\
 1,&u_i\le u\le u_j,\\
 u_j/u,&u>u_j .
 \end{cases}
\]
The two outer sums are geometric. The middle range contains at
most $1+\log_2(u_j/u_i)$ dyadic heights, and $u_j/u_i=A_2/A_1$. This proves \eqref{endpt:colforest}.

Finally, for a single bounded function $G$ in position $i$ we have
\begin{equation}\label{packet:csBound}
 S_i\le C(1+\log B)^{1/2}\|G\|_\infty .
\end{equation}
For $G\chi_{3T}$ use the fixed-length estimate in the proof of
Lemma~\ref{pk:extraction}, by duality. In fact, arbitrary packets
with scalar coefficients in place of $c_P$ satisfy the very same
synthesis estimate at a fixed length. On the lacunary part their
supports in physical frequency satisfy
\[
 .009/s\le|\xi-k_i\theta|\le27B/s ,
\]
so Plancherel's theorem and bounded overlap in the lengths bound
the sum of the squared norms of these projections of $G\chi_{3T}$ by
\[
 C(1+\log B)|T|\|G\|_\infty^2.
\]
For the exterior part, the first inequality of
\eqref{endpt:groupgram} at a fixed $J$ also holds for arbitrary
scalar coefficients. Its dual bounds the sum of the coefficient
squares at $J$ by
\[
 C\|W_J^{-1}G\chi_{(3T)^c}\|_2^2
 \le C\|G\|_\infty^2 s(s/|T|)^4 .
\]
Summing first over $J$ and then over the lengths proves
\eqref{packet:csBound}.

\section{Selection by convolution averages and common first inputs}
\label{endpt:sec:variable}

We now return to the spatial tree $\cB$ of Proposition~\ref{prop:local}.
For each of our two packet decompositions we have an estimate in
terms of sizes and $L^2$ norms. Using the $L^2$ norm of the
first input directly would save only the square root of its
density. To obtain the additional gain we shall project this input
onto frequencies detected by the second one. We must first arrange
for the convolution hypothesis of Theorem~\ref{endpt:normalized}
to hold. Moreover, many spatial intervals must use the same
function in the first position, so that its $L^2$ norm is counted
only once.

In this and the following two sections let $D=D_3(\alpha,\beta)$ and set
\[
 N\ge\max(N_*,D),\qquad L=\log(2N),\qquad Z=L^4,\qquad R=Z^4 ,
\]
where $N_*$ is a sufficiently large absolute constant.
From now on $D$ again measures the separation of the slopes.
When we use Sections~\ref{endpt:sec:whit} and~\ref{endpt:sec:forest}
we specify their precision parameter separately. We write $B=1/\delta$ for the nearly equal
slopes of Section~\ref{endpt:sec:col}. Both normalizations give
\begin{equation}\label{pr:gamma}
 (1+\gamma)x=z+\gamma y,
\end{equation}
where we keep $\gamma$ for the speeds $1,-\gamma$ and set
$\gamma=-1/(1+\delta)$ for the speeds $1+\delta,1$.
In both cases $\gamma$ is the factor by which we multiply a physical
frequency in the second position to obtain its normalized frequency.
In both cases $0<|\gamma|\le1$ and $1+\gamma>0$. In particular,
\[
 D=\frac{1+|\gamma|}{1+\gamma},\qquad
 1+\frac4{1+\gamma}\le5D .
\]
For the nearly equal slopes the first expression is $(2+\delta)/\delta$.
The last inequality bounds the enlargement of the image interval in the proof of~\eqref{endpt:restweighted}.

For a single selection take $N^{-1}\le v\le1$ and $e^{-Z}\le\eta\le1$. The additional upper bound on $\eta$ in~\eqref{endpt:vardens} is needed only for the frequency projection. In applying Theorem~\ref{endpt:normalized} the cutoff there will be $410R\eta$, whereas $v_0=v$. Denote the current spatial top by $I$
and let $|f|\le\chi_F$ with $F\subseteq I$ and $|F|\ge e^{-Z}|I|$.
We allow $|g|,|h|\le1$ supported in $3I$. For the estimate of the error assume that
$\av{|g|}V\le b$ on each interval $V$ containing a member of $\cB$.
Neither $g$ nor $h$ enters the selection.

\subsection{Selection by convolution averages}

Start with $\Omega_I=F$. At each $K\in\cB$ begin with the incoming set
$\Omega_K$. Remove subsets until the remaining set $S_K$ satisfies
\begin{equation}\label{endpt:survivors}
 \|\chi_X*\chi_Y\|_2^2\le v|X||Y|^2
 \quad(X\subseteq S_K,\ Y\subseteq K,\ |Y|\ge\eta|K|).
\end{equation}
Pass the remaining set to each child by intersection, making every child
outside $\cB$ terminal. At a terminal interval no test is made.

Write $k=|K|$. If~\eqref{endpt:survivors} fails on the current set in $K$, take a violating pair with
$X_0$ in the part of $\Omega_K$ still present and $Y\subseteq K$ with $|Y|\ge\eta k$. Set
\[
 \begin{gathered}
 m_Y=\chi_Y/|Y|,\qquad \Xi_X=\chi_X*m_Y,\qquad
 \Gamma_X(y)=\int \Xi_X(y+q)m_Y(q)\,\rd q,\\
 Q(X)=\|\Xi_X\|_2^2=\int_X\Gamma_X\,\rd y .
 \end{gathered}
\]
Thus $Q(X_0)>v |X_0|$. Set $\sigma_j=Q(X_j)/|X_j|$ and retain
$X_{j+1}=X_j\cap\{\Gamma_{X_j}\ge\sigma_j/2\}$. It has positive
measure by the integral identity. With $E=X_j\setminus X_{j+1}$,
\[
 Q(X_{j+1})=Q(X_j)-2\int_E\Gamma_{X_j}\,\rd y+Q(E)
             \ge \sigma_j |X_{j+1}|.
\]
Young's inequality gives $\sigma_j\le\min(1,|X_j|/|Y|)$. Hence
$W=\bigcap_j X_j$ has positive measure, and $\sigma_j$ increases to a limit.
Since $\chi_{X_j}$ decreases to $\chi_W$, dominated convergence in the two
averages and in $Q$ gives,
with $\Xi=\Xi_W$ and $\Gamma=\Gamma_W$,
\begin{equation}\label{endpt:restprune}
 \sigma=\|\Xi\|_2^2/|W|\ge\sigma_0>v,\qquad
 |W|\ge\sigma |Y|,\qquad \Gamma\ge\sigma/2\quad\text{on }W .
\end{equation}
Remove $W$ and continue. Each removal has measure at least
$v\eta k$, and $v=1$ precludes any removal.

Let $E_K$ be the union of the sets removed at $K$, and at a
terminal interval set $E_K=\Omega_K$. These sets partition $F$ up to
null sets. For each $J\in\cB$ define the residual
\[
 f^J=f\Big(1-\sum_{K\supseteq J}\chi_{E_K}\Big).
\]

Thus $f^J$ omits the pieces removed at $J$ and its ancestors, but
keeps the rest of the function on the whole line. We will use the
following consequence of the test on the parent. Whenever
$K\ne I$ is a node, including a terminal one, we have
\begin{equation}\label{pr:parent}
 \|\chi_X*\chi_Y\|_2^2\le v|X||Y|^2
 \quad(X\subseteq\Omega_K,\ Y\subseteq K,\ |Y|\ge2\eta |K|).
\end{equation}
Indeed, if $\widehat K$ is the parent of $K$, then
$\Omega_K=S_{\widehat K}\cap K$. Since $Y\subseteq\widehat K$
and $|Y|\ge2\eta|K|=\eta|\widehat K|$, the estimate follows
from~\eqref{endpt:survivors} at $\widehat K$, even when no test
is made at $K$.

\subsection{Cumulative densities}

We replace the functions $f^J$ by sums of common entries.
The intervals indexing $E_K$ will be used to assign a portion of
the parameter line to each set. On a descending chain these portions
will be successive disjoint intervals, possibly with gaps.
The gaps allow us to account for the contributions of neighboring
spatial intervals and will give the separation needed for the
Fourier projections.

Omit the sets $E_K$ of measure zero. With $k=|K|$ write
\begin{equation}\label{pr:clock}
 \tau_K=\frac{|E_K|}{k},\qquad
 b_K=1+\sum_{\substack{|V|>k\\3K\subseteq3V}}\tau_V,\qquad
 C_K=[b_K,b_K+\tau_K).
\end{equation}
Here and in sums involving these densities, $V$ runs through
the intervals of the selection including the terminal intervals.
If $K'\subsetneq K$, then $3K'\subseteq3K$, so
$b_{K'}\ge b_K+\tau_K$. For an interval $U$ on the parameter line set
\[
 F_U=\sum_K \frac{|C_K\cap U|}{\tau_K} f\chi_{E_K}.
\]
For $J\in\cB$ with $s=|J|$ we use the cutoff
\[
 a_J=1+\sum_{\substack{|V|\ge s\\J\subseteq3V}}\tau_V .
\]
When $k\ge s$ and $J\subseteq3K$, all the summands in $b_K-1$,
as well as $\tau_K$, occur in $a_J-1$. Thus
$\sup C_K\le a_J$. In particular $F_{[a_J,\infty)}$ vanishes
on every piece deleted in $f^J$.

We show that this cutoff changes the sum by at most
\begin{equation}\label{pr:clockerror}
 \sum_{J\in\cB}|\Lambda_J(f^J-F_{[a_J,\infty)},g,h)|
 \le C D Z b |F|.
\end{equation}
Integrating in $z$ in~\eqref{endpt:dec} contributes at most $Cbs$
for the factor $|g(z)|D_J(z)^{-6}$ by summation on concentric
dilates of $J$. We therefore have to bound
\[
 \sum_J\int_{\R} |f^J(y)-F_{[a_J,\infty)}(y)|D_J(y)^{-6}\,\rd y .
\]
For $k\ge s$ a loss on $E_K$ is possible only for $J$ disjoint
from $K$, by dyadic nesting. At length $s$ the sum of their
weights is bounded on $K$ by
$C(1+\dist(y,\partial K)/s)^{-5}$, by summing from the two
endpoints of $K$. Its integral over $E_K$ is at most
$C\min(|E_K|,s)$. Splitting the dyadic lengths at $|E_K|$
and using concavity of the logarithm gives a total at most
\[
 C\sum_K |E_K|\log\frac{2k}{|E_K|}
 \le C |F|\log\frac{2\sum_K k}{|F|}.
\]
The terminal intervals are disjoint,
and each nonterminal $K$ retained in this sum has $|E_K|\ge v\eta k$.
Consequently
\begin{equation}\label{pr:lengthsum}
 \sum_K k\le |I|+(v\eta)^{-1}|F|\le e^{2Z}|I|,
\end{equation}
where we used $v\ge N^{-1}$ and $\eta\ge e^{-Z}$. Since
$|F|\ge e^{-Z}|I|$, the argument of the preceding logarithm
is at most $2e^{3Z}$.

For $k<s$ the error on $E_K$ is bounded by the fraction
$|C_K\cap[1,a_J)|/\tau_K$. The weight $D_J^{-6}$ varies by a factor
at most $2^6$ on $K$, so the contribution at $J$ is at most
\[
 C\int_{\R}D_J(y)^{-6}\sum_{k<s}\chi_K(y)
         |C_K\cap[1,a_J)|\,\rd y .
\]
To sum this estimate, fix $x$ and set
\[
 c_s(x)=1+\sum_{\substack{|V|\ge s\\
                 \dist(x,(3V)^c)>2s}}\tau_V .
\]
If $x\in K$ and $k<s$, then $3K$ lies within distance $2s$ of $x$.
Hence $b_K\ge c_s(x)$. By disjointness on a chain,
\[
 \begin{split}
 \sum_{k<s}\chi_K(x)|C_K\cap[1,a_J)|
 &\le (a_J-c_s(x))_+\\
 &\le \sum_{\substack{|V|\ge s\\J\subseteq3V}}
       \tau_V\chi_{\{x:\,\dist(x,(3V)^c)\le2s\}}(x).
 \end{split}
\]
The last step subtracts the two sums of densities.
For a fixed $V$ and $s\le|V|$, we have
\[
 \sum_{\substack{|J|=s\\J\subseteq3V}}
 \int_{\{x:\,\dist(x,(3V)^c)\le2s\}}D_J(x)^{-6}\,\rd x
 \le Cs .
\]
Indeed, inside $3V$ the region of integration has length at most $4s$
and the weights have bounded sum. Outside $3V$ the integral for each
$J$ is at most $Cs(1+\dist(J,\partial(3V))/s)^{-5}$, which we sum
from the two endpoints. Thus the contribution of $V$ is at most
$C\tau_V\sum_{s\le |V|}s\le C\tau_V|V|$, with the sum over dyadic
lengths. This proves \eqref{pr:clockerror} since $\sum_V\tau_V|V|=|F|$.

\subsection{A finite family of common inputs}

Decompose $[a_J,\infty)$ into its maximal dyadic intervals $U$,
up to the possible omission of the endpoint. Such an interval is
a right child with $\inf U\in[a_J,a_J+|U|)$, since the parent
crosses $a_J$. There is thus at most one interval $U(J,\Delta)$
of each dyadic length $\Delta$. Use a zero entry for a missing
interval. We obtain
\[
 F_{[a_J,\infty)}=\sum_{\Delta\in 2^\Z} F_{U(J,\Delta)},\qquad
 \sum_\Delta |F_{U(J,\Delta)}|\le\chi_F.
\]
At a fixed length $\Delta$ we refer to the distinct intervals
$U(J,\Delta)$ as labels. They are disjoint. Hence
\begin{equation}\label{endpt:envel}
 \sum_U|F_U|\le \chi_F,\qquad
 \sum_U\|F_U\|_2^2\le C|I|\min(1,\Delta^{-1},e^{2Z}\Delta).
\end{equation}
Indeed, if $F_U$ is nonzero at $x\in E_K$, then
$\sup C_K>\inf U\ge\Delta$ because the left endpoint is a positive
multiple of $\Delta$. Hence
$\sum_V\tau_V\chi_{3V}(x)>\Delta-1$. The integral of this sum
is $3|F|$, proving the second bound for $\Delta\ge2$ by
Chebyshev's inequality. For the last bound, on $E_K$ the sum of
the squares of the fractions defining $F_U$ is at most
$\Delta/\tau_K$, since their sum is at most one.
Use~\eqref{pr:lengthsum}.

There is also a spatial consequence of~\eqref{pr:clock}. If
$|C_K\cap U(J,\Delta)|>0$, then
\begin{equation}\label{endpt:sepcell}
 k\le s+\dist(x,J)\qquad(x\in K).
\end{equation}
For $k\ge s$ we have $J\not\subseteq3K$, so $J$ is disjoint from
$3K$, a union of dyadic intervals of length $s$. This proves
the inequality. In particular $E_I$ never contributes.

We keep only the lengths $e^{-120Z}\le\Delta\le e^{120Z}$ and set
\[
 r_J=\sum_{\Delta\ \mathrm{kept}} F_{U(J,\Delta)} .
\]
The functions $r_J$ are fixed before any further choice of spatial
tops, inputs $g,h$ or frequency groups. They satisfy
$|r_J|\le\chi_F$ and
\begin{equation}\label{endpt:common}
 \sum_{J\in\cB}|\Lambda_J(f^J-r_J,g,h)|
 \le C D Z b|F| + e^{-50Z}|I|.
\end{equation}

To justify the omission, fix $\Delta$ outside the indicated range.
The first energy is at most $C e^Z e^{-|\log\Delta|/2}|I|^{1/2}$
by~\eqref{endpt:envel}. The other energies are at most
$(3|I|)^{1/2}$. In the nearly equal case use~\eqref{endpt:colforest}
with $l=f$, taking the same upper size $C(1+\log B)^{1/2}$ and
the same upper energy for both other positions. The bound is at most
\[
 C Z^C e^Z e^{-|\log\Delta|/2}|I|.
\]
For separated slopes use the first bound of~\eqref{endpt:upass}
and~\eqref{endpt:tailpass}, with reference length $|I|$ and
initial precision $D_0=Z+|\log\Delta|$. At every precision
$H\ge D_0$ the initial long size is at most $C H^C$. To see this,
on a tree with top $(T,\beta)$ first restrict the entries to $3T$.
At a fixed length the Gram matrix has absolute row sums at most
$C(1+A(H))$ by spatial decay and multiplicity. On the lacunary
part the spectra lie in
\[
 c/s\le|\xi-\beta|\le C(1+A(H))/s .
\]
These annuli have overlap at most $C(1+\log(1+A(H)))$ over the
dyadic lengths. Project first onto each annulus and use the Gram
bound and Plancherel's identity separately for each label. The
sum of the squared norms of the restricted entries is at most
$3|T|$. For the exterior part the individual bound is
$C\sqrt{s}(s/|T|)^2$ by decay. Its squares are summable over
at most $C(1+A(H))|T|/s$ tiles per length.
We may therefore take $\mathfrak e_f=C e^Z e^{-|\log\Delta|/2}$ and
$\mathfrak e_g,\mathfrak e_h$ absolute constants in the unweighted estimate. This gives
\[
 C\big(D_0^C e^Z e^{-|\log\Delta|/2}+e^{-90D_0}\big)|I|.
\]
In both cases the model coefficients have a uniformly bounded
absolute sum. To sum over the omitted lengths, put $t=|\log\Delta|$.
For $t>120Z$ and sufficiently large $N_*$, the polynomial factors
including their constants are bounded by $e^{t/20}$. Hence, after
division by $|I|$, the two tails together are bounded by
\[
 2\sum_{\substack{j\ge1\\j\log 2>120Z}}
 \big(e^Z 2^{-9j/20}+2^{-90j}\big)
 \le C e^{-53Z}\le e^{-50Z}.
\] The initial splitting
in $\Delta$ is legitimate by the pointwise absolute sum and
integrability of the kernel at each $J$. This proves~\eqref{endpt:common}
by~\eqref{pr:clockerror}.

\section{Frequency projections on an arbitrary spatial top}\label{sec:proj}

In estimating $r_J$ we shall use the $L^2$ norm of the third
function with a weight determined by the second one. For separated
slopes this is the weight required in the two short positions. For
nearly equal slopes a lower bound for the weight will suffice.
The use of a common weight will allow the same averaging argument
in both cases.

Let $\mathcal V$ consist of all bounded intervals containing a
member of the current spatial tree $\cB$ and set
\[
 \cU=\{U:\ (4/|\gamma|)U\in\mathcal V\}.
\]
Both families are closed under enlargement. Indeed, for $U\subseteq V$ the centers satisfy $|o_U-o_V|\le (|V|-|U|)/2$, so $rU\subseteq rV$ for $r\ge1$.
For a family $\mathcal A$ of bounded intervals write
$\M_{\mathcal A}H(x)=\sup_{x\in U\in\mathcal A}\av{|H|}U$.
For $0\le G\le1$ and $e^{-Z}\le\tau\le1$, the weight
$w=\tau+\M_{\mathcal U}G$ satisfies
\begin{equation}\label{endpt:restAone}
        \av wB\le C (1+\log(1/\tau))\inf_B w
             \qquad\text{for every bounded interval }B.
\end{equation}
Indeed, a witness $U$ meeting $B$ of length at least $|B|$ has
$3U\supset B$, so its average is at most $3\inf_B w$. The shorter
witnesses lie in $3B$. If one exists then $3B\in\mathcal U$, so
$\int_{3B}G\,\rd x\le3|B|\inf_B w$. Integrate the ordinary weak
$(1,1)$ maximal estimate for $G\chi_{3B}$ from $\tau$ to $1$ and
bound the remaining lower levels by $\tau|B|$. This proves the
$A_1$ assertion.

\begin{proposition}\label{pr:residual}
Let $T_0\subseteq I$ be an interval, and $\cJ$ a nonempty collection
of members of $\cB$ contained in $T_0$. Use the functions $r_J$
formed with parameters $v,\eta$ in Section~\ref{endpt:sec:variable}.
Assume now that $|g|,|h|\le1$ are supported in $3I$, and that
whenever $V$ contains a member of $\cJ$ we have
\begin{equation}\label{endpt:vardens}
 \av{|g|}V\le c,\quad \av{\chi_F}V\le d,\quad
 e^{-Z}\le c,d\le1,\quad 410R\eta\le c\,e^{-C_f L^2},
\end{equation}
with $C_f$ as in Theorem~\ref{endpt:normalized} for the absolute
constant of Lemma~\ref{endpt:circlemix}. For $e^{-Z}\le\tau\le1$
and any common multiplier $|w_0|\le1$ set
$w=\tau+\M_{\cU}|g|$. Then
\begin{equation}\label{endpt:res}
 \sum_{J\in\cJ}|\Lambda_J(w_0 r_J,g,h)|
 \le C Z^C\sqrt{D \, v \, d \, c \, |T_0|}\,
       \|h\chi_{4RT_0}\|_{L^2(w+c)}+ e^{-30Z}|T_0|.
\end{equation}
\end{proposition}

The right side contains $\sqrt v$ in addition to the gain
$\sqrt d$ from the density of $F$. This is where the selection
will enter our estimate. We first give a size bound that will
make the complementary frequencies negligible, and then prove
the proposition. We prove it for dyadic $T_0$ first.

\subsection{Whitney intervals and smooth tests}

Given any nonempty finite family of packets, set
\[
 r(x)=\min_P\big(s_P+\dist(x,J_P)\big).
\]
Use the maximal dyadic intervals $K$ with $100Rk\le\inf_K r$,
where $k=|K|$. This is a partition of the line, since $r$ has
a positive minimum and the inequality fails on large ancestors
of any fixed point. By the parent test and the Lipschitz bound,
\[
 100Rk\le r(x)\le 205Rk\qquad (x\in K).
\]
Intersecting triples have comparable lengths by the same
Lipschitz bound. Hence the $3K$ have bounded overlap. Only
finitely many $K$ meet a bounded interval. For every $P$ in the
family, if $k\ge s=s_P$ then
\begin{equation}\label{endpt:gapcell}
 \dist(3K,J_P)\ge 100Rk-s-k>10Rs+k .
\end{equation}

We use this partition separately for each label. For the following
lemma the partition for label $a$ may be formed with any collection
containing the packets of that label in the lemma. This freedom
is important since we want the same intervals to work on all
smaller trees.
\begin{lemma}\label{endpt:testsizes}
Fix a dyadic top $T$, a physical frequency $\lambda_0$ and a finite
collection of packets $\phi_P$ with dyadic $J=J_P\subseteq T$, $s=|J|$.
Assign to each packet a label $a(P)$. Let $M_0\ge1$. Suppose there are at most $C M_0$ packets per
$J$ and each spectrum lies in
\[
 \{c/s\le|\xi-\lambda_0|\le C M_0/s\}.
\]
Suppose the packets have physical centers $\lambda_P$ such that
$s|\lambda_P-\lambda_0|\le C M_0$ and, for $j\ge0$,
\[
 \left|\partial_x^j\big(e^{-2\pi i\lambda_P x}\phi_P(x)\big)\right|
 \le C^{j+1}(j!)^2 s^{-1/2-j}e^{-c\sqrt{\dist(x,J)/s}}.
\]

For each label $a$ let $U_a=\sum_K u_{a,K}$ be a finite sum,
where the $K$ belong to its Whitney partition and
$\supp u_{a,K}\subseteq3K$. Suppose $\rho_a\ge0$ is a function
assigned to the label $a$, with $\sum_a \rho_a\le1$. Write
$\mu_{a,K}=\av{\rho_a}{K}$ and suppose
\[
 \|u_{a,K}\|_1\le C k\sqrt{\mu_{a,K}}.
\]
Let $Q\ge e^{-100Z}$. For $P$ of label $a=a(P)$ and $K$ of this
label with $\dist(3K,J_P)\le2Rs_P$ assume
\begin{equation}\label{endpt:ctest}
 \left|\int_{3K}u_{a,K}(x)e^{-2\pi i\lambda x}B_1(x)\,\rd x\right|
 \le Q k\sqrt{\mu_{a,K}},\qquad \lambda\in\{\lambda_0,\lambda_P\},
\end{equation}
for all tests with $|\partial^j B_1|\le C_b^{j+1}(j!)^2 k^{-j}$
on $3K$, $j\ge0$. Here $C_b$ is a sufficiently large absolute
constant determined by the packet bounds. Then
\begin{equation}\label{endpt:csize}
 \left(\frac1{|T|}\sum_P|\langle U_{a(P)},\phi_P\rangle|^2\right)^{1/2}
 \le C\sqrt{M_0(1+\log M_0)}\,Q .
\end{equation}
\end{lemma}

\begin{proof}
We suppress $a$ on individual pieces. Define
\[
 b_{K,P}=1+\dist(3K,J_P)/s_P,\qquad
 b_K'=\min_{P:\,a(P)=a} b_{K,P},\qquad
 \alpha_K=\sqrt{\mu_{a,K}}(b_K')^{-2},
\]
omitting unused labels. For $x\in J_P$, $y\in3K$ and $s=s_P$,
\[
 b_K'\le b_{K,P}\le1+|x-y|/s\le C b_{K,P}
\]
by~\eqref{endpt:gapcell}. Applying this to a minimizing packet,
with $J_P\subseteq T$ and $s\le|T|$, gives
$1+\dist(y,T)/|T|\le C b_K'$ on $K$. Thus
\begin{equation}\label{pr:alpha}
 \sum_{a,K} k\alpha_K^2
 \le C \int_{\R} (1+\dist(y,T)/|T|)^{-4}\sum_a \rho_a(y)\,\rd y
 \le C |T|.
\end{equation}

Call a piece near if $b_K'\le 2$. For the near pieces remove the
mean after modulation. In the notation
\[
 u_K^0(y)=u_{a,K}(y)e^{-2\pi i\lambda_0y},\qquad
 \psi_P(y)= e^{2\pi i\lambda_0y}\overline{\phi_P(y)},\qquad
 m_K=\frac1k\int_{3K}u_K^0(y)\,\rd y ,
\]
the contribution of this piece to the coefficient is
\[
 m_K\int_K\psi_P(y)\,\rd y+
 \int_{3K} u_K^0(y)\left(\psi_P(y)-\av{\psi_P}K\right)\,\rd y.
\]
The mean satisfies $|m_K|\le4Q\alpha_K$ by~\eqref{endpt:ctest}
with $B_1=1$ for a minimizing packet. The squared norms of
$\sum_{K\ \mathrm{near}}m_K\chi_K$ sum over labels to at most
$CQ^2|T|$ by~\eqref{pr:alpha}. For each label, the Bessel bound
for the squared sum of the coefficients of the demodulated packets
is $C M_0(1+\log M_0)$. Indeed at one length the absolute row sums of
the Gram matrix are bounded by $C M_0$ by spatial decay, and the
frequency annuli in the statement have overlap at most
$C(1+\log M_0)$ over the lengths. Projecting onto these annuli
before using the fixed length estimate proves the assertion.
This bounds the contribution of the means.

We claim that the integral with the difference is bounded by
\begin{equation}\label{endpt:difftest}
 C Q\alpha_K\frac{k}{\sqrt s}
     \min(M_0 k/s,1,s/k)\, b_{K,P}^{-2}.
\end{equation}
For $k<s$ and $b_{K,P}\le 1+2R$, use~\eqref{endpt:ctest}.
If $M_0 k/s\le1$, divide the packet difference by
$s^{-1/2}(M_0 k/s)b_{K,P}^{-4}$. This gives an admissible test at
$\lambda_0$. At order zero use the mean value theorem, and at
order $j\ge1$ use the product rule, which contributes  $(C M_0/s)^j$
in addition to $(j!)^2$ and $s^{-1/2}b_{K,P}^{-4}$.
After division the factor $(M_0 k/s)^{j-1}$ is at most one.
If $M_0 k/s>1$, test the packet at its own frequency $\lambda_P$,
using $k<s$, and its average at $\lambda_0$. Both estimates
allow the factor $s^{-1/2}b_{K,P}^{-4}$ by spatial decay.
If $b_{K,P}>1+2R$, use the $L^1$ bound in place of the tests.
The same estimates at order zero, including the mean value theorem
when $M_0 k/s\le1$, give the required gain since half the exponential
decay supplies $e^{-100Z}$. This includes $k\ge s$ by~\eqref{endpt:gapcell},
in which case $k/s\le b_{K,P}$ and one more power of decay
supplies $s/k$.

Set $L_s(x,y)=s^{-1}(1+|x-y|/s)^{-2}$. For $x\in J_P$ we may bound
\eqref{endpt:difftest} divided by $\sqrt s$ by
\[
 C Q\alpha_K\min(M_0 k/s,1,s/k)\int_K L_s(x,y)\,\rd y.
\]
Sum in $K$ and apply Cauchy--Schwarz using the disjointness of the
$K$ for a fixed label and $\int_\R L_s(x,y)\,\rd y=2$.
Integration over $J_P$ bounds the squared contribution at $P$ by
\[
 C Q^2\sum_K\alpha_K^2\min(M_0 k/s,1,s/k)^2
            \int_K\int_{J_P}L_s(x,y)\,\rd x\,\rd y .
\]
At fixed $a,K,y,s$ the inner integrals sum to at most $C M_0$
over packets. The sum of the squared minimum over dyadic $s$
is at most $C(1+\log M_0)$ by splitting at $k$ and $M_0k$.
Equation~\eqref{pr:alpha} proves the assertion for the differences.

For the other pieces, with $b_K'>2$, no subtraction is needed.
Denote by $E_a$ the union of their intervals $K$ and set
$A_a=\sum_{K:\,b_K'>2}\alpha_K\chi_K$. For $x\in J_P$ of label
$a$ we have $d_a(x)=\dist(x,E_a)\ge s$. At each such piece
\[
 \left|\int_{3K}u_{a,K}(y)\overline{\phi_P(y)}\,\rd y\right|
 \le C Q\alpha_K k\,s^{-1/2} b_{K,P}^{-3}.
\]
Indeed use the test at $\lambda_P$ with five powers of decay
when $b_{K,P}\le 1+2R$, which implies $k<s$, and otherwise
use the $L^1$ bound and the exponential decay as above.
The absolute sum for $P$, divided by $\sqrt{s}$, is at most
\[
 C Q\frac{s}{d_a(x)}\int_\R L_s(x,y)A_a(y)\,\rd y
 \le C Q\frac{s}{d_a(x)}\mathcal M A_a(x)
\]
by integration on successive dilates of an interval centered at $x$.
If $E_a$ is empty there is no contribution. Square and integrate
over $J_P$. At each $x$ and fixed label there are at most $C M_0$
packets per length, and the sum of $(s/d_a(x))^2$ over dyadic
$s\le d_a(x)$ is bounded. The squared contribution is therefore
at most
\[
 C Q^2 M_0\sum_a\|\mathcal M A_a\|_2^2
 \le C Q^2 M_0\sum_{a,K} k\alpha_K^2\le C Q^2 M_0|T|,
\]
by the $L^2$ maximal theorem and~\eqref{pr:alpha}.
\end{proof}

\subsection{Localization and the hereditary estimate}

We begin the proof of Proposition~\ref{pr:residual}. Let $T_0$
be dyadic. There are three operations whose order matters here.
We restrict the original functions in the spatial variables.
We then expand the localized forms in packets. Only after fixing
a finite collection of these packets will we choose the Whitney
intervals and the frequencies of the projection.

Absorb the common multiplier $w_0$ into each $F_U$.
By splitting the real and imaginary parts of $g$ into their positive
and negative parts we may work with a nonnegative function, still
denoted by $g$. Throughout the proof keep the weight formed with the
original $|g|$. It dominates the required maximal averages after
each restriction.

First restrict all three inputs, including each $F_U$, to
$4RT_0$ in the physical form. Any change forces one of $x,y,z$
to be at distance at least $R|T_0|$ from $J$.
By~\eqref{endpt:dec} and the additional exponential kernel decay in
both geometries, the error is at most
\[
 C D s\,e^{-c_1\sqrt{R|T_0|/s}}
 \le e^{-100Z}s(s/|T_0|)^2
\]
at $J$, since $D\le N$. Summation over the at most $|T_0|/s$
intervals at each length gives at most $C e^{-100Z}|T_0|$.
The sum over labels and parameter lengths here uses the pointwise
bound at each $J$ before the packet expansion.

Use now a fixed retained length $\Delta$, a fixed normalized
packet model and any finite subcollection of its packets over
$\cJ$. For each label $U$ take the Whitney partition formed
from all packets of this label in the subcollection, using
the same dyadic grid as the spatial selection. The two translated
grids used below are only for the frequency tests.
Write $K$ for a Whitney interval and $H$ for an interval of
the original selection. If $\int_K |F_U|\,\rd x>0$, then $k\le |I|/(40R)$,
since $K$ meets $I$ and $r\le 2|I|$ there. For each $E_H$
contributing on $K$, formula~\eqref{endpt:sepcell} holds with
$H$ in place of $K$ for every packet of this label. Applying it
at a point of $H\cap K$ gives $|H|\le205Rk$.
Also $|H|\le |I|/2$ since $E_I$ does not contribute.

Take the dyadic ancestor $A$ of $K$ of length
\[
 |A|=\min(|I|/2,2^j k),\qquad 205R\le2^j<410R.
\]
It contains all such $H$ by dyadic nesting. Thus it belongs to
the selection, possibly as a terminal interval, and
$|F_U|\chi_K\le\chi_{\Omega_A}$, since all the pieces at $A$
or below it came from $\Omega_A$. We have $3k\le|A|<410Rk$.
Since $3k\le|A|$, choose $t$ such that $3K+t\subseteq A$ up to endpoints. For $Y\subseteq3K$,
\[
 (\chi_X*\chi_{Y+t})(x)=(\chi_X*\chi_Y)(x-t).
\]
Translating $Y$ alone therefore preserves the convolution norm.
Since $A$ is a proper descendant of $I$, we may apply
\eqref{pr:parent} to $X$ and $Y+t$, where
$X\subseteq\{F_U\ne0\}\cap K\subseteq\Omega_A$ and $Y\subseteq3K$,
provided that
\[
 |Y|\ge (410R\eta)\,3k\ge2\eta |A|.
\]
Consequently Lemma~\ref{endpt:circlemix} gives~\eqref{endpt:mix}
for the copy $F_U\chi_K$ on $3K$ with $v_0=v$ and cutoff
$410R\eta$. The enlarged cutoff is allowed by~\eqref{endpt:vardens}.
The argument works even for a Whitney interval meeting several of
the original pieces.

\subsection{The projection determined by the second function}

Use the two translated grids of Section~\ref{endpt:sec:whit}
for $r=R$, with tops of length $t_0$ between $10^7R^2|T_0|$
and $2\cdot10^7R^2|T_0|$ and centers $o_{T_0}\pm t_0/6$.
For each packet define
\[
 z_P=c^{-1/2}\sup_{V,\xi} Q_V(\xi)^{1/2},\qquad
 V\supseteq (10R+10)J_P,\qquad
 |\gamma\xi-\zeta_{P,g}|\le N^5/s_P .
\]
Here $V$ belongs to either grid and $Q_V$ is defined as in
Theorem~\ref{endpt:normalized}, with the localized $g$ and
the factor $\gamma$ from~\eqref{pr:gamma}. Since
$Q_V(\xi)\le\av gV\le c$, we have $0\le z_P\le1$.
Let $\vartheta_0$ be the smallest dyadic number at least $N^{-2}$.
For dyadic $\vartheta_0<\vartheta\le1$ group the packets by
$\vartheta/2<z_P\le\vartheta$. The last group, indexed by
$\vartheta_0$, contains all packets with $0\le z_P\le\vartheta_0$. There are at most $C L$ groups.

For each copy extend $F_U\chi_K$ by zero to $3K$ and set
\[
 a_{K,n}=\frac1{3k}\int_K F_U(x)e^{-2\pi i nx/(3k)}\,\rd x,
 \qquad \mu_K=\av{|F_U|}K ,
\]
suppressing $U$ in the indices. The average $\mu_K$ is taken on
$K$, whereas the copy in Theorem~\ref{endpt:normalized} is defined
on $3K$. Its normalized mass is therefore $\mu_K/3$, and Parseval gives
\[
 3k\sum_n |a_{K,n}|^2=\int_K |F_U|^2\,\rd x\le k\mu_K .
\]
For a group above the last one,
retain an integer $n$ if a grid interval $V$ containing $3K$
and at least one packet interval of the group admits a frequency
$\xi$ with
\begin{equation}\label{endpt:keep}
 |3k\gamma\xi-n|\le N^{10},\qquad Q_V(\xi)>\vartheta^2c/4 .
\end{equation}
Let $\omega_K$ be a cutoff of Gevrey order two at scale $k$,
supported strictly inside $3K$, equal to one on $K$ and between
zero and one. Set
\[
 F_K^+(x)=\omega_K(x)\sum_{n\ \mathrm{retained}}
                  a_{K,n}e^{2\pi i n x/(3k)},\qquad
 F_K^-= F_U\chi_K-F_K^+,\qquad F_U^\pm=\sum_K F_K^\pm .
\]
In the last group take $F_K^+=F_U\chi_K$. All Fourier series here
are taken in $L^2(3K)$. The term $F_K^-$ is precisely the
complementary series multiplied by the same cutoff, since the
whole series gives $F_U\chi_K$ there. In particular
\begin{equation}\label{pr:localenergy}
 \|F_K^\pm\|_2^2\le\int_K |F_U|^2\,\rd x\le\mu_K k,\qquad
 \|F_K^\pm\|_1\le\sqrt{3\mu_K}\, k .
\end{equation}

The projection remains fixed throughout a group, including when
the spatial top of a packet tree changes. For the retained part
we need to gain the square root of $v$ in the energy. For the
complement the goal is quite different. It suffices to make the
size small, since the second bound in~\eqref{endpt:upass} or
the product $S_f^*E_h^*$ in~\eqref{endpt:colforest} then gives a small
contribution using just an upper bound for the first energy. We verify these
two properties separately.

\medskip
We first estimate the energy of the retained terms $F_U^+$.
Let $E_\vartheta^2=\sum_U\|F_U^+\|_2^2$ for the given group.
We have
\begin{equation}\label{endpt:poseng}
 \sum_\vartheta \vartheta^2 E_\vartheta^2
       \le C R^2 Z^2 L^5 v d |T_0|.
\end{equation}
Indeed, use the bounded overlap of the $3K$ for each label and
Parseval's identity before multiplication by $\omega_K$.
For each copy and each grid $j$ let $Q^*_{j,K,n}$ be the
supremum of $Q_V(\xi)$ over $V$ containing $3K$ and any packet
interval of the entire finite collection, with
$|3k\gamma\xi-n|\le N^{10}$. Set empty suprema equal to zero.
By geometric summation the sum of $\vartheta^2$ over all the
groups above the last retaining this coefficient is at most
$C c^{-1}\sum_{j=1}^2 Q^*_{j,K,n}$. Hence the contribution of
one copy above the last group is bounded by
\[
 C c^{-1}3k\sum_n |a_{K,n}|^2\sum_{j=1}^2 Q^*_{j,K,n}.
\]
In each grid use the tree of all grid intervals containing
some packet interval of the finite collection. This tree is
finite, contains every intermediate ancestor and satisfies
both density bounds in~\eqref{endpt:vardens}. For its top $O$
use $F\cap O$ and all copies on $3K\subseteq O$. The sum of
their absolute values is at most $\chi_{F\cap O}$
by~\eqref{endpt:envel} and disjointness of the $K$ within a label.
The required convolution estimate was proved above, and changing
the origin on $3K$ does not change $|a_{K,n}|$. Thus
Theorem~\ref{endpt:normalized} gives the stated bound after
division by $c$, since $|O|\le C R^2|T_0|$. In the last group there is no frequency restriction. In particular, for each $U$ the sum over $K$ is exactly the localized $F_U$. Since $\sum_U|F_U|^2\le\chi_F$ and $\vartheta_0<2N^{-2}$, this group contributes
 at most $4N^{-4}\int_{4RT_0}\chi_F\,\rd x\le16N^{-4} R d |T_0|$,
which fits~\eqref{endpt:poseng} because $v\ge N^{-1}$.

\medskip
We next estimate the first size of the complementary terms $F_U^-$.
Consider a lacunary tree in the first position satisfying the packet
hypotheses of Lemma~\ref{endpt:testsizes} with $M_0\le N$ and
\begin{equation}\label{endpt:freqcompare}
 s_P|\lambda-\zeta_{P,g}|\le C M_0,\qquad
 \lambda\in\{\lambda_0,\lambda_P\}.
\end{equation}
Suppose $\dist(3K,J_P)\le2Rs_P$ for a copy assigned to $P$.
Then $k<s_P$ by~\eqref{endpt:gapcell}. Unless we are in the
last group, a witness for $z_P>\vartheta/2$ contains $3K$
since it contains $(10R+10)J_P$. For $|n-3k\lambda|\le N^2$
it satisfies
\[
 |3k\gamma\xi-n|\le N^2+3(k/s_P)(N^5+C M_0)<N^{10}.
\]
Thus every integer in this window was retained. For any test
in~\eqref{endpt:ctest},
\[
 \left|\frac{1}{3k}\int_{3K}\omega_K(x)B_1(x)
       e^{2\pi i(n/(3k)-\lambda)x}\,\rd x\right|
 \le C e^{-c_1\sqrt{|n-3k\lambda|}}
\]
by the Gevrey bounds and the strict interior support.
For each integer $j\ge N-1$ there are at most $4j+4$ integers
$n$ with $j^2\le |n-3k\lambda|<(j+1)^2$, uniformly in $\lambda$.
Thus the sum of the squares outside the window is at most
\[
 C\sum_{j\ge N-1}(j+1)e^{-2c_1j}\le C e^{-c_2 N}.
\]
Since $C e^{-c_2 N/2}\le e^{-100Z}$ for sufficiently large $N$,
Cauchy--Schwarz and Parseval give
\begin{equation}\label{endpt:negtest}
 \left|\int_{3K}F_K^-(x)e^{-2\pi i\lambda x}B_1(x)\,\rd x\right|
 \le e^{-100Z}\sqrt{\mu_K}\, k .
\end{equation}
This holds also in the last group since $F_K^-=0$ there.
Lemma~\ref{endpt:testsizes} applies with $\rho_U=|F_U|$ for label $U$,
by~\eqref{endpt:envel} and~\eqref{pr:localenergy}. In taking the size supremum we may use dyadic tops, as in Section~\ref{endpt:sec:high21}. With $M_0\le N$, the factor $C\sqrt{M_0(1+\log M_0)}$ in~\eqref{endpt:csize} is at most $e^{10Z}$ for large $N_*$. Thus the first
size of the complementary entries is at most $e^{-90Z}$ whenever
the indicated frequency and multiplicity conditions hold.

\subsection{Summation for separated slopes}

Use $|T_0|$ as the reference length in the forest estimates.
Write $H$ for the precision denoted by $D$ in
Sections~\ref{endpt:sec:whit} and~\ref{endpt:sec:forest}, reserving
$D$ here for the slope ratio. At the initial precision $H=Z$,
the spatial parameter $r=H^4$ equals $R$, and
$A(Z)=1000(41+L^{200})$.
For a first lacunary tree of top frequency $\beta$ take
$\lambda_0=\beta$, $\lambda_P=\zeta_{P,f}$ and $M_0=1+A(Z)$.
This is at most $N$ for large $N_*$. The packet hypotheses
and~\eqref{endpt:freqcompare} follow from the aperture condition
and~\eqref{endpt:center}. At all later precisions $H$ we still have
a first size bound $C H^C$ for both projections. Indeed, apply
Lemma~\ref{endpt:testsizes} with $M_0=1+A(H)$, using just
the $L^1$ bound in~\eqref{pr:localenergy} to take $Q=C$
in~\eqref{endpt:ctest}. This application does not use a frequency
window at the larger aperture.

All the unweighted energies divided by $\sqrt{|T_0|}$ are at most
$C\sqrt R$ by~\eqref{pr:localenergy}, bounded overlap, the
envelope and localization. For the complementary projection the
second bound of~\eqref{endpt:upass} and~\eqref{endpt:tailpass}
therefore give at most $e^{-80Z}|T_0|$ per group. For the retained
projection the hypotheses of~\eqref{endpt:Qscore} hold with
$S=\vartheta\sqrt c$. In particular the weight used there
dominates the required maximal function for each localized part,
and $[w]_{A_1}\le C Z$ by~\eqref{endpt:restAone}.
In~\eqref{endpt:wpass} take
\[
 \mathfrak e_f=E_\vartheta/\sqrt{|T_0|}+e^{-100Z},\qquad
 \mathfrak e_h=\|h\chi_{4RT_0}\|_{L^2(w)}/\sqrt{|T_0|}+e^{-100Z},
\]
where $h$ denotes the input before localization. These choices
lie in the required range. The terms involving the added
constants and the remainder~\eqref{endpt:tailpass} together contribute 
at most $e^{-80Z}|T_0|$ per group. For the main terms use
Cauchy--Schwarz over the at most $CL$ groups. By~\eqref{endpt:poseng},
\[
 \left(\sum_\vartheta\vartheta E_\vartheta\right)^2
 \le CL\sum_\vartheta\vartheta^2 E_\vartheta^2
 \le C R^2 Z^2 L^6 v d |T_0|.
\]
Since $R=Z^4$ and $L=Z^{1/4}$, we obtain
\begin{equation}\label{pr:weightedenergy}
 \sum_\vartheta\vartheta E_\vartheta\le C Z^C\sqrt{v d |T_0|}.
\end{equation}
Multiplication by $C Z^C\sqrt c\,\|h\chi_{4RT_0}\|_{L^2(w)}$
gives the required bound at the present parameter length.

\subsection{Summation for nearly equal slopes}

In this case $\gamma=1/k_g=-1/(1+\delta)$, where $\delta$ is
the difference of the normalized slopes. Since $1/2<|\gamma|<1$,
the dyadic number used in Section~\ref{endpt:app:ft} equals one.
Thus the short partition of $V$ consists of $V$ itself and
\[
 Q_V(\xi)=\frac{|\int_V g(x)e^{-2\pi i x\xi}\,\rd x|^2}
                      {|V|\int_V g(x)\,\rd x}.
\]
As before, the value is zero if the denominator vanishes.
To distinguish the two uses of $\delta$, the partition parameter of Section~\ref{endpt:app:ft} is $1$ here, whereas the slope difference in $\lfloor\delta n\rfloor$ remains $1/B$. The first and second lacunary parts have at most $C B$ packets
per $J$ and physical frequency supports within
$.009/s\le|\xi-k_i\theta|\le27B/s$ for top frequency $\theta$.
Use $M_0=B\le N$ in Lemma~\ref{endpt:testsizes}.
In the first position~\eqref{endpt:freqcompare} holds for
$\lambda_0=\theta$ and $\lambda_P=\xi^0_{P,f}$
by~\eqref{endpt:colcenters}. Thus $S_f\le e^{-90Z}$ for the
complementary projection. We apply the forest estimate to each
group separately. Its clusters consist of the remaining indices
with the same $(J,\lfloor\delta n\rfloor)$, so each output packet
is counted once per cluster within the group.
In~\eqref{endpt:colforest} take
$(i,j,l)=(f,h,g)$, the common upper energy $C\sqrt{R|T_0|}$
and upper size $C(1+\log B)^{1/2}$ for $h$. The contribution  is at most
$e^{-80Z}|T_0|$ per group.

For the retained projection we need a corresponding bound for
the size of the second input on the group. We claim that
\begin{equation}\label{endpt:cgsize}
 S_g\le C\sqrt{B L}\,R^2\vartheta c .
\end{equation}
Fix the lacunary part of a tree in this position. Form its Whitney
intervals as in the proof above, now with just one label for
this part. Use a smooth partition of unity $\vartheta_K$ on
$2K$, obtained by dividing bumps equal to one on $K$ by their
sum. The first two derivatives are bounded by $C k^{-j}$,
$j=1,2$, by bounded overlap and comparability of intersecting
lengths. Use $u_K=g\vartheta_K$ and $\rho_a=1$.

For each $2K$ meeting $4RT_0$ let $P_K$ attain $r(o_K)$.
Then
\[
 100Rk\le r(o_K)\le(2R+2)|T_0|+k,\qquad
 s_{P_K}\le r(o_K)\le205Rk .
\]
An interval of length $30Rr(o_K)$ centered at $o_K$ contains
both $3K$ and $(10R+10)J_{P_K}$. It lies inside $10^5 R^2 T_0$.
The two grids therefore provide an interval $V$ containing both
with $|V|\le C R^2 k$, by taking the first dyadic length larger
than three times that of the interval to cover.

For a packet $P$ with $\dist(3K,J_P)\le2Rs_P$ we have $k<s_P$.
Its normalized center and that of $P_K$ are at distances at most
$13B/s_P$ and $13B/s_{P_K}$ from $\theta$.
For $\lambda=k_g\theta$ or $\lambda=\xi^0_{P,g}$ it follows that
\[
 s_{P_K}|\gamma\lambda-\zeta_{P_K,g}|\le C B R.
\]
Extend $\vartheta_K B_1$ by zero from $3K$ for a test
in~\eqref{endpt:ctest}. Its Fourier transform is bounded by
$C k(1+k|\xi|)^{-2}$ by two integrations by parts.
Invert against $g\chi_V$ modulated by $e^{-2\pi i\lambda x}$.
For $|\xi|\le N^3/k$ the frequency $\lambda-\xi$ lies in the
window of $P_K$, since $C B R+205 R N^3\le N^5$. Hence
\[
 \left|\int_V g(x)e^{-2\pi i(\lambda-\xi)x}\,\rd x\right|
 \le\vartheta\sqrt{c\av gV}\,|V|\le\vartheta c|V|.
\]
For the remaining frequencies use $\int_Vg\,\rd x\le c|V|$ and the
integral of the Fourier majorant on the tail, at most
$C N^{-3}\le C\vartheta$. This verifies~\eqref{endpt:ctest}
with $Q=C R^2\vartheta c$, which is at least $e^{-100Z}$
by~\eqref{endpt:vardens}. Equation~\eqref{endpt:csize} proves
\eqref{endpt:cgsize}.

Write $H_0=\|h\chi_{4RT_0}\|_2$ with the original $h$.
Apply~\eqref{endpt:colforest} with $(i,j,l)=(g,h,f)$,
the upper sizes from~\eqref{endpt:cgsize} and~\eqref{packet:csBound},
and the upper energies
\[
 C\sqrt{R |T_0|},\qquad H_0+e^{-100Z}\sqrt{|T_0|},
 \qquad E_\vartheta
\]
in this order, omitting a group if $E_\vartheta=0$. For the logarithm in~\eqref{endpt:colforest}, use the stated upper bounds themselves as the size and energy parameters. Then
\[
 \frac{A_1}{A_2}\asymp
 \frac{\sqrt{B L}\,R^2\vartheta c}{\sqrt{1+\log B}}\,
 \frac{H_0+e^{-100Z}\sqrt{|T_0|}}{\sqrt{R|T_0|}} .
\]
Here $H_0\le 2\sqrt{R|T_0|}$, $1\le B\le N$, $R=Z^4$,
$N^{-2}\le\vartheta\le1$ and $e^{-Z}\le c\le1$.
Since $1+\log B\le B$, we have
\[
 C^{-1}R^{3/2}N^{-2}e^{-101Z}\le A_1/A_2\le C\sqrt{NL}\,R^2.
\]
In particular $|\log(A_1/A_2)|\le CZ$ even when $H_0=0$. Using the product involving the size of $g$
and summing by~\eqref{pr:weightedenergy}, we obtain at most
\[
 C Z^C\sqrt B\, c\sqrt{v d |T_0|}\, H_0+e^{-80Z}|T_0|.
\]
The term from the lower bound imposed on the energy of $h$ fits
the error since $\sqrt{B}\le\sqrt N$. Thus the only power of
$B$ in this argument is the square root from~\eqref{endpt:cgsize},
arising from the multiplicity in the input frequency intervals.

Since $\sqrt c\, H_0\le\|h\chi_{4RT_0}\|_{L^2(w+c)}$,
this is the asserted form. The term $c$ added to the weight
will contribute only a power of $Z$ on the tops used below.

In both geometries these bounds are independent of the finite
subcollection, even though its Whitney intervals and projections
can depend on it. Apply them to increasing finite subsets of the
nonnegative packet sums for the original localized entries,
using the triangle inequality in the first coefficient after
projection. The bounds pass to the full sums by monotone convergence.
Sum the absolutely summable model factors, then the at most $C Z$
parameter lengths. All errors, including the physical localization,
are together at most $e^{-40Z}|T_0|$ after increasing $N_*$.

Finally, for any bounded interval $T_0\subseteq I$ decompose it
into maximal dyadic intervals $T$ up to endpoints. Each $J\in\cJ$
lies in one of them, and there are at most two at each length since
a parent would have to reach an endpoint of $T_0$. Apply the
dyadic estimate on each $T$ with the same $w,c,d$. We have
$4RT\subseteq4RT_0$, $\sum_T |T|\le |T_0|$ and
$\sum_T\sqrt{|T|}\le C\sqrt{|T_0|}$. This proves
Proposition~\ref{pr:residual}.\hfill$\square$

\section{An averaging identity and the finite iteration}\label{endpt:sec:rest}

We prove the local estimate~\eqref{endpt:localboth} in both
geometries. Under its hypotheses set
\[
 N=\max\{N_*,2+D/(ab)\},\qquad L=\log(2N),\qquad Z=L^4,\qquad R=Z^4.
\]
Our goal is
\begin{equation}\label{endpt:local}
 \sum_{J\in\cB}|\Lambda_J(f,g,h)|\le C Z^C D a b |I|.
\end{equation}
The parameters $N,L,Z,R$ are kept fixed. Replacing $F$ by $F\cap I$
and then enlarging it inside $I$, we may assume that $F\subseteq I$
and $|F|=a|I|$.

A simple repetition of the selection on the removed sets might
lose the gain $\sqrt v$ of Proposition~\ref{pr:residual}, since
$v$ increases at every step. We shall use the lower bound
in~\eqref{endpt:restprune} to recover this gain by averaging the
second and third functions. Only the original functions, without
the averaging factors, are passed on to the next selection.

\subsection{The successive selections}

At generation $i$ use
\begin{equation}\label{endpt:restschedule}
 v_i=\min(2^i a,1),\qquad
 \eta_i=e^{-(i+1)A_*L^2},\qquad 0\le i\le\lceil\log_2(1/a)\rceil ,
\end{equation}
where $A_*=C_f+3$ and $N_*$ is chosen sufficiently large afterwards.
The subscripts in~\eqref{endpt:restschedule} count generations.
At generation $i$ the parameters denoted by $v_0$ and $\eta$
in~\eqref{endpt:mix} are $v_i$ and $410R\eta_i$, respectively.
In particular, the first of these parameters need not remain
equal to $a$ after the initial selection.
Since $N\ge D/(ab)$ and $D\ge1$, we have $a,b\ge N^{-1}$. Thus $i+1\le 2+\log_2 N$ and
\[
 -\log\eta_i\le (2+\log_2 N)A_*L^2\le L^4/2=Z/2
\]
once $N_*$ is large enough in terms of the already fixed $A_*$.
Moreover 
\[
 410R e^{-3L^2}=410L^{16}e^{-3L^2}\le N^{-1}\le b.
\]
 Applying this to $\eta_0$ and to $\eta_{i+1}/\eta_i$, both equal to $e^{-A_*L^2}$, gives
\begin{equation}\label{pr:sched}
 410R\eta_0\le b e^{-C_f L^2},\qquad
 410R\eta_{i+1}\le b\eta_i e^{-C_f L^2}.
\end{equation}
Begin at $i=0$ on $F$. For each $W$ removed at a node $K$ of a
selection with parameters $v_i,\eta_i$, perform a new selection at
generation $i+1$ on $W$ in the subtree consisting of all members
inside $K$. There is no removal in the final generation because
$v_i=1$ there.

For the selection on $W$ at generation $i+1$ write $v=v_{i+1}$ and $\eta=\eta_{i+1}$ for its parameters,
$k=|K|$, and take $Y,\Xi,\Gamma,\sigma$ from the removal that
produced $W$. Write $\nu=|Y|/k$, $\tau=b\nu$. In particular
\[
  \Gamma(y)=\frac{1}{|Y|}\int_Y\Xi(y+q)\,\rd q\ge\sigma/2
       \quad(y\in W),\qquad \|\Xi\|_2^2=\sigma|W|,
 \qquad 0\le\Xi\le\chi_{K+K}.
\]
We have $v\le2v_i<2\sigma$ and $\nu\ge\eta_i$. Thus
$410R\eta\le b\eta_i e^{-C_f L^2}\le\tau e^{-C_f L^2}$.
For the initial selection use $v=v_0=a$ and $\eta=\eta_0$.
The same data are available for the initial selection by taking
\[
 K=I,\quad W=F,\quad Y=I,\quad
 \sigma=a,\quad\Xi=(a/\sqrt{2})\chi_{I+I}.
\]
Indeed $\Gamma=a/\sqrt{2}$ on $W$ and $\|\Xi\|_2^2=a|W|$.
Thus in every selection, including the first,
\begin{equation}\label{endpt:restfloors}
 \begin{gathered}
 v\le2\sigma,\quad \sigma\ge N^{-1},\quad
 \nu\ge e^{-Z/2},\quad
 410R\eta\le \tau e^{-C_f L^2},\\
 \tau\ge e^{-Z},\qquad |W|/k\ge\sigma\nu\ge e^{-Z},\qquad
 b\sigma^2\nu^2\ge N^{-3}e^{-Z}\ge e^{-2Z}.
 \end{gathered}
\end{equation}
Here we used~\eqref{endpt:restprune} and~\eqref{pr:sched}.
In particular $|W|/k\ge e^{-Z}$, as required for the next selection. In applying Proposition~\ref{pr:residual} below we shall have $c\ge\tau$ and $d\ge|W|/k$. Hence $c,d\ge e^{-Z}$ and $410R\eta\le c\,e^{-C_f L^2}$, with the same $N,L,Z,R$ in every generation.

For this selection denote the original first function restricted
to $W$ by $f_W$, and the corresponding residuals by $f_W^J$.
Restrict $g,h$ to $3K$ for the estimate of these residuals, writing
$g^\circ,h^\circ$ for the restrictions. This contributes $C D b|W|$
in total. Indeed if $z$ or $x$ is outside $3K$, reserve
a factor $C(s/k)^2$ in that variable in~\eqref{endpt:dec}.
The $z$ integral against the remaining weight contributes $Cbs$,
and the sum of the $y$ weights over $J$ at length $s$ is bounded.
Sum the resulting bound $C D b(s/k)^2 |W|$ over $s\le k$.
Now apply~\eqref{endpt:common} once, before introducing the
averages. Its contribution is at most $C D Z b|W|+e^{-50Z}k$. We are left
with the functions $r_J$ of this selection, supported on $W$.

\subsection{A periodic averaging identity}

Write $G$ and $H$ for the periodizations of $\chi_Y$ and $\Xi$,
respectively, with period $20k$. The translates have disjoint
supports in each sum. With $\gamma$ from~\eqref{pr:gamma}, set
\[
 g_u(z)=g^\circ(z)G(u+z/\gamma),\qquad
 h_u(x)=h^\circ(x)H(u+(1+\gamma)x/\gamma),
\]
and integrate with $\rd\mu(u)=\rd u/|Y|$ on $[0,20k)$.
The total mass is $20/\nu$ independently of the slopes.
For $y\in W$ and $x,z$ satisfying $(1+\gamma)x=z+\gamma y$,
as on the support of the kernel, we have
\[
 \int G(u+z/\gamma)H(u+(1+\gamma)x/\gamma)\,\rd\mu(u)
 =\frac{1}{|Y|}\int_Y\Xi(y+q)\,\rd q=\Gamma(y).
\]
Indeed, by~\eqref{pr:gamma} the two arguments differ by $y$.
Translating the integration interval over one period and keeping
the representative $q\in Y$ for the first argument gives the
identity, since $y+q\in K+K$.

Set $w_0=\sigma/(2\Gamma)$ on $W$ and zero elsewhere.
It is bounded by one and is the same for every $J$.
By Fubini's theorem in the localized kernels,
\begin{equation}\label{endpt:restperiod}
 \Lambda_J(r_J,g^\circ,h^\circ)=
 \frac2{\sigma}\int\Lambda_J(w_0r_J,g_u,h_u)\,\rd\mu(u).
\end{equation}

\subsection{Integrals of the maximal functions}

From now on $\mathcal V$ and $\cU$ are the families of
Section~\ref{sec:proj} for the current subtree with top $K$.
We use the same maximal function inequality for either family
$\mathcal A$, and also for all intervals. In each case the family is closed under enlargement. Set $\rho_0=e^{-5Z}$.
For $0\le F_1\le 2$ and $H_1\ge0$ integrable we have
\begin{equation}\label{endpt:restdual}
 \int H_1\,\M_{\mathcal A} F_1\,\rd x
 \le \rho_0 \int H_1\,\rd x+C Z\int F_1\,\M_{\mathcal A} H_1\,\rd x .
\end{equation}
For each level $t>0$ cover compact subsets of the strict
superlevel set by fivefold dilates of disjoint witnessing intervals
$V$. Witnesses can be enlarged slightly so that the tested points
lie in their interiors. Since $5V\in\mathcal A$ and
$t|V|<\int_V F_1\,\rd x$, we have
$t\int_{5V}H_1\,\rd x\le5\int_V F_1\,\M_{\mathcal A}H_1\,\rd x$.
Summing over the disjoint intervals and exhausting the superlevel
set by compact subsets gives, for every $t>0$,
\[
 t\int_{\{\M_{\mathcal A}F_1>t\}} H_1\,\rd x
 \le 5\int F_1\,\M_{\mathcal A} H_1\,\rd x .
\]
We shall also use this estimate at a single level. Dividing by
$t$ and integrating from $\rho_0$ to $2$ gives the second term
in~\eqref{endpt:restdual}, since $\log(2/\rho_0)\le C Z$.
The levels below $\rho_0$ give the first term.
All suprema over intervals used below are measurable, also in $u$,
by enlargement to intervals with rational endpoints. We take
Borel representatives of the functions and sets in the translations,
which does not change any of the integrals.

Write $w_u=\tau+\M_{\cU}|g_u|$, $H_u=|h_u|^2$ and $A=\sigma|W|$.
We claim that
\begin{equation}\label{endpt:restweighted}
 \int\!\int H_u(x)w_u(x)\,\rd x\,\rd\mu(u)\le C D Z^2 b A .
\end{equation}
First integrate in $u$. Since the translates defining $H$
have disjoint supports, the integral of $H^2$ over one period
is $\|\Xi\|_2^2=A$. Consequently
\[
 \int H_u(x)\,\rd\mu(u)=\frac{A}{|Y|}|h^\circ(x)|^2 .
\]
Using $\tau=b|Y|/k$ and $\|h^\circ\|_2^2\le3k$, we obtain
\[
 \tau\int\!\int H_u(x)\,\rd x\,\rd\mu(u)\le3bA .
\]
The first term of~\eqref{endpt:restdual}, applied with
$F_1=|g_u|$ and $H_1=H_u$, satisfies the same bound after
integration in $u$, since $\rho_0\le\tau$.

For the other term translate the period at each $z$ to obtain
\[
 \int\!\int |g_u(z)|\M_{\cU}H_u(z)\,\rd z\,\rd\mu(u)
 =\frac1{|Y|}\int_Y\int |g^\circ(z)|
       \M_{\cU}H_{q-z/\gamma}(z)\,\rd z\,\rd q .
\]
Fix $q\in Y$ and set $H_q^0(y)=\Xi(q+y)^2$. It is supported in
$3K$ and has integral $A$. The function $H_{q-z/\gamma}(x)$
is bounded by the periodization of $H_q^0$ evaluated at
\[
 y=z+\frac{1+\gamma}{\gamma}(x-z).
\]
For $z\in3K$ and $U\in\cU$ containing $z$, denote the image
of $U$ under this affine map by $U'$. It contains $z$ and has
length $t=\lambda|U|$, where $\lambda=(1+\gamma)/|\gamma|$.
The absolute Jacobian $\lambda$ cancels
in the average, also when $\gamma<0$. Thus the average of
$H_{q-z/\gamma}$ on $U$ is bounded by the average of the
periodization of $H_q^0$ on $U'$. If $t\ge k$, split $U'$ into full periods and a remainder of length less than $20k$. Positivity and periodicity bound the integral by $(t/(20k)+1)A$, so the average is at most $3A/k$.
If $t<k$, then $U'\subseteq5K$, and only the central translate
of $3K$ can meet $U'$ because the period is $20k$. The
smallest interval containing both the image and $(4/|\gamma|)U$
belongs to $\mathcal V$ and has length at most
$t+4t/(1+\gamma)\le 5Dt$, since both contain $z$. Therefore
\[
 \M_{\cU}H_{q-z/\gamma}(z)
 \le 3A/k+5D\,\M_{\mathcal V}H_q^0(z).
\]
We have $\int|g^\circ|\,\rd x\le3bk$ and
$\M_{\mathcal V}|g^\circ|\le b$ by the original density
hypothesis. By~\eqref{endpt:restdual},
\[
 \int |g^\circ|\,\M_{\mathcal V}H_q^0\,\rd x
 \le 3\rho_0 b k+C Z b A\le C Z b A,
\]
because $A/k\ge \sigma^2\nu\ge e^{-2Z}$.
Averaging over $q$ and using $\int|g^\circ|\,\rd x\le3bk$
bounds the integral involving $\M_{\cU}H_u$ by $9bA+CDZbA$.
The factor $CZ$ in~\eqref{endpt:restdual} now gives
\eqref{endpt:restweighted}. The only factor of $D$ comes from
enlarging the image interval to an interval in $\mathcal V$.

\subsection{Summation over the spatial tops}

Fix $u$ and set $Q_u=|g_u|+\tau\chi_K$. For each $J$ in the
current subtree round the two suprema
\[
 \sup_{V\supseteq J}\av{Q_u}V,\qquad
 \sup_{V\supseteq J}\av{\chi_W}V
\]
upwards to dyadic numbers $c_0,d$, respectively, and set
$c=\min(1,c_0)$. Testing $K$ gives $\tau\le c\le1$,
$|W|/k\le d\le1$, and $c_0\le2$. Thus there are at most
$C Z^2$ pairs. Index the classes by $(c_0,d)$ before capping $c_0$ at one. For a fixed pair let $\mathcal T_u$ consist of the disjoint maximal members $T$ of its class, taking $\mathcal T_u=\varnothing$ if the class is empty. In the integrals below we fix a dyadic pair from the ranges
$\tau\le c_0\le2$ and $|W|/k\le d\le1$. Thus $c,d$ are fixed even though $\mathcal T_u$ may vary with $u$.
On the members of the class contained in $T$ the hypotheses
of Proposition~\ref{pr:residual} hold with the same $c,d$, by
\eqref{endpt:restfloors}. If $c>4\tau$, then each $T\in\mathcal T_u$ has a witness
$V\supseteq T$ with $\av{Q_u}V>c/2$, so $\av{|g_u|}V>c/4$.
In particular
\[
 \bigcup_{T\in\mathcal T_u}T
 \subseteq K\cap\{\M_{\mathcal V}|g_u|>c/4\}
 \qquad(c>4\tau).
\]

We need two estimates for the sum over $\mathcal T_u$.
First,
\begin{equation}\label{endpt:restpack}
 \int cd\sum_{T\in\mathcal T_u}|T|\,\rd\mu(u)
 \le C Z b |W|.
\end{equation}
For the fixed density $d$ put
\[
 E_d=K\cap\{\M_{\mathcal V}\chi_W>d/2\}.
\]
This set is independent of $u$, and $d|E_d|\le C|W|$ by the
weak $(1,1)$ inequality for the ordinary maximal operator.
Each $T\in\mathcal T_u$ is contained in $E_d$ and in
$\{\M_{\mathcal V}Q_u>c/2\}$. Since the tops are disjoint,
the estimate at a single level in the proof of~\eqref{endpt:restdual}, with $F_1=Q_u$, $H_1=\chi_{E_d}$
and $t=c/2$, gives
\[
 c d\sum_{T\in\mathcal T_u}|T|
 \le 10d\int Q_u\,\M_{\mathcal V}\chi_{E_d}\,\rd x .
\]
Integrating in $u$ replaces $Q_u$ by
$G_*=\int Q_u\,\rd\mu(u)=|g^\circ|+20b\chi_K$.
In particular $\int G_*\,\rd x\le23bk$ and
$\M_{\mathcal V}G_*\le21b$. Apply~\eqref{endpt:restdual}
with $F_1=\chi_{E_d}$ and $H_1=G_*$. We obtain
\[
 d\int G_*\,\M_{\mathcal V}\chi_{E_d}\,\rd x
 \le 23d\rho_0 b k+C Z b d|E_d|\le C Z b|W|,
\]
since $d\le1$ and $\rho_0 k\le|W|$ by~\eqref{endpt:restfloors}.
This proves~\eqref{endpt:restpack}.

Second, we have
\begin{equation}\label{endpt:restover}
 \int\sum_{T\in\mathcal T_u}\|h_u\chi_{4RT}\|_{L^2(w_u+c)}^2
             \,\rd\mu(u)
 \le C R D Z^3 b\sigma|W| .
\end{equation}
For fixed $u$, disjointness of the $T$ gives
\[
 \sum_T\int_{4RT} H_u w_u\,\rd x
 \le 4R\int_K\mathcal M(H_u w_u)\,\rd x
 \le C R\left(\rho_0 k + Z\int H_u w_u\,\rd x\right)
\]
by~\eqref{endpt:restdual} for all intervals, since $H_u w_u\le2$.
Integrate in $u$ and use~\eqref{endpt:restweighted}.
Since $\int\rd\mu=20/\nu$ and, by~\eqref{endpt:restfloors},
\[
 \frac{\rho_0 k}{\nu}\le e^{-3Z}b\sigma |W|,
\]
the part of~\eqref{endpt:restover} involving $w_u$ is bounded
by $C R D Z^3 b A$, where $A=\sigma|W|$. This also controls
the part involving $c$ when $c\le4\tau$, since $\tau\le w_u$.

Suppose $c>4\tau$. Set $P_u=\M_{\cU}H_u$. Since $4RT\in\cU$,
the average of $H_u$ on $4RT$ is at most $\inf_T P_u$.
Using disjointness on the original tops and the estimate at
level $c/4$ in the proof of~\eqref{endpt:restdual}, we obtain
\begin{align*}
 c\sum_{T\in\mathcal T_u}\int_{4RT}H_u\,\rd x
 &\le 4Rc\int_{K\cap\{\M_{\mathcal V}|g_u|>c/4\}}P_u\,\rd x\\
 &\le 80R\int |g_u|\,\M_{\mathcal V}(\chi_K P_u)\,\rd x .
\end{align*}
Apply~\eqref{endpt:restAone} to $e^{-Z}+P_u$ with $G=H_u$.
Taking the supremum over intervals in $\mathcal V$ gives
\[
 \M_{\mathcal V}(\chi_K P_u)\le C Z(e^{-Z}+P_u).
\]
The proof of~\eqref{endpt:restweighted} gave
\[
 \int\!\int |g_u|P_u\,\rd x\,\rd\mu(u)\le CDZbA .
\]
Also $\int |g_u|\,\rd\mu(u)=|g^\circ|$ and
$A/k\ge\sigma^2\nu\ge N^{-2}e^{-Z/2}\ge e^{-Z}$
for sufficiently large $N_*$. Hence the constant term contributes
at most $C R Z e^{-Z}bk\le C R Z b A$.
The part involving $c$ is therefore at most $C R D Z^2 b A$
in this case. This proves~\eqref{endpt:restover}.

We can now apply~\eqref{endpt:res} in~\eqref{endpt:restperiod}.
For a fixed pair of densities, Cauchy--Schwarz in $T,u$ and
the estimates~\eqref{endpt:restpack} and~\eqref{endpt:restover}
bound the principal contribution by
\[
 \begin{aligned}
 &\frac{C Z^C\sqrt{D v}}{\sigma}
 \left(\int cd\sum_{T\in\mathcal T_u}|T|\,\rd\mu(u)\right)^{1/2}
 \left(\int\sum_{T\in\mathcal T_u}
       \|h_u\chi_{4RT}\|_{L^2(w_u+c)}^2\,\rd\mu(u)\right)^{1/2}\\
 &\hspace{15mm}\le C Z^C D b |W|\sqrt{v/\sigma}
 \le C Z^C D b |W|.
 \end{aligned}
\]
Indeed, the product of the two square roots is bounded by
$C\sqrt R\,Z^2\sqrt{D\sigma}\,b|W|$, and $\sqrt R\,Z^2=Z^4$.
Thus for nearly equal slopes the factor $\sqrt D$ in the residual
estimate is accompanied by a second $\sqrt D$ from the weighted
integral, with no further power of $D$. The factor $1/\sigma$
in the averaging identity has been absorbed using $v\le2\sigma$.

Summing the errors in~\eqref{endpt:res} over the disjoint tops,
the period and the density pairs contributes at most
\[
 C Z^2 e^{-30Z} k/(\sigma\nu)\le C b|W|,
\]
since $b|W|\sigma\nu/k\ge b\sigma^2\nu^2\ge e^{-2Z}$.
The preliminary error $e^{-50Z}k$ obeys the same bound.
Including the restrictions and~\eqref{endpt:common}, we have
therefore proved
\[
 \sum_{\substack{J\in\cB\\J\subseteq K}}
 |\Lambda_J(f_W^J,g,h)| \le C Z^C D b |W|
\]
for each selection, including the first.

Finally, at a given interval $J$ in a selection we omitted exactly the
sets removed at $J$ and its ancestors. Each such set starts a new
selection on precisely the subtree where it was omitted. Hence
for each $J$ the function $f$ is the sum, on the whole line, of the actual residuals
$f_W^J$ of all selections whose subtrees contain $J$. There is no
remainder in the last generation. The sets starting a given generation
are disjoint, since the sets removed by any one selection are
disjoint and contained in its starting set. Thus their measures
sum to at most $a|I|$ in each generation. The triangle inequality
at each $J$ and the bound $C L$ for the number of generations
prove~\eqref{endpt:local}, and hence Propositions~\ref{prop:local}
and~\ref{endpt:col}, since $Z\le C[\log(2+D/(ab))]^4$
and $D=1+2B\le3B$ in the latter case.

\section{Global consequences of the local estimate}
\label{sec:global}
Here $D=D_3(\alpha,\beta)$ and $T=H_{\alpha,\beta}$. We first treat
$|f|\le\chi_A$, $|g|\le\chi_B$, with both sets of finite measure.
We use positive upper bounds for the measures throughout, so that
the sets can always be enlarged. Write $E_\lambda=\{|T(f,g)|>\lambda\}$.

\subsection{Approximation}
We use the uniform $L^3\times L^3\to L^{3/2}$ theorem of
Grafakos and Li \cite{grafakosli}. It gives a common definition
on bounded entries of finite support measure and allows passage
to almost everywhere limits along subsequences. For subindicators,
first restrict to compact subsets and then convolve with nonnegative
smooth approximate identities of sufficiently small compact support.
The measures of the new supports are at most the original measures
plus a quantity tending to zero. This follows by outer regularity.
The convergence holds in every finite input norm. Apply Fatou's
lemma to the output, or to the indicator of a strict level set.
Finite rank sums can be handled first, and exhaustions of bounded
inputs in $L^3$ then give the asserted inequalities on simple
functions and on Schwartz functions. For other finite input
exponents the resulting bounded maps extend by continuity, using
the $p$th power of the quasi-norm as a metric on differences for
$p<1$. For the weak estimate at output one we use local
convergence in measure as explained in Section~\ref{sec:spread}.
In particular these passages do not
assume any uniform boundedness statement in the range being proved.
\subsection{Summation over the densities}
We shall use the local estimate twice. Summing all density levels
gives an estimate for the integral of the modulus. Restricting the
test to a suitable part of a level set gives a stronger estimate
at small levels.

Normalize the slopes as in Section~\ref{sec:adjoints}, permuting
the inputs and their support sets together if needed. Since the
estimates below are symmetric in the two measures, neither this
operation nor the possible change of sign affects the conclusions.
Set $a_0=|A|$, $b_0=|B|$,
assuming both measures are positive. Take smooth compactly supported
inputs first and sum over a finite consecutive set of dyadic lengths.
At each length the sum over spatial intervals is absolutely convergent
by the integrability of the scale kernel and the spatial cutoffs.
Let $U=\chi_A/a_0+\chi_B/b_0$. As in~\cite{AG}, group the dyadic
intervals $J$ at these lengths by
\[
 r\le\sup_{V\supseteq J}\av UV<2r,\qquad r\in 2^\Z,
\]
where $V$ runs through bounded intervals. Set
\[
 a_r=\min(1,2ra_0),\qquad b_r=\min(1,2rb_0),\qquad t_r=a_rb_r.
\]
The maximal members $I$ in a class are disjoint and lie in
$\{\M U>r/2\}$. Their total length is at most $C/r$ since
$\|U\|_1=2$. Under each such $I$ the class forms a tree by
monotonicity of the supremum. The averages of $\chi_A,\chi_B$ on
all intervals containing a tree member are at most $a_r,b_r$.

Let $|h|\le1$. Restrict the three entries to $I$. If any variable
lies outside $I$, retain two powers of the corresponding decay
in~\eqref{endpt:dec}. For $s=|J|$ the error is bounded by
\[
 CD t_r s\big(1+\dist(J,\partial I)/s\big)^{-2}.
\]
Indeed the integral of $(1+\dist(y,J)/s)^{-4}$ over $A$ is at
most $Ca_rs$ by summation on the dilates $2^iJ$, and similarly
for $B$. Counting the intervals from the two ends of $I$ and
summing $s$ gives an error at most $CD t_r|I|$ per tree. Apply
\eqref{endpt:localboth} to the restrictions. The whole class
therefore contributes at most
\begin{equation}\label{capglobal}
 CD r^{-1}t_r[\log(2+D/t_r)]^K.
\end{equation}
The finite multipliers are uniformly bounded and converge to the
multiplier of $T$ off a line as the length range increases to
$2^\Z$. Dominated convergence against
$|\widehat f(\xi)\widehat g(\eta)|$ justifies passage to the
limit on testing against any bounded $h$ of finite support measure.

For $D\le3$ we obtain, by taking the conjugate phase of the output
on increasing bounded intervals,
\begin{equation}\label{L1rank}
 \|T(f,g)\|_1\le C_K
 \min(a_0,b_0)\,[1+|\log(a_0/b_0)|]^{K+1}.
\end{equation}
For example, when $a_0\le b_0$, sum separately $r\le1/b_0$, $1/b_0<r<1/a_0$, and
$r\ge1/a_0$. These contributions are respectively at most
$C_K a_0[1+\log(b_0/a_0)]^K$,
$C_K a_0[1+\log(b_0/a_0)]^{K+1}$, and $C a_0$.
In the first range use $r^{-1}t_r\le4ra_0 b_0$ and sum a
geometric series with a polynomial factor in the distance from the
largest scale of that range. In the middle range each term is at
most $C a_0[1+\log(b_0/a_0)]^K$, and in the last range sum $C/r$.

For arbitrary $D$, take any set $E$ of finite positive measure and
dilate all three sets so that $|E|=1$, using $a_0,b_0$ now for
the rescaled measures. Take
\[
 E'=E\cap\{\M U\le C_0\},\qquad |E'|\ge1/2,
\]
with $C_0$ a sufficiently large absolute constant. If $r>4C_0$,
choose $V\supseteq I$ with $\av UV>r/2$. For $x\in E'$
let $V_x$ be the smallest interval containing $V$ and $x$.
Since $\M U(x)\le C_0$, we have
\[
 C_0|V_x|\ge\int_V U\,\rd y>r|V|/2 .
\]
Thus $\dist(x,I)\ge |V_x|-|V|\ge r|I|/(4C_0)$. For $|h|\le\chi_{E'}$ retain
four powers of the decay in $x$ in~\eqref{endpt:dec}. The contribution 
of $J$ is at most $CD t_r s(s/(r|I|))^4$. There are at most
$|I|/s$ intervals of length $s$ in $I$. Summing in $s,I$ bounds
this class by $CDt_r r^{-5}$.
Set $m=a_0b_0$. Together with~\eqref{capglobal} this gives
\[
 \int_{E'} |T(f,g)|\,\rd x\le CD\left(
 \sum_{r\le4C_0}\frac{t_r}{r}[\log(2+D/t_r)]^K+
 \sum_{r>4C_0}\frac{t_r}{r^5}\right)
 \le CDm[\log(2+D/m)]^K.
\]
For the last inequality write $t_r=4r^2 m u$, $0<u\le1$,
use boundedness of $u(1+|\log u|)^K$ and sum
$r(1+|\log r|)^K$ over dyadic $r\le4C_0$. Consequently, for
$E\subseteq E_\lambda$ with $0<|E|<\infty$ in the original coordinates,
\begin{equation}\label{endpt:rank}
 \lambda\le CDm[\log(2+D/m)]^K,\qquad m=|A||B|/|E|^2.
\end{equation}
In passing to general subindicators we use the approximation
described above. Fix $0<\lambda'<\lambda$ and write $T_n=T(f_n,g_n)$ for a subsequence converging almost everywhere to $T(f,g)$. For $E_n=E\cap\{|T_n|>\lambda'\}$ we have $\chi_{E_n}\to\chi_E$ almost everywhere, so $|E_n|\to|E|$. The approximating support bounds may be taken to be $|A|+\varepsilon_n$ and $|B|+\varepsilon_n$ with $\varepsilon_n\downarrow0$. Apply~\eqref{endpt:rank} at $\lambda'$ with these bounds and $E_n$ for all sufficiently large $n$. The resulting parameter tends to $m$. First let $n\to\infty$ and then $\lambda'\uparrow\lambda$.

\subsection{Decreasing rearrangements and conjugate exponents}
For $t>0$ write
\[
 f^*(t)=\inf\{a\ge0:|\{x:|f(x)|>a\}|\le t\}.
\]
We use disjoint pieces $f_j$ of $f$ corresponding to the ranks
$[2^j,2^{j+1})$, $j\in\Z$. Thus $|\{x:f_j(x)\ne0\}|\le2^j$ and
$|f_j|\le f^*(2^j)$. We use the analogous pieces $g_j$ for $g$. For simple functions this amounts to ordering
the level sets by decreasing modulus and cutting each set in
order of increasing spatial coordinate, which is possible since
Lebesgue measure has no atoms. The same construction for general
functions with finite distribution at positive levels cuts only the
countably many positive levels of positive measure. We can work
with simple functions of finite support measure and finite rank
ranges first. Write $u=1/p_1$, $v=1/p_2$ and
\begin{equation}\label{rankseq}
 a_j=2^{ju}f^*(2^j),\quad b_j=2^{jv}g^*(2^j),\qquad
 \|a\|_{\ell^{p_1}}\le 2\|f\|_{p_1},\quad
 \|b\|_{\ell^{p_2}}\le 2\|g\|_{p_2}.
\end{equation}
Integrate on $[2^{j-1},2^j)$ to obtain these inequalities.

When $u+v=1$ with $p_1=r$ and $p_2=r^\prime$, $1<r<\infty$, and $D\le3$, applying~\eqref{L1rank} to $f_j,g_k$
bounds the integral of the modulus by
\[
 C(1+|j-k|)^{K+1} 2^{-|j-k|\min(u,v)}a_j b_k .
\]
H\"older's inequality on each diagonal $j-k=d$ and summation in
$d$ yield
\begin{equation}\label{sepone}
 \|T(f,g)\|_1\le C\max(r,r')^{K+2}\|f\|_r\|g\|_{r'},
 \qquad 1<r<\infty,\quad D\le3.
\end{equation}
Here $\min(u,v)=1/\max(r,r')$ and we used
$\sum_{n\ge0}(1+n)^k2^{-n\theta}\le C_k\theta^{-k-1}$
for $0<\theta\le1$, by comparison with the corresponding integral.
Only the conjugate estimate is needed before we turn to arbitrary
slopes.

\section{Localization at the scale of the input separation}\label{endpt:p:sec:model}

We now use the two-scale estimates with the \emph{test function} in
the long position. In this section the notation is
\[
 T_\beta=H_{1+\beta,1},\qquad 0<\beta<1,\qquad
 B=\beta^{-1},\qquad D_3(1+\beta,1)=1+2B.
\]
At integration scale $t$ the two inputs are evaluated at points
separated by about $\beta t$, whereas the output can be at distance
comparable to $t$. We use a representation that allows a spatial
cutoff at the smaller scale and preserves the exact relation among
the three points.

\subsection{The representation}
Choose the following three compactly supported
functions of Gevrey order $4/3$ in $(-10^{-8},10^{-8})$. Take
$\phi_1=\psi'$ with $\psi,\phi_2$ nonnegative and nonzero,
and $\phi_3$ equal to one on the set of numbers $-\beta u-w$
for $u\in\supp\psi$, $w\in\supp\phi_2$ and $0\le\beta\le1$.
This is possible by choosing the first two supports sufficiently small.
In particular
\begin{equation}\label{dens:vanish}
 |\check\phi_1(v)|\le C_N \min\{|v|,(1+|v|)^{-N}\}
 \qquad(N\ge1)
\end{equation}
since $\int\phi_1\,\rd \xi=0$. The zero at the origin will be used to
estimate the integral on each distant annulus.

For Schwartz functions set
\begin{equation}\label{endpt:p:pack}\begin{aligned}
 F_1(x,\eta,t)&=\int\widehat h(\xi)\phi_1(t\xi-t\eta)e^{2\pi i x\xi}\,\rd\xi,\\
 F_2(x,\eta,t)&=\int\widehat f(\xi)\phi_2(\beta t\xi-t\eta+1)e^{2\pi i x\xi}\,\rd\xi,\\
 F_3(x,\eta,t)&=\int\widehat g(\xi)\phi_3(\beta t\xi+(1+\beta)t\eta-1)e^{2\pi i x\xi}\,\rd\xi.
\end{aligned}\end{equation}
At a fixed truncation $0<\varepsilon<t<M<\infty$ integrate
$F_1F_2F_3$ against $m(x,t)\,\rd x\,\rd\eta\,\rd t$, where $m$ is a
bounded measurable cutoff function. Denote the resulting
form by $\Lambda_m(f,g,h)$, suppressing the truncation.
These integrals converge absolutely by rapid decay in frequency and
integration by parts for spatial decay.

For $m=1$ the integral in $x$ imposes $\xi_h+\xi_f+\xi_g=0$.
Set $\kappa=\xi_h-\beta\xi_f=-(1+\beta)\xi_f-\xi_g$. The change
$u=t(\xi_h-\eta)$ gives the multiplier
\[
 \int_\varepsilon^M m_\beta(t\kappa)\,\frac{\rd t}t,\qquad
 m_\beta(v)=\int\psi'(u)\phi_2(1+u-v)
                    \phi_3(-\beta u-1-u+v)\,\rd u.
\]
It uses a smooth function $m_\beta$ supported in $[.99,1.01]$
with uniformly bounded seminorms. By the choice of $\phi_3$ and
integration by parts,
\[
 \int_0^\infty m_\beta(v)\frac{\rd v}v
 =\iint\frac{\psi'(u)\phi_2(w)}{1+u-w}\,\rd u\,\rd w
 =\iint\frac{\psi(u)\phi_2(w)}{(1+u-w)^2}\,\rd u\,\rd w
 =c_*>0.
\]
Thus the multiplier tends to $c_*\chi_{\{\kappa>0\}}$, and with
the bilinear pairing
\begin{equation}\label{endpt:p:recover}
 \int_\R T_\beta(f,g)(x)h(x)\,\rd x
 = i\left(\frac2{c_*}\lim_{\varepsilon\downarrow0,\ M\uparrow\infty}
      \Lambda_1(f,g,h)-\int fgh\,\rd x\right).
\end{equation}
For Schwartz $f,g$ this convergence holds uniformly in $h$ in the
unit ball of $L^1$, by dominated convergence against
$|\widehat f(\xi_f)\widehat g(\xi_g)|$.

Write $X$ for the packet center. Insert the three convolution formulas in
\eqref{endpt:p:pack}, with arguments $X-tu_1,X-\beta t v,X-\beta t u$,
respectively. Fourier inversion in $\eta$ imposes $u_1=(1+\beta)u-v$ with
Jacobian $1/t$. Set
\[
 w=t(u-v),\quad z=X-\beta t u,\quad
 W_\beta(v,u)=\check\phi_1((1+\beta)u-v)\check\phi_2(v)\check\phi_3(u)
                    e^{2\pi i(u-v)}.
\]
For any cutoff function as above,
\begin{equation}\label{endpt:p:spatial}
 \Lambda_m(f,g,h)
 =\int_\varepsilon^M\iiint
 h(z-w) f(z+\beta w)g(z)\,
 W_\beta(v,u)m(z+\beta t u,t)\,
 \rd z\,\rd v\,\rd u\,\frac{\rd t}t .
\end{equation}
This is ordinary Fourier inversion at fixed $X,t$. The right hand
side is well defined for $L^3$ entries by H\"older's inequality in $z$
and the uniform Schwartz bounds for $W_\beta$. Its bound at this stage is
$C\|m\|_\infty\log(M/\varepsilon)\|f\|_3\|g\|_3\|h\|_3$.
For bounded $f,g$ the corresponding output is given pointwise by
the same integral without $h$, setting $z=x+w$. We distinguish estimates at a fixed truncation from estimates
for the limit superior as $\eps\downarrow0$ and $M\uparrow\infty$.

We shall also use the limit in~\eqref{endpt:p:recover} for
$L^3$ inputs. To see the required uniform bound, write the
truncated multiplier as
\[
 \int_0^\infty m_\beta(v)
 \big(\chi_{\{\kappa>v/M\}}-\chi_{\{\kappa>v/\eps\}}\big)
 \,\frac{\rd v}v .
\]
Each half-plane multiplier is obtained from the one at zero by
modulating the second input and undoing the modulation on the
output. Its $L^3\times L^3\to L^{3/2}$ norm is bounded by an
absolute constant by~\cite{grafakosli} and H\"older's inequality.
Also $\int |m_\beta(v)|\,\rd v/v\le C$. For inputs with smooth
compactly supported Fourier transforms the second half-plane is
eventually disjoint from the support and the first converges in
$L^{3/2}$ on the output by continuity of modulation in finite
Lebesgue norms, followed by dominated convergence in $v$.
Density and the uniform bound give convergence in $L^{3/2}$
for all $L^3$ inputs. We can therefore pass to a subsequence
converging almost everywhere whenever a pointwise limit is needed.

\subsection{An open set and the part over its interior}
Let $O$ be open of finite measure, $d(X)=\dist(X,O^c)$, and
\[
 R_t(X)=\chi_1\big(d(X)/(\beta t)\big),
\]
where $\chi_1$ is smooth, nonincreasing on $[0,\infty)$, one on
$[0,1]$ and zero on $[2,\infty)$. Suppose $|f|,|g|\le1$ and
\begin{equation}\label{mask:inputdens}
 \M |f|\le C a,\qquad \M |g|\le C b\quad\text{on } O^c
\end{equation}
with an absolute constant in each inequality. We use $R$ to
denote the cutoff function $(X,t)\mapsto R_t(X)$. In the interior, the
two input densities alone give the useful estimate
\begin{equation}\label{mask:inside}
 |\Lambda_{1-R}(f,g,h)|\le CB ab |O|,\qquad |h|\le\chi_{O^c}.
\end{equation}
We use the spatial integral for this estimate, which also makes
sense for such bounded tests.
If $O$ is empty there is nothing to prove. Use the maximal dyadic intervals $Q$
for which $\dist(Q,O^c)\ge10|Q|$. They cover $O$ up to endpoints and have
disjoint interiors. For $l=|Q|$, failure of the parent test gives
$\dist(Q,O^c)\le22l$. On $2Q$ the distance is between $9l$ and $25l$. In
particular the doubles have bounded overlap since intersecting doubles have
comparable lengths. Choose a smooth partition of unity $(\vartheta_Q)$ on $O$
with $0\le\vartheta_Q\le1$, supported in $2Q$, and $|\vartheta'_Q|\le C/l$. One
obtains it by normalizing smooth bumps equal to one on $Q$. A point of $O^c$
within $24l$ of the center of $Q$ and \eqref{mask:inputdens} give, for every dilation factor $r\ge1$,
\begin{equation}\label{endpt:p:dens}
 \int_{rQ} (|f|+|f|^2)\,\rd x\le C a r l,\qquad
 \int_{rQ} (|g|+|g|^2)\,\rd x\le C b r l .
\end{equation}
Insert $\vartheta_Q(X)$ into the integral with $1-R_t(X)$. For the positive
bound keep the restriction $\beta t<\dist(X,O^c)$, on which this cutoff function is
supported. Write
\[
 y=X-\beta t v,\qquad z=X-\beta t u,\qquad
 x=z-w=\frac{(1+\beta)z-y}{\beta}.
\]
At fixed $X,t$, $\rd v\,\rd u=(\beta t)^{-2}\,\rd y\,\rd z$,
and we have $t\le25l/\beta$ and $|X-x|\ge9l$ on the contributing
set. By decay of the three inverse Fourier transforms, integrating
in $X$ bounds the kernel in absolute value, with respect to
$\rd y\,\rd z\,\rd t/t$, by
\[
 \frac{C}{\beta t}(1+l/t)^{-4}
 \prod_{\zeta\in\{y,z\}}
 (1+\dist(\zeta,Q)/l)^{-4}.
\]
Indeed the long factor has argument $(X-x)/t$ and one can
reserve $(1+|X-z|/(\beta t))^{-2}$ to integrate in $X$.
By~\eqref{endpt:p:dens}, the integral of the $y$ weight against
$|f|$ is at most $Ca l\sum_{j\ge0}2^{-3j}$, by summing over
successive dyadic dilates of $Q$. The analogous integral for $g$
is at most $Cb l$. Thus integration in $y,z$ contributes at most
$Cab l^2$. Since $\int_0^\infty(1+l/t)^{-4}\,\rd t/t^2\le C/l$,
summing $CBab l$ over $Q$ proves~\eqref{mask:inside}.

\subsection{The exterior estimate}
Only the second short position will need a density bound. In the following
lemma the two short positions can be assigned in either order. The
symbols $f,g$ in the hypotheses on their sizes refer to the first
and second short position, respectively, and the formula for the
operator keeps the original order of the slopes.

\begin{lemma}\label{mask:exterior}
Let $0<a,b\le1$, $U>0$, and suppose the entries are bounded by one,
\[
 \|h\|_2^2\le U,\qquad \|f\|_2^2\le aU,\qquad
 \|g\|_2^2\le U,\qquad \M |g|\le C b\quad\text{on } O^c.
\]
For $m(X,t)=R_t(X)$ and some absolute positive integer $K$,
\begin{equation}\label{mask:outside}
 |\Lambda_m(f,g,h)|\le C U b\sqrt a\,[\log(2+1/(ab))]^K.
\end{equation}
With the same hypotheses on $f,g,h$, the bound also holds for $|\Lambda_m(g,f,h)|$, 
with the cutoff function and the slopes unchanged. In particular, under \eqref{mask:inputdens}, if
$\|f\|_2^2\le aU$, $\|g\|_2^2\le bU$, the factor $b\sqrt a$
can be replaced with $\min(a\sqrt b,b\sqrt a)$.
\end{lemma}

\begin{proof}
We will use the unweighted sizes and packing already proved in
Sections~\ref{endpt:sec:high21}--\ref{endpt:sec:forest}. In the
initial selection, the second short position will be bounded using
its density on the support of the cutoff function. Only in subsequent
selections will we need its ordinary low-pass tests.

\medskip
We discretize the variables $t$ and $\eta$.
Write $t=\theta s$, $1\le\theta<2$, with $s$ dyadic, and
$\eta=(n\sigma+\omega)/s$, $n\in\mathbb Z$, $0\le\omega<\sigma$,
where $\sigma>0$ is a small fixed mesh. Thus $\rd\eta\,\rd t=
\rd\omega\,\rd\theta$ on each such rectangle. For fixed
$(\theta,\omega)$ keep only those lengths in the truncation.
The three positions in the notation of \eqref{endpt:model} are now
$(h,f,g)$, and the three normalized centers, with $\gamma=\beta$, are
\[
 s(\zeta_{P,f},\zeta_{P,g},\zeta_{P,h})
 = (n\sigma+\omega,\ n\sigma+\omega-1/\theta,       n\sigma+\omega-1/((1+\beta)\theta)).
\]
Here the subscripts are the \emph{model} position names. The physical
frequencies are the centers divided by $1,\beta,-\beta/(1+\beta)$
respectively. In particular the center separations required in the
near/far splitting and in the packing lemmas hold. The first and
second differ by $1/(\theta s)$, and the first and third by at least
$1/(4s)$. The short kernels are at scale $\beta s$, with fixed
uniform Gevrey bounds after removal of the carriers.

For $\Lambda_m(g,f,h)$ keep $f$ in the first short position
and $g$ in the second. Now $f$ occurs in $F_3$ and $g$ in $F_2$
of~\eqref{endpt:p:pack}. Taking $\gamma=-\beta/(1+\beta)$ gives
the normalized frequencies
\[
 \gamma\xi_f=-\frac{\beta}{1+\beta}\xi_f,\qquad
 -\frac{\gamma}{1+\gamma}\xi_g=\beta\xi_g .
\]
Their centers are $\eta-1/((1+\beta)t)$ and $\eta-1/t$,
respectively. Since $t=\theta s$, the absolute offsets from
$\eta$ in units of $1/s$ lie between $1/4$ and $1$. This suffices for the annular and support
conditions used in the tree estimate. Also $\beta/2\le|\gamma|\le\beta$
and $1+\gamma\ge1/2$.

For the long factors, use the partition of unity
$\sum_{J:|J|=s}\rho((z-o_J)/s)=1$ from
Section~\ref{endpt:sec:model}. Set $X=(z-o_J)/s$,
$u=s(\xi-\eta)$ in the long factor, and expand
$\phi_1(\theta u)e^{2\pi i Xu}$ on a fixed small interval
$[-c,c]$ containing the support in its interior. The Fourier
coefficient of index $j$ is
\[
 L_j(X)=\frac1{2c}\int_{-c}^c
 \phi_1(\theta u)e^{2\pi i(X-j/(2c))u}\,\rd u .
\]
Reinsert a Gevrey cutoff $\chi_0(u)$ of order $4/3$, equal to one on the support and supported
inside $(-c,c)$. The resulting long coefficient and atom before
normalization are
\[
 c_{P,j}=\sqrt s\int\widehat h(\xi)\chi_0(u)
             e^{2\pi i(o_J/s+j/(2c))u}\,\rd\xi,
 \qquad
 a_{P,j}(z)=s^{-1/2}e^{2\pi i\eta z}\rho(X)L_j(X).
\]
Use sufficiently small $c,\sigma$ and Fourier support of $\rho$ to
meet the radii in Section~\ref{endpt:sec:high21}. These formulas
give exactly the Fourier series of the long factor times the
spatial cutoff. They do not expand either $m(z,\theta s)$ or the
short factors. The atom before normalization has the product of
Gevrey decays at $X$ and $X-j/(2c)$, while the coefficient packet has
Gevrey decay at its translated center. Weakening the decay of the
latter to order two about $J$ contributes at most $Ce^{C\sqrt{|j|}}$.
The atom has a gain $Ce^{-c_1|j|^{3/4}}$ after retaining a fixed
fraction of both spatial decays. The same holds for the scaled
derivatives, by Leibniz's rule. Hence the product can be written as
a summable scalar multiple of the standard packets with constants
independent of $j,\theta,\omega,\beta$ (order two and
$e^{-c_2\sqrt{\dist(z,J)/s}}$ suffice). The packing estimates require
only the weighted packet bounds and the frequency supports. The
near/far tree argument uses these weaker Gevrey bounds. We obtain
sums of
\begin{equation}\label{mask:model}
 |c_P|\left|\int a_P(z) m(z,\theta s_P)
                  (\Pi_P f)(z)(\Pi'_P g)(z)\,\rd z\right|.
\end{equation}
It suffices to bound the sum on an arbitrary finite collection.
Indeed for each fixed $s$ use $|c_P|\le C \|h\|_2$,
$\sum_{|J|=s}|a_{(J,n)}(z)|\le C s^{-1/2}$, and the fact
that the short projections at given $s,n$ are independent of $J$.
Cauchy--Schwarz in $n,z$ and bounded frequency overlap give an
absolute sum at most $Cs^{-1/2}\|h\|_2\|f\|_2\|g\|_2$. This
justifies the expansions and integration in $\theta,\omega$ for
Schwartz functions. For general entries as in the lemma the same
identity follows by approximation in $L^2\cap L^3$ at a fixed
truncation, using \eqref{endpt:p:spatial} for the other side.
The estimates below apply directly to the given entries, so no
density hypothesis is needed on the approximating functions.

\medskip
We use the density bound on $O^c$ to prove a pointwise estimate and a square function estimate.
Let $|q|\le1$ and $\mathcal M|q|\le C_{\rm dens}d_0$ on $O^c$, where $0<d_0\le1$ and $C_{\rm dens}$ is a fixed absolute constant independent of the frequency cutoff $C_0=40$. Let $q^0$ be any modulation of $q$.
Use $t_s=|\gamma|s$ and $D_x=(2\pi i)^{-1}\partial_x$.
The symbols $m_s$ in this paragraph refer to the short Fourier
multipliers, independently of the cutoff function. We use the uniform
Schwartz kernel bounds of these multipliers. For $d(z)\le C t_s$,
\begin{equation}\label{mask:pointwise}
 |m(t_sD_x)q^0(z)|\le C d_0
\end{equation}
by integration on annuli about a point of $O^c$ at distance
at most $C t_s$. The same pointwise bound holds for every frequency translate.
For a tree of top $T$ and filled ancestors $A_s$ as in Section~\ref{endpt:sec:variance}, take any collar parameter $L\ge1$. Uniformly in $L$ and $0<\beta<1$, the stronger estimate for
multipliers with symbol vanishing at zero is
\begin{equation}\label{mask:square}
 \sum_s\int_{A_s^{(L)}\cap\{d\le Ct_s\}}
 |m_s(t_sD_x)q^0|^2\,\rd z\le C L^Kd_0^2 |T|,
 \qquad m_s(0)=0 .
\end{equation}
Here we only need symbols in a fixed bounded smooth family
with common compact support, and may take the pointwise supremum
over the family inside the integral.

To prove this, take the disjoint Whitney intervals $Q$ of $O$ used
in the interior estimate. Subtract the mean of $q^0$ on each $Q$,
writing $q^0=q_0+\sum_Q b_Q$, where
$\|q_0\|_\infty\le C d_0$, $\int b_Q\,\rd x=0$ and
$\|b_Q\|_1\le C d_0|Q|$. These statements follow by the
maximal bound at a nearby point of $O^c$.
Use first the part of $q_0$ in a fixed sufficiently large
$(CL)$-dilate of $T$. The smooth square inequality in
Section~\ref{endpt:sec:whit} gives \eqref{mask:square} for it,
even with the indicated supremum. The other part contributes at
most $C d_0(t_s/(L|T|))^2$ pointwise on the collar, by kernel decay.

For $k=|Q|\le C't_s$, cancellation gives
\[
 |m_s(t_sD_x)b_Q(z)|\le C d_0(k/t_s)^2
          (1+\dist(z,Q)/t_s)^{-8}.
\]
For $k>C't_s$ and $d(z)\le Ct_s$, Lipschitz continuity of
$d$ and the Whitney condition imply $\dist(z,Q)\ge c k$,
provided $C'$ is large enough. Direct kernel decay then gives the upper bound
$C d_0(k/t_s)(1+\dist(z,Q)/t_s)^{-8}$.
Fix a sufficiently large absolute constant $C_1$ and write
$\mathcal Q_k=\{Q:|Q|=k,\ Q\subseteq C_1LT\}$ and
$G_k=\sum_{Q\in\mathcal Q_k}\chi_Q$.
Integrating the displayed bounds over the intervals in place of
their lengths, and summing annuli, gives on the cutoff region 
\[
 \sum_{Q\in\mathcal Q_k}|m_s(t_sD_x)b_Q(z)|
 \le C d_0\min(k/t_s,t_s/k)\mathcal M G_k(z).
\]
For example in the second case averaging on radii at least
$ck$ supplies a factor $(t_s/k)^7$ before weakening to $t_s/k$.
To check uniformity in the slope, choose an integer $j_0$ with $2^{j_0}\le|\gamma|<2^{j_0+1}$. For $k=2^i$ and $s=2^j$,
\[
 \min(k/t_s,t_s/k)\le 2\,2^{-|i-j-j_0|}.
\]
Each row and each column of this majorant has sum
$2\sum_{\ell\in\mathbb Z}2^{-|\ell|}=6$, independently of $j_0$.
Restricting the scales can only decrease these sums. Young's inequality on
the scale indices and the $L^2$ maximal inequality now apply,
since $\sum_k\|G_k\|_2^2\le C L|T|$.
For the other $Q$, if $k$ is greater than a sufficiently large
multiple of $L|T|$, the localized condition forces distance
$\ge c k$. Otherwise the choice of the large dilate gives
distance $\ge c L|T|$, with $k$ at most a constant times that
distance. Their disjointness consequently bounds the sum of the
direct kernel estimates by
\[
 Cd_0\int_{|v-z|\ge c L|T|}
           t_s^{-1}(1+|v-z|/t_s)^{-4}\,\rd v
 \le C d_0(s/|T|)^2 .
\]
This is square summable on the collar, completing the proof.
The same arguments with $C\beta s$ in place of $Ct_s$ and
various fixed multiples of the scale include all symbols needed
at $s,2s$ below.

\medskip
We now sum the terms in~\eqref{mask:model} over a single tree.
Fix a precision $N$. In applying Section~\ref{endpt:sec:forest},
the frequency cutoff parameter of Section~\ref{endpt:sec:whit}
at precision $H$ is $H^{50}$, whereas $B=\beta^{-1}$ here
depends only on the slopes. Thus the aperture and the radius
parameter at precision $H$ are
\[
 A(H)=1000(41+H^{50}),\qquad r(H)=H^4 .
\]
Use the sizes and low-pass quantities at $H=N$ unless another
precision is specified. Write $M_s(z)$
for $m(z,\theta s)$. For a tree with top interval $T$, we claim that this sum is at most
\begin{equation}\label{dens:tree}
 C N^K|T|\,S_F\,L_1 L_2,\qquad
 L_1=S_G+G_N+e^{-900N}.
\end{equation}
Here $S_F$ is the long size of $h$, $S_G$ the first short square
size, and $G_N,H_N$ the low-pass quantities of the first and second
short positions. We will use the following two choices,
\[
 \begin{array}{lll}
 N'=N,   & L_2=b, & b\ge e^{-100N},\\
 N'=N/2, & L_2=H_{N'}+e^{-900N'}, & \text{with no density requirement}.
 \end{array}
\]
The latter choice keeps the quantity at the preceding precision
while the aperture of the new tree may be larger.

On the far part use Cauchy--Schwarz inside the integral. For the
first choice the pointwise bound \eqref{mask:pointwise} on the
support of $M_s$, and $\|a_P D_J^{20}\|_2\le C$, give
\[
 \left|\int a_P M_s(\Pi_P f)(\Pi'_P g)\,\rd z\right|
       \le C b\, b_P ,
\]
where $b_P=\|D_J^{-20}\Pi_P f\|_2$. For the second choice the
individual low-pass bound at precision $N'$ in the far part of
\eqref{endpt:utree} gives the same estimate with
$C N^KL_2$ in place of $b$, since $|M_s|\le1$.
Sum using the two square sizes.

On the near part, as in the proof of \eqref{endpt:utree}, first
separate the tiles into boundedly many subcollections with at
most one tile per interval. This is possible since the near
aperture and mesh are fixed. Demodulate and decompose each
short symbol as its value at zero times a fixed low-pass cutoff,
plus a symbol vanishing at zero. Use the collar
$A_s^{(L)}$, $L=(N')^4$, formed from the intervals of the part
in question and their filled ancestors. On the portion of the
collar where $d(z)\le 16\beta s$, the following bounds hold in
position $i$ with constant $S_i^*=C N^KL_i$.
\begin{itemize}
\item For every interval $I$ of length $s$ meeting $A_s^{(L)}$,
the $L^2$ norm on $I\cap\{d\le16\beta s\}$ is at most
$S_i^*\sqrt{s}$.
\item For the short symbols vanishing at zero the sum
over $s$ of the squared $L^2$ norms on this region is at most
$(S_i^*)^2|T|$.
\item For low-pass symbols the $L^2$ norm of the pointwise supremum
over the indicated lengths and regions is at most $S_i^*\sqrt{|T|}$.
\end{itemize}
In the first position, and also in the second when $N'=N/2$, these are
\eqref{endpt:wl}, \eqref{endpt:wh} and \eqref{mask:localmax}.
The near condition uses $C_0=40$ at both precisions.
When $N'=N/2$, the estimates for the first short input are available on the larger
neighborhood with radius parameter $N^4$, while the second short input uses
$(N')^4$. Both therefore hold on the indicated common region. For the density
choice in the second position use \eqref{mask:pointwise} and
\eqref{mask:square}, observing that all the collars are contained
in a fixed $(CL)$-dilate of $T$.

The proof of \eqref{endpt:utree} for terms with at least one short
symbol vanishing at zero uses only absolute values and these first
two bounds. Indeed for two such symbols one uses the singleton long
bound and Cauchy--Schwarz in space and scale. For a single such
symbol the long atom is annular since both short symbols vanish
at zero whenever the long center is within $.01/s$ of the tree
frequency. Pair its coefficient by
Cauchy--Schwarz with the integral, using the local bound for the
low factor and the summed squares for the other. The restriction
to the support of $M_s$ is allowed in both applications. Outside
the collar the same atom tails as in \eqref{endpt:utree} contribute 
at most $Ce^{-c\sqrt L}|T|S_F$ by \eqref{endpt:var:edges}. For large $N$
this is dominated by \eqref{dens:tree} in both cases.

For the term with both fixed low-pass cutoffs absorb the two
bounded values at zero into $c_P$. The long atoms are annular.
Apply Lemma~\ref{endpt:lem:variance} with $t_s=|\gamma|s$,
$\Omega_s=\{d\le16\beta s\}$, $M_s(z)=R_{\theta s}(z)$
and collar parameter $L$. On intermediate scales introduced by
filling ancestors we use the same formula for $M_s$, even when
the corresponding coefficients are zero. Thus the truncation
introduces no jumps in the cutoff functions. In fact, for
$C_s=\{\theta\beta s\le d\le 4\theta\beta s\}$ we have
\[
 |M_{2s}-M_s|\le\chi_{C_s},\qquad
 |t_s\partial_z M_s|\le C\chi_{C_s}
\]
almost everywhere. If $d(z)>0$, the dyadic lengths satisfy
$s\in[d(z)/(4\theta\beta),d(z)/(\theta\beta)]$, so at most three
occur. For $d(z)=0$ none occur.
Thus~\eqref{var:mask} with $d_s=C\chi_{C_s}$ follows by taking
the supremum of the low factors on the indicated collars, using
the third bound above. For the factors at $2s$ we use
$A_s^{(L)}\subseteq A_{2s}^{(L)}$. The other two bounds are
exactly the restricted local and square estimates required in the
lemma. The long coefficients have sum of squares at most
$CS_F^2|T|$ since they are on the lacunary part. This gives
\eqref{dens:tree} also for the product of the low factors.
\medskip
Use the initial precision $N=C\log(2+1/(ab))$ with $C$ sufficiently
large, and the unweighted selection of Section~\ref{endpt:sec:forest}
with reference length $U$ and energy bounds $1,\sqrt a,1$ in the
order long, first short, second short. At each precision $H=2^jN$, $j\ge0$, the initial long size of a single bounded entry is at most $C H^K$, with aperture $A(H)$. Indeed
for the part on $3T$ sum the fixed-scale Bessel inequality, using
the bounded overlap of the annular frequency ranges across scales
up to a factor $C(1+\log(1+A))$ at aperture $A$. For the part off
$3T$ each coefficient is at most $C\sqrt s(s/|T|)^4$ by spatial
decay. Sum its square over at most $C(1+A)$ indices per interval and
at most $C|T|/s$ intervals per length.

At a height $\lambda$ of the first selection the total length of
the trees is at most $C N^KU\lambda^{-2}$ and on each tree
$S_F\le C \lambda$, $L_1\le C \lambda\sqrt a$. Indeed, $a,b\ge e^{-100N}$ and $\lambda\ge e^{-400N}/2$, so
\[
 e^{-900N}\le \tfrac12 e^{-450N}\le\lambda\sqrt a .
\]
Thus the additive term in $L_1$ is absorbed uniformly down to the
last height, and $b$ satisfies the lower bound for the first
choice of $L_2$. By \eqref{dens:tree} with $L_2=b$ the contribution 
of all the heights, of which there are at most $CN$, is bounded by $C N^KU\sqrt a\,b$. The
second short-position quantity is reduced in this selection even though its
bound was not needed for this summation. Thus the remainder
satisfies $H_N\le e^{-299N}$. On it use the doubled precisions
and the second choice in \eqref{dens:tree}. This gives exactly
the summation \eqref{endpt:tailpass}, since no cutoff function enters the
selection itself and the bound at the preceding precision suffices on the right
of \eqref{dens:tree}. Indeed, writing $N=C_*\log(2+1/(ab))$ with $C_*\ge1$ sufficiently large, we have
\[
 e^{-90N}\le e^{-N/C_*}=\frac{ab}{1+2ab}\le ab\le\sqrt a\,b .
\]
Thus the remainder is at most $U\sqrt a\,b$. Summing the scalar coefficients
in the discretization and integrating in $\theta,\omega$ proves
\eqref{mask:outside}.
\end{proof}

\section{The uniform weak \texorpdfstring{$L^1$}{L¹} estimate in Theorem~\ref{endpt:thm}}\label{sec:spread}

We prove~\eqref{weakone}. The estimate~\eqref{sepone} already
gives the stronger $L^1$ bound when $D_3(\alpha,\beta)\le3$.
Suppose $D_3(\alpha,\beta)>3$ and keep the notation of
Section~\ref{endpt:p:sec:model}. Both partial adjoints now have
separated input slopes. This makes it possible to use~\eqref{sepone}
when one of the inputs is bounded. The difficulty comes from pairs
of inputs which can both be large on a very small part of a Whitney
interval. We shall translate several copies of each pair inside a
slightly larger interval. The relation between their translations
is chosen so as to preserve the output point. This allows us to
estimate a sum of local pairings in a single application of a
separated adjoint. We must control the overlaps of the translated
sets and remove the terms involving different pairs. An integral
of the exponentials of the overlap counts will give the first
control, and orthogonality on the circle will remove the latter
terms.

\subsection{Comparison with transforms on Whitney intervals}

Let $1/r+1/s=1$, $1<r,s<\infty$. In this proof denote the
full exponent $K+2$ in~\eqref{sepone} by $K_0$, and put
$K_1=K_0+1$.
Let $O$ be open and use the cutoff functions $R_t$ associated with $O$.
Suppose $|O|\le1$, $|h|\le\chi_{E\setminus O}$ with $|E|\le1$,
and $f,g$ are bounded with bounded support and satisfy
\begin{equation}\label{spread:hyp}
 \M(|f|^r),\ \M(|g|^s)\le1\qquad\text{on } O^c .
\end{equation}
We will prove
\begin{equation}\label{signed}
 \limsup_{\eps\downarrow0,\ M\uparrow\infty}
       |\Lambda_{1-R}(f,g,h)|\le C \max(r,s)^{K_1+1} .
\end{equation}
Here $M$ in the limit denotes the upper cutoff. Take the Whitney
intervals and partition of unity used in~\eqref{mask:inside}.
For $l=|Q|$ and $a\ge1$ we have
$\int_{aQ}(|f|^r+|g|^s)\,\rd x\le Ca l$ by~\eqref{spread:hyp}.
Set $F_Q=f\chi_{6Q}$, $G_Q=g\vartheta_Q$. At each fixed truncation,
\begin{equation}\label{directQ}
 \left|\Lambda_{1-R}(f,g,h)
       -\sum_Q\Lambda_1(F_Q,G_Q,h)\right|\le C\sum_Q l .
\end{equation}
Indeed, in~\eqref{endpt:p:spatial} compare
$\vartheta_Q(X)(1-R_t(X))$ with
$\vartheta_Q(z)\chi_{6Q}(z+\beta w)$, where $X=z+\beta t u$.
For $\beta t\le25l$, if either $z$ or $X$ is in $2Q$, the two
input points belong to $C(1+|u|+|v|)Q$. The integral of their
absolute product in $z$ is at most $Cl(1+|u|+|v|)$ by
H\"older's inequality. This suffices for $l<\beta t\le25l$.
For $\beta t\le l$, $R_t$ vanishes on $2Q$. Replacing
$\vartheta_Q(X)$ by $\vartheta_Q(z)$ gains the factor
$C\beta t|u|/l$ in the error. Inserting the restriction to $6Q$
contributes only the tail $|u-v|\ge2l/(\beta t)$. Both estimates are
integrable against $|W_\beta|\,\rd u\,\rd v\,\rd t/t$, with
total error at most $Cl$.

For $\beta t>25l$ only the second term remains. Both input points
are now in $6Q$, so the integral in $z$ is at most $Cl$ and
$|u-v|\le4l/(\beta t)$. Integration in this strip against the
rapidly decreasing kernel gives a factor $Cl/(\beta t)$.
This proves~\eqref{directQ}. For the localized full terms one
also has $t|u-v|=|x-z|\ge9l$ on the contributing set.
Consequently the part $t<l$ is bounded by $Cl$ by kernel decay.
Together these estimates give the summable majorant
$Cl(1+\log B)$ at each fixed $\beta$ for passage to the limit.
The dependence on $B$ in this majorant is used only for convergence.

Since $h$ vanishes on $O$, the product correction for each $Q$
in~\eqref{endpt:p:recover} is zero. It suffices to bound the sum
of the forms
\begin{equation}\label{translatedform}
 \mathcal L(F_Q,G_Q)=
 \iint h(x) F_Q((1+\beta)z-\beta x)G_Q(z)
                           \frac{\rd z\,\rd x}{z-x}.
\end{equation}
This form is $-\pi$ times the pairing with $T_\beta$, by the
substitution $z=x-t$. The integral is nonsingular here. The identity
for the indicated bounded functions follows by smooth approximation
in $L^3$ preserving positive separation between the support of the
second entry and that of $h$. On the bounded input supports the
kernel is then bounded, so the integral converges as well, by
H\"older in $z$ and approximation of the test in $L^1$.

\subsection{Translating the two inputs}

Work with a finite collection of $Q$. Suppose that on each $Q$
the two entries in~\eqref{translatedform} are subindicators on $6Q,2Q$,
in the original order of the positions. Write $U_Q,V_Q$ for them in
order of decreasing support bounds $a_Ql,b_Ql$, where
$0<b_Q\le a_Q\le8$. Keep this ordering the same for all $Q$,
and assume $b_Q/a_Q=\rho$ is independent of $Q$.
We use $\mathcal L$ in that order, permuting its arguments back
when necessary. We claim that for $|\omega_Q|\le1$,
\begin{equation}\label{spread}
 \left|\sum_Q\frac{\omega_Q}{a_Q}\mathcal L(U_Q,V_Q)\right|
 \le C\rho [1+\log(1/\rho)]^{K_1}.
\end{equation}

Take $n_Q=\lceil 1/a_Q\rceil$, so $1\le n_Qa_Q\le9$.
For $d\in[-l/8,l/8]$ translate the original second entry by
$d$ and the original first entry by $(1+\beta)d$, where the
translate by $d$ sends $u(z)$ to $u(z-d)$. Both translated
supports lie in $7Q\subset O$. On replacing $z$ by $z+d$ in
\eqref{translatedform}, the input changes cancel. The kernel changes
by at most $Cl/|x-o_Q|^2$. At fixed $x$, the integral in $z$ of
the absolute product is at most $b_Ql$ in either order since
$1+\beta\ge1$. Thus each translation changes the form by at most
$Cb_Ql$.

We choose $n_Q$ translations in succession. Let $U,V$ now denote
the two counts of translated supports already covering a spatial
point in $7Q$. Starting with zero counts, consider the integral
\[
 I(U,V)=\int_{7Q}\big(e^U+\rho^{-1}(e^V-1)\big)\,\rd x.
\]
At a fixed point, the average of the next support indicator over
$[-l/8,l/8]$ is at most $4a_Q$ or $4b_Q$, respectively, by change
of variables. Since $e^{u+1}-e^u=(e-1)e^u$, the average increase
of the integral is at most
\[
 C a_Q\int_{7Q}(e^U+e^V)\,\rd x\le C a_Q I(U,V).
\]
Choose a translation giving at most this increase. Iteration gives
\[
 I(U,V)\le 7l(1+Ca_Q)^{n_Q}\le Cl.
\]

In particular the integrals of $e^U-1$ and $e^V-1$ are at most
$Cl$ and $C\rho l$, respectively.

Assign distinct integers $m_{Q,j}$ to all the translated pairs.
With $U_{Q,j},V_{Q,j}$ denoting these entries, set, for $0\le t\le1$,
\[
 U_t=\sum_{Q,j} e^{2\pi i m_{Q,j}t} U_{Q,j},\qquad
 V_t=\sum_{Q,j}\frac{\omega_Q e^{-2\pi i m_{Q,j}t}}{n_Qa_Q}V_{Q,j}.
\]
Integration of the bilinear pairing in $t$ leaves only the
matching pairs by orthogonality. The accumulated translation error
is at most $C\rho\sum_Q l$. The intervals $7Q$ have bounded
overlap, say at most $A$, since at points of $7Q$ the distance
to $O^c$ lies between $6l$ and $27l$. Convexity, padding the
counts by zeros to $A$ terms, gives
\[
 \int_\R(e^{|U_t|/A}-1)\,\rd x\le C,\qquad
 \int_\R(e^{|V_t|/A}-1)\,\rd x\le C\rho .
\]
This holds for every $t$, since $n_Qa_Q\ge1$.

Set $L_\rho=1+\log(1/\rho)$, $s_0=1+1/L_\rho$.
The two inequalities give
\[
 \|V_t\|_{s_0}\le C\rho^{1/s_0}\le Ce\rho,\qquad
 \|V_t\|_3\le C,\qquad
 \|U_t\chi_{\{|U_t|>C_1L_\rho\}}\|_3\le C\rho .
\]
For the first two bounds use $x^q\le C_A(e^{x/A}-1)$ for $x\ge0$, uniformly for $1\le q\le3$, and
$\rho^{1/s_0-1}=\exp((L_\rho-1)/(L_\rho+1))\le e$.
For the last bound use $x^3\le C e^{-C_1L_\rho/(2A)}
(e^{x/A}-1)$ for $x>C_1L_\rho$ and take $C_1\ge6A$.
The part of $U_t$ below this threshold can be used as test in
a separated adjoint. By~\eqref{sepone} with inputs $V_t,h$ at
$s_0,s_0'$ its contribution is at most
\[
 C\rho L_\rho\max(s_0,s_0')^{K_0}
 \le C\rho L_\rho^{K_1},
\]
since $s_0'=1+L_\rho\ge s_0$ and $\|h\|_{s_0'}\le1$.
For the other part use the uniform trilinear $L^3$ estimate
of~\cite{grafakosli}. This proves~\eqref{spread}.

\subsection{Summing the pairs}
Use local decreasing rearrangements with respect to $\rd x/l$
on $6Q$, extending $G_Q$ by zero from $2Q$ to $6Q$. Denote these
rearrangements by $F_Q^*,G_Q^*$ and extend them by zero for
ranks at least six. For $j\le3$ use the rank interval
$[2^{j-1},2^j)$ with height bounds $A_{Q,j}=F_Q^*(2^{j-1})$
and $B_{Q,j}=G_Q^*(2^{j-1})$. Since
\[
 2^j A_{Q,j}^r\le4\int_{2^{j-2}}^{2^{j-1}}F_Q^*(t)^r\,\rd t
\]
and the same estimate holds for $G_Q^*$ with exponent $s$,
\eqref{spread:hyp} gives
\[
 \sum_j 2^j A_{Q,j}^r+\sum_j 2^j B_{Q,j}^s\le C .
\]
For $d\ge0$ consider the diagonal with indices $j,j-d$ and
set $\rho=2^{-d}$. By H\"older's inequality,
\[
 \sum_j 2^j A_{Q,j} B_{Q,j-d}\le C\rho^{-1/s}.
\]
Divide each nonzero piece by its height. In a finite range choose,
on each $Q$, a pair of these normalized pieces maximizing
$2^{-j}|\mathcal L(U_{Q,j},V_{Q,j-d})|$ on the diagonal, omitting
empty choices. The sum of the absolute contributions on $Q$ is
at most this maximum times $C\rho^{-1/s}$. Apply~\eqref{spread}
to the maximizing pairs with $a_Q=2^j$ and phases making the
summands nonnegative. Since $\rho^{-1/s}\rho=2^{-d/r}$, the sum over $Q$ is at most
$C(1+d)^{K_1}2^{-d/r}$. The reverse order with $d>0$ gives
$C(1+d)^{K_1}2^{-d/s}$. Summing the two geometric series with
polynomial factors gives at most $C\max(r,s)^{K_1+1}$.
For fixed $Q$ the two partial sums of ranks are bounded in modulus by $|F_Q|$ and $|G_Q|$, respectively. On the support of the integrand $|z-x|\ge9l$, so the integrable majorant
$\|F_Q\|_\infty |G_Q(z)h(x)|/(9l)$ justifies exhaustion of the ranks in~\eqref{translatedform}. Exhausting the Whitney intervals proves
\eqref{signed} by~\eqref{directQ} and the preceding limit argument.

\subsection{Proof of the uniform weak estimate}
We now deduce~\eqref{weakone} for $D_3(\alpha,\beta)>3$. Take bounded inputs of
bounded support with norms one in $L^r,L^s$. By dilation and
renormalization we may test on an arbitrary measurable set $E$
of measure one. We seek a subset of measure at least $1/2$ on
which the integral of the modulus is at most $C\max(r,s)^{K_3}$.
Here $K_2$ denotes the exponent in~\eqref{mask:outside} and
$K_3=1+\max(K_1,K_2)$.
For the contribution with $|f|\le1$, pair with any $|h|\le\chi_E$
and use~\eqref{sepone} in the first adjoint on $g,h$. For the
remaining contribution with $|g|\le1$ use the other adjoint.
These two bounds hold on all of $E$.

Denote the remaining inputs again by $f,g$ and take
$O=\{\M(|f|^r+|g|^s)>C_0\}$ with $C_0$ so large that $|O|\le1/2$.
For $|h|\le\chi_{E\setminus O}$, apply~\eqref{signed} to $C_0^{-1/r}f$ and $C_0^{-1/s}g$.
Restoring the two factors costs only $C_0$, since $1/r+1/s=1$. The product contributes at most
one by H\"older's inequality. On the exterior write
\[
 f=\sum_{j\ge0}2^{(j+1)/r}F_j,\qquad
 F_j=2^{-(j+1)/r}f\chi_{\{2^j<|f|^r\le2^{j+1}\}},
\]
and similarly use $G_k$ for $g$ with exponent $s$.
We have $|F_j|\le1$, $\|F_j\|_2^2\le2^{-j}$ and
$\M|F_j|\le C_0 2^{-j}$ off $O$, with corresponding bounds
for $G_k$. Lemma~\ref{mask:exterior} with $U=1$ gives for $j\le k$
an upper bound for the contribution of the pair, including its
coefficients, of
\[
 C(1+j+k)^{K_2}2^{j/r+k/s-j/2-k}
 = C(1+j+k)^{K_2}2^{-j/2-(k-j)/r}.
\]
For $j>k$ the exponent becomes $-k/2-(j-k)/s$.
For $j\le k$ put $d=k-j$. Since $1+2j+d\le(1+2j)(1+d)$,
the sum in this range is bounded by
\[
 C\sum_{j\ge0}(1+2j)^{K_2}2^{-j/2}
   \sum_{d\ge0}(1+d)^{K_2}2^{-d/r}
 \le C r^{K_2+1}.
\]
The range $j>k$ contributes at most $Cs^{K_2+1}$. These estimates for $\Lambda_R$ hold at every truncation.
For the interior term we use only the limit superior in~\eqref{signed}.
Keeping $h$ fixed, we obtain
\[
 \limsup_{\eps\downarrow0,\ M\uparrow\infty}
 |\Lambda_1(f,g,h)|
 \le C\big(\max(r,s)^{K_1+1}+\max(r,s)^{K_2+1}\big)
 \le C\max(r,s)^{K_3}.
\]
By~\eqref{endpt:p:recover} and the product estimate this bounds
the pairing with the full transform up to an absolute factor.
Adding back the two contributions estimated on all of $E$ and
taking the conjugate phase of the full output on $E\setminus O$
gives the desired integral bound.

For a subset of measure $0<m<\infty$ of a strict level set,
use the functions $m^{1/r}f(m\,\cdot)$ and $m^{1/s}g(m\,\cdot)$.
The threshold becomes $m\lambda$. The integral on the retained subset is at least $m\lambda/2$,
so $m\lambda\le C\max(r,s)^{K_3}$. Exhaustion proves~\eqref{weakone}. To pass to general inputs, approximate each input in its norm
by bounded functions of bounded support. Bilinearity and
\eqref{weakone} applied to the two terms in a difference show
that the outputs are locally Cauchy in measure. They have a
unique limit in measure on each bounded interval, independent of
the approximations. A subsequence converges almost everywhere,
so the estimate passes to the limit by Fatou's lemma. For each
fixed pair of slopes the strong extension constructed below
gives the same limit. This proves Theorem~\ref{endpt:thm} at
$p=1$. The case $p<1$ will follow in Section~\ref{sec:levels}.

\section{Distribution functions and proofs of Theorems~\ref{endpt:thm} and~\ref{th:dist}}\label{sec:levels}

We prove Theorem~\ref{th:dist}, deduce the upper bound
in~\eqref{mainquasi} and then use it to complete the proof of
Theorem~\ref{endpt:thm}.

Let $T=H_{\alpha,\beta}$ and $D=D_3(\alpha,\beta)$.
We first improve the
logarithm in~\eqref{endpt:rank}. This will allow us to integrate
the rearrangement of the output beyond rank $D$ when the larger
input support has measure one. Up to that rank we shall use the
estimates at conjugate exponents.

\subsection{Proof of Theorem~\ref*{th:dist}}

Under the hypotheses of Theorem~\ref{th:dist}, take a subset $E$
of $E_\lambda$ of finite positive measure and set
$m=|A||B|/|E|^2$. By~\eqref{weakone} at $(2,2)$ and the strong
estimate of~\cite{grafakosli} at $(3,3)$,
\begin{equation}\label{simplelev}
 \lambda\le C\min(\sqrt m,m^{1/3}).
\end{equation}
For $D>3$ and $0<m\le1$ we claim
\begin{equation}\label{rankrefine}
 \lambda\le C\big(Dm+m^{3/4}[\log(2+1/m)]^K\big).
\end{equation}
Dilate so that $|E|=1$ and denote the rescaled input sets in
order of decreasing measure by $A_1,A_2$, with $a=|A_1|$,
$b=|A_2|$. Thus $m=ab$. If $a\ge1$, use the corresponding input
as test in~\eqref{adjoint}, taking the conjugate phase of the
output on $E$ as one of the new inputs. Since this adjoint has
separated slopes, \eqref{L1rank} bounds the pairing by
$Cb(1+\log(1/b))^{K+1}\le Cb^{3/4}\le Cm^{3/4}$.

If $a,b\le1$, choose an absolute $C_0$ so large that
\[
 O=\{\M(\chi_{A_1}/a+\chi_{A_2}/b)>C_0\},
 \qquad |O|\le1/2.
\]
Use the conjugate phase on $E\setminus O$ as test in
\eqref{endpt:p:recover}, in the slope normalization of
Section~\ref{endpt:p:sec:model}. The product term is bounded
by $Cm$ by differentiation off $O$. At each truncation the
interior term contributes at most $CDab|O|$ by~\eqref{mask:inside},
since the parameter $B$ there equals $(D-1)/2$. For the exterior
term use Lemma~\ref{mask:exterior} with $U=1$, assigning the
smaller support to the position requiring a density bound. This
gives $Cb\sqrt a\,[\log(2+1/m)]^K$. Since $b\sqrt a\le m^{3/4}$
and $|E\setminus O|\ge1/2$, passage to the limit proves
\eqref{rankrefine}.

We can now show that for all $D\ge1$ and $m>0$,
\begin{equation}\label{ranklog}
 \lambda\le CDm\left[1+\log_+\left(\frac1{D^2m}\right)\right]^K .
\end{equation}
For $D\le3$ this follows from~\eqref{endpt:rank}, and for $m\ge1$
from~\eqref{simplelev}. For $D>3$ and $m\le D^{-3}$, set
$Y=1/(D^2m)$. Then $Y\ge D$, so $D/m=D^3Y\le Y^4$ and
\eqref{endpt:rank} still suffices. For $D^{-3}<m<1$, the ratio
of the second term inside the parentheses in~\eqref{rankrefine}
to the first is at most $CD^{-1/4}[\log(2+D)]^K$, which is
bounded.

To express~\eqref{ranklog} in terms of $\lambda$, set
$X=\lambda/(Dm)$. If $X\ge1$, then $1/(D^2m)=X/(D\lambda)$,
and consequently
\[
 X\le C\left[\log\left(2+\frac1{D\lambda}\right)\right]^K
       +C(\log X)^K.
\]
The last term is at most $X/2$ for all sufficiently large $X$.
Thus $X\le C[\log(2+1/(D\lambda))]^K$ in every case. Taking
square roots gives the first bound in~\eqref{endpt:endpoint} with logarithmic exponent $K/2$. We can take $M=\lceil K/2\rceil$ after adjusting the absolute constant, since $\log(2+1/(D\lambda))\ge\log 2$. The other two bounds follow from~\eqref{simplelev}. Exhausting $E_\lambda$ proves~\eqref{endpt:endpoint}.

In fact, for some absolute integer $N$ we have
\begin{equation}\label{nological}
 \lambda\ge D^{-3}[\log(2+D)]^N
 \quad\Longrightarrow\quad \lambda\le CDm .
\end{equation}
For bounded $D$ the threshold gives $\lambda\ge c>0$.
Thus~\eqref{simplelev} yields
$\lambda\le C^2m/\lambda\le C^2m/c$, which suffices since $D\ge1$. For large $D$ we need only consider
$m<1$. Set $L_D=\log(2+D)$ and $m_0=D^{-4}L_D^{4K}$, with $K$
as in~\eqref{rankrefine}. If $m\ge m_0$, then $1/m\le D^4$ and
\[
 \frac{m^{3/4}[\log(2+1/m)]^K}{Dm}
 \le \frac{(4L_D)^K}{D\,m_0^{1/4}}=4^K.
\]
This is an absolute bound since $K$ is fixed. If $m=m_0 t$, $0<t<1$, then
\[
 m^{3/4}[\log(2+1/m)]^K
 \le C m_0^{3/4} L_D^K t^{3/4}(1+|\log t|)^K
 \le C D^{-3} L_D^{4K}.
\]
Also $Dm<Dm_0=D^{-3}L_D^{4K}$. Thus~\eqref{rankrefine} gives $\lambda\le C_1D^{-3}L_D^{4K}$ in this case. With $N=4K+4$, the hypothesis of~\eqref{nological} excludes this case as soon as $L_D^4>C_1$.
Since $L_D^N\le D$ for sufficiently large $D$, the same conclusion
holds for $\lambda\ge D^{-2}$, again using~\eqref{simplelev} for
bounded $D$. This completes the proof of Theorem~\ref{th:dist}.

\subsection{Integration over the output ranks}

By dilation and interchange of the two inputs and their slopes,
suppose $|A|=1$ and $|B|=b\le1$, $b>0$. Set
$L=1+\log(1/b)$ and $F=T(f,g)$. In the next three estimates
take $K$ to be the largest of the logarithmic exponents in
\eqref{L1rank} and~\eqref{ranklog} and the polynomial degree
in~\eqref{weakone}. This common choice is valid since $L\ge1$.
We have
\begin{align}
 \int_0^1 F^*(t)\,\rd t &\le C b L^K,\label{firstrank}\\
 F^*(t)&\le C b L^K/t,\qquad 1\le t\le D,\label{middlerank}\\
 F^*(t)&\le C D b t^{-2}[L+\log(t/D)]^K,\qquad t\ge D.
 \label{largerank}
\end{align}
Indeed, the integral in~\eqref{firstrank} is the supremum of
$\int_E|F|\,\rd x$ over $|E|=1$, by taking the largest values first
and cutting a level set if necessary. For $D\le3$ apply
\eqref{L1rank} directly. For $D>3$ apply it in the first
adjoint to $g$ and the conjugate phase on $E$, with $f$ as test.
For~\eqref{middlerank} use~\eqref{weakone} with
$r=2+\log(1/b)$. Then $\max(r,r')\le 2L$ and
$\|f\|_r\|g\|_{r'}\le b^{1-1/r}\le e b$.
Finally, for $0<\lambda<F^*(t)$ we can take $|E|=t$
in~\eqref{ranklog}, so $m=b/t^2$. Increasing $\lambda$ to
$F^*(t)$ gives~\eqref{largerank}.

Take $1/2<p\le1$ and let $u=1/p_1$, $v=1/p_2$,
$u+v=1/p$. By concavity,
$\int_0^1 F^*(t)^p\,\rd t\le(Cb L^K)^p$. The next integral,
over $[1,D]$, is at most $(Cb L^K)^p(\Phi_p(D)-1)$.
For the last one set $t=D e^x$. This gives
\[
 \int_D^\infty F^*(t)^p\,\rd t
 \le C b^p D^{1-p}\int_0^\infty e^{-(2p-1)x}(L+x)^{Kp}\,\rd x
 \le C (bL^K)^p\Phi_p(D)\max(p_1',p_2')^{K+1}.
\]
Indeed, $D^{1-p}\le\Phi_p(D)$ and
\[
 2p-1=p(1/p_1'+1/p_2')\ge 2p/\max(p_1',p_2').
\]
Since $L\ge1$ and $0<2p-1\le1$, the substitution $y=(2p-1)x$
bounds the integral in $x$ by
\[
 L^{Kp}(2p-1)^{-K-1}\int_0^\infty e^{-y}(1+y)^K\,\rd y.
\]
Consequently
\begin{equation}\label{substrong}
 \|T(f,g)\|_p\le C\max(p_1',p_2')^M b L^K \Phi_p(D)^{1/p},
\end{equation}
where we may take $M=2(K+1)$ since $1/p\le2$. The middle ranks thus account for the full
integral in~\eqref{Phi}.

\subsection{The upper bound in Theorem~\ref{main} for \texorpdfstring{$1/2<p\le1$}{1/2 < p ≤ 1}}

We finish the proof of the upper estimate in~\eqref{mainquasi}
by summing over the input ranks. For general inputs use the pieces and sequences of~\eqref{rankseq}.
If $j\ge k$, normalize the heights of $f_j,g_k$ and dilate by
$2^j$. The support bounds become $1$ and $2^{k-j}$.
By~\eqref{substrong}, the factor multiplying $a_j b_k$ apart
from $C\max(p_1',p_2')^M(1+j-k)^K\Phi_p(D)^{1/p}$ is
\[
 2^{j/p}2^{k-j}2^{-ju-kv}=2^{-(j-k)(1-v)}.
\]
For $k>j$ the corresponding factor is $2^{-(k-j)(1-u)}$.
Both are at most $2^{-|j-k|/\max(p_1',p_2')}$. By subadditivity of the
$p$th power, it suffices to sum the $p$th powers of the bounds.
On each diagonal $j-k=d$, H\"older's inequality gives
\[
 \sum_k a_{k+d}^p b_k^p
 \le\|a\|_{\ell^{p_1}}^p\|b\|_{\ell^{p_2}}^p.
\]
The remaining series in $d$ is at most
$\sum_{d\in\Z}(1+|d|)^K 2^{-|d|/(2\max(p_1',p_2'))}\le C\max(p_1',p_2')^{K+1}$.
Taking the $p$th root adds at most $2(K+1)$ to the degree
in~\eqref{substrong}. Thus $M=4(K+1)$ suffices for the upper
bound in~\eqref{mainquasi}. The estimates apply first to finite
rank ranges, then to the full functions by the approximation of
Section~\ref{sec:global}. In particular,
\begin{equation}\label{sepstrong}
 \bm{C}_{\alpha,\beta}(p_1,p_2)\le C\max(p_1',p_2')^M,\qquad
 D\le3,\quad 1/2<p\le1 .
\end{equation}

\subsection{Completion of the proof of Theorem~\ref*{endpt:thm}}

The factor $\Phi_p(D)^{1/p}$ can be too large for the weak
estimate when $p$ is close to one. We apply the strong estimate
only to the large values of both inputs, at an exponent bounded
away from one.

Normalize both input norms to one. Let $E$ be a subset of a
strict level set at $\lambda$ with $0<|E|<\infty$, and put
$\ell=|E|/D$. The inputs $\ell^u f(\ell\,\cdot)$ and
$\ell^v g(\ell\,\cdot)$ still have norm one. Their output is
$\ell^{1/p}T(f,g)(\ell\,\cdot)$, so the new level and set are
\[
 \lambda_\ell=\ell^{1/p}\lambda,\qquad
 E_\ell=\{x:\ell x\in E\},\qquad |E_\ell|=D .
\]
It suffices to show that $\lambda_\ell\le C\max(p_1',p_2')^M/D$.

In these coordinates split $f=f_0+f_1$, where
$f_0=f\chi_{\{|f|\le1\}}$, and split $g$ in the same way.
For $T(f_0,g)$ we have $\|f_0\|_{p_2'}\le1$, since $p_2'\ge p_1$.
Also $p_2\le p_1'$, so $\max(p_2,p_2')\le \max(p_1',p_2')$. By~\eqref{weakone}
this term is at most $C\max(p_1',p_2')^M/D$ in modulus off a set of measure at
most $D/4$. The same holds for $T(f_1,g_0)$ with the roles reversed.

For $T(f_1,g_1)$ take
\[
 \frac1{s_i}=\frac{1+1/p_i}{2},\qquad
 \frac1s=\frac1{s_1}+\frac1{s_2}=1+\frac1{2p}.
\]
Then $1<s_i<p_i$, so both large parts have norms at most one
in their respective $L^{s_i}$ spaces. Moreover $\max_i s_i'=2\max(p_1',p_2')$
and $1/2<s\le2/3$, whence $\Phi_s(D)\le3D^{1-s}$.
By the upper estimate in~\eqref{mainquasi},
$\|T(f_1,g_1)\|_s\le C\max(p_1',p_2')^M D^{1/s-1}$. Off a third set of measure
at most $D/4$ this gives a bound of $C\max(p_1',p_2')^M/D$, by Chebyshev's
inequality and $4^{1/s}\le16$.

The three exceptional sets have union of measure at most $3D/4$.
On the remaining subset of $E_\ell$, of measure at least $D/4$,
the triangle inequality gives the asserted bound for $\lambda_\ell$.
Since $\lambda |E|^{1/p}=\lambda_\ell D^{1/p}$, we obtain
$\lambda |E|^{1/p}\le C\max(p_1',p_2')^M D^{1/p-1}$. This argument applies
directly to simple functions of finite support measure. Exhaustion
of the level set and almost everywhere convergence along a
subsequence using the strong estimate give~\eqref{weakall} for
all inputs. This completes the proof of Theorem~\ref{endpt:thm}.

\addtocontents{toc}{\protect\setcounter{tocdepth}{1}}
\section{The upper bound of Theorem~\ref*{main} in the Banach range}\label{sec:ban}

We use partial adjoints to prove the upper estimate
in~\eqref{mainbanach}, including the cases of an infinite input.
Suppose $1\le p<\infty$ and set $(q_1,q_2,q_3)=(p_1,p_2,p')$, so
that $\max(p,p_1',p_2')=\max_i q_i'$. Choose $i$ for which $D_i(\alpha,\beta)$ is largest.
We will prove
\begin{equation}\label{banach:pre}
 \bm{C}_{\alpha,\beta}(p_1,p_2)
 \le C \max(p,p_1',p_2')^M\min\{1+\log D_i(\alpha,\beta),q_i\}.
\end{equation}
This suffices for the upper estimate in~\eqref{mainbanach}.
Indeed, $\Phi_{q_i'}(D_i(\alpha,\beta))$ is one of the three summands of
$S_{p_1,p_2}(\alpha,\beta)$.
For $1<q<\infty$,
\[
 \Phi_{q'}(D)=1+(q-1)\big(1-e^{-\log D/(q-1)}\big).
\]
Since $(1-e^{-1})\min(x,1)\le1-e^{-x}\le\min(x,1)$ for $x\ge0$,
this quantity is between $(1-e^{-1})\min(1+\log D,q)$ and
$\min(1+\log D,q)$. For $q=\infty$ the assertion follows from
$\Phi_1(D)=1+\log D$.

By~\eqref{adjoint} write the form with position $i$ as output,
denoting the transform in this ordering by $T$ and the three
entries by $f,g,h$. Let $u,v,w$ be their reciprocal exponents,
in that order. Thus $u+v+w=1$ and $w=1/q_i$. With either $f$ or
$g$ as output the slope ratio is at most three. We can therefore
use~\eqref{L1rank} whenever one of these two functions is treated
as a bounded test. If $w=0$, the upper bound in~\eqref{mainquasi}
at $p=1$ in the new ordering gives~\eqref{banach:pre}.

Let $w>0$. We first consider simple functions of finite support
measure. Use the ranks of~\eqref{rankseq}, with the present
$u,v$, and set $c_l=2^{lw}h^*(2^l)$. We allow $1/0=\infty$
in sequence norms. The estimate in~\eqref{rankseq} holds also
with that convention. In the full sum over the input ranks
$j,k$ group together the terms $j\ge k$ by writing
\[
 F_k=\sum_{j\ge k}f_j,\qquad H_k=T(F_k,g_k).
\]
The important fact is that $|F_k|\le2^{-ku}a_k$ regardless of
the number of ranks in the sum. We work first with finite ranges,
using the heights of the original functions as bounds.
The remaining terms $j<k$ will be grouped in the opposite order,
with a strict inequality in the definition of the sum.

For any test supported on a set of measure $2^l$ and bounded by one,
use $F_k$ as the test in the corresponding partial adjoint.
By~\eqref{L1rank} the resulting bound, applied to the conjugate
phase of $H_k$ on such a set and then taking the supremum over
the sets, gives
\[
 \int_0^{2^l} H_k^*(t)\,\rd t
 \le C 2^{-k(u+v)} a_k b_k\, 2^{\min(k,l)}(1+|k-l|)^K.
\]
Here and below we enlarge the absolute exponent $K$ to include
the additional logarithmic power in~\eqref{L1rank}. By the
Hardy--Littlewood rearrangement inequality it suffices to sum
the integrals of $H_k^* h^*$ over $[2^l,2^{l+1})$ and then over
$k$. Using the preceding bound at $l+1$ gives
\begin{equation}\label{banach:small}
 \int_{2^l}^{2^{l+1}} H_k^* h^*\,\rd t
 \le C a_k b_k c_l (1+|k-l|)^K
 \begin{cases}
 2^{-(k-l)(1-w)}, & l<k,\\
 2^{-(l-k)w}, & l\ge k .
 \end{cases}
\end{equation}
For $0<\xi\le1$, comparison with an integral gives
\[
 \sum_{d\ge0}(1+d)^K2^{-d\xi}
 \le 2\int_0^\infty(1+x)^K2^{-x\xi}\,\rd x
 \le C_K\xi^{-K-1}.
\]
We apply this with $\xi=1-w$ for $l<k$ and with $\xi=w$
for $l\ge k$. On each diagonal $l-k$ the sum of $a_k b_k c_l$ is at most
$\|a\|_{\ell^{1/u}}\|b\|_{\ell^{1/v}}\|c\|_{\ell^{1/w}}$
by H\"older's inequality. Since $1-w\ge1/\max(p,p_1',p_2')$, the first part
always contributes at most an absolute polynomial in $\max(p,p_1',p_2')$. When
$w\ge1/(2\max(p,p_1',p_2'))$ the same holds for the second part and proves
the desired estimate, including the case $u=0$ or $v=0$.
In fact if $u=0$, then $w=1-v\ge1/\max(p,p_1',p_2')$, and likewise if $v=0$.

Suppose now that $0<w<1/(2\max(p,p_1',p_2'))$. Then
\[
 u=1-v-w>\frac{1}{2\max(p,p_1',p_2')},\qquad
 v=1-u-w>\frac{1}{2\max(p,p_1',p_2')}.
\]
For $l\ge k$ the polynomial factor in~\eqref{banach:small}
would give too large a power of $q_i$. We give two bounds for
these ranks, using the weak and strong estimates at output one,
respectively.

Take $r=2/u$ and $1/r'=1-u/2$. By disjointness of the ranks,
\[
 \|F_k\|_r\le 2^{-ku/2}A_k,\qquad
 A_k=\left(\sum_{j\ge k}2^{-(j-k)}a_j^{2/u}\right)^{u/2},
 \qquad
 \|g_k\|_{r'}\le 2^{k(1-u/2-v)}b_k .
\]
Moreover
\[
 \sum_k A_k^{1/u}
 \le\sum_k\sum_{d\ge0}2^{-d/2}a_{k+d}^{1/u}
 \le C\sum_j a_j^{1/u}.
\]
Thus $\|A\|_{\ell^{1/u}}\le C\|a\|_{\ell^{1/u}}$. The product
of the two input norms is at most $2^{kw}A_k b_k$, and
$\max(r,r')\le4\max(p,p_1',p_2')$. By~\eqref{weakone},
\[
 \int_{2^l}^{2^{l+1}} H_k^* h^*\,\rd t
 \le C \max(p,p_1',p_2')^M 2^{-(l-k)w} A_k b_k c_l .
\]
Indeed the bound on $H_k^*(t)$ contains $1/t$, whose integral
over this interval is $\log 2$. The same diagonal summation now
contributes only $(1-2^{-w})^{-1}\le C/w=Cq_i$.

For the other bound let $\bm{C}_T(r,r')$ denote the strong norm of
$T$ at these conjugate exponents. By monotonicity of $h^*$,
\begin{equation}\label{banach:log}
 \int_{2^k}^\infty H_k^*(t)h^*(t)\,\rd t
 \le 2^{-kw}c_k\|H_k\|_1
 \le \bm{C}_T(r,r') A_k b_k c_k .
\end{equation}
The upper estimate in~\eqref{mainquasi} gives
$\bm{C}_T(r,r')\le C \max(p,p_1',p_2')^M(1+\log D_i(\alpha,\beta))$. Sum by H\"older's inequality
in $k$ and take the smaller of the two bounds. Thus the degree
$M$ in~\eqref{banach:pre} may be taken to be the maximum of
$K+1$ and the degrees in~\eqref{weakone} and~\eqref{mainquasi}
at output exponent one. In the reverse
order replace $u$ by $v$ and form the tail of $g$ with indices
strictly larger than the fixed index of $f$. All the positive
majorants remain valid with the indices interchanged. This proves
\eqref{banach:pre} by~\eqref{rankseq}. The estimates are uniform
in the rank ranges. Their exhaustion is justified by convergence
in the three $L^3$ norms for the simple functions under consideration,
including when one of their assigned exponents is infinite. When all three exponents are finite the form extends by density. When one exponent is infinite, take the infinite position as the test. The two finite exponents are conjugate. For simple entries in these two positions the output belongs to $L^{3/2}$, so testing against its conjugate phase on bounded intervals, approximated by simple functions of modulus at most one, gives the $L^1$ bound by exhaustion. Extend in the two finite positions by density. Pairing this $L^1$ output with an arbitrary $L^\infty$ function now gives the extension of Section~\ref{sec:adjoints} with the same constant.

This proves the upper bound in~\eqref{mainbanach}. Only the
lower bounds in Theorem~\ref{main} remain to be established.

\addtocontents{toc}{\protect\setcounter{tocdepth}{2}}
\section{Lower bounds and completion of the proof of Theorem~\ref*{main}}\label{sec:lower}

We prove the lower bounds in~\eqref{mainquasi}
and~\eqref{mainbanach} and verify the sharpness of the powers
of $D_3(\alpha,\beta)$ in Theorems~\ref{endpt:thm} and~\ref{th:dist}.
We then show that the strong-type range is optimal.

\subsection{Two interval tests}

Normalize the larger absolute speed to one, interchanging the
inputs if necessary. With speeds $1,q$, $|q|\le1$, take
$f=\chi_{[0,1]}$ and $g=\chi_{[-2,2]}$. For $0<x<1/4$, $g(x-qt)=1$
on $x-1\le t\le x$, and so
\[
 |H_{1,q}(f,g)(x)|=\frac1\pi\log\frac{1-x}{x}.
\]
For the lower bound one can use smooth functions bounded by one
converging to the two indicators, equal to one on increasing
compact subintervals of their interiors. For fixed $x$ in this
range the integrand is constant apart from $1/t$ on a common
neighborhood of zero for all sufficiently large indices. Dominated
convergence off this neighborhood and Fatou's lemma justify the
test, also for an infinite input. For every output exponent
$s>1/2$, integration on $0<x<e^{-2s}/4$ gives a lower bound
$cs$ for the operator norm, since the input norms have product
at most four and $(e^{-2s}/4)^{1/s}\ge e^{-2}/16$.
Taking in turn each position as output for $p\ge1$ gives the lower
bound $c\max(p,p_1',p_2')$. The same test gives an absolute positive lower
bound for all $p>1/2$.

Let $a,b$ be the two speeds for any choice of output, $s$ the
output exponent and $D=(|a|+|b|)/|a-b|$. We claim that for any
admissible input pair $(r_1,r_2)$ with $1/r_1+1/r_2=1/s$ and $1/2<s\le2$,
\begin{equation}\label{tailLower}
 \bm{C}_{a,b}(r_1,r_2)\ge c\, \Phi_s(D)^{1/s}.
\end{equation}
For $D<64$ this follows from the preceding test. Otherwise the speeds
have the same sign. Interchange them if necessary and rescale the
integration variable to obtain speeds $1,1-d$ with $d=2/(D+1)$.
A common negative rescaling merely reverses the sign of the operator.
Take both inputs equal to a smooth function between zero and one,
supported in $[0,1]$ and equal to one on $[1/8,7/8]$. For
$2\le x\le D/8$, the first support forces $t>0$.
On writing $t=x-z$ and taking $1/4\le z\le1/2$, the two arguments
$z$ and $z+d(x-z)$ lie in the plateau. Thus the output is at least
$1/(4\pi x)$. The input norms are at most one, and
\[
 \Phi_s(D)\le C\left(1+\int_2^{D/8}x^{-s}\,\rd x\right)
\]
by the substitution $t=8x$ on $[16,D]$. This proves
\eqref{tailLower} since $1/s<2$.

For $p\ge1$, let $(q_1,q_2,q_3)=(p_1,p_2,p')$.
If $q_i\ge2$, take position $i$ as output in \eqref{adjoint}, with
$s=q_i'$ and $D=D_i(\alpha,\beta)$. For $1<s\le2$ we have
$\Phi_s(D)^{1-1/s}\le(s')^{1/s'}\le C$, and at $s=1$ the
left side equals one. If $q_i<2$, then $\Phi_{q_i'}(D_i(\alpha,\beta))\le2$.
Thus the norm dominates each of the three slope terms in
\eqref{mainbanach}, up to an absolute factor. Together these
tests give both lower estimates and complete the proof of
Theorem~\ref{main}. Corollary~\ref{sharp} follows as shown in
the introduction.

The power $1/2$ of $D$ in~\eqref{endpt:endpoint} cannot be
decreased even allowing any fixed logarithmic loss in the level.
For slopes $1,1-d$ with $0<d<1/8$ and inputs $\chi_{[0,1]}$,
the output is at least $1/(2\pi x)$ on $2\le x\le1/(2d)$.
Indeed take $x-1/2\le t\le x$ in \eqref{definition}, where
both arguments belong to the interval and no negative $t$
contributes. At level $d/(2\pi)$ the measure is $\ge c/d$.
The same example gives a lower bound $cD^{1/p-1}$ for the
weak operator norm in \eqref{weakall}, uniformly for $1/2<p\le1$,
since the two input norms equal one and $D=(2-d)/d$.
For general slopes with large $D$ reduce to this choice by
rescaling and interchanging the inputs as above. For bounded
$D$ the first interval test on $0<x<1/8$ gives the corresponding
absolute lower bound. These tests can also be obtained by
approximation with interior smooth cutoffs.

For completeness the logarithm for an infinite input persists
even in the weak norm. For example, when $D_1(\alpha,\beta)$ is large normalize
the speeds to $1,q$ with $0<|q|<1/16$, so that
$1/|q|\le D_1(1,q)\le 3/|q|$. Take $f=\chi_{[-1/(4|q|),-1]}$
and $g=\chi_{[-1,1]}$. For $0<x<1/4$ only positive $t$ contribute
and the interval $2\le t\le1/(4|q|)$ contributes at least
$\pi^{-1}\log(1/(8|q|))$. This gives the asserted growth for
$p_1=\infty$ as $D_1(\alpha,\beta)$ tends to infinity. The other case follows
by exchange of the inputs.

\subsection{Optimality of the strong-type range}\label{sec:strongboundary}

\begin{proposition}\label{prop:strongboundary}
For each fixed pair of nondegenerate slopes, \eqref{norm} can
hold on Schwartz functions with $0<p_1,p_2,p\le\infty$ only
if~\eqref{eq:exponents} holds.
\end{proposition}

\begin{proof}
Dilation of both inputs by the same factor forces
$1/p=1/p_1+1/p_2$. Indeed, for inputs $f(s\,\cdot),g(s\,\cdot)$,
$s>0$, the output is $H_{\alpha,\beta}(f,g)(s\,\cdot)$, and
we may take a pair with nonzero output.
The first interval test of this section gives an unbounded
output for two indicators. A bound for $p=\infty$ would give
the same bound for that test by the pointwise convergence of
the smooth approximations on $(0,1/4)$.

Let $\rho=\beta/\alpha$ and $K=1+|\rho|$. A change of variable
gives $H_{\alpha,\beta}=\sgn(\alpha)H_{1,\rho}$.
For $1\le q\le\infty$ set $1/r=1+1/q$.
We test the estimate at $(1,q,r)$ with
\[
 f=\chi_{[0,1]},\qquad
 g_R(z)=(1+|z|)^{-1/q}\chi_{[-KR,KR]}(z),\qquad R>4.
\]
We work with $H_{1,\rho}$, since the sign of $\alpha$ does not affect the norm. For $2\le x\le R$ the first factor restricts $y$ to $[x-1,x]$. Thus $y>0$ and
$|x-\rho y|\le Kx\le KR$. There is no cancellation and
\[
 H_{1,\rho}(f,g_R)(x)
 \ge \frac{(1+Kx)^{-1/q}}{\pi x}
 \ge c_\rho x^{-1/r}.
\]
Since $\int_2^R x^{-1}\,\rd x=\log(R/2)$, we obtain
\[
 \|H_{1,\rho}(f,g_R)\|_r\ge c_\rho(\log R)^{1/r},
 \qquad
 \|f\|_1\|g_R\|_q\le C_\rho(\log R)^{1/q}.
\]
Indeed, for finite $q$ we have $\|g_R\|_q^q=2\log(1+KR)$,
and for $q=\infty$ the second input is an indicator of norm one.
Since $1/r-1/q=1$, the quotient grows at least as
$c_\rho\log R$, also when $q=1$ and $r=1/2$.

Finally, if $p_1<1$, take $\chi_{[0,h]}$ and
$\chi_{[-3K,3K]}$, where $0<h<1$. On $[2,3]$ the modulus of the output is at least $h/(3\pi)$, whereas the product of the input quasi-norms
is $(6K)^{1/p_2}h^{1/p_1}$. Let $h$ decrease to zero.
Both tests are valid for a bound assumed only on Schwartz
functions. For fixed $R$ or $h$, convolve the inputs with
nonnegative smooth approximate identities of compact support.
The finite quasi-norms converge by dominated convergence and
the supremum norms do not increase. On the indicated output
intervals the first support keeps $y$ in a bounded interval
away from zero, so dominated convergence and Fatou's lemma
give the same bounds for the tests. Exchanging the inputs and
their slopes completes the proof.
\end{proof}

The logarithm in this proof comes from the integral of $1/x$.
The corresponding power $x^{-1/r}$ has bounded weak $L^r$
quasi-norm on $[2,R]$, independently of $R$. We return to
the question of weak type in Section~\ref{sec:rwboundary}.

\addtocontents{toc}{\protect\setcounter{tocdepth}{1}}
\section{Additive estimates}\label{sec:add}

The preceding estimates determine the dependence on the slopes
for fixed exponents. We now allow the exponents and the slopes
to approach their limiting values simultaneously. We shall
separate the large polynomial in the exponents from the factor
describing the growth in the slopes.

\begin{theorem}\label{th:add}
For every $1/2<p_0\le1$ there are a constant $C_{p_0}$ and a
positive integer $M(p_0)$ depending only on $p_0$ such that, under
the hypotheses of Theorem~\ref{main}, for $p_0\le p\le1$,
\begin{equation}\label{mainadd}
 \bm{C}_{\alpha,\beta}(p_1,p_2)
 \le C_{p_0}\big(\max(p_1',p_2')^{M(p_0)}+\Phi_p(D_3(\alpha,\beta))^{\frac 1 p}+\max(p_1',p_2') D_3(\alpha,\beta)^{\frac 1p-1}\big).
\end{equation}
\end{theorem}

We first treat $3/4\le p\le1$. The argument uses the exterior
estimate at a succession of densities. On a given output set we
stop the decomposition as soon as the exterior estimate can be
used on the whole set. All preceding terms can then be estimated
away from the corresponding Whitney intervals. There we can keep
the smaller input ranks together and avoid a logarithmic loss.

\subsection{An estimate for a group of ranks}
Let $D=D_3(1+\beta,1)>3$, $T_\beta=H_{1+\beta,1}$, $0<\beta<1$,
$B=1/\beta$, so $D=1+2B$. Write $T(F,G)$ for either
$T_\beta(F,G)$ or $T_\beta(G,F)$, keeping the choice fixed
in each application.

\begin{lemma}\label{lem:block}
Let $3/4\le p\le1$, $L>0$, and suppose
\[
 |F|\le\chi_A,\qquad |A|\le L,\qquad
 G=\sum_{m\ge0} c_m G_m,\qquad
 |G_m|\le\chi_{C_m},\quad |C_m|\le 2^{-m}L ,
\]
where the $c_m$ are nonnegative and only finitely many are nonzero.
There is an absolute integer $K$ such that, with
\[
 V=\sum_{m\ge0}2^{-m}c_m,\qquad
 W=\sum_{m\ge0}(1+m)^K2^{-m}c_m,
\]
we have
\begin{equation}\label{blockest}
 \|T(F,G)\|_p\le C L^{1/p}
          \big(W+\Phi_p(B)^{1/p} V\big).
\end{equation}
The constant is absolute and the sets $C_m$ need not be disjoint.
\end{lemma}

\begin{proof}
Assume $V>0$. By a common dilation we may take $L=1$.
Set
\[
 U=|F|+|G|/V+\sum_{m:\,c_m>0}\frac{2^m}{(1+m)^2}|G_m|,\qquad
 O_i=\{\M U>2^{-i}\},\quad i=0,1,\ldots ,
\]
where $\M$ is the uncentered maximal operator. We have
$\|U\|_1\le C$, hence $|O_i|\le C 2^i$.

Test the full transform against an arbitrary $|h|\le\chi_{O_0}$.
Use~\eqref{adjoint} with the position occupied by $F$ as output. This is valid for such tests by the trilinear
$L^3$ bound and approximation. The resulting output ratio is either
$(1+2\beta)$ or $1$, in particular at most three. Apply
\eqref{L1rank} to $G_m,h$, enlarging their support sets to
measures $2^{-m}$ and a fixed absolute constant at least one.
Since $|F|\le1$ this gives
\[
 \int_{O_0}|T(F,G)|\,\rd x\le C
      \sum_m c_m 2^{-m}(1+m)^{K_4}
\]
where $K_4$ is the logarithmic exponent in~\eqref{L1rank}.
Let $K_5$ and $K_6$ denote the corresponding exponents
in~\eqref{mask:outside} and~\eqref{ranklog}, respectively.
Throughout this section we take
$K=\max\{K_4,K_5+2,K_6+4\}$ in the definition of $W$. Thus
$\|\chi_{O_0}T(F,G)\|_p\le C W$ for $K\ge K_4$, by the
finite measure inequality
$\int_E|H|^p\,\rd x\le |E|^{1-p}(\int_E|H|\,\rd x)^p$.

Suppose $U$ is nonzero. The open sets $O_i$ increase to $\R$,
since every point lies in an interval on which $U$ has positive
average. We work at a fixed truncation in~\eqref{endpt:p:recover}.
For $x\in E_j=O_{j+1}\setminus O_j$, $j\ge0$, use the identity
\[
 1=R_j+\sum_{i=0}^j(R_{i-1}-R_i),\qquad R_{-1}=1,
\]
where $R_i$ is the cutoff function associated with $O_i$.
The $R_i$ decrease since the distances to the complements
increase. Write $N$ for the output on these disjoint sets
obtained using $R_j$ on $E_j$, and $H$ for the remaining sum.
We set both to zero on $O_0$. Here the constant and product
correction of~\eqref{endpt:p:recover} are left out.

For $a=2^{-j}$ we have on $O_j^c$
\[
 \M |F|\le a,\qquad \M |G|\le a V,\qquad
 \M |G_m|\le b_m=\min(1,a(1+m)^2 2^{-m})\quad(c_m>0).
\]
Test on $E_j$ with the conjugate phase. For each pair $(F,G_m)$
use Lemma~\ref{mask:exterior} with reference length $C2^j$,
first parameter $a$ and second parameter $b_m$. Indeed
$\|F\|_2^2\le1$, $\|G_m\|_2^2\le1$ and $|E_j|\le C2^j$.
In either ordering $F$ occupies the position with the energy bound and $G_m$ the position with the density bound. In fact $a(C2^j)=C\ge1$. Since $b_m\ge a2^{-m}$, we have $\log(2+1/(a b_m))\le C(1+j+m)$. This gives
\[
 \int_{E_j}|N|\,\rd x\le C 2^j\sum_m c_m b_m\sqrt a(1+j+m)^{K_5}
 \le C 2^{-j/2}(1+j)^{K_5} W ,
\]
where $K\ge\max(K_4,K_5+2)$. In particular
\begin{equation}\label{add:near}
 \|N\|_p^p\le C W^p\sum_{j\ge0}
  2^{j(1-3p/2)}(1+j)^{K_5p}\le C W^p,\qquad 3/4\le p\le1 .
\end{equation}

Each difference with index $i$ enters $H$ precisely on $O_i^c$.
Insert the partition $\vartheta_Q$ for $O_i$, and denote the
resulting output for $\vartheta_Q(R_{i-1}-R_i)$ by $T_{i,Q}$.
There is no convergence issue in this identity, since only
finitely many $i$ occur at any $x$ and the spatial formula at a
fixed truncation is absolutely integrable for bounded inputs.
Write $\ell=|Q|$, $a_0=1$, $a_i=2^{1-i}$ for $i\ge1$.
On $O_i^c$ the distance to $Q$ is at least $10\ell$. We claim
that, for $\nu\ge0$,
\begin{align}
 E_{Q,\nu}&=\{x\in O_i^c:2^\nu\ell\le\dist(x,Q)<2^{\nu+1}\ell\},
       \notag\\
 \int_{E_{Q,\nu}}|T_{i,Q}|\,\rd x&\le
 C\ell a_i^2 V\min\{1,(B2^{-\nu})^4\}.\label{add:far}
\end{align}

To prove this claim, set $d_\nu=2^\nu\ell$. The cutoff function requires
$X\in2Q$ and $t\le25B\ell$. Thus $d_\nu/2\le |X-x|\le3d_\nu$
on the indicated annulus. By~\eqref{dens:vanish} the long factor
contributes at most $C\min(d_\nu/t,(d_\nu/t)^{-4})$. With $r=\beta t$
the other factors after the change to input variables, including
the Jacobian $r^{-2}$, are bounded by $Ck_r(X-y)k_r(X-z)$,
where $k_r(w)=r^{-1}(1+|w|/r)^{-6}$. For $i\ge1$, for every point 
at which the cutoff function is nonzero, there exists a point of $O_{i-1}^c$ within $2r$
of $X$. By summing on concentric dilates of the interval of
radius $r$ around $X$, the two convolutions with $|F|,|G|$ are
bounded by $Ca_i,Ca_i V$. Integrate their product over $2Q$.
For $i=0$ use the bound by one on $F$, and
\[
 \int_{2Q}(k_r*|G|)(X)\,\rd X
 \le C\int |G(z)|(1+\dist(z,Q)/\ell)^{-4}\,\rd z
 \le C V\ell .
\]
Here $r\le25\ell$ and a point of $O_0^c$ within $24\ell$ of
the center has $\M |G|\le V$. In both cases the remaining factor is
\[
 \int_0^{25B\ell}\min(d_\nu/t,(d_\nu/t)^{-4})\,\frac{\rd t}t
 \le C\min\{1,(B2^{-\nu})^4\}.
\]
This proves~\eqref{add:far}. The zero of the long kernel at the
origin is essential in the integration over $t>d_\nu$.

Uniformly for $1/2<p\le1$,
\begin{equation}\label{add:series}
 \sum_{\nu\ge0}2^{\nu(1-p)}
           \min\{1,(B2^{-\nu})^{4p}\}\le C \Phi_p(B).
\end{equation}
Indeed, up to $\lfloor\log_2 B\rfloor$ each term after the first
is bounded by a fixed multiple of the integral of $t^{-p}$ on
$[2^{\nu-1},2^\nu]$. The remaining geometric tail is
at most $CB^{1-p}$, and $B^{1-p}=1+(1-p)(\Phi_p(B)-1)\le\Phi_p(B)$.
Since $|E_{Q,\nu}|\le C2^\nu\ell$, the finite measure inequality
and~\eqref{add:far} give
\[
 \int_{E_{Q,\nu}}|T_{i,Q}|^p\,\rd x
 \le C\ell a_i^{2p}V^p\,2^{\nu(1-p)}
          \min\{1,(B2^{-\nu})^{4p}\}.
\]
For each $i$ the Whitney intervals have total length at most
$C2^i$. Moreover $a_0=1$ and $a_i=2^{1-i}$ for $i\ge1$, so
\[
 \sum_{i\ge0}2^ia_i^{2p}
 =1+\frac{2}{1-2^{-(2p-1)}}\le\frac{C}{2p-1}.
\]
By subadditivity and~\eqref{add:series} we obtain
\begin{equation}\label{farall}
 \|H\|_p^p\le C V^p\Phi_p(B)\sum_{i\ge0}2^i a_i^{2p}
 \le C V^p\Phi_p(B)/(2p-1).
\end{equation}
The product $FG$ is supported on a set of measure at most one
and $\int|FG|\,\rd x\le V$, hence $\|FG\|_p\le V$. For $p\ge3/4$
combine~\eqref{add:near} and~\eqref{farall}, pass to an almost
everywhere convergent subsequence in~\eqref{endpt:p:recover}
and apply Fatou's lemma. Including $O_0$ proves~\eqref{blockest}.
\end{proof}

\subsection{Grouping the input ranks}

We prove, for $3/4\le p\le1$,
\begin{equation}\label{additive}
 \bm{C}_{\alpha,\beta}(p_1,p_2)
 \le C\big(\max(p_1',p_2')^M+\Phi_p(D_3(\alpha,\beta))^{1/p}+\max(p_1',p_2') D_3(\alpha,\beta)^{1/p-1}\big) .
\end{equation}
For $D_3(\alpha,\beta)\le3$ this follows from \eqref{sepstrong}. For the other
slopes we use the normalization of Lemma~\ref{lem:block}. Label
the entries so that
\[
 u=1/p_1\le v=1/p_2,\qquad
 \varepsilon=1/p-1,\qquad r=1-v=1/\max(p_1',p_2') .
\]
Thus $u=r+\varepsilon$ and $u\le2/3$. For the ranks $f_j,g_k$
of Section~\ref{sec:global}, set
\[
 a_j=2^{ju}f^*(2^j),\qquad b_k=2^{kv}g^*(2^k).
\]
Their $\ell^{1/u}$ and $\ell^{1/v}$ norms are bounded by absolute
multiples of the corresponding input norms. We first keep only
finitely many ranks in each variable and set the unused coefficients
equal to zero.

Set $d=\lfloor1/u\rfloor$, so $1/2\le ud\le1$. For each
$J\in d\Z$ let $f^{(J)}=\sum_{J-d<j\le J} f_j$ and
$A_J=\max_{J-d<j\le J} a_j$. The choice of $d$ ensures
\[
 |\supp f^{(J)}|\le 2^{J+1},\qquad
 \|f^{(J)}\|_\infty\le2\cdot2^{-Ju} A_J,\qquad
 \|(A_J)\|_{\ell^{1/u}(d\Z)}\le\|a\|_{\ell^{1/u}}.
\]
Here and below the support measure means the measure of the nonzero
set up to null sets. Pair this entire block with all $g_k$ for
$k\le J$. In \eqref{blockest} take $L=2^{J+1}$ and $m=J-k$,
using $2^{-kv}b_k$ as the coefficient of a subindicator in the
second entry. Zero coefficients can be omitted. By homogeneity,
\begin{align}
 \left\| T\left(f^{(J)},\sum_{k\le J}g_k\right)\right\|_p
 &\le C A_J\big(W_J+\Phi_p(B)^{1/p} V_J\big),\label{add:oneblock}\\
 V_J&=\sum_{m\ge0}2^{-rm}b_{J-m},\qquad
 W_J=\sum_{m\ge0}(1+m)^K2^{-rm}b_{J-m}.\notag
\end{align}
Indeed the support condition for $g_{J-m}$ follows from $2^{J-m}\le 2^{-m}L$. Including the height bound for the first input and using $u+v=1/p$ gives
\[
 L^{1/p}\,(2\cdot2^{-Ju})\,2^{-m}\,2^{-(J-m)v}
 =2^{1+1/p}2^{-rm}.
\]
The extra factor is at most $2^{7/3}$ for $p\ge3/4$.

Young's inequality on all integer indices gives
\[
 \|(W_J)\|_{\ell^{1/v}(d\Z)}
    \le C \max(p_1',p_2')^{K+1}\|b\|_{\ell^{1/v}},
\]
since the sum of $(1+m)^K2^{-rm}$ is at most $C_K r^{-K-1}$ by comparison
with an integral. For $V_J$ it is important to use the spacing of the block
endpoints. Set
\[
 b_I^\circ=\Big(\sum_{I-d<k\le I} b_k^{1/v}\Big)^v
                  \qquad(I\in d\Z).
\]
H\"older's inequality on each group $nd\le m<(n+1)d$ gives
\[
 V_J\le d^{1-v}\sum_{n\ge0}2^{-rnd} b_{J-nd}^\circ.
\]
Here $d^{1-v}=d^r\le r^{-r}\le e^{1/e}$ because $r\le u$.
As the blocks are disjoint, Young's inequality on $d\Z$ yields
\begin{equation}\label{add:spaced}
 \|(V_J)\|_{\ell^{1/v}(d\Z)}
 \le C \frac{\|b\|_{\ell^{1/v}}}{1-2^{-rd}}
 \le C (1+\max(p_1',p_2')\varepsilon)\|b\|_{\ell^{1/v}}.
\end{equation}
In the last step use $1+(rd)^{-1}\le1+2u/r=3+2\max(p_1',p_2')\varepsilon$.

Sum \eqref{add:oneblock} in the $p$th power over $J$ and apply
H\"older's inequality with exponents $1/(pu)$ and $1/(pv)$.
The quasi-norm of this part is bounded by
\[
 C\big[\max(p_1',p_2')^{K+1}+(1+\max(p_1',p_2')\varepsilon)\Phi_p(B)^{1/p}\big]
            \|f\|_{p_1}\|g\|_{p_2}.
\]
For the remaining pairs, keep $k$ fixed and let $J_-(k)$ be the
largest multiple of $d$ strictly below $k$. The missing first ranks
are exactly $j\le J_-(k)$. Use \eqref{blockest} in the reverse order
with $g_k$ as the single bounded piece, $L=2^k$, and $m=k-j$.
The estimate for this $k$ is at most
\[
 C b_k\big(1+\Phi_p(B)^{1/p}\big)
       \sum_{m\ge1}(1+m)^K2^{-(1-u)m}a_{k-m}.
\]
Dropping the restriction $k-m\le J_-(k)$ on the positive majorant
only increases it. The kernel now has absolutely bounded sum since
$1-u\ge1/3$. Young's inequality and the same H\"older summation give
the required bound for the remaining pairs. This partitions the
bilinear sum exactly, even when the two ranks lie in the same block.

For $p<1$ we have
\[
 \varepsilon\Phi_p(B)^{1/p}
 \le p^{-1}(1-p)^{-\varepsilon}B^\varepsilon
 \le C B^\varepsilon,
\]
using $\Phi_p(B)\le B^{1-p}/(1-p)$ and the boundedness of
$(1-p)\log(1/(1-p))/p$ on the stated range. For $p=1$ the term on
the left is zero. Thus \eqref{add:spaced} gives exactly the dependence
in \eqref{additive}, since $B\le D_3(1+\beta,1)$. All constants are uniform
as $p$ tends to one and $B$ tends to infinity together.
Finally, for Schwartz inputs the finite rank sums converge in $L^3$
in both positions. As in Lemma~\ref{lem:block}, convergence of the outputs
along a subsequence and Fatou's lemma complete the proof of
\eqref{additive}.

\subsection{Splitting the output ranks below \texorpdfstring{$3/4$}{3/4}}
Now suppose that $1/2<p_0\le p\le3/4$. The series in~\eqref{add:near}
converges only for $p>2/3$, since its geometric factor is
$2^{j(1-3p/2)}$. We use its bound at $3/4$ for the initial
output ranks. For the tail we apply~\eqref{ranklog} separately
to each pair $(F,G_m)$ before summing over $m$.
The powers of the rank in the two bounds balance at $D^{3/2}$. The logarithm in the tail estimate will use part of the resulting power gain.

In the notation of Lemma~\ref{lem:block}, after normalizing $L=1$,
write $J=T(F,G)$, $\sigma=1/p-1$ and $\omega=2-1/p$.
We claim that
\begin{equation}\label{split:bound}
 \|J\|_p\le C_{p_0} D^\sigma
       \big(V+D^{-\omega/4} W\big)
\end{equation}
with the same choice of $K$ in $W$ as above.
For any measurable set of measure $R\ge D$, the contribution
of $N$ on the set has $L^p$ quasi-norm at most
$CW R^{1/p-4/3}$ by~\eqref{add:near} at $3/4$ and H\"older.
For $H$, use~\eqref{farall} on the whole line. Since
$2p-1\ge2p_0-1$ and $\Phi_p(B)\le4D^{1-p}$, we have
\[
 \|H\|_p\le C(2p_0-1)^{-1/p}D^\sigma V
 \le C(2p_0-1)^{-2}D^\sigma V .
\] The product and the part on $O_0$
satisfy the previous bounds. Passing to the limit on the set
and then taking the supremum gives
\[
 \left(\int_0^R J^*(t)^p\,\rd t\right)^{1/p}
 \le C_{p_0}\big(W R^{1/p-4/3}+D^\sigma V\big).
\]

For the tail take $\delta_m=6/(\pi^2(1+m)^2)$ for $m\ge0$,
so $\sum_m\delta_m=1$. Outside a union of sets of total measure
at most $t$, each $|T(F,G_m)|$ is at most
$(T(F,G_m))^*(\delta_m t)$. By bilinearity and $c_m\ge0$,
\[
 J^*(t)\le\sum_m c_m(T(F,G_m))^*(\delta_m t).
\]
By~\eqref{ranklog} with the support measures enlarged to
$1,2^{-m}$, for $t\ge D$ this is at most
\begin{align*}
 & CD t^{-2}\sum_m c_m2^{-m}\delta_m^{-2}
 \left[1+\log_+\!\left(\frac{2^m\delta_m^2t^2}{D^2}\right)\right]^{K_6}\\
 &\qquad\le CD t^{-2} W [1+\log(t/D)]^{K_6}.
\end{align*}
Indeed $\delta_m^{-2}\le C(1+m)^4$ and the bracket is bounded by $C(1+m)[1+\log(t/D)]$. The resulting power of $1+m$ is $K_6+4\le K$.
For $R\ge D$, putting $t=Re^x$ gives
\begin{align*}
 \int_R^\infty J^*(t)^p\,\rd t
 &\le C(DW)^p R^{1-2p}[1+\log(R/D)]^{K_6p}\\
 &\qquad{}\times\int_0^\infty e^{-(2p-1)x}(1+x)^{K_6p}\,\rd x .
\end{align*}
With $y=(2p-1)x$, the last integral is bounded by
\[
 (2p_0-1)^{-K_6-1}\int_0^\infty e^{-y}(1+y)^{K_6}\,\rd y .
\]
Taking the $p$th root gives the bound
$C_{p_0}DW R^{1/p-2}[1+\log(R/D)]^{K_6}$ for the tail.
For $R=D^{3/2}$,
\[
 R^{1/p-4/3}=D R^{1/p-2}=D^{\sigma-\omega/2}.
\]
Put $\omega_0=2-1/p_0$, so $0<\omega_0\le\omega\le1/2$.
With $x=\omega_0\log D/4$, we have
\[
 [1+\log(R/D)]^{K_6}
 =(1+2x/\omega_0)^{K_6}
 \le C_{K_6}\omega_0^{-K_6} e^x
 \le C_{K_6}\omega_0^{-K_6} D^{\omega/4}.
\]
Thus the term involving $W$ is bounded by
$C_{p_0}D^{\sigma-\omega/4}W$. This proves~\eqref{split:bound}
even at $p=2/3$, where $\omega=1/2$.

Return to $u=1/p_1$ and $v=1/p_2$. In this range we no
longer assume $u\le2/3$. For fixed $j$ group all $k\le j$,
using $m=j-k$. Restoring the dilation factor $2^{j/p}$ in~\eqref{split:bound},
the resulting bound is
\[
 C_{p_0}D^\sigma a_j\sum_{m\ge0}
  2^{-m(1-v)}\big(1+D^{-\omega/4}(1+m)^K\big)b_{j-m}.
\]
Here $1-v=1/p_2'\ge1/\max(p_1',p_2')$. For $h\in\{0,K\}$ the bound
\[
 \sum_{m\ge0}2^{-m(1-v)}(1+m)^h
 \le C_h(1-v)^{-h-1}\le C_h \max(p_1',p_2')^{h+1}
\]
gives the two kernel sums $C\max(p_1',p_2')$ and $C_K D^{-\omega/4}\max(p_1',p_2')^{K+1}$ as upper bounds. After interchanging the inputs we use $1-u=1/p_1'\ge1/\max(p_1',p_2')$. Sum the $p$th powers by H\"older
and Young as above, and use the same argument with interchanged
inputs for $j<k$. We conclude that
\[
 \bm{C}_{\alpha,\beta}(p_1,p_2)\le
 C_{p_0}D^\sigma(\max(p_1',p_2')+D^{-\omega/4}\max(p_1',p_2')^{K+1}).
\]
If $D^{\omega/4}\ge \max(p_1',p_2')^K$, then $D^{-\omega/4}\max(p_1',p_2')^{K+1}\le \max(p_1',p_2')$, so the second term is absorbed by the first. Otherwise $D^\sigma\le \max(p_1',p_2')^{4K/\omega_0}$, since $\sigma<1$.
Thus the second term including $D^\sigma$ is at most
$\max(p_1',p_2')^{K+1+4K/\omega_0}$. Together with~\eqref{sepstrong}
and~\eqref{additive} this proves Theorem~\ref{th:add}. In
particular one can take $M(p_0)$ to be the larger of the absolute
degrees already used and $\lceil K+1+4K/\omega_0\rceil$ for this
range. No power here depends on the slopes.

\subsection{A consequence for the Banach range}
For $1\le p<\infty$ the preceding theorem gives, in the notation of Section~\ref{sec:ban},
\begin{equation}\label{minban}
 \bm{C}_{\alpha,\beta}(p_1,p_2)
 \le C\min\{\max(p,p_1',p_2')^M+1+\log D_i(\alpha,\beta),\ \max(p,p_1',p_2')^M q_i\}
\end{equation}
for an absolute degree $M$. Indeed in~\eqref{banach:log}
the conjugate exponents are at most $4\max(p,p_1',p_2')$. Applying
\eqref{mainadd} at output one with $p_0=3/4$ replaces the factor
$C\max(p,p_1',p_2')^M(1+\log D_i(\alpha,\beta))$ by $C(\max(p,p_1',p_2')^M+1+\log D_i(\alpha,\beta))$.
The summation in the other ranks contributes only an absolute polynomial
in $\max(p,p_1',p_2')$. When $w=0$ use the same additive bound directly, and
when $w\ge1/(2\max(p,p_1',p_2'))$ use the polynomial estimate already obtained.

\section{Joint lower bounds}\label{sec:joint}

We prove the stronger lower bound
\begin{equation}\label{jointlower}
 \bm{C}_{\alpha,\beta}(p_1,p_2)\ge
       c\big(\max(p_1',p_2') D_3(\alpha,\beta)^{1/p-1}+\Phi_p(D_3(\alpha,\beta))^{1/p}\big),
       \qquad 1/2<p\le1.
\end{equation}
Only the first term for $p<1$ remains to be proved. The input
with the smaller exponent will be the first entry. If it moves
at a speed comparable to or larger than that of the other input,
a test with two powers suffices. For a very slowly moving first
entry we need a test involving several scales.

\subsection{A power test at colliding slopes}

Suppose $1/2<p<1$ and, after an interchange, $p_1\le p_2$. Normalize
the speeds to $1,q$ with $q=\beta/\alpha$. When $|q|\le2$ we claim
\begin{equation}\label{exponentlower}
 \bm{C}_{1,q}(p_1,p_2)\ge c \max(p_1',p_2') D_3(1,q)^{1/p-1}.
\end{equation}
Set $u=1/p_1$, $v=1/p_2$, $d=|1-q|$ and $\delta=d/12$.
For $0<\eta<\min(u,v)/2$ use
\[
 f_\eta(z)=|z|^{-u+\eta}\chi_{(-1,0)}(z),\qquad
 g_\eta(z)=|z|^{-v+\eta}\chi_{I_q}(z),
\]
where $I_q=(0,1)$ for $q<1$ and $I_q=(-1,0)$ for $q>1$.
Their norms are $(p_1\eta)^{-u}$ and $(p_2\eta)^{-v}$.
Write $y$ for the integration variable in~\eqref{definition}.
For $0<x<1/8$ the first support forces $y>0$, so smooth cutoffs
inside the two intervals and Fatou's lemma justify these tests.
Take $y=x(1+t)$ with $0<t<\delta$. Then the arguments are $-xt$
and $x(1-q-qt)$. The second has the sign of $1-q$ and modulus
between $3dx/4$ and $5dx/4$. Both arguments are in the supports.
Since $\rd y/y=\rd t/(1+t)$, the output dominates
\[
 c x^{-1/p+2\eta}d^{-v+\eta}
               \frac{\delta^{1-u+\eta}}{1-u+\eta}.
\]
Taking the norm on $(0,1/8)$ and dividing by the input norms gives
\[
 \bm{C}_{1,q}(p_1,p_2)\ge
 c\,\frac{p_1^u p_2^v}{(2p)^{1/p}}\,
       8^{-2\eta}d^{-v+\eta}\frac{\delta^{1-u+\eta}}{1-u+\eta}.
\]
Letting $\eta$ decrease to zero gives a lower bound
$c \max(p_1',p_2') d^{1-1/p}$. This implies \eqref{exponentlower}, since
$D_3(1,q)=(1+|q|)/d$ and $0<1/p-1<1$.

\subsection{Periodic tests at separated frequency scales}

Write $\T=\R/\Z$ with normalized measure. For $q\ne0,1$ let $B_q$
denote the circle multiplier $- i\sgn(n+qm)$, with $\sgn(0)=0$.
For a function $F$ of $N$ circle variables, let $F_h$ denote its
integral in the last $N-h$ variables. Write $B_q^{[h]}$ for $B_q$
acting in coordinate $h$ with all earlier variables held fixed.

\begin{lemma}\label{lowertransfer}
Let $F,G$ be real trigonometric polynomials on $\T^N$ such that for
every pair of frequencies $\bm n,\bm m$ in their respective supports
and every $j$,
\begin{equation}\label{lowernonres}
 n_j+qm_j=0\quad\Longrightarrow\quad n_j=m_j=0.
\end{equation}
For the full range of exponents under consideration,
\[
 \left\|\sum_{h=1}^N B_q^{[h]}(F_h,G_h)\right\|_{L^p(\T^N)}
 \le \bm{C}_{1,q}(p_1,p_2)
       \|F\|_{L^{p_1}(\T^N)}\|G\|_{L^{p_2}(\T^N)}.
\]
\end{lemma}

\begin{proof}
Denote the sum by $W$. Every frequency pair except the zero pair
contributes only at the largest $h$ for which $(n_h,m_h)\ne(0,0)$.
Indeed, a smaller index integrates out at least one nonzero frequency,
and for a larger one the multiplier vanishes. By \eqref{lowernonres}
the sign at $h$ is nonzero and agrees with the sign of
$\sum_j L^{j-1}(n_j+qm_j)$ for every sufficiently large integer $L$.

Restrict $F,G,W$ to $(x,Lx,\ldots,L^{N-1}x)$, denoting the resulting
periodic functions by $F^L,G^L,W^L$. For fixed large $L$, modulate
$F^L$ by $e^{2\pi i\tau x}$ with $\tau>0$ small enough to preserve
all the nonzero signs. Multiply both inputs by $\psi(x/R)$, with
$\psi$ the convolution of $\chi_{[0,1]}$ with a nonnegative
Schwartz approximate identity of compact Fourier support. Such an
identity is obtained by dilating the normalized square of the modulus
of a nonzero Schwartz function of compact Fourier support. For sufficiently large $R$
the multiplier is constant on each product of the resulting frequency
bands. Removing the modulation from the output gives exactly
\[
 \psi(x/R)^2\big(W^L(x)- i\wh F(0)\wh G(0)\big).
\]
The multiplier is purely imaginary and odd. Thus $W$ is real
for real inputs, and the last display has modulus at least
$\psi(x/R)^2|W^L(x)|$.

For continuous periodic $A$ and integrable $V$,
$\int_{\R} V(t)A(Rt)\,\rd t\to(\int_{\R}V)(\int_{\T}A)$
by trigonometric approximation and the Riemann--Lebesgue lemma.
Use this fact after $x=Rt$ in each finite norm, bounding any infinite
input norm by its periodic supremum times $\|\psi\|_\infty$.
The powers of $R$ cancel. Letting the approximate identity
concentrate removes all cutoff norms. Indeed $0\le\psi\le1$,
$\psi$ tends to $\chi_{[0,1]}$ almost everywhere, and the functions
have uniform rapid decay outside $[-1,2]$. Thus every relevant
integral of a positive power tends to one. Finally,
$\int_{\T} A(x,Lx,\ldots,L^{N-1}x)\,\rd x\to\int_{\T^N}A$
for continuous $A$ on $\T^N$, since each nonconstant character
eventually has integral zero on the restriction. Apply this to
the appropriate powers of the absolute values, using the full
supremum for any infinite exponent. Only the thresholds for $L$,
$\tau$ and $R$ depend on the frequencies and slopes.
\end{proof}

\subsection{A nested test for unequal speeds}

\begin{proposition}\label{nestedlower}
For $1/2<p<1$ and all nondegenerate slopes,
\[
 \bm{C}_{\alpha,\beta}(p_1,p_2)\ge c \max(p_1',p_2').
\]

\end{proposition}

\begin{proof}
Again take $p_1\le p_2$ and speeds $1,q$. By \eqref{exponentlower}
we may assume $|q|>2$. The construction uses a nested sequence of
sets. We prescribe the averages of the second input in equal pairs
so that on every odd step the operator in that coordinate reduces
to the linear Hilbert transform.

If $q=b/d$ in lowest terms, $d>0$, set
$a=\lfloor |b|/2\rfloor/|b|$. Otherwise set $a=1/2$.
Then $1/3\le a\le1/2$. Let $A=[-a/2,a/2]\subset\T$ and
$U=\chi_A$. Its Fourier coefficients at $n\ne0$ are given
by $\sin(\pi an)/(\pi n)$. In the rational case they vanish on
nonzero multiples of $b$. Thus \eqref{lowernonres} holds whenever
the frequencies of the first factor in each coordinate belong to
the support of $\wh U$.

Let $N=2\lfloor \max(p_1',p_2')/2\rfloor$. Since $p_1\le p_2$ and $p<1$, we have
$p_1<2$, hence $\max(p_1',p_2')/2\le N\le \max(p_1',p_2')$. On $\T^N$ set
\[
 F(\bm x)=\prod_{j=1}^N U(x_j),\qquad
 b_{2k-1}=b_{2k}=a^{-(2k-1)/p_2}\quad(1\le k\le N/2),
 \qquad b_{N+1}=b_N.
\]
On the set where $j$ is the first index with $x_j\notin A$, set
$G(\bm x)=w_j$, where
\[
 w_j=\frac{b_j-a b_{j+1}}{1-a}.
\]
Set $G=b_{N+1}$ if all coordinates belong to $A$. The equality
$(1-a)w_j+a b_{j+1}=b_j$ shows by backward induction that on
$x_1,\ldots,x_{j-1}\in A$,
\[
 G_j=w_j(1-U(x_j))+b_{j+1}U(x_j).
\]
In particular $G_j=b_j=a^{-j/p_2}$ there for every odd $j$.
For odd $j$ we have $w_j=b_j$, while for even $j$ we use $b_{j+1}\le a^{-(j+1)/p_2}$ and $a^{1-1/p_2}\le1$. Thus $|w_j|\le C a^{-j/p_2}$ with an absolute constant, even when $p_2$ is large. Each first exit set has measure $a^{j-1}(1-a)$, and $a^N b_{N+1}^{p_2}=a$. Consequently $\|G\|_{p_2}^{p_2}\le C^{p_2}N/a+a$. Since $a\ge1/3$, this gives
\begin{equation}\label{lowerinputs}
 \|F\|_{p_1}=a^{N/p_1},\qquad \|G\|_{p_2}\le C N^{1/p_2}.
\end{equation}

To apply Lemma~\ref{lowertransfer}, replace $U$ by its Fej\'er
means $U_M$ in $F$ and in the expression
\[
 G=\sum_{j=1}^N w_j(1-U(x_j))\prod_{k<j}U(x_k)
                   +b_{N+1}\prod_{k=1}^N U(x_k).
\]
The inputs converge in every finite norm. The sum defining $W$
converges in $L^2(\T^N)$ to the same expression with $U$ in place
of $U_M$. Indeed, in each active coordinate only factors $1,U_M$
occur by bilinearity. For trigonometric polynomials $V,Z$,
Parseval and Young's inequality for sequences give
\[
 \|B_q(V,Z)\|_2\le
 \|\,|\wh V|*|\wh Z|\,\|_{\ell^2}
 \le\|\wh V\|_{\ell^{4/3}}\|\wh Z\|_{\ell^{4/3}}.
\]
Here $\wh U_M\to\wh U$ in $\ell^{4/3}$ by the coefficient formula,
and all factors involving earlier coordinates are uniformly bounded
for fixed $N$ and converge almost everywhere. This proves the
assertion by the finite product expansion and also gives convergence
in $L^p$ on the torus of measure one. Thus the lemma applies with the
indicated limiting sum $W$.

Fix an odd $j$ and let $x_1,\ldots,x_{j-1}\in A$, $x_j\notin A$.
Terms of $W$ with $h>j$ vanish because $F_h$ contains the factor
$U(x_j)$ outside the active coordinate. Earlier terms are independent
of $x_j$, and the $j$th term is
\[
 a^{N-j}b_j\mathcal H U(x_j).
\]
Here $\mathcal H$ denotes the Hilbert transform on the circle
with multiplier $-i\sgn(n)$. To compute it away from $A$, use the
kernels $2\sum_{n\ge1}t^n\sin(2\pi nx)$, $0<t<1$. The geometric
series tends locally uniformly off the integers to $\cot(\pi x)$,
and the multipliers converge on $L^2(\T)$ by Parseval. Integrating
$\cot(\pi(x-y))$ in $y$ over $A$ gives the logarithm below.
On $S=[a/2+1/32,a/2+1/16]$ the odd function
\[
 \mathcal H U(x)=\frac1\pi\log
 \left|\frac{\sin(\pi(x+a/2))}{\sin(\pi(x-a/2))}\right|
\]
is bounded below by an absolute positive constant. Pair $x_j\in S$
with $-x_j\in -S$, both outside $A$. Since
$\max(|z+t|,|z-t|)\ge |t|$, one of the two values of $|W|$ is at
least $c a^{N-j} b_j$. Integrating and using disjointness of the
exit sets yields
\[
 \|W\|_p^p\ge c
 \sum_{\substack{1\le j\le N\\j\ \mathrm{odd}}}
 a^{j-1}(a^{N-j}a^{-j/p_2})^p
 =c a^{Np-1}\sum_{\substack{1\le j\le N\\j\ \mathrm{odd}}}a^{-jp/p_1'}
 \ge c a^{Np} N.
\]
By \eqref{lowerinputs} the quotient is at least
$c a^{N/p_1'}N^{1/p_1}\ge c' \max(p_1',p_2')$, because $N\le \max(p_1',p_2')$, $N\ge \max(p_1',p_2')/2$,
$a\ge1/3$ and $\max(p_1',p_2')^{1/\max(p_1',p_2')}$ is bounded. All constants remain absolute
after taking the $p$th root since $1/p<2$.
\end{proof}

For $1/2<p<1$, interchange the inputs and their slopes if necessary
so that $p_1\le p_2$. If $D_3(\alpha,\beta)>3$, the slopes have
the same sign and $1/2<|\beta/\alpha|<2$. Thus the ordering
required in~\eqref{exponentlower} is compatible with the speed
restriction. For $D_3(\alpha,\beta)\le3$, use
Proposition~\ref{nestedlower} and $D_3(\alpha,\beta)^{1/p-1}\le3$.
Combining these estimates with~\eqref{tailLower} proves
\eqref{jointlower} for $p<1$. At $p=1$ it follows directly
from the lower bound in~\eqref{mainbanach}. Since
$\Phi_p(D)\le D^{1-p}/(1-p)$ for $p<1$ and
$\Phi_p(D)\le 3$ when $D\le3$ and $p\le1$, the product bound
\begin{equation}\label{productlower}
 \bm{C}_{\alpha,\beta}(p_1,p_2)\ge c \max(p_1',p_2')\Phi_p(D_3(\alpha,\beta))^{1/p}
\end{equation}
holds with an absolute constant when $D_3(\alpha,\beta)\le3$ or $p\le3/4$.
More generally it holds uniformly for $1/2<p\le p_*<1$ with
a constant depending only on $p_*$.

\section{Two limitations on joint estimates}\label{sec:digit}
\subsection{The product lower bound near one}
The conclusion of \eqref{productlower} changes when both parameters
are allowed to vary. More precisely,
\[
 \inf_{\substack{\alpha\beta(\alpha-\beta)\ne0,\ 3/4<p<1\\
       1<p_1,p_2<\infty,\ 1/p=1/p_1+1/p_2}}
 \frac{\bm{C}_{\alpha,\beta}(p_1,p_2)}
      {\max(p_1',p_2')\Phi_p(D_3(\alpha,\beta))^{1/p}}=0.
\]
Indeed for integers $n\ge4$ set
\[
 \frac1{p_1}=1-\frac1n,\qquad
 \frac1{p_2}=\frac1n+e^{-n},\qquad
 D=e^{e^n},\qquad \alpha=1,\quad\beta=\frac{D-1}{D+1}.
\]
The two reciprocals lie strictly between zero and one,
$\max(p_1',p_2')=n$, $p=(1+e^{-n})^{-1}$ and $D_3(\alpha,\beta)=D$. The slopes are distinct
and tend to the same nonzero limit. Now $D^{1/p-1}=e$ while
$\Phi_p(D)^{1/p}\ge1+\log D\ge e^n$. Apply~\eqref{mainadd} with $p_0=3/4$ and write $M=M(3/4)$.
Dividing by the proposed product gives the upper bound
\[
 C\left(n^{M-1}e^{-n}+\frac1n+e^{1-n}\right)\longrightarrow0 .
\]
The limit holds for every fixed degree $M$.
Thus the uniform product is false in the joint limit. This leaves
both the joint lower bound \eqref{jointlower} and the product
estimate in the subranges specified after it intact.

\subsection{Failure of a single additive estimate down to \texorpdfstring{$1/2$}{1/2}}

We next show that there are no absolute constants $C,M$ for which
\eqref{mainadd} holds over the entire interval $1/2<p\le1$.
This time both input exponents approach one. We need many disjoint
sets of output points, each giving a lower bound of the same kind
as the one arising from a single interval. The difficulty is
cancellation from pairs of points in different intervals.
We choose the digits of the input set so that the images of all
pairs under the affine projection have bounded overlap at the
finest scale.

\begin{proposition}\label{digit:prop}
Let $b\ge2049$ be an odd integer, $B=b/16$,
$\alpha=1+1/B$ and $\beta=1$. For $1/2<p\le1$ and admissible
input exponents we have
\begin{equation}\label{digit:bound}
 \bm{C}_{\alpha,\beta}(p_1,p_2)^p
 \ge \frac{c B^{1-p}}{b^{2p-1}-1}
\end{equation}
with an absolute constant $c>0$.
\end{proposition}

\begin{proof}
Fix a positive integer $N$. Starting with $[0,1)$, replace every
interval $I=[a_I,a_I+\ell)$ at each step by the $b$ children
\[
 a_I+\ell\left[\frac j b,\frac j b+\frac1{b^2}\right),
 \qquad 0\le j<b.
\]
Write $\mathcal I_m$ for the intervals after $m$ steps and
$A$ for the union after $N$ steps. Thus in base $b$ the first
$N$ pairs of digits are of the form $(j,0)$ and subsequent digits
are unrestricted. We have
\[
 |A|=a=b^{-N},\qquad \#\mathcal I_m=b^m,\qquad
 \ell_m=b^{-2m},\qquad |A\cap I|=\mu_m=a b^{-m}
 \quad(I\in\mathcal I_m).
\]
Distinct left endpoints at level $m$ are separated by at least
$b\ell_m$, since they are distinct multiples of this number.

For $y=x-(1+1/B)t$ and $z=x-t$, the output point is
\[
 x=\pi_B(y,z)=(1+B)z-By,\qquad t=B(z-y).
\]
The Jacobian of the change from $(y,z)$ to $(x,t)$ is $B$ in
absolute value. Thus away from $y=z$ the trilinear integral is the
push-forward under $\pi_B$ of the measure
$\pi^{-1}\chi_A(y)\chi_A(z)\,\rd y\,\rd z/(z-y)$.
We first estimate the corresponding density without the denominator.

For $I\in\mathcal I_m$, let $h_I$ be the density of the image
of $\chi_{A\cap I}(y)\chi_{A\cap I}(z)\,\rd y\,\rd z$. We claim
\begin{equation}\label{digit:density}
 0\le h_I(x)\le \frac{C\mu_m^2}{B\ell_m}\qquad\text{a.e.}
\end{equation}
To see this, consider the pairs of terminal intervals inside $I$.
Their lengths are $l=b^{-2N}$. The projection of a pair is an
interval of length $(1+2B)l$, and its density is bounded by $l/B$,
by integrating first in $y$ for a fixed $z$. The projected points
corresponding to the two left endpoints have the form
\[
 a_I+\frac{bl}{16}
 \sum_{h=1}^{N-m}\big((b+16)j_h-b i_h\big)(b^2)^{N-m-h},
\]
where $i_h,j_h\in\{0,\ldots,b-1\}$ are the successive free
digits for $y,z$. The $b^2$ integers $(b+16)j-bi$ are distinct
modulo $b^2$. Indeed reducing first modulo $b$ determines $j$,
since $16$ is relatively prime to $b$, and reducing the difference
divided by $b$ then determines $i$. Reducing the sum successively
modulo $b^2$ from the last digit proves distinctness of the
displayed points. They have spacing at least $Bl$. The projection
intervals extend $Bl$ to the left and $(1+B)l$ to the right of
these points, so their multiplicity is at most four for $B\ge1$.
Since $l=\mu_m^2/\ell_m$, we may take $C=4$
in~\eqref{digit:density}. At $m=0$ this bounds the density
for all of $A\times A$ by $4a^2/B$.

For $0\le m<N$ and $I\in\mathcal I_m$ consider the interval
\[
 E_I=a_I+[B\ell_m/4,\,2B\ell_m].
\]
These intervals are pairwise disjoint, even as $m$ varies.
Indeed $I\cup E_I$ lies in $[a_I,a_I+2B\ell_m]$ and such
enlargements are disjoint at the same generation. Each child's
enlargement ends at or before $a_I+\ell_m+2B\ell_m/b^2$,
strictly to the left of $E_I$ since $1+2B/b^2<B/4$ for $b\ge2049$. This also shows that
all the $E_I$ miss $A$. For $x\in E_I$ the contributing pairs
from $I\times I$ have $z>y$ since $x>z$. No pair from
$I'\times I'$ for any other $I'\in\mathcal I_m$ contributes,
since its image lies between $a_{I'}-B\ell_m$ and
$a_{I'}+(1+B)\ell_m$.

Each of the first and last quarters of $I$ contains at least
$\lfloor b/4\rfloor\ge b/8$ children, each carrying mass $\mu_m/b$.
Pairs with $y$ in the first quarter and $z$ in the last satisfy
$\ell_m/2\le z-y\le\ell_m$. Since $x=z+B(z-y)$ and $B\ge1$,
they project into $E_I$. Thus $\int_{E_I}h_I\,\rd x\ge\mu_m^2/64$.
Set
\[
 E'_I=\{x\in E_I:h_I(x)\ge\mu_m^2/(256B\ell_m)\}.
\]
Since $|E_I|\le2B\ell_m$, the integral over $E_I\setminus E'_I$
is at most $\mu_m^2/128$. Using~\eqref{digit:density} with $C=4$
gives $|E'_I|\ge B\ell_m/512$.

On $E'_I$ the pairs from $I\times I$ contribute at least
$a^2/(256\pi B\ell_m)$, since $0<z-y\le\ell_m$ and
$\mu_m^2=a^2\ell_m$. All other contributing pairs come from
distinct intervals of $\mathcal I_m$, so $|z-y|\ge(b-1)\ell_m$.
The density bound at $m=0$ bounds their total contribution
in modulus by
\[
 \frac{4a^2}{\pi B(b-1)\ell_m}
 \le\frac{a^2}{512\pi B\ell_m}.
\]
Thus at least half the lower bound survives, uniformly in $m,N$. The density calculations apply
to the transform almost everywhere on these output intervals.
Indeed each is at positive distance from $A$, where the kernel
formula follows by approximation or direct substitution. For
fixed $b,N$ one may also test on compact subintervals there and
pass from smooth inputs in $L^3$ before exhausting them.

Since $p\le1$, the lower bounds on $E'_I$ and its measure
allow $c=1/(512^2\pi)$ in~\eqref{digit:bound}.
Write $\bm{C}_{\alpha,\beta}=\bm{C}_{\alpha,\beta}(p_1,p_2)$. The product
of the input norms to the power $p$ equals $a$. By disjointness
of the output sets,
\begin{align*}
 \bm{C}_{\alpha,\beta}^p
 &\ge \frac c a\sum_{m=0}^{N-1}b^m B\ell_m
                 \left(\frac{a^2}{B\ell_m}\right)^p\\
 &=c B^{1-p} b^{-N(2p-1)}\sum_{m=0}^{N-1} b^{m(2p-1)}
 =c B^{1-p}\frac{1-b^{-N(2p-1)}}{b^{2p-1}-1}.
\end{align*}
Let $N$ tend to infinity for fixed $p>1/2$.
\end{proof}

Now take integers $n$ tending to infinity and set
\[
 b=3^n,\qquad p_1=p_2=\frac{n^3}{n^3-1},\qquad
 p=\frac{n^3}{2(n^3-1)},\qquad D=D_3(\alpha,\beta)=1+3^n/8.
\]
By Proposition~\ref{digit:prop} we may use~\eqref{digit:bound}
with this $b$ and $B=b/16$. Here the slopes in the proposition are
$\alpha=1+16/3^n$ and $\beta=1$, whence
$D_3(\alpha,\beta)=1+2B$. Since $p_1'=p_2'=n^3$ and
$2p-1=1/(n^3-1)$, we have
$b^{2p-1}-1=e^{n\log(3)/(n^3-1)}-1\le C/n^2$.
Writing $\sigma=1/p-1=1-2/n^3$, we get
\[
 \bm{C}_{\alpha,\beta}(p_1,p_2)\ge c n^{2/p} B^\sigma
                      \ge c' n^4 D^\sigma
\]
since $n^{2/p}=n^{4-4/n^3}$ and $D\le3B$.
But $\Phi_p(D)^{1/p}\le C D^\sigma$ here. A version
of~\eqref{mainadd} with a single absolute degree and constant
would therefore give
\[
 c' n^4 D^\sigma\le C\big(n^{3M}+n^3 D^\sigma\big).
\]
Dividing by $n^4D^\sigma$ gives a contradiction for every fixed
$M$ since $\sigma\ge1/2$ for large $n$. Thus the additive
estimate on fixed subranges and the absolute polynomial estimate
in~\eqref{mainquasi} have different ranges of validity.

\section{Failure of restricted weak type on the boundary}\label{sec:rwboundary}

For $1/r=1+1/q$ the example in Section~\ref{sec:strongboundary}
gives a large $L^r$ quasi-norm by integration over many levels. To see the limitation of
Theorem~\ref{th:dist} we need a large contribution at a single
level, with both inputs characteristic functions. We give a
variant of the periodic argument of Section~\ref{sec:joint}.
It works for each pair of slopes separately.

\begin{proposition}\label{prop:rwboundary}
There are absolute constants $c,\lambda_0>0$ such that for every
nondegenerate pair $\alpha,\beta$ and every $0<\lambda<\lambda_0$
there are sets $A,B\subset[0,1]$ of positive measure for which
\begin{equation}\label{eq:rwboundary}
 \frac{\lambda\,|\{|H_{\alpha,\beta}(\chi_A,\chi_B)|>\lambda\}|^{1+1/q}}
 {|A|\,|B|^{1/q}}\ge c\sqrt{\log\log(1/\lambda)}
 \qquad(1\le q\le\infty).
\end{equation}
The same assertion holds with the exponents on $|A|,|B|$
interchanged, possibly with different sets.
\end{proposition}

It suffices to treat the first assertion for $H_{1,\rho}$,
$\rho=\beta/\alpha\ne0,1$, by rescaling and exchanging the inputs.
In the nested test of Section~\ref{sec:joint} the contributions
arise on successive sets of decreasing measure. Here we retain
both parts at each division by using two copies of the preceding
pair of functions.
An auxiliary cosine in the first function gives a sine in the
output. Reflecting the auxiliary variables will isolate the sum
of these contributions. We need only the second and fourth powers
of this sum.

\subsection{Separation of the frequencies}

We use an ordered list of variables of two kinds, ordinary and
auxiliary, with normalized Lebesgue measure on the product.
Each auxiliary variable $t$ belongs to $\T$. For each ordinary
variable we need to follow both $x$ and $\rho x$ modulo one.
For such a variable $w$ define $u(w),v(w)$ modulo one as follows.
If $\rho=k/d$ in lowest terms, $d>0$, take $w\in\T$ and
$u=dw$, $v=kw$. If $\rho$ is irrational, take $w=(u,v)\in\T^2$.
In either case $u,v,u-v$ each have normalized Lebesgue measure
on $\T$ as their image measure. We use $w$ also for the full list,
and $u,v$ for the lists of the corresponding coordinates.

Let $I=[0,1]$. For $x\in I$ and a positive integer $M$, define
$w_M(x)$ by making the following substitutions modulo one at
position $j$, starting with $j=1$,
\[
 (w_M(x))_j=
 \begin{cases}
  M^j x &\text{for an auxiliary variable},\\
  M^j x/d &\text{for an ordinary variable if $\rho=k/d$},\\
  (M^j x,\rho M^j x)&\text{for an ordinary variable if $\rho$ is irrational}.
 \end{cases}
\]
Thus $u_j=M^j x$ and $v_j=\rho M^j x$ wherever these coordinates
occur.
For a first input $P(w)$ and a second input $Q(u)$, write
$P_M(x)=\chi_I(x)P(w_M(x))$ and similarly for $Q_M$.

We record the modification of Lemma~\ref{lowertransfer} needed
when nonzero frequencies can cancel. On a pair of Fourier
monomials write $\xi_j M^j,\eta_j M^j$ for their frequencies
in $x$ coming from position $j$. Set $\omega_j=\xi_j+\rho\eta_j$.
Define $Z(P,Q)$ on the product of $I$ and the circles by
multiplying the product of the monomials by
\[
 \begin{cases}
 -i\sgn(\omega_h),& h=\max\{j:\omega_j\ne0\},\\
 H_{1,\rho}(\chi_I,\chi_I)(x),&\text{if all $\omega_j$ vanish}.
 \end{cases}
\]
Extend by bilinearity to trigonometric polynomials. We show that
$Z$ extends to $L^3\times L^3$ with values in $L^{3/2}$ on the
product of $I$ and the circles. For bounded Borel inputs continuous
almost everywhere and every bounded Lipschitz function
$\varphi\colon\mathbb C\to\R$ we have
\begin{equation}\label{eq:bdlimit}
 \lim_{M\to\infty}\int_I \varphi\big(H_{1,\rho}(P_M,Q_M)(x)\big)\,\rd x
 =\int \varphi\big(Z(P,Q)(x,w)\big)\,\rd x\,\rd w .
\end{equation}

To see this, first observe that
\[
 \lim_{M\to\infty}\int_I U(x,w_M(x))\,\rd x
 =\int U(x,w)\,\rd x\,\rd w
\]
for bounded Borel functions $U$ continuous almost everywhere. For continuous $U$ this follows by trigonometric
approximation in the circle variables and the Riemann--Lebesgue
lemma, since every nonconstant monomial has frequency tending
to infinity in modulus. In the two-dimensional case this uses
the irrationality of $\rho$. Approximation from above and below
gives the assertion for Riemann integrable functions.
For a pair of monomials the factor in the transform at $0<x<1$ is
\[
 \frac1\pi\,\mathrm{p.v.}\int_{-a_x}^{b_x}
 e^{-2\pi i y\sum_j M^j\omega_j}\,\frac{\rd y}{y},
\]
where $(-a_x,b_x)$ is specified by $x-y,x-\rho y\in(0,1)$.
Here $a_x,b_x>0$. If some $\omega_j\ne0$, the highest nonzero
power of $M$ determines the sign of the sum for large $M$.
The Dirichlet integral on the symmetric part
and the Riemann--Lebesgue lemma on the remainder give precisely
the multiplier above in the limit. In the zero case it equals
$\pi^{-1}\log(b_x/a_x)$ for every $M$. The formula for the cutoffs
follows by smoothing the indicators at their endpoints. For fixed
$x\in(0,1)$ this leaves a neighborhood of $y=0$ unchanged, and
$L^3$ convergence of the inputs identifies the limit almost
everywhere by~\cite{grafakosli}. Thus for polynomials the
difference between the transform and $Z(P,Q)(x,w_M(x))$ tends
to zero almost everywhere. Bounded convergence after applying
$\varphi$ and the integration rule with $U=\varphi(Z(P,Q))$
prove~\eqref{eq:bdlimit}.

Taking $\varphi(z)=\min(|z|^{3/2},R)$ and then letting $R$
increase to infinity, we obtain from~\cite{grafakosli}
\[
 \|Z(P,Q)\|_{3/2}\le C\|P\|_3\|Q\|_3.
\]
Thus $Z$ extends by density. Approximate both inputs by Fourier
polynomials in $L^3$. For each fixed approximation the $L^3$
errors after substitution converge to the product space errors,
by the same integration rule. By bilinearity the upper limit
of the $L^{3/2}(I)$ error in the transforms for approximants
$P',Q'$ is therefore at most
\[
 C\big(\|P-P'\|_3\|Q\|_3+\|P'\|_3\|Q-Q'\|_3\big).
\]
The same bound holds for the error in $Z$. The Lipschitz
inequality now gives~\eqref{eq:bdlimit}.

\subsection{The odd part}

Let $P$ be even in each auxiliary variable. Denote by $Y(P,Q)$
half the difference of $Z(P,Q)$ and its reflection in all the
auxiliary variables simultaneously. Since $Q$ uses none of
these variables, reflection preserves the set of indices with
$\omega_j=0$. It changes the sign of the multiplier precisely
when the last nonzero frequency occurs in an auxiliary position.

To describe the contribution of the variables following this
position, define on any consecutive part of the list
\[
 \mathcal C(P,Q)(w)=
 \int P(w-w')Q(u(w)-v(w'))\,\rd w'
\]
with the integration over that part. This average retains just
the terms for which
every $\omega_j$ there vanishes. In an ordinary position with
$\rho=k/d$, a pair of indices $m$ in $w_j$ and $\ell$ in $u_j$
gives frequency $-m-k\ell=-d\omega_j$ in $w'_j$. In the
irrational case a pair of indices $(m_1,m_2)$ and $\ell$ gives
$(-m_1,-m_2-\ell)$, which vanishes precisely when
$m_1+\rho(m_2+\ell)=0$. An auxiliary position simply gives
the negative of the first frequency.
Also $\mathcal C(P,Q)$ is independent of all auxiliary variables,
since $Q$ does not involve them.

Let $P_i,Q_i$ be bounded functions as above on two consecutive
parts of the list, numbered $1,2$ in that order. We have
\begin{equation}\label{eq:bdproduct}
 Y(P_1P_2,Q_1Q_2)
 =Y(P_1,Q_1)\mathcal C(P_2,Q_2)+P_1Q_1Y(P_2,Q_2).
\end{equation}
In fact the first part determines the sign only if all frequencies
$\omega_j$ in the second part vanish. Otherwise the first factors
are simply multiplied. The term in which all frequencies cancel
is even in the auxiliary variables and disappears. This proves
the identity for polynomials and hence for bounded factors by
Fej\'er approximation in $L^3$, since $\|\mathcal C(P,Q)\|_\infty
\le\|P\|_2\|Q\|_2$ by Cauchy--Schwarz. In particular $Y$ is
independent of $x$. It is zero on a list without auxiliary
variables. On one auxiliary circle,
\[
 \theta(t)=\frac{1+\cos(2\pi t)}2,\qquad
 Y(\theta,1)=\tfrac12\sin(2\pi t).
\]

\subsection{Two copies of the preceding pair}

Fix a positive integer $n$ and set $\delta=2^{-n-6}$.
On one ordinary variable take $L(u)=\chi_{[0,1/2)}(u)$,
$R=1-L$. Start with $F=1$, $G=L$. At each step take two
copies $F_-,G_-$ and $F_+,G_+$ on disjoint lists of variables. Precede these lists, in the order $-,+$, by a new auxiliary variable $t$ followed by a new ordinary variable with coordinates $u,v$. Define the new pair by
\begin{equation}\label{eq:bdpair}
 \begin{aligned}
 F&=L F_-\big(1+\theta(t)(V_+-1)\big)+R F_+,\\
 G&=L G_-+R G_+,\qquad
 V_+=\prod_{j\ \mathrm{ordinary\ in}\ +}
       \frac{\chi_{\{\dist(v_j,\Z)<\delta\}}}{2\delta}.
 \end{aligned}
\end{equation}
Here $L,R$ use the new $u$. The factor multiplying $F_-$ is a convex combination of $1$ and $V_+$. It has integral one in the second list. Thus $F\ge0$, $\int F\,\rd w=1$, and $G$ is an indicator of integral $1/2$. Let $m_j$ be the number of ordinary variables after $j$ steps
and $A_j$ the corresponding supremum norm of $F$, keeping
$\delta$ fixed. Then $m_0=A_0=1$ and
\[
 m_{j+1}=1+2m_j,\qquad A_{j+1}\le A_j(2\delta)^{-m_j},
\]
since the two branches have disjoint supports and $V_+$ uses
exactly $m_j$ ordinary variables. Thus $m_j=2^{j+1}-1$ and
\[
 \|F\|_\infty=A_n\le(2\delta)^{-(2^{n+1}-2-n)}
                    \le(2\delta)^{-2^{n+1}}.
\]

The purpose of $V_+$ is to keep the value of the second input in the average instead of just its integral. Indeed, writing $B=\mathcal C(V_+,G_+)$ and changing variables in the average, we obtain
\[
 B(w)=\int V_+(w')G_+\big(u(w)-v(w)+v(w')\big)\,\rd w'
\]
on the second list. This equals $G_+(u-v)$ unless some $u_j-v_j$ is within $\delta$ of $0$ or $1/2$ modulo one. The exceptional measure is at most $4\delta\,2^{n+1}\le1/8$. Consequently $0\le B\le1$ and $\int(B-1/2)^2\,\rd w\ge 7/32$.

Writing $Y_\pm=Y(F_\pm,G_\pm)$, we claim that
\begin{equation}\label{eq:bdrec}
 Y(F,G)= L Y_-+R Y_+
       +\tfrac12\sin(2\pi t)\,\mathcal C(L,R)(B-1/2).
\end{equation}
Expand~\eqref{eq:bdpair} by bilinearity. First consider the term
in~\eqref{eq:bdproduct} in which the new
auxiliary variable determines the sign. Only $\theta(t)$ contributes.
Against $L G_-$ the factor $V_+-1$ has integral zero. Against
$R G_+$, the average of $L,R$ is $\mathcal C(L,R)$, the factor
$F_-$ integrates to one and $\mathcal C(V_+-1,G_+)=B-1/2$.
This gives the last term of~\eqref{eq:bdrec}.
For the remaining terms the new ordinary variable has zero odd
part, so $L,R$ multiply pointwise and the mixed products vanish.
For the term with $L^2=L$, apply~\eqref{eq:bdproduct} to the
two copies with $t$ fixed. The factor $1+\theta(t)(V_+-1)$ has
average one against $1$ and has zero odd part, since it uses
no auxiliary variable of the second list. This leaves $LY_-$.
For $R^2=R$ the first list is unused and we get $RY_+$. This proves~\eqref{eq:bdrec}.

Since $0\le R\le1$ and $u(w')$ is uniformly distributed,
\[
 0\le\mathcal C(L,R)(w)\le\int L(u(w)-u(w'))\,\rd w'=\tfrac12 .
\]
For fixed $w'$ the variable $s=u(w)-u(w')$ runs over the circle
with normalized measure. Thus
\[
 \int \mathcal C(L,R)\,\rd w=
 \int_\T L(s)\int R(s+u(w')-v(w'))\,\rd w'\,\rd s=\tfrac14,
\]
since $u-v$ also has normalized measure. It follows by
Cauchy--Schwarz that
\[
 \int\mathcal C(L,R)^2\,\rd w\ge1/16.
\]
The three factors in the last term of~\eqref{eq:bdrec}
use disjoint variables. Thus its squared $L^2$ norm is bounded
below by an absolute positive constant. Its integral in
$t$ vanishes and the first two terms have disjoint supports.
Thus, for an absolute constant $c_1>0$,
\[
 \int |Y(F,G)|^2\,\rd w\ge
 \tfrac12\int |Y_-|^2\,\rd w+\tfrac12\int |Y_+|^2\,\rd w+c_1.
\]
Both copies have the same squared norm as at the preceding step, with the terminal depth $n$ and hence $\delta=2^{-n-6}$ held fixed throughout the recursion. In particular one may take $c_1=(1/8)(1/16)(7/32)=7/4096$, since $\int_\T|\tfrac12\sin(2\pi t)|^2\,\rd t=1/8$. Hence after $n$ steps
$\int |Y(F,G)|^2\,\rd w\ge c_1 n$.

Fix the ordinary variables. At each step exactly one preceding
copy contributes. By~\eqref{eq:bdrec}, $Y(F,G)$ is therefore a sum
of $n$ terms $a_j\sin(2\pi t_j)$ in distinct auxiliary variables.
The coefficients depend only on the ordinary variables and satisfy
$|a_j|\le1/8$, since $\mathcal C(L,R)\le1/2$ and $|B-1/2|\le1/2$.
Writing $\mathbb E_t$ for integration in the auxiliary variables,
we obtain
\[
 \mathbb E_t |Y(F,G)|^4
 =\frac38\sum_j a_j^4+\frac32\sum_{j<k}a_j^2a_k^2
 \le\frac34\left(\sum_j a_j^2\right)^2
 \le\frac{3n^2}{16384}.
\]
Indeed, odd powers of a sine integrate to zero and its second
and fourth moments are $1/2$ and $3/8$. The same upper bound
holds after integrating in the ordinary variables.
Writing $E=\{|Y(F,G)|>\sqrt{c_1n/2}\}$, we obtain
\[
 c_1n\le\int |Y(F,G)|^2\,\rd w
 \le c_1n/2+|E|^{1/2}\left(\int |Y(F,G)|^4\,\rd w\right)^{1/2}.
\]
Consequently $|E|\ge c_2$, where we may take
$c_2=4096c_1^2/3=49/12288$, independently of $n$ and $\rho$.

\subsection{Passage to two characteristic functions}

Let $0<a\le(2\delta)^{2^{n+1}}$. Append a last ordinary variable
and take $\widetilde F=\chi_{\{0\le u_*<aF\}}$ using its coordinate
$u_*\in[0,1)$. Then $\int\widetilde F\,\rd w=a$ and
\[
 Y(\widetilde F,G)=aY(F,G).
\]
Indeed, the last variable has zero odd part and averaging in it
gives $aF$. Put $J_r=[(r-1)/m,r/m)$ and approximate
$\widetilde F$ by
\[
 F_m=\sum_{r=1}^m\chi_{\{aF\ge r/m\}}\chi_{J_r}(u_*).
\]
On the last variable $\mathcal C(\chi_{J_r}(u_*),1)=1/m$
by uniformity of $u_*$, and $Y(\chi_{J_r}(u_*),1)=0$ since
there is no auxiliary variable in this block.
Applying~\eqref{eq:bdproduct} term by term gives
$Y(F_m,G)=Y(\lfloor maF\rfloor/m,G)$, with the right side
computed on the original list. The two indicators $F_m$ and
$\widetilde F$ differ on a set of measure at most $1/m$,
and $\lfloor maF\rfloor/m$ converges uniformly to $aF$.
Passing to the limit by $L^3$ continuity in the first input
proves the identity. Wherever $|Y(\widetilde F,G)|>a\sqrt{c_1n/2}$,
at least one of the two reflected values of $Z$ has modulus
above that height. Since reflection preserves measure,
$|Z(\widetilde F,G)|>c_3 a\sqrt n$ on a set of measure at least
$c_2/2$, with $c_3=\sqrt{c_1/2}$.

Both indicators are continuous almost everywhere, since their
discontinuities are confined to interval boundaries and a graph
in the last coordinate. By~\eqref{eq:bdlimit}, for sufficiently
large $M$ their substitutions give sets $A,B\subset I$ with
$0<|A|\le2a$, $0<|B|\le1$ and
\[
 |\{x\in I:|H_{1,\rho}(\chi_A,\chi_B)(x)|>c_3 a\sqrt n\}|
 \ge c_2/4 .
\]
Indeed the two measures converge to $a$ and $1/2$ by the
integration rule. For the output, approximate the indicator of
the strict inequality from below by bounded Lipschitz functions.

Finally, take $n=\lfloor\log\log(1/\lambda)/(2\log 2)\rfloor$
and $a=\lambda/(c_3\sqrt n)$. For sufficiently small $\lambda$
this is admissible, since
$2^{n+1}\log(1/(2\delta))\le C(n+1)\sqrt{\log(1/\lambda)}
\le\tfrac12\log(1/\lambda)$.
Consequently $(2\delta)^{2^{n+1}}\ge\sqrt{\lambda}\ge a$
for all sufficiently small $\lambda$. Also the integer part
gives $n\ge\log\log(1/\lambda)/(4\log 2)$ once the quantity
being rounded down is at least two.
Since $1\le1+1/q\le2$, the quotient in~\eqref{eq:rwboundary}
is at least $(c_2/4)^2\lambda/(2a)\ge c\sqrt n$ simultaneously
for all $q$. The size of $M$ can depend on $\rho,n,a$, but the
constants in this lower bound are absolute. This proves
Proposition~\ref{prop:rwboundary}.\hfill$\square$

Consequently, when one input exponent is one, even the restricted
weak-type estimate fails. This rules out both weak type for general
inputs and strong type for characteristic functions. Even a weak
estimate assumed only for Schwartz functions would apply to these
sets by mollification, using convergence in $L^{3/2}$ of the
outputs and the strict level inequality. In particular, taking square roots in~\eqref{eq:rwboundary}
at $q=1$ gives
\[
 |\{|H_{\alpha,\beta}(\chi_A,\chi_B)|>\lambda\}|
 \ge c\sqrt{|A||B|/\lambda}\,[\log\log(1/\lambda)]^{1/4}.
\]
Thus for fixed nondegenerate slopes the logarithmic factor in
the first term of~\eqref{endpt:endpoint} cannot be replaced by
$o([\log\log(1/\lambda)]^{1/4})$ as $\lambda$ tends to zero.
The optimal loss remains undetermined.

\medskip
Our final comment concerns the value of the constant $M$ in Theorem~\ref{main}. 
A careful computer-assisted recording of the appearance of $M$ in this proof yields 
that   $M=776$ works in \eqref{mainquasi}. We believe this value 
can be significantly decreased. 

\section*{Acknowledgments}

The authors take responsibility for the development of the proof and its correctness and acknowledge the use of AI assistance in the preparation of this manuscript. The research
of Alves was supported by King Abdullah University of Science and Technology (KAUST) under Award No. ORFS-CRG12-2024-6430. The research of Grafakos was supported by the
Simons Foundation under Grant No. SFI-MPS-TSM-00012681.


\begin{thebibliography}{99}

\bibitem{AG} N. J. Alves and L. Grafakos, The bilinear Hilbert transform in the
full range of exponents, preprint, arXiv:2612.22828, 2026.

\bibitem{AGmaximal} N. J. Alves and L. Grafakos, The full boundedness range of the bilinear maximal function, preprint, arXiv:2612.21235, 2026.

\bibitem{bilykgrafakos2006distributional} D. Bilyk and L. Grafakos,
Distributional estimates for the bilinear Hilbert transform, \emph{J. Geom.
Anal.}, 16, 563--584, 2006.

\bibitem{Buckley} S. M. Buckley, Estimates for operator norms on weighted spaces
and reverse Jensen inequalities, \emph{Trans. Amer. Math. Soc.} 340, 253--272,
1993.

\bibitem{calderon1965commutators} A. P. Calder\'on, Commutators of singular
integral operators, \emph{Proc. Natl. Acad. Sci. USA}, 53, 1092--1099, 1965.


\bibitem{diplinio2026critical} F. Di Plinio, The critical line for modulation
invariant bilinear multipliers, preprint, arXiv:2611.02768, 2026.

\bibitem{grafakosli} L. Grafakos and X. Li, Uniform bounds for the bilinear
Hilbert transforms, I, \emph{Ann. of Math.} (2) 159, 889--933, 2004.

\bibitem{hu2026weak} B. Hu, Weak $L^{2/3}$ bounds for the bilinear Hilbert
transform, preprint, arXiv:2611.13598, 2026.

\bibitem{Hyt} T. P. Hyt\"onen, The sharp weighted bound for general
Calder\'on--Zygmund operators, \emph{Ann. of Math.} (2) 175, 1473--1506, 2012.

\bibitem{lacey1997p} M. Lacey and C. Thiele, $L^p$ estimates on the bilinear
Hilbert transform for $2<p<\infty$, \emph{Ann. of Math. (2)}, 146(3), 693--724,
1997.

\bibitem{LT} M. Lacey and C. Thiele, On Calder\'on's conjecture, \emph{Ann. of Math.} (2) 149, 475--496, 1999.

\bibitem{li} X. Li, Uniform bounds for the bilinear Hilbert transforms, II,
\emph{Rev. Mat. Iberoam.} 22, 1069--1126, 2006.

\bibitem{thiele2002uniform} C. Thiele, A uniform estimate, \emph{Ann. of Math. (2)}, 156(2), 519--563, 2002.

\bibitem{UW} G. Uraltsev and M. Warchalski, The full range of uniform bounds for
the bilinear Hilbert transform, preprint, arXiv:2205.09851, 2022.

\end{thebibliography}
\end{document}